\documentclass[10pt]{amsart}
\usepackage{amssymb}
\usepackage{enumerate, xspace}
\usepackage{enumitem}
\usepackage{mathrsfs}
\usepackage[normalem]{ulem}
\usepackage{bbm} 
\usepackage[backgroundcolor=blue!20!white, linecolor=blue!20!white,
textsize=footnotesize]{todonotes}
\usepackage{verbatim}
\usepackage[colorlinks=true,linkcolor=blue,citecolor=magenta]{hyperref}
\usepackage{bookmark}
\numberwithin{equation}{section}

\usepackage{crossreftools}

\makeatletter
\newcommand{\optionaldesc}[2]{
 #1\protected@edef\@currentlabel{#1}\label{#2}%
}
\makeatother

\makeindex
\newtheorem{theorem}{Theorem}[section]
\newtheorem{lemma}[theorem]{Lemma}

\newtheorem{proposition}[theorem]{Proposition}
\newtheorem{corollary}[theorem]{Corollary}

\newtheorem{definition}[theorem]{Definition}
\newtheorem{remark}[theorem]{Remark}

\newtheorem{assumption}[theorem]{Assumption}

\newcommand\bE{{\mathbb E}}

\newcommand\bG{{\mathbb G}}

\newcommand\bK{{\mathbb K}}
\newcommand\bL{{\mathbb L}}

\newcommand\bN{{\mathbb N}}

\newcommand\bR{{\mathbb R}}
\newcommand\bS{{\mathbb S}}
\newcommand\bT{{\mathbb T}}
\newcommand\bU{{\mathbb U}}
\newcommand\bV{{\mathbb V}}
\newcommand\bW{{\mathbb W}}

\newcommand\bZ{{\mathbb Z}}

\newcommand\boG{{\mathbf G}}

\newcommand\boP{{\mathbf P}}

\newcommand\cA{{\mathcal A}}

\newcommand\cC{{\mathcal C}}
\newcommand\cD{{\mathcal D}}

\newcommand\cF{{\mathcal F}}
\newcommand\cG{{\mathcal G}}
\newcommand\cH{{\mathcal H}}

\newcommand\cJ{{\mathcal J}}
\newcommand\cK{{\mathcal K}}

\newcommand\cM{{\mathcal M}}
\newcommand\cN{{\mathcal N}}
\newcommand\cO{{\mathcal O}}
\newcommand\cP{{\mathcal P}}
\newcommand\cQ{{\mathcal Q}}
\newcommand\cR{{\mathcal R}}
\newcommand\cS{{\mathcal S}}
\newcommand\cT{{\mathcal T}}
\newcommand\cU{{\mathcal U}}

\newcommand\cX{{\mathcal X}}

\newcommand\cZ{{\mathcal Z}}

\newcommand\fF{{\mathfrak F}}
\newcommand\fG{{\mathfrak G}}

\newcommand\fJ{{\mathfrak J}}

\newcommand\fO{{\mathfrak O}}
\newcommand\fP{{\mathfrak P}}

\newcommand\fR{{\mathfrak R}}
\newcommand\fS{{\mathfrak S}}

\newcommand\fd{{\mathfrak d}}
\newcommand\fe{{\mathfrak e}}

\newcommand\fg{{\mathfrak g}}
\newcommand\fh{{\mathfrak h}}

\newcommand\fl{{\mathfrak l}}
\newcommand\fm{{\mathfrak m}}

\newcommand\fq{{\mathfrak q}}
\newcommand\fr{{\mathfrak r}}
\newcommand\fs{{\mathfrak s}}
\newcommand\ft{{\mathfrak t}}

\newcommand\fv{{\mathfrak v}}

\newcommand\Id{{\mathbbm{1}}}
\newcommand\bdelta{{\boldsymbol \delta}}
\newcommand\ve{\varepsilon}
\newcommand\vf{\varphi}
\renewcommand{\ge}{\geqslant}
\renewcommand{\le}{\leqslant}
\renewcommand{\hat}{\widehat}
\renewcommand{\tilde}{\widetilde}
\renewcommand{\bar}{\overline}

\newcommand\Const{C_\#}
\newcommand\const{c_\#}

\newcommand{\para}{\boldsymbol a}
\newcommand{\parb}{\boldsymbol b}
\newcommand{\parc}{\boldsymbol c}

\newcommand{\matdesc}{heir}
\newcommand{\matdescs}{heirs}
\newcommand{\Matdescs}{Heirs}
\newcommand{\amatdesc}{an heir}
\newcommand{\Amatdesc}{An heir}

\begin{document}
\title[Sinai billiards in 3D]{Sinai billiards and the Lorentz gas in \\ dimension three}

\author{Giovanni Canestrari}
 \address{University of Toronto\\
 40 St. George Street, Toronto.}
\email{giovanni.canestrari@utoronto.ca}
 \author{Shuang Chen}
 \address{School of Mathematics and Statistics, Central China Normal University, Wuhan, Hubei 430079, P. R. China.}
 \email{schen@ccnu.edu.cn}
 
\author{Carlangelo Liverani}
 \address{Università di Roma Tor Vergata\\
 Via della Ricerca Scientifica 1, 00133 Roma, Italy.\endgraf
 University of Maryland, Maryland, USA.}
 \email{liverani@mat.uniroma2.it}
\date{\today}

\maketitle

\begin{abstract}
We show that the billiard map of Sinai billiards with finite horizon and spherical scatterers in 3D is exponentially mixing. This allows us to establish a CLT for the Lorentz gas with finite horizon. Our methods are based on a one-step expansion for a new boundary functional which takes into account the anisotropy of standard pairs and do not require any assumption on the complexity.
\end{abstract}
\tableofcontents
\section{Introduction}
Dispersing billiards are a cornerstone model in hyperbolic dynamics and in the statistical physics of hard-core interactions. Their interest goes back to Boltzmann, who used the gas of hard spheres to derive the laws of thermodynamics from microscopic dynamics. The first rigorous treatment is the paper of Sinai \cite{MR274721} in the 70s, which proved the ergodicity of dispersing billiards, that is, billiards with convex scatterers. Since then, the field has grown in multiple directions, and it has become an extremely active area of mathematical physics. The first results on statistical properties were proved in \cite{MR606459} with Markov partitions. Exponential decay of correlations was proved in \cite{MR1637655} with Young towers, and then extended in \cite{MR1675363} to a broader class of dispersing billiards. Decades later, the exponential decay of correlations was proved for the billiard flow in \cite{MR3742756}. Particularly relevant for the development of the field was the book \cite{MR2229799}, which laid a common ground of knowledge and terminology. Yet, all the above results are limited to two-dimensional billiards. 

For billiards in higher dimension there exist important results on the ergodic properties \cite{MR896880, MR1051504, MR1915299, MR2448022}, while the only quantitative results on the statistical properties are conditional on hypotheses on the complexity. Under such a hypothesis, exponential decay of correlations and the Central Limit Theorem, for H\"older observables of the billiard map, are proved in \cite{MR2453251}, by verifying the conditions of an abstract theorem of Chernov \cite{MR1675363}. For the Lorentz gas with finite horizon, in any dimension, the Central Limit Theorem and the invariance principle had been obtained in \cite{Che94}, again assuming bounded complexity; moreover, part of the construction is only outlined, and the argument uses that the singularities have bounded curvature, which is false in general \cite{MR2052299}. Whether the complexity hypotheses are generic is an open problem \cite{MR3716095}. As of today there is not a single known example where they can be verified, and there are cases in which they are violated \cite{MR2914139} (see also \cite{NT26} for a discussion of this topic).

In this paper we consider Sinai billiards in 3D with finite horizon, whose scatterers are spheres, possibly of different radii. Dispersing billiards with finite horizon exist by \cite{MR1924485, MR2059040}, but explicit examples have been found only recently \cite{Esl26, NT26}. We prove that the billiard map of these billiards is exponentially mixing (Theorem \ref{thm:main}). More precisely, exponential mixing follows (Theorem \ref{thm:decay}) from an equidistribution condition at one scale and one time, Assumption \ref{ass:EN}. This condition may look cumbersome but, in contrast with the traditional mixing assumption, it can in principle be checked by a computer. Moreover, it is implied by mixing (Theorem \ref{thm:E}), and these billiards are known to be mixing (Remark \ref{rem:mixing}). Next, we prove the Central Limit Theorem for the periodic Lorentz gas with finite horizon: if $q(t)$ is the position of the particle, then $q(t)/\sqrt{t}$ converges in law, as $t\to\infty$, to a Gaussian random variable (Theorem \ref{thm:lorentz}), which is nondegenerate (Corollary \ref{cor:lorentz-D}). To our knowledge, these are the first complete proofs of exponential mixing and of the Central Limit Theorem for billiards in dimension larger than two without assumptions on the complexity. 

The central objects of our investigation are \textit{standard pairs}. These are a particular class of measures which are smooth in directions close to the unstable one and singular in the others, with a control on the `complexity' of the geometry of their support. These objects have a long history in hyperbolic dynamics and were first employed by Pesin and Sinai \cite{MR721733} to prove the existence of SRB measures. Their modern formulation is due to Dolgopyat \cite{MR2241812}. The real strength of standard pairs appears in combination with \textit{coupling}. This is a technique of probabilistic origin, introduced into smooth dynamical systems by Lai-Sang Young \cite{MR1750438} and further developed in \cite{MR2241812,MR2219528,MR2499824}.\footnote{ In fact, it was previously used in abstract dynamical systems under the name of {\em joining}.} In the context of billiards,  standard pairs were used in combination with coupling, without towers, first in \cite{MR2219528} and then in \cite{MR2499824}. Finally, we mention that, motivated by questions in heat diffusion, the equidistribution for standard pairs \textit{for the billiard flow} was shown in \cite{MR3775149}.

The rough idea of coupling in hyperbolic systems is the following. One needs to show that there are a coupling time \(N_c\) and a fraction \(p_c \in (0,1)\) such that, for any two small unstable surfaces\footnote{Here, we mean submanifolds whose dimension is the unstable dimension and whose tangent spaces lie in the unstable cones. In particular, the intersection of an unstable manifold of the map with a small ball would be a natural choice.} \(W_1\) and \(W_2\) whose size is bounded from below, a fraction \(p_c\) of the mass of \(\cF^{N_c} (W_1)\) and of \(\cF^{N_c} (W_2)\) can be coupled along stable manifolds. We mention that coupling has been used also in higher dimensions, see Eslami \cite{Esl17} for multidimensional piecewise expanding maps, while discontinuous multidimensional hyperbolic maps are treated in \cite{MR1665752} by means of Young towers.

While some of our arguments are close in spirit to these references, we find it convenient to adopt a different coupling scheme, developed in \cite{MR5068786, Can26}, which in turn was inspired by \cite{MR3556527}. Instead of stable manifolds, we use a transversal between two unstable surfaces which plays the role of the stable manifolds, and we pair points with the same position and close momenta. The hyperbolicity of the dynamics makes the gaps between the momenta, and between the curvatures of the fronts, contract exponentially, although only for part of the mass. The mass that fails to stay coupled must be coupled again at later times. This allows us to avoid the construction of a hyperbolic product structure, made of Cantor rectangles of stable and unstable manifolds, which is at the core of the approach via Young towers and which in higher dimension is quite technical and requires a fine control of the regularity of the stable manifolds \cite{MR1665752}.

The main novelties of our approach are
\begin{enumerate}
\item[(A)] The introduction of a new characterization of approximate unstable manifolds, which is local rather than infinitesimal (Definition \ref{def:local-cone}).
\item[(B)] The introduction of a new functional that keeps track not only of the size of the boundary, but also of the \textit{anisotropy of the shape of the pieces} (Section \ref{sec:dir-families}). This allows us to define standard families whose evolution can be controlled  without any complexity assumption.
\item[(C)] The study of the evolution of standard pairs under the flow, rather than under the Poincaré map. This allows us to isolate the effect of a single collision, again avoiding complexity assumptions.
\item[(D)]  A direct proof, without coboundaries or stable manifolds, that periodic orbits detect the degeneracy of the variance (Theorem \ref{thm:CLT-var} and Corollary \ref{cor:lorentz-D}). For the Lorentz gas this criterion goes back to \cite[Section 6]{Che94}. The periodic orbits needed to apply it to the Lorentz gas always exist (Lemma \ref{lem:periodic}).
\end{enumerate}
Of the above, the most far-reaching point is probably (B), which tackles the problem of higher dimensional systems with strong anisotropies. We explain it in a little more detail. When a wave front meets a tangency, it is torn along an almost straight segment that crosses it, which coincides with the projection of the tangent collisions on the wave front. Near this tear the image is stretched enormously. However, this stretching happens only \textit{across} the tear: along the direction parallel to the discontinuity, the expansion stays bounded. It turns out that, because of this anisotropy, the old boundary is only mildly contracted, contrary to the case of 2D billiards. Moreover, the new boundary created by the singularity can be comparable to the old one. Hence, in one step the total boundary weight can grow, and choosing the size of the wave front does not help (contrary to the 2D case). 

The key observation, though, is the following. When a wave front with boundary of order one meets a tangency, the resulting piece from the colliding side is stretched enormously in one direction (we call these `spaghetti'-like standard pairs \textit{needles}). On the other hand, when a needle meets a tangency, its boundary essentially does not grow. If the tear is transversal to the needle, the boundary that it creates is small. If it is almost parallel to the needle, the new boundary can be as long as the old one, but the old boundary on the colliding side gets enormously contracted by the expansion. This suggests introducing a Lyapunov functional that takes into account also the \textit{shape} of standard pairs. We do so by adding a term to the traditional boundary Lyapunov function which measures the boundary in the direction in which it is smallest, and which is then small for a needle (Definition \ref{def:W}).

We restrict ourselves to three dimensions and spherical scatterers to present clearly the result and the techniques, but we expect the extension to arbitrary smooth strictly convex scatterers to be essentially routine, and we believe that this approach could have applications well beyond it. For billiards with corners or edges the above ideas could substantially simplify the problem, but some complexity estimates seem unavoidable (see \cite{MR3205751} for the two-dimensional case).

The paper is structured as follows. Section \ref{sec:setting} contains the setting and the results, and Section \ref{sec:basic} the basic properties of the billiard flow. Section \ref{sec:standard} introduces standard pairs, standard families and the functional $W$. Sections \ref{sec:evolution}--\ref{sec:density-inv} describe the evolution of a standard pair over one step and show that its images are again standard pairs. Section \ref{sec:boundary-evol}, the heart of the paper, proves that each step contracts $W$ up to an additive constant. Section \ref{sec:coupling-tools} develops the coupling, Section \ref{sec:decay} proves exponential mixing under Assumption \ref{ass:EN}, and Section \ref{sec:CLT} proves the Central Limit Theorem and its consequences for the Lorentz gas. Appendix \ref{app:E} deduces Assumption \ref{ass:EN} from mixing, Appendix \ref{app:density} contains the proofs of Lemmata \ref{lem:hole-free} and \ref{lem:domains}, and Appendix \ref{app:periodic} constructs periodic orbits with displacement prescribed modulo \(2\bZ^3\), needed to prove the nondegeneracy of the variance.\\
A final comment on notation: we denote by $\Const$ (large) and $\const$ (small) positive constants, possibly different at each occurrence; what they depend on is explained after the list of symbols, at the end of the paper.

\subsection*{Lean}\ \\
The results of the paper are all formalized in Lean, where the finite horizon and the mixing of the billiard map are hypotheses. The Lean formalization can be found at \url{https://github.com/carlangelo-liverani/Billiard3D}. It follows the text closely, apart from a few places where the Lean statement is slightly more general, or the text relies on the literature and Lean supplies a direct proof.

\subsection*{AI statement}\ \\
We began this project in November 2024 and started adopting AI in September 2026 through the Claude models Opus and Fable. While all the core ideas and much of the core text that made this work possible came before the adoption of AI, we used models to test, verify and simplify some technical computations. In the final stage of the work, we used AI to help us polish and write some more or less standard proofs.  Finally, the Lean formalization is entirely AI-generated under the authors' direction and revised by them.

\subsection*{Acknowledgments}\ \\
We thank Oliver Butterley for reviewing the Lean code and for useful suggestions on its presentation. G.C. and C.L. acknowledge membership in the GNFM/INDAM and the UMI group DinAmicI.

\section{Setting and result}\label{sec:setting}
Let $\bT^3$ be the three-dimensional torus, $\{B_j\}_j$ finitely many closed balls of radii $\kappa_j^{-1}$, whose lifts to $\bR^3$ are pairwise disjoint, and let 
\[
\cD = \bT^3 \setminus \cup_j \operatorname{int}B_j
\]
be the configuration space.  We write $\kappa$ for $\kappa_j$ when it is clear which obstacle $B_j$ we are considering, for example the one of a given collision, and we let $\kappa_{\min}=\min_j\kappa_j$. The flow $\Phi_t$ describes a point particle performing linear motion and elastic reflections with the obstacles. By energy conservation, the speed is constant and by a simple time rescaling we can assume it to be one. Then, the phase space is given by \(\Omega_0=\cD\times \bS^{2}\),
which can be seen as a subset of \(\bR^6\). In what follows, we identify $\bS^{2}$ with $\{p\in\bR^3\;:\;\|p\|=1\}$. We can then use the coordinates $(q, p) \in\Omega_0$, 
where $q$ is the position and $p$ the velocity (or momentum, since we assume the particle's mass is $1$). It is sometimes convenient to define the quotient
\begin{equation}\label{eq:Omega_def}
\Omega = \{ (q, p)\mid q \in \cD , \quad p \in \bS^{2}\} /\sim
\end{equation} 
as the phase space for the billiard flow $\Phi_t:\Omega\to \Omega$, where $\sim$ identifies ingoing and outgoing velocity vectors at the collisions, via the reflection with respect to the boundary of the scatterer at $q\in \partial \cD$. In this way, $\Phi_t$ becomes a continuous flow. Writing $(q(t),p(t))=\Phi_t(q,p)$, we denote by $\tau: \Omega \to \bR_+ \cup\{0\}$ the collision time,
\begin{equation}\label{eq:tau-def-here}
\tau(q,p) = \inf \{t > 0: q+tp \in \partial \cD \quad \text{and} \quad \langle p,n(q + tp)\rangle<0\}.
\end{equation}
Here and from now on we denote by $n(q)$ the unit normal at $q \in \partial\cD$ pointing into $\cD$. In particular, according to the equation above, tangent contacts are not considered collisions as the incoming momentum has to point inside the scatterer. At a collision we choose as representative of the class in $\Omega$ the one with outgoing velocity.

We assume that the billiard has finite horizon. This means that every straight line in $\bT^3$ meets the interior of some obstacle. Under this assumption, there exists $L>0$ such that every segment of length $2L$ meets the interior of some obstacle. Indeed, the sets 
\[
 \{(q,p) \in \bT^3\times\bS^2 : q+tp\in\operatorname{int}\cup_jB_j\text{ for some }|t|\le m\}
\]
are open, increasing in $m$ and by the finite horizon assumption they cover all $\bT^3\times\bS^2$. Hence, by compactness of $\bT^3\times\bS^2$, we have that $\tau \leq \tau_{\max}$ for some \(\tau_{\max} >0\). Moreover, since the lifts of the scatterers to $\bR^3$ are closed, disjoint and form a periodic array, they are at distance at least some $\tau_{\min}>0$ from each other. Hence, for all \((q,p) \in \Omega\), $q\in \partial \cD$ and $\langle p,n(q)\rangle \ge 0$ we have that
\[
0 < \tau_{\min}\leq  \tau(q,p) \leq \tau_{\max} < \infty.
\]
The following observation from \cite[Lemma 4.1]{MR2052299} follows by a refinement of the argument above and will be crucial to show the existence of an invariant family of divergent wave fronts. At a collision, we denote by $\vf$ the angle between the outgoing velocity and the normal. That is, for any \((q, p) \in \Omega\), \(q \in \partial \cD\) and \(p\) any outgoing velocity, we set \(\cos \vf = \langle p,n(q)\rangle \).
\begin{lemma}\label{def:mild-tangency}
There exist $\vf_0\in(0,\frac\pi2)$ and $M\in\bN$, $M\ge1$, such that no orbit of the flow has more than $M$ consecutive near-tangent collisions, that is, collisions with $|\vf|>\vf_0$.
\end{lemma}
The main result of the paper concerns the billiard map. Let \(\cM\) be the cross section identified by hitting a scatterer
\[
\cM = \{(q,p)\;:\; q\in\partial \cD, \text{ } p\in\bS^2,\ \langle p,n(q)\rangle\geq 0\}.
\]
The points of $\cM$ are the states of the particle just after a collision. The billiard map $\cF :\cM\to\cM$ is the map induced by the flow \(\Phi_t\) on the cross section \(\cM\). It is well known that \(\cF\) preserves the probability measure
\[
d\mu = c \langle p,n(q)\rangle dA(q) d\omega(p),
\]
where $dA$ is the area on $\partial \cD$, $d\omega$ the area on $\bS^2$ and $c>0$ a normalizing constant.

For $\alpha\in(0,1]$ let $C^\alpha(\cM)$ be the space of the $\alpha$-H\"older functions on $\cM$. For \(f : \cM \to \bR\), we write
\[
\|f\|_{\alpha} = \sup_{\cM}|f| + \sup_{x\neq y}\frac{|f(x)-f(y)|}{\|x-y\|^{\alpha}}.
\]
Here, $\|x-y\|$ is the natural Euclidean distance of $\bT^3 \times \bS^2 \subseteq \bT^3 \times \bR^3$. We present the main result on exponential mixing in two ways. The first assumes an equidistribution property at some finite scale. Roughly speaking, we fix a partition of the phase space into sufficiently small cells, and we ask that, after a fixed number of collisions, every standard family gives to each cell at least a fixed fraction of the measure of the cell. See Assumption \ref{ass:EN} for the precise statement. See also Definition \ref{def:standard-family} for the meaning of standard families and Definition \ref{def:E} for this particular notion of equidistribution. 
\begin{theorem}[Exponential mixing I]\label{thm:decay}
Suppose that Assumption \ref{ass:EN} is verified. Then for every $\alpha\in(0,1]$ there exist $C>0$ and $\vartheta\in(0,1)$ such that, for all $f,g\in C^\alpha(\cM)$ and $n\ge 0$,
\[
\left|\int_{\cM} f\circ \cF^n g d\mu - \int_{\cM} f d\mu\int_{\cM} g d\mu\right|\leq C\|f\|_{\alpha}\|g\|_{\alpha}\vartheta^{n}.
\]
\end{theorem}
Theorem \ref{thm:decay} is proved in Section \ref{sec:proof-main}.
\begin{theorem}[Exponential mixing II]\label{thm:main}
Mixing implies exponential mixing: if the billiard map is mixing, then for every $\alpha\in(0,1]$ there exist $C>0$ and $\vartheta\in(0,1)$ such that, for all $f,g\in C^\alpha(\cM)$ and $n\ge 0$,
\[
\left|\int_{\cM} f\circ \cF^n g d\mu - \int_{\cM} f d\mu\int_{\cM} g d\mu\right|\leq C\|f\|_{\alpha}\|g\|_{\alpha}\vartheta^{n}.
\]
\end{theorem}
\begin{proof}
By Theorem \ref{thm:E}, the mixing of the billiard map implies that  $(\frac12,\ve_0)$-equidistribution holds (see Definition \ref{def:E}) for any \(\ve_0 >0\). Hence, Assumption \ref{ass:EN} is verified and Theorem \ref{thm:decay} applies.
\end{proof}
The assumption in the first statement definitely looks more cumbersome. Its interest lies in the fact that, in principle, it can be checked by a computer.

\begin{remark}\label{rem:mixing}
In \cite{MR896880} the authors investigate systems of \(N\) rigid disks and balls on the torus. As a byproduct of that analysis, they prove that the billiard map of a dispersing billiard is ergodic, in any dimension (see Section 4, after Theorem 5'). In dimension larger than two, the treatment of the singularities required the corrections of \cite{MR1915299} (see also \cite{MR1051504}, where Theorem 7.1 gives the K-property of the flow), which apply to spherical scatterers. No assumption on the complexity is needed. The same argument applies to all the iterates of the map, since they have the same stable and unstable manifolds and the map cannot permute cyclically the ergodic components of an iterate (see the end of the proof of Theorem 4.4 in \cite{MR2448022}); hence they are all ergodic. Since the map is hyperbolic, this implies the K-property and mixing (see  Remark 4.5 in \cite{MR2448022}). Therefore, our Theorem \ref{thm:main} implies that all Sinai billiards in 3D with spherical scatterers and finite horizon are exponentially mixing. For concrete examples of such systems see \cite{Esl26, NT26}.
\end{remark}

A somewhat routine yet important consequence of the results above is the Central Limit Theorem, stated in Proposition \ref{thm:CLT}. Here we state what it says about a physically relevant model, the periodic \emph{Lorentz gas}: the motion of the particle in the cover $\bR^3$ of $\bT^3$, among the lifts of the obstacles. In the rest of this section we assume that the billiard map is mixing, both for the table and for the {\em doubled table}, that is, the same obstacles on $(\bR/2\bZ)^3$. By Remark \ref{rem:mixing} this hypothesis is always met in the tables we investigate here.\footnote{In the Lean formalization, instead, mixing is an explicit hypothesis of each theorem. That is, the results below are proved there as conditional statements: if the billiard map, of the table or of the doubled table, is mixing, then the conclusion holds.}

For $x=(q,p)\in\cM$ let $\varkappa(x)=\tau(x)p\in\bR^3$ be the displacement in the cover between two collisions. We call \emph{adapted H\"older} with exponent $\alpha\in(0,1]$ any bounded Borel function $f:\cM\to\bR^d$ such that $\|f(x)-f(y)\|\le C\|x-y\|^\alpha$ for some $C>0$ and all $x=(q,p)$, $y=(q',p')$ that are on the same obstacle, have $\langle p,n(q)\rangle>0$, $\langle p',n(q')\rangle>0$ and collide with the same next obstacle in the cover. H\"older functions belong to that class. By \eqref{eq:tau-explicit}, both $\tau$ and $\varkappa$ are adapted H\"older with exponent $\alpha=1/2$. For an adapted H\"older $f$ with $\int f\,d\mu=0$, consider the \(d\times d\) matrix
\begin{equation}\label{eq:CLT-cov}
\Sigma_f=\int_{\cM} f\otimes f\,d\mu+\sum_{k\ge1}\int_{\cM}\big(f\otimes f\circ\cF^k+f\circ\cF^k\otimes f\big)\,d\mu .
\end{equation}
By Proposition \ref{thm:CLT} the series converges exponentially fast, and $\Sigma_f$ is the covariance in the Central Limit Theorem for $f$. By time reversal, $\int_{\cM}\varkappa\,d\mu=0$.

\begin{theorem}[Diffusion]\label{thm:lorentz}
Let $q(t)\in\bR^3$ be the position at time $t$ of the particle of the periodic Lorentz gas, with initial condition distributed according to a probability measure absolutely continuous with respect to the Liouville measure on a fundamental domain. Then $t^{-\frac12}q(t)$ converges in law to $\cN(0,D)$, with $D=\Sigma_\varkappa/\int_{\cM} \tau d\mu$.
\end{theorem}

To establish a satisfactory CLT one needs to know whether  $\Sigma_\varkappa$ can be degenerate.\\
A point $a\in\cM$ is \emph{periodic}, of period $q\in \bN$, $q\ge1$, if $\cF^qa=a$, and it is \emph{nonsingular} if its orbit has no tangent contact.

\begin{theorem}[Positive variance]\label{thm:CLT-var}
Let $f$ be adapted H\"older, with $\int_{\cM} f\,d\mu=0$, and let $a$ be a nonsingular periodic point, of period $q$. If $\xi\in\bR^d$ and $\Sigma_f\,\xi=0$, then $\big\langle\xi,\sum_{k<q}f(\cF^ka)\big\rangle=0$.
\end{theorem}
For a nonsingular periodic point $a$ of period $q$, the vector $w(a)=\sum_{k<q}\varkappa(\cF^ka)$ is the displacement of the particle, in the cover, during one period.
\begin{lemma}[Periodic orbits]\label{lem:periodic}
For every $\nu\in\bZ^3$ there is a nonsingular periodic point $a$ such that $w(a)\in\nu+2\bZ^3$. In particular, there are three nonsingular periodic points whose displacements are linearly independent.
\end{lemma}
Lemma \ref{lem:periodic} is proved in Appendix \ref{app:periodic}. The existence of three such points was already argued by Chernov \cite[Section 6]{Che94}, assuming bounded complexity and using stable and unstable manifolds. We take from there the idea of passing to a larger torus, but we find the orbits by minimizing the length of a closed polygon, with no assumption on the complexity.
\begin{corollary}\label{cor:lorentz-D}
The kernel of the matrix $D$ of Theorem \ref{thm:lorentz} is orthogonal to $w(a)$, for every nonsingular periodic point $a$. Hence, by Lemma \ref{lem:periodic}, $D$ is positive definite.
\end{corollary}
Theorems \ref{thm:lorentz}, \ref{thm:CLT-var} and Corollary \ref{cor:lorentz-D} are proved in Section \ref{sec:CLT}.

\section{Basic properties of the billiard}\label{sec:basic}
In this section we describe basic properties of the billiard flow and, in particular, we compute the differential in suitable coordinates. The billiard flow is a free flight with elastic reflection. For \((q, p) \in \Omega\) and \(t \geq 0\), let \((q(t), p(t)) = \Phi_t(q,p)\). In the absence of collisions,
\begin{equation}\label{eq:no_collisions}
\begin{split}
&q(t)=q+pt\\
&p(t)=p.
\end{split}
\end{equation}
Recalling \eqref{eq:tau-def-here} for the definition of \(\tau\), for any given \((q,p) \in \Omega\), we let \((q_{-}, p_{-}) = \lim_{t \uparrow \tau}\Phi_t (q,p)\) be the state just before the collision and \((q_{+}, p_+) = \Phi_{\tau}(q,p)\) just after. At the collision, the equation of motion is
\begin{equation}\label{eq:coll}
\begin{split}
&q_+=q_{-}\\
&p_+=p_{-}-2\langle p_{-},n(q_-)\rangle n(q_-) = p -2\langle p ,n(q_-)\rangle n(q_-).
\end{split}
\end{equation}
The above two equations entirely define the flow \(\Phi_t\) for all times. For \((q,p) \in \Omega\) and \((\bdelta q, \bdelta p)\) in the tangent space \(T_{(q,p)}\Omega\), we denote by \((\bdelta q (t), \bdelta p(t)) = d\Phi_t (\bdelta q, \bdelta p)\) the evolution of tangent vectors under the differential of the flow. Here, and whenever we differentiate the flow or the collision time, we assume that the orbit has no tangent contact in the time under consideration, since otherwise the derivative may fail to exist. We also assume that $t$ is not a collision time, since there the velocity is discontinuous; at a collision time $\tau$ we denote by $(\bdelta q(\tau),\bdelta p(\tau))$ and $(\bdelta q(\tau_+),\bdelta p(\tau_+))$ the limits from the left and from the right. As can be easily verified from \eqref{eq:no_collisions} and \eqref{eq:coll}, the billiard flow is a contact flow, meaning that
\begin{equation}\label{eq:contact}
\text{if }\langle \bdelta q, p\rangle=0\text{ then } \langle \bdelta q(t),p(t)\rangle=0 \; \textrm{ for all such } t\geq 0.
\end{equation}
Moreover, \(\langle \bdelta p, p\rangle = 0\) by the conservation of energy, and the sub-bundle \(V\subseteq T\Omega\),
\[
V(q,p)=\{(\bdelta q,\bdelta p)\in\bR^{6}\;:\; \langle \bdelta q, p\rangle=\langle \bdelta p, p\rangle=0\}
\]
is invariant in the sense that $d\Phi_t V(q,p)=V(\Phi_t(q,p))$. From now on we will always consider tangent vectors in \(V\) unless otherwise stated. For $q \in\partial\cD$ and $p\in\bS^2$ with $\langle p,n(q)\rangle\neq0$, we define the following linear operators in \(\bR^3\). For any \(\xi \in \bR^3\), set
\[
\begin{split}
    \cR(q)\xi =& \xi -2\langle \xi,n(q)\rangle n(q), \quad \Pi(q,p)\xi = \xi -\frac{\langle \xi,n(q)\rangle}{\langle p, n(q)\rangle}p, \\
    & \cK(q) \xi =\kappa (\xi-n\langle n,\xi\rangle) = \kappa (\Id - n \otimes n) \xi.
\end{split}
\]
The operator \(\cR(q)\) reflects momenta with respect to the plane orthogonal to the normal at \(q \in \partial \cD\), \(\Pi(q,p)\) projects an infinitesimal displacement onto the tangent space at \(q \in \partial \cD\) along the direction \(p\) and $\cK(q)$ is the curvature of the boundary of the obstacle, which maps an infinitesimal displacement on the boundary of a scatterer into the corresponding infinitesimal displacement of the normal.\footnote{For general strictly convex obstacles, $\cK(q)$ is a positive definite symmetric operator on $T_q\partial\cD$.} It is convenient to think of \(\cR(q) : \bR^3 \to \bR^3\), $\Pi(q,p): \bR^3 \to T_q\partial\cD$ and \(\cK(q) : T_{q}\partial \cD \to T_{q}\partial \cD\), where \(T_{q}\partial \cD\) has to be interpreted as a subspace of \(\bR^3\). 

We denote by $\bdelta q_\pm$, $\bdelta p_+$ the derivatives of $q_\pm$, $p_+$, as functions of $(q,p)$, in the direction $(\bdelta q,\bdelta p)$.
\begin{lemma}\label{lem:collder-lemma}
  We have that 
  \begin{equation}\label{eq:collder}
\begin{split}
\bdelta q_+=&\bdelta q_-=\bdelta q+\tau \bdelta p-\frac{\langle n(q_+), \bdelta q+\tau\bdelta p\rangle}{\langle p,n(q_+)\rangle} p=\Pi(q_+,p)(\bdelta q+\tau\bdelta p)\\
\bdelta p_+=&\bdelta p -2\langle \bdelta p,n(q_-)\rangle n(q_-)-2\langle p, n(q_+)\rangle \Pi(q_+,p_+)^*\cK(q_+)\bdelta q_-.
\end{split}
\end{equation}
\end{lemma}
\begin{proof}
Consider \((q,p) \in \Omega\) and \((q_{\pm}, p_{\pm})\) as defined above. By definition of \(\tau\), we have that $\langle p, n(q_-)\rangle < 0$, i.e., in our convention tangent collisions count as no collision. Here \(n\) is the normal of some obstacle \(B_i\). We first show that $\tau$ is smooth at a non-grazing collision. Denoting by $c$ the centre of $B_i$, \(\tau\) is the smaller root of the equation 
\[
\|q+\tau p-c\|^2=\kappa^{-2},
\]
which characterizes the collision between the trajectory and the obstacle. The discriminant of the equation above is $4\kappa^{-2}\langle p,n(q_-)\rangle^2$, which is strictly bigger than \(0\) at a non-grazing collision. Moreover, since there are no tangent contacts before the collision, the nearby orbits also have their next collision with $B_i$. Hence, \(\tau\) depends smoothly on \(p\) and \(q\) (as also \(n(q_-)\) does). Differentiating the identity $\|q+\tau(q,p)p-c\|^2=\kappa^{-2}$ in the direction of the tangent vector $(\bdelta q,\bdelta p)$, we get
\[
0=\langle\bdelta q_-, n(q_-)\rangle=\langle \bdelta q+\langle\nabla \tau, (\bdelta q,\bdelta p)\rangle p+\tau\bdelta p, n(q_-)\rangle.
\]
The identity $\|q+\tau p-c\|^2=\kappa^{-2}$ defines $\tau$ also for $p\in\bR^3$ close to $\bS^2$, so we can take $(\bdelta q,\bdelta p)$ arbitrary, and the equation above implies that
\begin{equation}\label{eq:tauder}
\nabla \tau=\frac{-1}{\langle p,n(q_-)\rangle}(n(q_-),\tau n(q_-)).
\end{equation}
We can then finally compute $(\bdelta q_+,\bdelta p_+)$. By differentiating \eqref{eq:coll} at the point $(q_-,p_-)$ and recalling the definition of \(\Pi(q,p)\), we obtain
\begin{equation}
\begin{split}
\bdelta q_+=&\bdelta q_-=\bdelta q+\tau \bdelta p-\frac{\langle n(q_+), \bdelta q+\tau\bdelta p\rangle}{\langle p,n(q_+)\rangle} p=\Pi(q_+,p)(\bdelta q+\tau\bdelta p)\\
\bdelta p_+=&\bdelta p -2\langle \bdelta p,n(q_-)\rangle n(q_-)-2\langle p, n(q_+)\rangle \Pi(q_+,p_+)^*\cK(q_+)\bdelta q_-.
\end{split}
\end{equation}
Here, we also used that the differential of $n$ at $q_-$ is $\cK(q_-)$, that $\langle n,\bdelta q_-\rangle=0$, $\langle p_+,n\rangle=-\langle p,n\rangle$ and $\langle p_+,\bdelta q_-\rangle=\langle p,\bdelta q_-\rangle$. This concludes the proof of the lemma.
\end{proof}

For \((\bdelta q, \bdelta p) \in V(q,p)\), we find it convenient to set \(\widetilde{\bdelta q} = \bdelta q + \tau \bdelta p\). In the next lemma we compute the differential of the flow.
\begin{lemma}\label{lem:aa}
 Assume that the trajectory undergoes a single collision before time \(t\) at \(q_{-} = q_{+}\). Then
\begin{equation}\label{eq:deriv_flow-2}
\begin{split}
\bdelta q(t)&= \cR(q_{-}) \widetilde{\bdelta q} +(t-\tau)\bdelta p_+\\
\bdelta p(t)&=\cR \bdelta p + 2\cos \vf \Pi(q_+,p_+)^*\cK(q_+)\bdelta q_+.
\end{split}
\end{equation}
\end{lemma}
\begin{proof}
Combining equations \eqref{eq:no_collisions}, \eqref{eq:coll}, we obtain, for the particle after just one collision,
\begin{equation}\label{eq:q-two} 
(q(t),p(t))=(q_++(t-\tau(q,p))p_+, p_+).
\end{equation} 
By equations \eqref{eq:q-two} and \eqref{eq:tauder}, and since $\langle p_-, n(q_-)\rangle =-\cos\vf<0$, we obtain
\begin{equation}\label{eq:deriv_flow}
\begin{split}
\bdelta q(t)&= \bdelta q_-+(t-\tau)\bdelta p_+-\frac{1}{\cos\vf}\langle n,\bdelta q+\tau \bdelta p\rangle p_+,\\
\bdelta p(t)&=\bdelta p_+.
\end{split}
\end{equation}
The statement follows by combining the equation above with Lemma \ref{lem:collder-lemma}.
\end{proof}

\subsection{Adapted coordinates in tangent space}\label{sec:adapted-coordinates}\ \\
The previous two lemmata compute the differential \(d\Phi_t\) across one collision in the usual coordinates. As noticed in \cite{MR2052299}, 3D billiards are highly anisotropic. As we will see, by choosing vectors in particular cones in the tangent space, one can ensure an expansion of order \(\gtrsim 1\) (possibly very close to one) in all directions and an expansion of order \(1/\cos \vf\) in a particular direction identified by the tangency. To better emphasize this anisotropic expansion, we will occasionally need `rotated' coordinates in the tangent space. Let
\begin{equation}\label{eq:eta-piu}
\begin{split}
&\eta=n(q_-)-\langle n(q_-),p\rangle p, \quad \eta_+=n(q_-)-\langle n(q_-),p_+\rangle p_+.
\end{split}
\end{equation}
Note that $\|\eta\|=\|\eta_+\|=\sin\vf$, so that 
\[
\hat\eta=\frac{1}{\sin\vf}\eta \text{ }\text{ and }\text{ } \hat\eta_+=-\frac{1}{\sin\vf}\eta_+
\]
are unit vectors (if $\vf=0$, take any unit vector $\hat\eta=\hat\eta_+$ orthogonal to $p$). The next lemma collects the identities we need in these coordinates.
\begin{lemma}\label{lem:phit_differential}
Set $n=n(q_-)$ and $\Pi_+ = \Pi(q_+,p_+) = \Id-\frac1{\cos\vf}p_+\otimes n$. Then the following algebraic relations hold
\[
\begin{split}
\eta&=n+\cos\vf\,p\\
\eta_+&=n-\cos\vf\,p_+\\
\cR\hat\eta&=\hat\eta_+\\
n&=-\sin\vf\,\hat\eta_++\cos\vf\,p_+\\
\Pi(q_+,p)\cR&=\cR\Pi_+\\
(\Id-n\otimes n)\cR&=\Id-n\otimes n\\
(\Id-n\otimes n)\Pi_+&=\Pi_+\\
\Pi_+^*\Pi_+&=\Id-p_+\otimes p_++\tan^2\vf\,\hat\eta_+\otimes\hat\eta_+.
\end{split}
\]
\end{lemma}

\begin{proof}
These relations follow by a direct linear algebra computation from $\langle p,n\rangle=-\cos\vf$, $\langle p_+,n\rangle=\cos\vf$, $\cR=\Id-2n\otimes n$ and $\cR p=p_+$. For the last one, expand $\Pi_+^*\Pi_+$ and use the expression of $n$ in the fourth line.
\end{proof}
Thus, combining the last four items of the list, Lemma \ref{lem:aa} and \eqref{eq:eta-piu}, we see that, in a collision, the component of $\widetilde{\bdelta q}$ along $\hat\eta$ contributes to $\bdelta p(t)$ with the factor $2\kappa/\cos\vf$ and the one orthogonal to $\hat\eta$ with the factor $2\kappa\cos\vf$. After a subsequent free flight, small but bounded from below, this causes the anisotropic expansion of wave fronts that we mentioned at the beginning of this subsection. Wave fronts are a particular class of geometrical objects invariant under the flow that we precisely define in Section \ref{sec:local-cones}.

\subsection{Lagrangian subspaces}\label{subsec:Lagrangian-subspaces}\ \\
A central object in our analysis will be \textit{wave fronts}. To define them it is convenient to consider their infinitesimal versions, which are Lagrangian subspaces. Roughly speaking, a Lagrangian subspace is determined by the ratio \(\bdelta p/\bdelta q\). Let $B$ be a symmetric matrix such that \(Bp = 0\). The corresponding Lagrangian space is 
\[
\bV_{q,p}(B):=\{(v, Bv)\;:\;v\in{\bR^3},\,\langle v,p\rangle=0\}.
\]
Note that \(\bV_{q,p}(B) \subset V(q,p)\) for any choice of \(B\) as above. Given an initial matrix $B\ge0$, we denote by $B(t)$ the matrix associated to the space $d\Phi_t(\bV_{q,p}(B))$. For each symmetric matrix $\tilde B\ge0$ with $\tilde Bp=0$, we set
\begin{equation}\label{eq:GcK}
\begin{split}
&\bU_t(\tilde B)=(\Id+t \tilde B)^{-1}\tilde B\\
&\bK(\tilde B)=\cR \tilde B\cR +2\kappa\cos\vf \Pi(q_+,p_+)^*(\Id-n\otimes n)\Pi(q_+,p)\cR\\
& \phantom{\bK(\tilde B)}=\cR \tilde B\cR +2\kappa\cos\vf \Pi(q_+,p_+)^*\Pi(q_+,p_+)\\
& \phantom{\bK(\tilde B)}=\cR \tilde B\cR +2\kappa\cos\vf\left[\Id-p_+\otimes p_++\tan^2\vf\,\hat\eta_+\otimes\hat\eta_+\right].
\end{split}
\end{equation}
The equations above are nothing but the equations of motion for Lagrangian subspaces, where the first line corresponds to free flight and the second to collisions, see also \cite[Equations (2.2) and (2.3)]{MR2052299}. The equalities in the last equation follow directly from Lemma \ref{lem:phit_differential}. The following lemma translates the effect of free flights and collisions into the defocusing nature of Lagrangian subspaces. For a vector \(\xi\), we denote \(\xi^{\perp} = \{\zeta \in \bR^3: \langle \xi, \zeta \rangle = 0\}\).
\begin{lemma}\label{eq:bound}
For each $t\geq 0$, $\bU_t$ and $\bK$ map positive matrices to positive matrices. In addition, if for some \(b\ge 0\), $\tilde B\geq b\Id$ on $p^\perp$, then, on $p^\perp$ and on $p_+^\perp$ respectively, we have
\[
\begin{split}
&\frac{b}{1+tb}\Id\leq\bU_t(\tilde B)\leq t^{-1}\Id\quad(t>0),\\
&\bK(\tilde B)\geq b\Id.
\end{split}
\]
\end{lemma}
\begin{proof}
The first assertion is the case $b=0$ of the second. Since $\langle(\Id+t\tilde B)w,w\rangle\ge\|w\|^2$, $\Id+t\tilde B$ is invertible on $p^\perp$. Given $v\in p^\perp$, let $w=(\Id+t\tilde B)^{-1}v$, so that $v=w+t\tilde Bw$ and $\bU_t(\tilde B)v=\tilde Bw$. Expanding $\|v\|^2$, we obtain the two identities
\[
\begin{split}
&\|v\|^2-t\langle \bU_t(\tilde B)v,v\rangle=\|w\|^2+t\langle\tilde Bw,w\rangle,\\
&(1+tb)\langle \bU_t(\tilde B)v,v\rangle-b\|v\|^2\\
&\qquad=\langle\tilde Bw,w\rangle-b\|w\|^2+t\big(\|\tilde Bw\|^2-b\langle\tilde Bw,w\rangle\big).
\end{split}
\]
Both terms are non-negative. The first inequality is a consequence of the fact that \(\tilde B\) is positive. As for the second, by assumption and by Cauchy--Schwarz, $b\|w\|^2\le\langle\tilde Bw,w\rangle\le\|\tilde Bw\|\|w\|$, so that $b\|w\|\le\|\tilde Bw\|$. Hence $b\langle\tilde Bw,w\rangle\le b\|\tilde Bw\|\|w\|\le\|\tilde Bw\|^2$. The non-negativity of the first line gives the right inequality in the first line of the statement while the non-negativity of the second term gives the left inequality in the same line. Finally, if $\langle v,p_+\rangle=0$, we have
\[
\begin{split}
\langle v,\bK(\tilde B)v\rangle=&\langle \cR v,\tilde B \cR v\rangle+2\kappa \cos \vf\langle \Pi(q_+,p_+)v, (\Id-n\otimes n)\Pi(q_+,p_+)v\rangle\\
&\geq b\|v\|^2+2\kappa \cos \vf\| \Pi(q_+,p_+)v\|^2\geq b\|v\|^2,
\end{split}
\]
since $\cR v\perp p$ and $\|\cR v\|=\|v\|$.
\end{proof}
The next lemma motivates the interpretation of \(\bU_t\) and \(\bK\) that we gave before.
\begin{lemma}\label{eq:B-evol}
Suppose that \((q,p)\) undergoes a single collision before time \(t\) and that $B\ge0$. Then
\[
B(t)=\bU_{t-\tau}(\bK(\bU_\tau(B))).
\]
\end{lemma}
\begin{proof}
Let $(\bdelta q,\bdelta p)$ be a tangent vector with $\bdelta p=\tilde B\bdelta q$. If there is no collision before time \(s\), then $\bdelta q(s)=\bdelta q+s\,\bdelta p=(\Id+s\tilde B)\bdelta q$ and $\bdelta p(s)=\bdelta p=\tilde B\bdelta q$. Hence
\[
\bdelta p(s)=\tilde B(\Id+s\tilde B)^{-1}\bdelta q(s)=\bU_s(\tilde B)\bdelta q(s).
\]
At the collision instead, by Lemma \ref{lem:aa} with $t$ tending to $\tau$ from above, we have that $\bdelta q(\tau_+)=\cR\bdelta q(\tau)$ and $\bdelta p(\tau_+)=\cR\bdelta p(\tau)+2\kappa\cos\vf\,\Pi(q_+,p_+)^*(\Id-n\otimes n)\Pi(q_+,p)\bdelta q(\tau)$. Hence, if $\bdelta p(\tau)=\tilde B\bdelta q(\tau)$, since $\bdelta q(\tau)=\cR\bdelta q(\tau_+)$ and by the definition of $\bK$, we have
\[
\begin{split}
\bdelta p(\tau_+)&=\big[\cR\tilde B+2\kappa\cos\vf\,\Pi(q_+,p_+)^*(\Id-n\otimes n)\Pi(q_+,p)\big]\bdelta q(\tau)\\
&=\big[\cR\tilde B\cR+2\kappa\cos\vf\,\Pi(q_+,p_+)^*(\Id-n\otimes n)\Pi(q_+,p)\cR\big]\bdelta q(\tau_+)\\
&=\bK(\tilde B)\bdelta q(\tau_+).
\end{split}
\]
Let now $\bdelta p=B\bdelta q$ and $\bdelta p (t)= B(t) \bdelta q(t)$. Applying the above to the free flight up to time $\tau$, to the collision and to the free flight from $\tau$ to $t$, we obtain
\[
\begin{split}
\bdelta p(\tau)=\bU_\tau(B)&\bdelta q(\tau),\qquad \bdelta p(\tau_+)=\bK(\bU_\tau(B))\bdelta q(\tau_+), \quad \text{and}\\
\bdelta p(t)&=\bU_{t-\tau}(\bK(\bU_\tau(B)))\bdelta q(t),
\end{split}
\]
that is, $B(t)=\bU_{t-\tau}(\bK(\bU_\tau(B)))$. This matrix is symmetric and $B(t)p(t)=0$, as required. Indeed, if $\tilde B\ge0$ is symmetric and $\tilde Bp=0$, then $\bU_s(\tilde B)$ is symmetric and $\bU_s(\tilde B)p=0$. Moreover, by \eqref{eq:GcK}, $\bK(\tilde B)$ is symmetric and, since $\cR p_+=p$ and $\Pi(q_+,p_+)p_+=0$,
\[
\bK(\tilde B)p_+=\cR\tilde Bp+2\kappa\cos\vf\,\Pi(q_+,p_+)^*\Pi(q_+,p_+)p_+=0 .
\]
\end{proof}
We will often compare the curvatures of two fronts after a collision. Consider a collision with angle $\vf$, $\cos\vf>0$, taking place at time $\tau\in[0,\tau_{\max}]$. Let also $s\in[\frac18\tau_{\min},\tau_{\max}]$ be some time after the collision and  $B\ge0$ a symmetric matrix with $Bp=0$. Let
\begin{equation}\label{eq:Theta}
    \begin{split}
&X=\bU_\tau(B),\quad \Theta_0=\cR X\cR+2\kappa\cos\vf\,(\Id-p_+\otimes p_+),\\
& \Theta=\Theta_0+\frac{2\kappa}{\cos\vf}\,\eta_+\otimes\eta_+ .
    \end{split}
\end{equation}
$X$ is the curvature at some point of the front just before the collision and, by \eqref{eq:GcK} and recalling $\hat\eta_+=-\eta_+/\sin\vf$, we have that $\Theta=\bK(X)$ is the one just after. Hence, by Lemma \ref{eq:B-evol}, if this is the only collision before the time $\tau+s$,
\begin{equation}\label{eq:sXO}
B(\tau+s)=\bU_s(\Theta) .
\end{equation}
Consider two matrices \(B\) and \(B'\) associated to two Lagrangian subspaces. Let \(\tau\), \(s\), \(\vf\), \(n\), etc. be associated to the collision of the trajectory associated to \(B\) and let a prime denote the same quantities for the collision of the trajectory carrying \(B'\) with a sphere of the same radius. Finally, let
\begin{equation}\label{eq:Delta-def}
\begin{split}
\Delta=|\tau-\tau'|+|s-s'|&+|\cos\vf-\cos\vf'|+\|n-n'\|\\
&+\|p-p'\|+\|p_+-p_+'\|+\|\eta_+-\eta_+'\| .
\end{split}
\end{equation}
The next lemma investigates the difference of resulting curvatures as a function of the parameters involved in the collision. Before stating it, we isolate two facts, which follow from Definition \eqref{eq:GcK} of $\bU_\sigma$ by a direct computation: for symmetric matrices $Y,Y'\ge0$ and any $\sigma\ge0$,
\begin{equation}\label{eq:Gamma-facts}
\begin{split}
&\bU_\sigma(Y)-\bU_\sigma(Y')=(\Id+\sigma Y)^{-1}(Y-Y')(\Id+\sigma Y')^{-1},\\
&\partial_\sigma\bU_\sigma(Y)=-\bU_\sigma(Y)^2 .
\end{split}
\end{equation}
Moreover, since \(Y \ge 0\), we have that $\|(\Id+\sigma Y)^{-1}\|\le1$, so that $\|\bU_\sigma(Y)\|\le\|Y\|$, and, for $\sigma>0$, $\|\bU_\sigma(Y)\|\le\sigma^{-1}$.
\begin{lemma}\label{lem:two-fronts}
Let $\|B\|,\|B'\|\le C_B$ for some \(C_B >0\). In this lemma the constants $\Const$, $\const$ depend only on the table and on $C_B$. Let $\omega\le1$ be the norm of $(\Id+\tau B)^{-1}$ on $p^\perp$. Then, for all $\sigma\in[\frac18\tau_{\min},\tau_{\max}]$,
\begin{equation}\label{eq:key-eta}
\|(\Id+\sigma\Theta)^{-1}\eta_+\|\le\Const\cos\vf .
\end{equation}
Moreover, the curvatures after the two collisions satisfy
\begin{equation}\label{eq:two-fronts}
\begin{split}
\|\bU_s(\Theta)-\bU_{s'}(\Theta')\|&\le\omega\,\|B-B'\|+\Const\Delta ,\\
\|(\bU_s(\Theta)-\bU_{s'}(\Theta'))\,\eta_+\|&\le\Const\big(\cos\vf\,\|B-B'\|+\Delta\big).
\end{split}
\end{equation}
Finally, the number $J_0=\cos\vf\,\det(\Id+s\Theta)\det(\Id+\tau B)$ belongs to $[\const,\Const]$ and
\[
|\ln J_0-\ln J_0'|\le\Const\big(\|B-B'\|+\Delta\big).
\]
\end{lemma}
\begin{proof}
Note that $0\le X\le C_B$ and $0\le\Theta_0\le\Const$. We start with \eqref{eq:key-eta}: near a tangency $1/\cos\vf$ is large, but the flight after the collision compensates it. Let $v=(\Id+\sigma\Theta_0)^{-1}\eta_+$. Applying $\Id+\sigma\Theta$ to $v$ one checks that
\[
(\Id+\sigma\Theta)^{-1}\eta_+=\frac{\cos\vf}{\cos\vf+2\kappa\sigma\langle\eta_+,v\rangle}\,v .
\]
Since $\|\eta_+\|=\sin\vf$ and $\Id\le\Id+\sigma\Theta_0\le\Const$, we have $\|v\|\le1$ and $\langle\eta_+,v\rangle\ge\const\sin^2\vf$. Hence the denominator is at least $\cos^2\vf+\const\sin^2\vf\ge\const$.

Next, we prove \eqref{eq:two-fronts}, starting with the flight before the collision. By \eqref{eq:Gamma-facts}, $\|\bU_\tau(B')-\bU_{\tau'}(B')\|\le C_B^2|\tau-\tau'|$ and
\[
\bU_\tau(B)-\bU_\tau(B')=(\Id+\tau B)^{-1}(B-B')(\Id+\tau B')^{-1} .
\]
Since $(\Id+\tau B)^{-1}p=p$, the first factor is the sum of $p\otimes p$ and of its restriction to $p^\perp$, while $\|(B-B')p\|=\|B'(p-p')\|\le C_B\Delta$. Hence $\|X-X'\|\le\omega\|B-B'\|+\Const\Delta$, and $\|\Theta_0-\Theta_0'\|$ satisfies the same bound.

For the flight after the collision, since $s,s'\ge\frac18\tau_{\min}$, $\|\bU_s(\Theta')-\bU_{s'}(\Theta')\|\le64\tau_{\min}^{-2}|s-s'|$. Moreover,
\begin{equation}\label{eq:Theta-diff}
\begin{split}
\bU_s(\Theta)-\bU_s(\Theta')&=(\Id+s\Theta')^{-1}(\Theta-\Theta')(\Id+s\Theta)^{-1},\\
\Theta-\Theta'&=(\Theta_0-\Theta_0')+2\kappa\Big[\frac{(\eta_+-\eta_+')\otimes\eta_+}{\cos\vf}+\frac{\eta_+'\otimes(\eta_+-\eta_+')}{\cos\vf'}\\
&\qquad+\frac{\cos\vf'-\cos\vf}{\cos\vf\,\cos\vf'}\,\eta_+'\otimes\eta_+\Big].
\end{split}
\end{equation}
By \eqref{eq:key-eta}, $(\Id+s\Theta)^{-1}\eta_+$ and $(\Id+s\Theta')^{-1}\eta_+'$ have norm at most $\Const\cos\vf$ and $\Const\cos\vf'$, which cancels the denominators. So the terms in the square bracket contribute at most $\Const\Delta$, and the first one at most $\|\Theta_0-\Theta_0'\|$. This is the first bound. For the second one, let $v_1=(\Id+s\Theta)^{-1}\eta_+$, so that $\|v_1\|\le\Const\cos\vf$. The term with $\Theta_0-\Theta_0'$ is at most $\Const\cos\vf\,(\|B-B'\|+\Delta)$. In the others $|\langle\eta_+,v_1\rangle|\le\Const\cos\vf$ cancels $\cos\vf$, and $\cos\vf'$ is cancelled as before, so they are at most $\Const\Delta$.

Finally, with $v=(\Id+s\Theta_0)^{-1}\eta_+$, we have 
\[\cos\vf\det(\Id+s\Theta)=\det(\Id+s\Theta_0)\,\big(\cos\vf+2\kappa s\langle\eta_+,v\rangle\big).
\] 
Hence
\[
J_0=\det(\Id+\tau B)\,\det(\Id+s\Theta_0)\,\big(\cos\vf+2\kappa s\langle\eta_+,v\rangle\big),
\]
where the last factor is at least $\const$, by the proof of \eqref{eq:key-eta}, and it is a Lipschitz function of $\cos\vf$, $s$, $\eta_+$ and $\Theta_0$. Since $|\ln\det M-\ln\det M'|\le3\|M-M'\|$ for symmetric matrices $M,M'\ge\Id$, the claim follows from the bounds on $\Theta_0-\Theta_0'$ and on the difference of the parameters of the collision.
\end{proof}

\subsection{Local cones and wave fronts}\label{sec:local-cones}\ \\
Lemma \ref{eq:B-evol} describes the evolution of Lagrangian subspaces. In this subsection we define wave fronts as local but not infinitesimal surfaces that are invariant under the dynamics. The reader may see the next discussion as a local version of  the infinitesimal analysis of Section \ref{subsec:Lagrangian-subspaces}. In this subsection we work in the cover $\bR^3$ of $\bT^3$. That is, the sets and the orbits are lifted, and two collisions are with the same obstacle if they are with the same lift. For $x=(q,p)$, $x'=(q',p')$ in $\Omega_0$, we set
\begin{equation}\label{eq:secant-ml}
\fm(x,x')=\langle q'-q,p'-p\rangle \text{ }\text{ and }\text{ }\fl(x,x')=\langle q'-q,p'+p\rangle .
\end{equation}
\begin{definition}\label{def:monotone}
A set $W\subset\Omega_0$ is {\em monotone} if, for all $x,x'\in W$,
\[
|\fl(x,x')|\le\fm(x,x').
\]
\end{definition}
The monotone condition is equivalent to
$\langle q'-q,p\rangle\le 0\le\langle q'-q,p'\rangle$ for all $x,x'\in W$. This means that for any \((q_*, p_*)\in W\), the positions of the other points of \(W\) stay behind the hyperplane through \(q_*\) orthogonal to \(p_*\), and this can be seen as a convexity condition on the front. If $W$ is a submanifold, letting \(x'\to x\) one recovers
$\langle\bdelta q,p\rangle=0$ and $\langle\bdelta q,\bdelta p\rangle\ge 0$ for
the tangent vectors of \(W\).  Monotonicity gives in particular that $\fm(x,x')\ge 0$. The next condition strengthens this to a quantitative lower bound which implies that the trajectories diverge at a definite rate.
\begin{definition}\label{def:local-cone}
Let $\para,\parb\ge0$. A set $W\subset\Omega_0$ satisfies the {\em local cone condition} with parameters $(\para,\parb)$ if it is monotone and, for all \(x=(q,p),\ x'=(q',p')\in W\),
\begin{equation}\label{eq:SC}
\fm(x,x')\ge\para\|q'-q\|^2+\parb\|p'-p\|^2.
\end{equation}
We call any such set a \emph{wave front} or simply a \emph{front}.
\end{definition}
The local cone condition becomes useful when at least one of $\para,\parb$ is strictly positive, but here we define this larger class. Clearly, subsets of sets that satisfy the local cone condition also satisfy it, and the property is invariant under rigid motions.  We now begin to investigate the invariance of Definition \ref{def:local-cone}.

Here and in the following, when we apply the flow to a point $(q,p)\in\Omega_0$ with $q\in\partial\cD$, we assume that $p$ is outgoing, according to the convention of Section \ref{sec:setting}. Let $x,x'\in\Omega_0$ and $t>0$. If the orbits of $x$ and $x'$ have no collisions in $(0,t]$, then 
\begin{equation}\label{eq:no-collision-global-cones}
\fm(\Phi_tx,\Phi_tx')=\fm(x,x')+t\|p'-p\|^2 \quad \text{and} \quad \fl(\Phi_tx,\Phi_tx')=\fl(x,x').
\end{equation}
We say that the orbits of $x$ and $x'$ have the {\em same itinerary} on $(0,t]$ if they have the same number $n$ of collisions in $(0,t]$ and for each $k$ their $k$-th collisions are with the same obstacle. Moreover, we require that the collisions are interlaced in the following sense: denoting by $T_k,T_k'$ the times of the $k$-th collisions for \(x\) and \(x'\), we have that $\max\{T_k,T_k'\}<\min\{T_{k+1},T_{k+1}'\}$ for $1\le k \le n-1$. Equivalently, there are $0=t_0<t_1<\dots<t_m=t$ such that on each $(t_{k-1},t_k]$ either both orbits have no collision, or both have exactly one collision with the same obstacle. We start by proving that the monotone condition is invariant under the flow.
\begin{lemma}\label{lem:monotone-inv}
Let \(t>0\) and \(W \subset \Omega_0\) be a monotone set such that any two points in \(W\) have the same itinerary up to time \(t\). Then \(\Phi_t (W)\) is monotone.
\end{lemma}
\begin{proof}
By \eqref{eq:no-collision-global-cones} when there are no collisions $\fm$ does not decrease and $\fl$ does not change. It is then sufficient to treat the case of one collision, since the general case follows by induction on the intervals $(t_{k-1},t_k]$ above. We now pick any two points \(x =(q,p)\) and \(x' = (q', p')\) in \(W\) and we show that their evolutions satisfy the monotone condition. Recall the notations $q_-=q+\tau p$, $q_-'=q'+\tau'p'$ for the collision points and $\cos\vf=-\langle p,n(q_-)\rangle$, $\cos\vf'=-\langle p',n(q_{-}')\rangle$. Then,
\begin{equation}\label{eq:flow-one-coll}
\Phi_t x=(q_-+(t-\tau)p(t),p(t)),
\end{equation}
with $p(t)=p+2\cos\vf\,n(q_-)$, and similarly for $x'$. Since $\fm-\fl=-2\langle q'-q,p\rangle$ and $\fm+\fl=2\langle q'-q,p'\rangle$, the fact that the two points $\Phi_t x$ and $\Phi_t x'$ satisfy the monotone relation is equivalent to 
\[
\langle q'(t)-q(t),p(t)\rangle\le 0\le\langle q'(t)-q(t),p'(t)\rangle.
\]
Since $t-\tau'\ge0$ and $\langle p'(t),p(t)\rangle\le1$,
\[
\begin{split}
\langle q'(t)-q(t),p(t)\rangle &= \langle q_-'-q_-,p(t)\rangle+(t-\tau')\langle p'(t),p(t)\rangle-(t-\tau)\\
&\le\langle q_-'-q_-,p(t)\rangle+\tau-\tau'.
\end{split}
\]
By the convexity of the obstacle, $\langle q_-'-q_-,n(q_-)\rangle\le0$, so that 
\[
\langle q_-'-q_-,p(t)\rangle\le\langle q_-'-q_-,p\rangle.
\]
Finally, since $\tau'\ge0$ and $\langle p',p\rangle\le1$,
\[
\langle q_-'-q_-,p\rangle=\langle q'-q,p\rangle+\tau'\langle p',p\rangle-\tau\le\langle q'-q,p\rangle+\tau'-\tau.
\]
Collecting the three inequalities, we obtain that $\langle q'(t)-q(t),p(t)\rangle\le\langle q'-q,p\rangle\le0$. Exchanging the roles of $x$ and $x'$ we obtain $\langle q'(t)-q(t),p'(t)\rangle\ge\langle q'-q,p'\rangle\ge0$. Hence the two points $\Phi_tx$ and $\Phi_tx'$ satisfy the monotone condition. Since $x,x'\in W$ are arbitrary, this proves the statement of the lemma.
\end{proof}
The next lemma is the local version of the fact that a collision can only increase the curvature of a front.
\begin{lemma}\label{lem:secant}
Let $x=(q,p)$, $x'=(q',p')$, $t>0$, and assume that $x$ and $x'$ have the same itinerary on $(0,t]$ with one collision. Then $\fm(\Phi_tx,\Phi_tx')\ge\fm(x,x')$.
\end{lemma}
\begin{proof}
We use the notation of the proof of Lemma \ref{lem:monotone-inv}, with $\tau=\tau(x)$ and $\tau'=\tau(x')$. By \eqref{eq:flow-one-coll}, and since $\|p'(t)-p(t)\|^2=2-2\langle p(t),p'(t)\rangle$,
\begin{equation}\label{eq:m-after}
\fm(\Phi_tx,\Phi_tx')=\langle q_-'-q_-,p'(t)-p(t)\rangle+\frac{2t-\tau-\tau'}2\|p'(t)-p(t)\|^2 .
\end{equation}
Since $p(t)=p+2\cos\vf\,n(q_-)$ and $p'(t)=p'+2\cos\vf'\,n(q_-')$,
\begin{equation}\label{eq:m-collision}
\begin{split}
\langle q_-'-q_-,p'(t)-p(t)\rangle=\ &\langle q_-'-q_-,p'-p\rangle\\
&+2\cos\vf'\langle q_-'-q_-,n(q_-')\rangle\\
&-2\cos\vf\langle q_-'-q_-,n(q_-)\rangle ,
\end{split}
\end{equation}
and the last two terms are non-negative, since $\langle q_-'-q_-,n(q_-')\rangle\ge0\ge\langle q_-'-q_-,n(q_-)\rangle$ by the convexity of the obstacle. Finally, since $q_-'-q_-=q'-q+\tau'p'-\tau p$,
\begin{equation}\label{eq:m-before}
\langle q_-'-q_-,p'-p\rangle=\fm(x,x')+\frac{\tau+\tau'}2\|p'-p\|^2\ge\fm(x,x').
\end{equation}
Since $\tau,\tau'\le t$, the claim follows.
\end{proof}

As is geometrically intuitive, the convexity of the front, guaranteed by the positivity of \(\fm\), determines the growth of the distance between two points.
\begin{lemma}\label{lem:distances}
Let $t>0$ and  $x=(q,p)$, $x'=(q',p')$ be two points with the same itinerary on \((0, t]\). Then
\begin{equation}\label{eq:dist-grows}
\|q'(t)-q(t)\|^2\ge\|q'-q\|^2+2t\,\fm(x,x').
\end{equation}
\end{lemma}
\begin{proof}
If there are no collisions, then $q'(t)-q(t)=q'-q+t(p'-p)$. Expanding the square we obtain
\begin{equation}\label{eq:dist-free}
\|q'-q+t(p'-p)\|^2=\|q'-q\|^2+2t\,\fm(x,x')+t^2\|p'-p\|^2 ,
\end{equation}
which implies \eqref{eq:dist-grows}. Assume now that there is one collision. We use the notation of the proof of Lemma \ref{lem:monotone-inv}. By \eqref{eq:flow-one-coll},
\[
q'(t)-q(t)=q_-'-q_-+(t-\tau')\,p'(t)-(t-\tau)\,p(t).
\]
Replacing $p(t)$ and $p'(t)$ by $p$ and $p'$ on the right hand side gives $q'-q+t(p'-p)$. Since all the velocities have norm one, comparing the squared norms of the two expressions yields
\begin{equation}\label{eq:dist-identity}
\begin{split}
\|q'(t)-q(t)\|^2=\ &\|q'-q+t(p'-p)\|^2\\
&+(t-\tau)(t-\tau')\left(\|p'(t)-p(t)\|^2-\|p'-p\|^2\right)\\
&+2\big\langle q_-'-q_-,(t-\tau')(p'(t)-p')-(t-\tau)(p(t)-p)\big\rangle .
\end{split}
\end{equation}
The last term is non-negative. Indeed $p(t)-p=2\cos\vf\,n(q_-)$ and $p'(t)-p'=2\cos\vf'\,n(q_-')$, while $\langle q_-'-q_-,n(q_-')\rangle\ge0\ge\langle q_-'-q_-,n(q_-)\rangle$ by the convexity of the obstacle. Hence, by \eqref{eq:dist-free},
\[
\begin{split}
    \|q'(t)-q(t)\|^2&\ge\|q'-q\|^2+2t\,\fm(x,x')\\
    &+\left[t^2-(t-\tau)(t-\tau')\right]\|p'-p\|^2+(t-\tau)(t-\tau')\|p'(t)-p(t)\|^2,
\end{split}
\]
and \eqref{eq:dist-grows} follows since $0\le(t-\tau)(t-\tau')\le t^2$. In general, let $s=t_{m-1}$, with $t_k$ as in the definition of same itinerary. By induction on $m$,
\[
\begin{split}
\|q'(t)-q(t)\|^2&\ge\|q'(s)-q(s)\|^2+2(t-s)\,\fm(\Phi_sx,\Phi_sx')\\
&\ge\|q'-q\|^2+2s\,\fm(x,x')+2(t-s)\,\fm(x,x'),
\end{split}
\]
since $\fm$ does not decrease along the flow by \eqref{eq:no-collision-global-cones} and Lemma \ref{lem:secant}.
\end{proof}
In particular, if we consider points in a front satisfying the local cone condition, the squared distances grow (at least) linearly. The next lemma shows how the parameters of the local cone condition change in a time interval with at most one collision. 
\begin{lemma}\label{lem:secant-cone}
Let \(t>0\) and $x,x'$ be two points with the same itinerary in $(0,t]$ and exactly one collision, such that \(|\fl(x,x')|\le\fm(x,x')\) and \(\fm(x,x')\ge\para\|q'-q\|^2\), for some $\para\ge0$. Then
\begin{equation}\label{eq:secant-cone}
\begin{split}
&\fm(\Phi_tx,\Phi_tx')\ge\para_1\|q'(t)-q(t)\|^2+\parb_1\|p'(t)-p(t)\|^2,\\
&\para_1=\min\left\{\frac{\hat\para}{1+2t\hat\para},\frac1{4t}\right\},\quad \parb_1=\frac34(t-\bar\tau),
\end{split}
\end{equation}
where $\hat\para=\para+\frac\kappa2(\cos\vf+\cos\vf')$ and $\bar\tau=\frac{\tau+\tau'}2$. If instead there are no collisions in $(0,t]$, \eqref{eq:secant-cone} holds with $\hat\para=\para$ and $\parb_1=\frac34t$.
\end{lemma}
\begin{proof}
We use the notation of the proof of Lemma \ref{lem:monotone-inv}. Since the obstacle is a sphere of radius $\kappa^{-1}$, we have $\langle q_-'-q_-,n(q_-')\rangle=-\langle q_-'-q_-,n(q_-)\rangle=\frac\kappa2\|q_-'-q_-\|^2$. Let
\[
\fg=\frac\kappa2(\cos\vf+\cos\vf')\|q_-'-q_-\|^2 .
\]
Since $\langle q'-q,p\rangle\le0\le\langle q'-q,p'\rangle$ (that is, $|\fl|\le\fm$) the front is divergent, and so \(\|q_{-}' - q_{-}\| \ge \|q'-q\|\): indeed
\[
\|q_-'-q_-\|^2=\|q'-q\|^2+2\tau'\langle q'-q,p'\rangle-2\tau\langle q'-q,p\rangle+\|\tau'p'-\tau p\|^2 .
\]
Hence,
\begin{equation}\label{eq:g-bound}
    \fg\ge\frac\kappa2(\cos\vf+\cos\vf')\|q'-q\|^2.
\end{equation}
This will be useful later on. By \eqref{eq:m-after}, \eqref{eq:m-collision} and \eqref{eq:m-before} we have that
\begin{equation}\label{eq:m-identity}
\fm(\Phi_tx,\Phi_tx')=\fm(x,x')+\bar\tau\|p'-p\|^2+2\fg+(t-\bar\tau)\|p'(t)-p(t)\|^2 .
\end{equation}
Next, we estimate the distance from above. The last term of \eqref{eq:dist-identity} is equal to $2\kappa\left[(t-\tau)\cos\vf+(t-\tau')\cos\vf'\right]\|q_-'-q_-\|^2$, which is at most $4t\fg$. Moreover, $t^2-(t-\tau)(t-\tau')\le2t\bar\tau$ and $(t-\tau)(t-\tau')\le t(t-\bar\tau)$. Hence, by \eqref{eq:dist-identity} and \eqref{eq:dist-free},
\[
\|q'(t)-q(t)\|^2\le\|q'-q\|^2+2t\,\fm(x,x')+2t\bar\tau\|p'-p\|^2+t(t-\bar\tau)\|p'(t)-p(t)\|^2+4t\fg .
\]
We multiply this inequality by $\para_1\le\frac1{4t}$ and subtract it from \eqref{eq:m-identity}. Dropping non-negative terms, we obtain
\[
\begin{split}
\fm(\Phi_tx,\Phi_tx')&-\para_1\|q'(t)-q(t)\|^2-\parb_1\|p'(t)-p(t)\|^2\\
&\ge(1-2t\para_1)\fm(x,x')+\fg-\para_1\|q'-q\|^2 .
\end{split}
\]
By \eqref{eq:g-bound} and, since $0\le1-2t\para_1\le1$, the right hand side is at least
\[
\left[(1-2t\para_1)\hat\para-\para_1\right]\|q'-q\|^2\ge0,
\]
where the last inequality is equivalent to $\para_1(1+2t\hat\para)\le\hat\para$.

If there are no collisions, then $\fm(\Phi_tx,\Phi_tx')=\fm(x,x')+t\|p'-p\|^2$ by \eqref{eq:no-collision-global-cones}, and the distance is given by \eqref{eq:dist-free}. The same computation, with $\fg=0$ and $\tau=\tau'=0$, gives the claim.
\end{proof}

The next important statement is the local counterpart of \cite[Sublemma 4.2]{MR2052299}. The idea is the following. When a wave front undergoes a collision that is not near-tangent, its curvature increases in all directions. During the free flight instead, it decreases following a profile that goes asymptotically to zero, and a near-tangent collision does not stop this decay in all directions, since in some directions it increases the curvature only by a very small amount. Because of Lemma \ref{def:mild-tangency}, we know that a trajectory must encounter a collision that is not near-tangent at least once every $M+1$ collisions. Thus the curvature stays uniformly bounded away from zero. The main difference with the 2D case is that this argument ensures only \textit{some} curvature, which is difficult to estimate. Let $\vf_0$ and $M$ be as in Lemma \ref{def:mild-tangency} and set
\begin{equation}\label{eq:chi-a0}
\chi=(1+2\tau_{\max})^{-1},\qquad \para_0=\chi\min\Big\{\frac{\kappa_{\min}}2\cos\vf_0,\frac14\Big\}.
\end{equation}
\begin{proposition}\label{cor:secant-block}
    Let \(t>0\) and \(W \subset \Omega_0\) be a wave front satisfying the local cone condition with parameters \(\para\) and \(\parb\). Assume that all the points of \(W\) have the same itinerary in \((0,t]\) and that no point of \(W\) has a collision in \((\delta_0,t]\), for some \(\delta_0 \in[0,t)\). Then \(\Phi_t(W)\) satisfies the local cone condition with parameters
    \[
    \chi^{M}\min \{\para_0 , \para \}\quad\text{and}\quad \frac34(t-\delta_0).
    \]
    If, moreover, the points of $W$ have at least $M+1$ collisions in $(0,t]$, then the first parameter can be replaced by $\chi^M\para_0$, whatever $\para\ge0$ is.
\end{proposition}
\begin{proof}
By Lemma \ref{lem:monotone-inv}, $\Phi_t(W)$ is monotone. Let $x,x'\in W$ and $c=\min\{\para_0,\para\}$.

We first investigate what happens with a single collision. Let $s\le2\tau_{\max}$ and let two points with $|\fl|\le\fm$ and $\fm\ge c'\|q'-q\|^2$, for some $0\le c'\le\frac14$, have the same itinerary in $(0,s]$ with at most one collision. We claim that the conclusion of Lemma \ref{lem:secant-cone} holds with $\para_1=\chi c'$ if there is no collision or the collision is near-tangent, and with $\para_1=\para_0$ if the collision has $\cos\vf\ge\cos\vf_0$. Let $\hat c$ be the $\hat\para$ of Lemma \ref{lem:secant-cone} for $\para=c'$. It suffices to check that $4s\para_1\le1$ and $\para_1(1+2s\hat c)\le\hat c$. In both cases $\para_1\le\chi\min\{\hat c,\frac14\}$, since $c'\le\min\{\hat c,\frac14\}$ and, if $\cos\vf\ge\cos\vf_0$, $\hat c\ge\frac{\kappa_{\min}}2\cos\vf_0$. Hence, as $s\le2\tau_{\max}$, we have $4s\para_1\le2\tau_{\max}\chi\le1$ and
\[
\para_1(1+2s\hat c)\le\chi\hat c+\tau_{\max}\chi\hat c=\chi(1+\tau_{\max})\hat c\le\hat c .
\]

We then iterate this estimate. If there are no collisions in $(0,t]$, then $t\le\tau_{\max}$ and the single collision estimate, with $c'=c$, gives the statement, as $M\ge1$. Otherwise, let $T_k,T_k'$, $1\le k\le n$, be the collision times of $x$ and $x'$ in $(0,t]$. Since the collisions are interlaced, we can choose $t_0=0$, $t_n=t$ and $t_k$ such that $\max\{T_k,T_k'\}<t_k<\min\{T_{k+1},T_{k+1}'\}$ for $1\le k<n$. Then $t_k-t_{k-1}\le2\tau_{\max}$, since two consecutive collisions are at most $\tau_{\max}$ apart, and the two points $\Phi_{t_{k-1}}x,\Phi_{t_{k-1}}x'$ have the same itinerary in $(0,t_k-t_{k-1}]$ with exactly one collision. By Lemma \ref{lem:monotone-inv} they satisfy the monotone condition. Let $c_0=c$ and, for $1\le k\le n$, let $c_k=\para_0$ if the $k$-th collision of $x$ has $\cos\vf\ge\cos\vf_0$, and $c_k=\chi c_{k-1}$ otherwise. Thus, $c_k\le\para_0\le\frac14$. By induction on $k$, the single collision estimate on $[t_{k-1},t_k]$, with $c'=c_{k-1}$, gives
\[
\fm(\Phi_{t_k}x,\Phi_{t_k}x')\ge c_k\|q'(t_k)-q(t_k)\|^2 .
\]
By Lemma \ref{def:mild-tangency} at most $M$ consecutive collisions of $x$ have $\cos\vf<\cos\vf_0$, hence $c_n\ge\chi^Mc$ and, if $n\ge M+1$, $c_n\ge\chi^M\para_0$. Finally, the estimate on the last interval gives also the term $\frac34\big(t-\frac12(T_n+T_n')\big)\|p'(t)-p(t)\|^2$, and $T_n,T_n'\le\delta_0$.
\end{proof}

We conclude this section by relating the local cone description with cones in the tangent space. For any \(\para, \parb \geq 0\), we define
\begin{equation}\label{eq:cone_def}
\cC_{\para,\parb}(q,p)=\Big\{(\bdelta q,\bdelta p)\in {V(q,p)}\;:\;\langle \bdelta q,\bdelta p\rangle\geq \para \|\bdelta q\|^2 + \parb \|\bdelta p\|^2\Big\}.
\end{equation}
Note that the above cone is nontrivial only if \(4\para\parb\le 1\).
\begin{lemma}\label{lem:cones-matrices}
A Lagrangian space $\{(v,Bv)\;:\;v\in{\bR^3}, \langle v,p\rangle=0\}\subset {V(q,p)}$, with $Bp=0$, belongs to the cone only if the restriction of $B$ to the space $\{v\in{\bR^3}\;:\; \langle v,p\rangle=0\}$ satisfies
\begin{equation}\label{eq:Bbound}
\frac{1-\sqrt{1-4\para\parb}}{2\parb}\Id\leq B\leq \frac{1+\sqrt{1-4\para\parb}}{2\parb}\Id.
\end{equation}
Here $\parb>0$ and $4\para\parb\le1$. If $\parb=0$, the condition reads $B\geq\para\Id$.
\end{lemma}
\begin{proof}
The case $\parb=0$ is immediate. Let $\parb>0$, $\langle v,p\rangle=0$, $\|v\|=1$ and $x=\langle v,Bv\rangle$. If the space belongs to the cone then, by Cauchy--Schwarz,
\[
x\ge\para+\parb\|Bv\|^2\geq \para+\parb x^2,
\]
which is \eqref{eq:Bbound}.
\end{proof}
Not surprisingly, a submanifold satisfying the local cone condition has tangent vectors in the cones above.
\begin{lemma}\label{lem:local-to-inf}
Let \(W \subset \Omega_0\) be a  $\cC^1$ submanifold satisfying the local cone condition with parameters \(\para\) and \(\parb\). Then \(T_x W \subset \cC_{\para, \parb}\) at each point \(x \in W\).
\end{lemma}
\begin{proof}
Let $(\bdelta q,\bdelta p)\in T_xW$ be the derivative at $h=0$ of a curve $h\mapsto x_h=(q_h,p_h)\in W$ with $x_0=x$. Since $\fm(x,x_h)=O(h^2)$, dividing $|\fl(x,x_h)|\le\fm(x,x_h)$ by $|h|$ and letting $h\to0$ gives $\langle\bdelta q,p\rangle=0$. Moreover $\langle\bdelta p,p\rangle=0$, because $\|p_h\|=1$. Hence, $(\bdelta q,\bdelta p)\in V(q,p)$. Finally, dividing by $h^2$ \eqref{eq:SC} evaluated at the two points $(x, x_h)$ and letting $h\to0$, one obtains that $\para\|\bdelta q\|^2+\parb\|\bdelta p\|^2\le\langle\bdelta q, \bdelta p\rangle$.
\end{proof}
\section[Standard pairs and families]{Standard pairs and standard families}\label{sec:standard}

In this section we define standard pairs and standard families. A standard pair \(\ell\) is, roughly speaking, a wave front \(W \subset \Omega_0\) supporting a density \(\rho: W \to \bR_+\). Rather than defining  \(\ell = (W, \rho)\) directly, we find it convenient to give a definition in terms of coordinates. This allows us to separate geometrical problems (e.g., that the invariant class of submanifolds is monotone and lies in a local cone as we saw in Section \ref{sec:basic}) from the problem of the regularity of the density and of the boundary. These two are defined on the charts and will be investigated in Sections \ref{sec:density-inv} and \ref{sec:boundary-evol}, respectively. Let \(D \subset \bR^2\), \(0 \in D\), be an open set serving as the domain for a standard pair, \(G  \in \cC^2(D, \bR)\) a function which defines the graph and \(\rho : D \to \bR_+\) the density. A standard pair is then a couple \(\ell = ((D, G), \rho)\). The precise regularity of these objects will be discussed shortly. To rigorously define the standard pair, we would also need a rotation \(R_G \in SO(3)\) and a centre \(q_G \in \bR^3\) to place the graph in the space. Since most of the time these do not play a significant role in the computations, we will often omit them from the list. We set, for \(\xi \in D\),
\begin{equation}\label{eq:etaG}
\begin{split}
\boG(\xi) &= q_G + R_G(\xi, G(\xi)) \quad \text{and} \quad \boP(\xi) = R_G \varpi_G(\xi),\\
\varpi_G(\xi) & =\left[\|\nabla G(\xi)\|^2+1\right]^{-1/2}(-\nabla G(\xi),1)=:N(\xi)(-\nabla G(\xi),1).
\end{split}
\end{equation}
The function \(\boG\) gives the position of a particle in the standard pair and \(\boP\) the associated velocity. Let also \(\bG = (\boG, \boP) \in \cC^2(D,\bR^{3})\times\cC^1(D,\bR^3)\). We call $\bG(D)$ the {\em leaf} or front associated to the pair. Finally, we introduce the curvature of the graph. For $\xi\in D$, let
\begin{equation}\label{eq:BG-def}
B_G(\xi)=-N(\xi)\,\big(\Id-\boP(\xi)\otimes\boP(\xi)\big)\,R_G\begin{pmatrix}D^2G(\xi)&0\\0&0\end{pmatrix}R_G^{*}\,\big(\Id-\boP(\xi)\otimes\boP(\xi)\big).
\end{equation}
For any given \(\xi \in D\), \(B_G(\xi)\) is a symmetric $3\times3$ matrix. Moreover, $B_G\boP=0$ and, as we will see in Lemma \ref{lem:p=Bq}, $D\boP\,\bdelta\xi=B_G\,D\boG\,\bdelta\xi$ for all $\bdelta\xi\in\bR^2$. 

It is convenient to take the domains associated to standard pairs as the nicest possible invariant class. A natural choice is the following. We denote by \(\cH^1\) the one-dimensional Hausdorff measure.
\begin{definition}\label{def:admissible-domain}
A bounded open set $D\subset\bR^2$ is {\em admissible} if $\cH^1(\partial D)<\infty$ and $\partial D$ is contained in a countable union of Lipschitz curves.
\end{definition}
If \(D\) is admissible, the boundary $\partial D$ has a unit normal $n$ at $\cH^1$-almost every point \cite[Thm.~15.19]{Mat95} and such normal is orthogonal to any curve locally parametrizing the boundary. Moreover, for any unit vector $u$ and each Borel function $g\ge0$ on $\partial D$, the area formula for the projection on $u^\perp$, the vector $u$ rotated by $\pi/2$, gives
\begin{equation}\label{eq:crossing}
\int_{\partial D}g\,|\langle n,u\rangle|\,d\cH^1=\int_{\bR}\sum_{x\in\partial D\cap L^u_r}g(x)\,dr,\qquad L^u_r=\{x:\langle x,u^\perp\rangle=r\}.
\end{equation}
The same holds for every countable union of Lipschitz curves in place of $\partial D$. Recall that a point $x$ is a {\em point of density} $t$ of a measurable set $E\subset\bR^2$ if $|E\cap B(x,r)|/(\pi r^2)\to t$ as $r\to0$. If $D$ is admissible, then it has finite perimeter and $\cH^1$-almost every point of $\bR^2$ is a point of density $0$, $\frac12$ or $1$ of $D$ \cite[Prop.~3.62, Thm.~3.61]{AFP00}. We want to exclude pathological shapes such as an open disk minus a radius.
\begin{definition}\label{def:no-slits}
An admissible set $D$ has {\em no slits} if $\cH^1$-almost every point of $\partial D$ is not a point of density one of $D$. An open set $V\subset\bR^2$ is {\em hole-free} if its connected components are simply connected.
\end{definition}
A bounded convex open set is admissible, hole-free and has no slits, since it lies on one side of a line through each point of its boundary.
To make a couple of arguments precise, we will need the following two intuitive geometric lemmata, whose proofs are in Appendix \ref{app:density}.
\begin{lemma}\label{lem:hole-free}
Let $V,V'\subset\bR^2$ be open and hole-free. Then $V\cap V'$ is hole-free, and so is the image of $V$ under a homeomorphism onto an open subset of $\bR^2$. Moreover, let $v$ be a unit vector and $g:V\to\bR$ a continuous function that is strictly increasing along each segment contained in $V$, parallel to $v$ and oriented by $v$. Then, for each $b\in\bR$, the sets $\{g<b\}$ and $\{g>b\}$ are hole-free.
\end{lemma}
\begin{lemma}\label{lem:domains}
Let $V\subset\bR^2$ be admissible.
\begin{enumerate}
\item[(a)] If $V$ is simply connected, then $\partial V$ is connected.
\item[(b)] If $V$ is connected, then $\cH^1$-almost every point of $\partial V$ is a point of density $\frac12$ or $1$ of $V$.
\item[(c)] Let $V$ have no slits and let $\{U_i\}$ be countably many pairwise disjoint, connected, admissible open subsets of $V$. Then $\cH^1$-almost every point of $\partial V$ belongs to $\partial U_i$ for at most one $i$, and $\cH^1$-almost every point of $V$ for at most two.
\item[(d)] Let $V$ have no slits and let $U\subset V$ be open and admissible. If each $x\in V\cap\partial U$ has a neighbourhood $B$ and a function $g\in\cC^1(B)$ with $\nabla g(x)\ne0$ and $U\cap B\subset\{g<g(x)\}$, then $U$ has no slits.
\item[(e)] Let $V$ have no slits and let $F:\overline V\to\bR^2$ be continuous and injective, with $F(V)$ open. If for each $x\in\partial V$ there exist a neighbourhood $B_x$ and a $\cC^1$ diffeomorphism $\tilde F_x$ of $B_x$ onto an open set, with $\tilde F_x=F$ on $B_x\cap\overline V$, then $\partial F(V)=F(\partial V)$ and $F(V)$ is admissible with no slits.
\end{enumerate}
\end{lemma}

We fix $\gamma\in(0,\frac12)$. For a function $\psi$ on $D$, we set
\begin{equation}\label{eq:gamma-hol-def}
\|\psi\|_{\cC^\gamma(D)}=\sup_{\xi\in D}\|\psi(\xi)\|+\sup_{\xi\neq\xi'\in D}\frac{\|\psi(\xi)-\psi(\xi')\|}{\|\boG(\xi)-\boG(\xi')\|^\gamma}.
\end{equation}

Recall \(\para_0 >0\) from \eqref{eq:chi-a0}. Set $\para_+ =\chi^M\para_0$. For some fixed $\para\in(0,\chi^{M+1}\para_+]$ and $\parb\in(0,\frac3{16}\tau_{\min}]$, as well as $\delta\in(0,\parb/8]$ and \(Z\geq Z_0\), where $Z_0=\frac{1+\sqrt{1-4\para\parb}}{2\parb}$ is the upper bound in \eqref{eq:Bbound}, we define the following class of \emph{admissible graphs},
\begin{equation}\label{eq:sp_manif}
\begin{split}
\Gamma=\Big\{(D,G )\;:\;& D\subset\bR^{2}\textrm{ open},\ 0\in D;\\
& D\textrm{ admissible, simply connected}\textrm{, without slits};\\
&G\in\cC^2(\overline D,\bR);\ G(0)=0;\ \nabla G(0)=0;\\
&\sup_{\xi\in D}\|\boG(\xi)-q_G\|< \delta;\ \|B_G\|_{\cC^\gamma(D)}\leq Z;\\
&\bG(D)\textrm{ satisfies the local cone condition}\\
&\qquad\text{ }\text{ }\text{ }\text{ }\text{ }\text{ }\text{ }\text{ }\text{ }\text{ }\text{ }\text{ }\text{ }\text{ }\textrm{with parameters }(\para,\parb)\Big\}.
\end{split}
\end{equation}
For the local cone condition see \eqref{eq:SC}. The parameters $\para,\parb$ are fixed once and for all, while $Z$ and then $\delta$ will be chosen later on, depending on them. Here, \(B_G\) is a function from \(D\) to the \(3\times 3\) matrices and in \eqref{eq:gamma-hol-def} we consider the classical operator norm. Moreover, $G\in\cC^2(\overline D,\bR)$ means that $G$ is the restriction to $D$ of a $\cC^2$ function defined in a neighbourhood of $\overline D$. This is a slightly stronger definition than the usual \(\cC^2\) up to the boundary. The set $\Gamma_+$ is defined as $\Gamma$ but with $\para_+$ in place of $\para$. The reason for these two definitions is that, by Proposition \ref{cor:secant-block}, the fronts obtained by evolving an initial graph in \(\Gamma_+\) satisfy the local cone condition of \(\Gamma\) (except shortly after a collision) and recover that of \(\Gamma_+\) after $M+1$ collisions.

\subsection{Properties of standard graphs}\ \\
Here, we collect some properties of this class of graphs. We use $\bdelta\xi \in \bR^2$ to designate a tangent vector in $D$ and we set $(\bdelta q,\bdelta p)=D\bG(\xi)\bdelta\xi$. Since $\varpi_G$ has norm one, $D\varpi_G\bdelta\xi$ is orthogonal to $\varpi_G$. Hence, differentiating \eqref{eq:etaG}, we find that
\begin{equation}\label{eq:G-differ}
\begin{split}
\bdelta q&=R_G(\bdelta\xi,\langle\nabla G,\bdelta\xi\rangle),\\
\bdelta p&=-N\big(\Id-\boP\otimes\boP\big)R_G(D^2G\bdelta\xi,0).
\end{split}
\end{equation}
Moreover, by \eqref{eq:etaG} and the first line of \eqref{eq:G-differ},
\begin{equation}\label{eq:constraints}
\langle D\boG\bdelta\xi,\boP(\xi)\rangle=0 \text{ }\text{ and }\text{ }\|\boP(\xi)\|=1,
\end{equation}
that is, $\boP$ is the unit normal to the graph. Hence, the previous two equations give
\begin{equation}\label{eq:dqp-prop}
\|\bdelta q\|^2=\|\bdelta\xi\|^2+\langle\nabla G,\bdelta\xi\rangle^2,\qquad\langle\bdelta q,\bdelta p\rangle=-N\langle\bdelta\xi,D^2G\bdelta\xi\rangle.
\end{equation}
The next lemma shows that the tangent spaces of these graphs are Lagrangian subspaces by construction.
\begin{lemma}\label{lem:p=Bq}
For each $\xi\in D$ and $\bdelta\xi\in\bR^2$ we have $\bdelta p=B_G(\xi)\bdelta q$.
\end{lemma}
\begin{proof}
Since $\bdelta q$ is orthogonal to $\boP$, \eqref{eq:BG-def} and \eqref{eq:G-differ} give $B_G\bdelta q=-N(\Id-\boP\otimes\boP)R_G(D^2G\bdelta\xi,0)=\bdelta p$.
\end{proof}
The local cone condition buys us certain Lipschitz bounds that hold on all $D$, whatever its shape.
\begin{lemma}\label{lem:C2bound}
There exists \(C_{\para, \parb} >0\) such that, for all \((D, G) \in \Gamma\) and all \(\xi, \xi' \in D\),
\[
\begin{split}
\|\boP(\xi)-\boP(\xi')\|&\le C_{\para, \parb} \|\xi-\xi'\|,\\
\|\xi-\xi'\|\le\|\boG(\xi)-\boG(\xi')\|&\le C_{\para, \parb} \|\xi-\xi'\|.
\end{split}
\]
In particular $G$, $\nabla G$, $\boG$ and $\boP$ are Lipschitz on $D$ with respect to $\|\xi-\xi'\|$, whatever the shape of $D$.
\end{lemma}
\begin{proof}
In this proof, we set $\Delta q=\boG(\xi')-\boG(\xi)$, $\Delta p=\boP(\xi')-\boP(\xi)$ and $\Delta\xi=\xi'-\xi$. By \eqref{eq:SC}, $\para\|\Delta q\|^2+\parb\|\Delta p\|^2\le\langle\Delta q,\Delta p\rangle\le\|\Delta q\|\,\|\Delta p\|$, hence
\[
\|\Delta p\|\le\parb^{-1}\|\Delta q\| .
\]
For $\xi'=0$, since $\boG(0)=q_G$ and $\|\boG(\xi)-q_G\|<\delta\le\parb/8$, this gives $\|\boP(\xi)-\boP(0)\|<\frac18$. Since $R_G^{-1}\boP=N(-\nabla G,1)$ and $R_G^{-1}\boP(0)=e_3$, we get $N>\frac78$ and $\|\nabla G\|^2=N^{-2}-1<\frac13$ on $D$. By \eqref{eq:etaG}, $R_G^{-1}\Delta q=(\Delta\xi,G(\xi')-G(\xi))$, so the monotonicity of $\bG(D)$, in the form $\langle\Delta q,\boP(\xi)\rangle\le0\le\langle\Delta q,\boP(\xi')\rangle$, reads
\[
\langle\nabla G(\xi'),\Delta\xi\rangle\le G(\xi')-G(\xi)\le\langle\nabla G(\xi),\Delta\xi\rangle .
\]
Hence $|G(\xi')-G(\xi)|\le\|\Delta\xi\|$ and $\|\Delta\xi\|\le\|\Delta q\|\le2\|\Delta\xi\|$, and the two inequalities of the lemma hold with $C_{\para,\parb}=\max\{2\parb^{-1},2\}$. Finally, $\nabla G$ equals minus the first two components of $R_G^{-1}\boP$ divided by the third, which is $N>\frac78$. Therefore $\nabla G$ is Lipschitz as well, concluding the proof.
\end{proof}

\subsection{Densities, boundary functionals and standard families}\label{sec:dir-families}

In this section we add the density supported on the graph (or wave front) just introduced. Fix some constant $\parc>0$. The precise value will be chosen later.
\begin{definition}\label{def:standard-pairs}
A  \emph{generalized standard pair} is a couple $\ell=((D,G),\rho)$ such that $(D,G)\in\Gamma$,  $\rho>0$, $\int_D\rho=1$ and the log-H\"older constant
\[
\parc(\ell)=\sup_{z\ne w\in D}\frac{|\ln\rho(z)-\ln\rho(w)|}{\|\boG(z)-\boG(w)\|^\gamma}
\]
is finite. It is a {\em standard pair} if $\parc(\ell)\le\parc$, and an {\em initial-standard pair} if, additionally, $(D,G)\in\Gamma_+$. 
\end{definition}
Since $\ln\rho$ is H\"older and bounded, it extends continuously to $\overline D$ with the same H\"older constant and $\inf_D\rho>0$. To a generalized standard pair we associate the measure
\[
\mu_\ell(\vf)=\int_D \vf\circ \bG(\xi)\rho(\xi) d\xi.
\]
Note that the density $\rho$ depends on the chart through the Jacobian of the change of chart. The chart of a pair is fixed with the pair, and $\parc(\ell)$ is computed in it.
A {\em generalized standard collection} $\cG=\{(p_i,\ell_i)\}$ consists of countably many generalized standard pairs $\ell_i$, possibly repeated, with weights $p_i>0$, $\sum_ip_i<\infty$. It is a {\em generalized standard family} if $\sum_ip_i=1$. The associated measure is
\[
\mu_\cG(\vf)=\sum_ip_i\mu_{\ell_i}(\vf).
\]
Let $\fF_+$ be the set of generalized  standard families. The $\ve$-boundary of a generalized standard pair $\ell=((D,G),\rho)$ is
\begin{equation}\label{eq:boundary}
\partial_\ve\ell=\{\xi\in D\;:\;\operatorname{dist}(\xi,\partial D)\le\ve\},
\end{equation}
and we set $|\partial_\ve\ell|=\int_{\partial_\ve\ell}\rho$. For a generalized standard family $\cG=\{(p_i,\ell_i)\}$, we define $|\partial_\ve \cG|=\sum_i p_i|\partial_\ve\ell_i|$. Since the densities supported by standard families will always be somewhat regular, these quantities measure how pathological the shape of a standard pair is. Quite imprecisely, there are two ways in which a standard family presents a big normalized boundary \(\ve^{-1}|\partial_{\ve}\cG|\). The first is that most of the pieces of the family are small. This is the nastier situation. The second, which has no counterpart in 2D billiards, is that many standard pairs in the family get `spaghettified'. This case represents a somewhat milder way in which the boundary can increase, because when a standard pair looks like a thin object in just one direction, further cutting produces less new boundary.

We will expand on these observations in Section \ref{sec:boundary-evol}. The bottom line is that, in contrast to the two-dimensional case, where the boundary has no geometric structure, in higher dimensions the boundary as in \eqref{eq:boundary} is too crude to effectively control the evolution of standard pairs. In what follows, we introduce a more refined directional version of the boundary that will give us the needed control over the dynamics. Let $\ell=((D,G),\rho)$ be a generalized standard pair. Since \(\rho\) has an extension to the boundary, we can define
\[
\mathfrak P(\ell)=\int_{\partial D}\rho \,d\cH^1.
\]
This quantity plays the role of  \(\lim_{\ve \to 0}\ve^{-1}|\partial_{\ve}\ell|\) and we call it \emph{boundary} of \(\ell\). Moreover, for any unit vector \(u\) and admissible domain \(D\), we define the \emph{directional boundary} in the \(u\) direction,
\[
\mathfrak P_u(\ell)=\int_{\partial D}\rho |\langle n,u\rangle|\,d\cH^1 .
\]
Here $n$ is the unit normal to $\partial D$, which is defined $\cH^1$-almost everywhere because \(D\) is admissible. For a generalized standard collection $\cG=\{(p_i,\ell_i)\}$, $\mathfrak P_u(\cG)=\sum_ip_i\mathfrak P_u(\ell_i)$, $\mathfrak P(\cG)=\sum_ip_i\mathfrak P(\ell_i)$. Let $u_\theta=(\cos\theta,\sin\theta)$. Since   $\int_0^\pi|\langle n,u_\theta\rangle|\,d\theta=2$, we have the following relations between boundary and directional boundary
\begin{equation}\label{eq:crofton}
\int_0^\pi\mathfrak P_{u_\theta}(\ell)\,d\theta=2\,\mathfrak P(\ell) \text{ }\text{ and }\text{ } \mathfrak P_u(\ell)\le\mathfrak P(\ell)\le\frac\pi2\sup_v\mathfrak P_v(\ell).
\end{equation}
When the density is clear from the context and $\sigma$ is a countable union of Lipschitz curves, with unit normal $n$, we also set $\mathfrak P(\sigma)=\int_\sigma\rho\,d\cH^1$ and $\mathfrak P_u(\sigma)=\int_\sigma\rho\,|\langle n,u\rangle|\,d\cH^1$. We now define the new Lyapunov function that will take the place of the classical boundary.

\begin{definition}\label{def:W}
Fix $\Lambda\ge1$. For a generalized standard pair $\ell$ and a generalized standard collection $\cG=\{(p_i,\ell_i)\}$, let
\begin{equation}\label{eq:new-idea}
W(\ell)=\mathfrak P(\ell)+\Lambda\,\min_{\|u\|=1}\mathfrak P_u(\ell),\qquad W(\cG)=\sum_ip_i\,W(\ell_i).
\end{equation}
\end{definition}
For \(\Lambda\) large, \(W\) can decrease even if the traditional boundary increases, provided that the new standard family is more anisotropic. We make a couple of observations. The minimum exists, since $u\mapsto\mathfrak P_u(\ell)$ is continuous. Moreover, it does not change if the coordinates in $D$ are rotated. Somewhat informally, if the minimum in the second term is small with respect to $\mathfrak P(\ell)$, we call $\ell$ a \emph{needle}. In this case, most of $\partial D$ is almost parallel to a direction. Moreover, the two functionals are equivalent in the sense that, by \eqref{eq:crofton},
\[
\mathfrak P(\cG)\le W(\cG)\le(1+\Lambda)\,\mathfrak P(\cG).
\]
Finally, note that $W$ is additive over collections. The constant $\Lambda$ is chosen in Section \ref{sec:W-proof}. Recall that $\fF_+$ is the set of generalized  standard families defined after Definition \ref{def:standard-pairs}.

\begin{definition}\label{def:standard-family}
Let $B>0$. The set of {\em {standard} families} is
\[
\fF=\Big\{\cG\in{\fF_+}\;:\;\text{the pairs of $\cG$ are standard},\ W(\cG)\le\delta^{-1}B\Big\}.
\]
\end{definition}

The next lemma relates the amount of mass in an \(\ve\)-boundary with our definition of boundary and is a consequence of the density being regular.
\begin{lemma}\label{lem:iso-layer}
Let $\ell=((D,G),\rho)$ be a standard pair. Then, for all $\ve>0$,
\[
|\partial_\ve\ell|\le8\pi e^{\parc(2\delta)^\gamma}\,\ve\,\mathfrak P(\ell).
\]
\end{lemma}
\begin{proof}
Since $D$ is bounded and simply connected, $\partial D$ is connected (Lemma \ref{lem:domains}(a)), hence $\operatorname{diam}\partial D\le\cH^1(\partial D)$.
We claim that the area of
$\partial_\ve\ell$ is at most $8\pi\,\ve\,\cH^1(\partial D)$. If $\operatorname{diam}\partial D<\ve$, then $D$ is
contained in a disk of radius $\operatorname{diam}\partial D$, so its area is at most $\pi(\operatorname{diam}\partial D)^2\le\pi\,\ve\,\cH^1(\partial D)$. Otherwise, let $x_1,\dots,x_N\in\partial D$ be a maximal set of points at mutual distance at least $\ve$. The disks $B(x_j,\ve/2)$ are disjoint, and each of them contains a part of $\partial D$ of length at least $\ve/2$, since $\partial D$ is connected and, as $\operatorname{diam}\partial D\ge\ve$, it is not contained in the disk. Hence $N\ve/2\le\cH^1(\partial D)$. By maximality the disks $B(x_j,\ve)$ cover $\partial D$, so the disks $B(x_j,2\ve)$ cover $\partial_\ve\ell$, whose area is then
at most $4\pi\ve^2N\le8\pi\,\ve\,\cH^1(\partial D)$. This proves the initial claim. Finally, since \((D, G) \in \Gamma\) we have $\|\boG(z)-\boG(w)\|<2\delta$ for any $z,w\in D$ and, by the regularity of the density,  
\[
\sup_D\rho\le e^{\parc(2\delta)^\gamma}\inf_D\rho.
\] 
On the other hand, $\mathfrak P(\ell)\ge\cH^1(\partial D)\,\inf_D\rho$. Therefore, we obtain the following estimate, which concludes the proof:
\[
|\partial_\ve\ell|\le8\pi\,\ve\,\cH^1(\partial D)\,\sup_D\rho
\le8\pi e^{\parc(2\delta)^\gamma}\,\ve\,\mathfrak P(\ell).
\]
\end{proof}

\section{Evolution of a standard family}\label{sec:evolution}

In this section we define the evolution of a standard family over suitable time steps, each containing at most one collision. This is more subtle than taking the push-forward of the measure: the image of a standard pair is cut by the billiard singularities given by the tangencies and along additional artificial cuts needed to control the distortion. In particular, we introduce the notion of \emph{right scale}, which plays the role of the homogeneity strips of two-dimensional billiards (see e.g. \cite[Chapter 5]{MR2229799}).

\subsection{Tangencies}\label{sec:tang}\ \\
Here we investigate the geometry of trajectories from a wave front that intersect a sphere. Let \(\ell = ((D, G), \rho)\) be a generalized standard pair, and let $O$ be an obstacle, of radius $\kappa^{-1}$, met by the line $q+sp$ of some point $(q,p)\in\bG(D)$ at a time $s\in[0,\tau_{\max}]$. We do not necessarily assume that $O$ is the first obstacle hit by the points of the pair: the computations below are purely geometric. We place the origin of the coordinates at the centre of $O$. Throughout Section \ref{sec:evolution}, $(q,p)=\bG(\xi)$ is the point of the leaf with coordinate $\xi\in D$, and we write $q(\xi)$, $p(\xi)$ when the dependence on $\xi$ matters. Let $q_\perp=q-\langle q,p\rangle p$ be the component of $q$ orthogonal to the velocity, and
\begin{equation}\label{eq:hdef}
h(\xi)=\|q_\perp(\xi)\|^2-\kappa^{-2}.
\end{equation}
Note that \(\|q_{\perp}(\xi)\|\) is the distance between the straight trajectory identified by \((q,p)\) and the centre of \(O\), while \(\kappa^{-1}\) is its radius. Therefore, the conditions \(h<0\), \(h = 0\) and \(h>0\) mean collision, tangency or no collision for the straight line through \(\bG(\xi)\). The collision or tangency lies in the future if and only if $\langle q,p\rangle\le0$. Let 
\[
\begin{split}
D_c=\{\xi\in D\;:\; & h(\xi)<0\}, \quad D_f=\{\xi\in D\;:\;h(\xi)>0\},\\
&\cS_b=\{\xi\in D\;:\;h(\xi)=b\}.
\end{split}
\]
These are the colliding and free parts of the pair, and \(\cS_b\) are the level curves of $h$. The set \(\cS_0\) consists of the points whose associated trajectory is tangent to the scatterer. For $\xi \in D_c$ let $\tau(\xi)$ be the time at which the associated trajectory enters the scatterer and let $q_-(\xi)$ be the contact point with the obstacle \(O\). Finally, $\cos\vf=-\langle p,n(q_-)\rangle$. On $D_c$, $\tau$ is the smaller root of $\|q+\tau p\|^2=\kappa^{-2}$ and, since the origin is at the centre of $O$, the normal at the collision point is $n(q_-)=\kappa q_-$. Hence
\begin{equation}\label{eq:tau-explicit}
\cos\vf=\kappa\sqrt{-h},\qquad \tau=-\langle q,p\rangle-\kappa^{-1}\cos\vf,\qquad q_-=q+\tau p .
\end{equation}
We first record some bounds that hold in general and then describe the geometry near tangency. First, observe that $h$ and $\langle q,p\rangle$ are polynomials in $(q,p)$ and that $\|q\|\le\kappa^{-1}+\tau_{\max}+2\delta$ on $D$, since some point of the pair reaches the obstacle within time $\tau_{\max}$. Moreover, since by Lemma \ref{lem:C2bound} we have $\|p(\xi)-p(\xi')\|\le\Const\|q(\xi)-q(\xi')\|$, for all $\xi,\xi'\in D$,
\begin{equation}\label{eq:h-lip}
|h(\xi)-h(\xi')|+|\langle q,p\rangle(\xi)-\langle q,p\rangle(\xi')|
\le \Const\|q(\xi)-q(\xi')\| .
\end{equation}

The following result shows that all the quantities `projected' on the obstacle are $1/2$-H\"older with respect to the distance on the front.
\begin{lemma}\label{lem:two-point}
For all $\xi,\xi'\in D_c$,
\begin{equation}\label{eq:half-hoelder}
|\cos\vf(\xi)-\cos\vf(\xi')|+|\tau(\xi)-\tau(\xi')|+\|q_-(\xi)-q_-(\xi')\|
\le\Const\,\|q(\xi)-q(\xi')\|^{\frac12}.
\end{equation}
\end{lemma}
\begin{proof}
Since $\cos\vf=\kappa\sqrt{-h}$ and $|\sqrt x-\sqrt y|\le|x-y|^{\frac12}$, we get $|\cos\vf(\xi)-\cos\vf(\xi')|\le\kappa\,|h(\xi)-h(\xi')|^{\frac12}\le\Const\|q(\xi)-q(\xi')\|^{\frac12}$, by \eqref{eq:h-lip}. The bounds on $\tau$ and $q_-$ follow from \eqref{eq:tau-explicit} and \eqref{eq:h-lip}, since $\|q(\xi)-q(\xi')\|<2\delta\le1$.
\end{proof}

Let $C_{\rm g}=1+2\Const$ where $\Const$ is the constant of \eqref{eq:h-lip}. We say that the pair is {\em near tangency} if \(|h|\le C_{\rm g}\delta\) and $\langle q,p\rangle\le0$ on \(D\). The second condition means that the obstacle lies ahead of the pair. In particular, near a tangency, on $D_c$,
\begin{equation}\label{eq:nablacos}
\cos\vf =\kappa\sqrt{-h} \le\kappa\,(C_{\rm g}\delta)^{\frac12}.
\end{equation}

The next lemma asserts that the tangency projected on the standard pair is essentially a line.

\begin{lemma}[Geometry near tangencies]\label{lem:singularity}
Let \(\ell = ((D, G), \rho)\) be a generalized standard pair near tangency and $\delta >0$ be small enough, depending on
$C_{\rm g}$. Then the tangency set $\cS_0$ and the level sets $\cS_b$, $b<0$, are (possibly empty or not connected) $\cC^1$ curves in \(D\) and
\[
\|\nabla h\|\ge(2\kappa)^{-1}.
\] 
Moreover, if $(1+Z)\delta^\gamma$ is small, the curves \(\cS_b\) are almost parallel straight lines. Calling $\hat\varsigma_G=\nabla h/\|\nabla h\|$ their normals, for all
$\xi,\xi'\in D$,
\[
\|\hat\varsigma_G(\xi)-\hat\varsigma_G(\xi')\|
\le\Const(1+Z)\,\|q(\xi)-q(\xi')\|^\gamma\le\Const(1+Z)\,\delta^\gamma .
\]
\end{lemma}
\begin{proof}
For $\bdelta\xi\in\bR^2$, we have here $(\bdelta q,\bdelta p)=D\bG\,\bdelta\xi$. By \eqref{eq:constraints} and Lemma \ref{lem:p=Bq} both $\bdelta q$ and $\bdelta p$ are perpendicular to \(p\) and $\bdelta p=B_G\bdelta q$. Since $B_G$ is symmetric, differentiating  $h=\|q\|^2-\langle q,p\rangle^2-\kappa^{-2}$ we obtain that
\[
\tfrac12\langle\nabla h,\bdelta\xi\rangle
=\langle q,\bdelta q\rangle-\langle q,p\rangle\langle q,\bdelta p\rangle
=\langle q_\perp,\bdelta q-\langle q,p\rangle B_G\bdelta q\rangle
=\langle w,\bdelta q\rangle.
\]
Here, we have set
\begin{equation}\label{eq:varsigma}
w=\big(\Id-\langle q,p\rangle B_G\big)q_\perp.
\end{equation}
That is, in order to move toward or away from the tangency, one needs a variation with a nonzero component along \(w\), which coincides with $q_\perp$ corrected by the curvature of the front. Hence, by \eqref{eq:G-differ}, we obtain that 
\[
\nabla h=2\varsigma_G \text{ }\text{ with }\text{ }\varsigma_G=\pi_dR_G^{-1}w+\langle R_G^{-1}w,e_3\rangle\nabla G,
\]
where we denoted by $\pi_d$ the projection on the first two coordinates. We start with the lower bound on $\nabla h$. Since the pair is near tangency, one has $\|q_\perp\|^2=\kappa^{-2}+h\ge\kappa^{-2}-C_{\rm g}\delta$, so that for $\delta$ small, on \(D\),
\begin{equation}\label{eq:qperp}
\|q_\perp\|\ge(2\kappa)^{-1}.
\end{equation}
Near tangency, $\langle q,p\rangle\le0$. Moreover $B_G\ge0$ on $p^\perp$ by Lemmata \ref{lem:local-to-inf} and \ref{lem:cones-matrices}. Hence
\[
\langle q_\perp,w\rangle=\|q_\perp\|^2-\langle q,p\rangle\langle q_\perp,B_Gq_\perp\rangle\ge\|q_\perp\|^2,
\]
and so $\|w\|\ge\|q_\perp\|$. Since $w\perp p$, there is $\bdelta\xi$ with $\bdelta q=w$. By \eqref{eq:dqp-prop}, $\|\bdelta\xi\|\le\|w\|$, so
\[
\|\nabla h\|\ge\frac{\langle\nabla h,\bdelta\xi\rangle}{\|\bdelta\xi\|}\ge\frac{2\|w\|^2}{\|w\|}\ge2\|q_\perp\|\ge(2\kappa)^{-1}.
\]
This proves the lower bound on $\|\nabla h\|$. The statement on the level sets follows then from the implicit function theorem.

We now compare the normals at two points. The vector $\varsigma_G$ is a polynomial in $q$, $p$, $\nabla G$ and $B_G$, affine in $B_G$. Here $q$, $p$ and $\nabla G$ are bounded by constants and $\|B_G\|\le Z$ by definition of admissible graphs. By Lemma \ref{lem:C2bound}, $q$, $p$ and $\nabla G$ are Lipschitz with respect to $\|q(\xi)-q(\xi')\|$. Moreover, $B_G$ is $\gamma$-H\"older with constant $Z$ again by definition. Since $\|q(\xi)-q(\xi')\|<2\delta\le1$,
\begin{equation}\label{eq:varsigma-hoelder}
\|\varsigma_G(\xi)-\varsigma_G(\xi')\|\le\Const(1+Z)\,\|q(\xi)-q(\xi')\|^\gamma .
\end{equation}
Finally, since $\|v/\|v\|-v'/\|v'\|\|\le2\|v-v'\|/\|v\|$ and $\|\varsigma_G\|\ge(4\kappa)^{-1}$ the bound on \(\varsigma_G\) yields the first bound in the second part of the statement. The last inequality follows since $\|q(\xi)-q(\xi')\|<2\delta$, by \eqref{eq:sp_manif}.
\end{proof}

\subsection{Steps and descendants}\label{sec:steps}\ \\
We want to control the evolution of standard pairs collision by collision. To this end, in this section we introduce a scheme to divide time into {\em steps}. During a step, each point of a standard pair undergoes at most one collision, and at the end of the step the pieces of its image are again ready for another step. Moreover, we will give a label to each step according to the type of collision that has happened.

\begin{definition}[Step]\label{def:step}
Let $\ell=((D,G),\rho)$ be a generalized standard pair. A {\em step}, or {\em admissible step}, for $\ell$ is a time $t\in[\tau_{\min}/4,\tau_{\max}]$ such that each point of $\bG(D)$ has at most one collision in $[0,t+\tau_{\min}/4]$, always with the same obstacle $O$ (in the cover $\bR^3$) and these collisions occur in the window $[\tau_{\min}/4,t-\tau_{\min}/4]$. If some point collides, we let $h$ be the function \eqref{eq:hdef} in the coordinates centred at $O$, and $D_c$, $\cS_b$, $D_f$ are the corresponding sets. In particular
\[
D_c=\{h<0\},\qquad \cS_0=\{h=0\},\qquad D_f=\{h>0\}.
\]
\end{definition}
The points of ready standard pairs are somehow in the middle between collisions.
\begin{definition}[Ready pair]\label{def:ready}
A generalized standard pair $\ell=((D,G),\rho)$ is {\em ready} if no point of $\bG(D)$ collides in the time interval $(-\tau_{\min}/4,\tau_{\min}/4]$.
\end{definition}
The definitions above are easy to iterate. If $t$ is a step for $\ell$, then every generalized standard pair whose leaf is contained in $\Phi_t\circ\bG(D)$ is ready, because by Definition \ref{def:step} no point of $\bG(D)$ collides in $(t-\tau_{\min}/4,t+\tau_{\min}/4]$. The next lemma says that the domain of a ready pair splits cleanly: some points hit the same obstacle at almost the same time while the others fly freely for quite a bit longer.
\begin{lemma}\label{lem:one-obstacle}
Let $\ell=((D,G),\rho)$ be a generalized standard pair and $\delta$ small enough. If $\ell$ is ready, the first collision times of the points of $\bG(D)$ belong to $(\tau_{\min}/4,\tau_{\max}-\tau_{\min}/4]$. Let $\tau_G$ be their infimum. The points that collide in $[\tau_G,\tau_G+\frac12\tau_{\min})$ collide with the same obstacle, at times in $[\tau_G,\tau_G+\Const\delta^{\frac12}]$, while the other points do not collide before $\tau_G+\tau_{\min}-\Const\delta$. Moreover, if $t$ is a step for $\ell$ in which some point collides, then $D_c$ is the set of the points of $D$ that collide in $[0,t]$, and \eqref{eq:tau-explicit} holds on $D_c$, with $\tau$ the collision time.
\end{lemma}
\begin{proof}
We lift the pair and the obstacles to $\bR^3$. Distinct obstacles $O\neq O'$ are at distance at least $\tau_{\min}$. By \eqref{eq:SC}, $\|p(\xi)-p(\xi')\|\le\parb^{-1}\|q(\xi)-q(\xi')\|$ and, by \eqref{eq:sp_manif}, $\|q(\xi)-q(\xi')\|<2\delta$. Hence, for all $\xi,\xi'\in D$ and $s\in[0,\tau_{\max}]$,
\begin{equation}\label{eq:lines-close}
\|q(\xi)+sp(\xi)-q(\xi')-sp(\xi')\|<C'\delta,\qquad C'=2+2\tau_{\max}\parb^{-1}.
\end{equation}
Let $O$ be an obstacle that the line $q+sp$ of some point of $\bG(D)$ meets at a time $s\in[0,\tau_{\max}]$. Then \eqref{eq:h-lip} and Lemma \ref{lem:two-point} apply to $O$. Let $h_O$ be the function \eqref{eq:hdef} in coordinates centred at $O$ and, on $\{h_O<0\}$, let $\tau_O$ be the $\tau$ of \eqref{eq:tau-explicit}, the time at which the line enters $O$. In particular, if \(h_O(\xi)\) and \(h_O(\xi')\) are negative,
\begin{equation}\label{eq:tauO}
|\tau_O(\xi)-\tau_O(\xi')|\le C_\tau\delta^{\frac12},
\end{equation}
with $C_\tau$ depending only on the table and on the cone. Before its first collision an orbit is a line. Moreover, its first collision is with $O$, at the time $\tau_O$, if and only if $h_O<0$, $\tau_O>0$ and the line enters no other obstacle before $\tau_O$, tangent contacts not being collisions.

Let now $\ell$ be ready. By the finite horizon each point has a last collision before time $0$, at a time at most $-\tau_{\min}/4$ since $\ell$ is ready, and the next one occurs after the time $\tau_{\min}/4$ and at most $\tau_{\max}$ after the last one. This is the first claim. Let $\xi,\xi'\in D$ have their first collisions at the times $s,s'$, with the obstacles $O,O'$. By \eqref{eq:lines-close} at the time $s$,
\[
\operatorname{dist}(O,O')\le\|q(\xi)+sp(\xi)-q(\xi')-s'p(\xi')\|<C'\delta+|s-s'| .
\]
Let $s\in[\tau_G,\tau_G+\frac12\tau_{\min})$. If also $s'<\tau_G+\frac12\tau_{\min}$, the right hand side is less than $\tau_{\min}$, so $O'=O$ and, by \eqref{eq:tauO}, $s\le s'+C_\tau\delta^{\frac12}$. Taking the infimum over $s'$ gives $s\le\tau_G+C_\tau\delta^{\frac12}$. If $s'\ge\tau_G+\frac12\tau_{\min}$, then $h_O(\xi')\ge0$: otherwise, by \eqref{eq:tauO}, the line of $\xi'$ would enter $O$ at a time in $(0,\tau_G+\frac12\tau_{\min})$, hence before $s'$. Thus $O'\neq O$ and $s'\ge s+\tau_{\min}-C'\delta$.

Finally, let $t$ be a step in which some point collides, and let $O$ be the obstacle of the step, so that $h=h_O$. A point that collides in $[0,t]$ has its first collision with $O$, so $h<0$ and \eqref{eq:tau-explicit} holds with $\tau=\tau_O$ its collision time. Let $\xi_0$ be such a point; then $\tau_O(\xi_0)\in[\tau_{\min}/4,t-\tau_{\min}/4]$. Conversely, let $h(\xi)<0$. By \eqref{eq:tauO}, $0<\tau_O(\xi)<t$. A collision of $\xi$ before $\tau_O(\xi)$ would occur in $[0,t]$, hence with $O$, while the line of $\xi$ does not meet $O$ before $\tau_O(\xi)$. Hence $\xi$ collides at the time $\tau_O(\xi)$.
\end{proof}

Together with the observation above, the next result allows the iteration of steps.
\begin{lemma}\label{lem:step-exists}
For $\delta$ small enough, every ready generalized standard pair $\ell=((D,G),\rho)$ admits a step $t$.
\end{lemma}
\begin{proof}
Let $\tau_G$ and the obstacle $O$ be as in Lemma \ref{lem:one-obstacle}, $T_*$ the supremum of the collision times in $[\tau_G,\tau_G+\frac12\tau_{\min})$ and $t=T_*+\tau_{\min}/4$. Then $\tau_{\min}/2\le t\le\tau_{\max}$ and, for $\delta$ small, $t+\tau_{\min}/4\le\tau_G+\frac12\tau_{\min}+\Const\delta^{\frac12}<\tau_G+\tau_{\min}-\Const\delta$. A point that collides with $O$ has no other collision for a time $\tau_{\min}$. Hence, by Lemma \ref{lem:one-obstacle}, the collisions in $[0,t+\tau_{\min}/4]$ are with $O$, at most one for each point, at times in $[\tau_G,T_*]\subset[\tau_{\min}/4,t-\tau_{\min}/4]$. Thus $t$ is a step.
\end{proof}

Loosely, if the points of a pair collide with different obstacles, a step ends before the second obstacle. The fact that $\Phi_t\circ\bG(D)$  can be decomposed into standard pairs is the content of the next sections. Here we showed only that the images of ready pairs under a step are again ready. The following definitions and lemmata are needed for book-keeping. We want to divide steps into transversal, grazing and collisionless ones and set up some terminology and basic facts used in the next sections.

\begin{definition}[Types of steps]\label{def:types}
Let $\ell=((D,G),\rho)$ be a generalized standard pair, $t$ an admissible step for $\ell$ and, if some point collides, $h$ as in Definition \ref{def:step}. The step $t$ is of {\em type F} (\emph{free flight}) if no point of $\bG(D)$ collides in $[0,t]$. It is of {\em type T} (\emph{transversal}) if some point collides and $\sup_Dh<-\delta$. It is of {\em type N} (\emph{near tangent}) if some point collides and $\sup_Dh\ge-\delta$.
\end{definition}

\begin{lemma}\label{lem:types}
Let $\delta >0$ be small enough and $t$ be an admissible step for $\ell$. If $t$ is of type T, then $D_c=D$ and $\cos\vf\ge\kappa\delta^{\frac12}$ on all of $D$. If $t$ is of type N, then $|h|\le {C_{\rm g}} \delta$ and $\langle q,p\rangle<0$ on $D$, i.e.\ $\ell$ is near tangency, and $\cos\vf\le \Const \delta^{\frac12}$ on $D_c$.
\end{lemma}
\begin{proof}
In type T, since $h<-\delta<0$ on $D$, all points collide (Lemma \ref{lem:one-obstacle}), and $\cos\vf=\kappa\sqrt{-h}\ge\kappa\delta^{\frac12}$ by \eqref{eq:tau-explicit}.
In type N, by \eqref{eq:h-lip} and the size condition $\sup_D\|\boG-q_G\|<\delta$ of \eqref{eq:sp_manif}, $\sup_Dh-\inf_Dh\le{2C}\delta$, with $C$ the constant of \eqref{eq:h-lip}. Since $h<0$ at a colliding point, we have $\sup_Dh\le{2C}\delta$, and since $\sup_Dh\ge-\delta$, $\inf_Dh\ge-(1+2C)\delta=-C_{\rm g}\delta$. The bound on $\cos\vf$ follows from \eqref{eq:tau-explicit}. At a colliding point $-\langle q,p\rangle=\tau+\kappa^{-1}\cos\vf\ge\tau_{\min}/4$, by \eqref{eq:tau-explicit} and Lemma \ref{lem:one-obstacle}; hence $\langle q,p\rangle<0$ on $D$, by \eqref{eq:h-lip}.
\end{proof}

\begin{definition}[Children and descendants]\label{def:children}
Let $\ell=((D,G),\rho)$ be a generalized standard pair and $t$ an admissible step for $\ell$. Let $D_*=D_c$ or $D_*=D_f$ if $t$ is of type N, and $D_*=D$ if $t$ is of type F or T. A pair $\ell'=((D',G'),\rho')$, with $G'\in\cC^2$, is a \emph{child} of $\ell$ if $\bG'(D')\subset\Phi_t\circ\bG(D_*)$ (we do not ask that $\ell'$ satisfies the conditions in \eqref{eq:sp_manif}). A \emph{descendant} of $\ell$ is the last pair of a chain $\ell=\ell_0,\ell_1,\dots,\ell_n$, $n\ge0$, in which $\ell_0,\dots,\ell_{n-1}$ are generalized standard pairs and each $\ell_{j+1}$ is a child of $\ell_j$, each with its own admissible step.
\end{definition}

\begin{lemma}\label{lem:history}
Let $\delta$ be small enough and $\ell_0$ be a ready initial-standard pair. Then the leaf of every descendant of $\ell_0$ satisfies the local cone condition \eqref{eq:SC}; in particular, it is monotone.
\end{lemma}
\begin{proof}
For $\ell_0$ itself the claim holds, since $\para\le\para_+$. Two points of the leaf of a descendant come from two points of $\bG_0(D_0)$ that, at each step, were on the same side of the tangency. Hence, by Lemmata \ref{lem:one-obstacle} and \ref{lem:types}, they have the same itinerary during each step, hence on the whole time interval. The claim follows from Proposition \ref{cor:secant-block} applied on this interval, whose last $\tau_{\min}/4$ contains no collision (so that $t-\delta_0\ge\tau_{\min}/4$ there), starting from $\para_+\le\para_0$, since $\para\le\chi^{M+1}\para_+$ and $\parb\le\frac3{16}\tau_{\min}$.
\end{proof}

\subsection{The image of a standard pair}\label{sec:graph}\ \\
In this section, we show that the image of a standard pair after a step is again a graph (in a new chart) with a new density. The difficult part, controlling the regularity of the new objects, is done in Sections \ref{sec:graph-inv} and \ref{sec:density-inv}. 

When evolving the standard pair, one has to decide in which chart the evolved object is.
\begin{definition}[Charts]\label{def:chart}
For a {generalized} standard pair and an admissible step $t$, let $D_* = D_c$, $D_f$ or $D$ as in Definition \ref{def:children}, and let $(q(t,\xi),p(t,\xi))=\Phi_t\circ\bG(\xi)$ and $(q(\xi),p(\xi))=\bG(\xi)$. For $\bar\xi\in D$, not necessarily in $D_*$, let $(q_{G_1},p_{G_1})=\Phi_t\circ\bG(\bar\xi)$ and $R_{G_1}\in SO(3)$ with $R_{G_1}e_3=p_{G_1}$. The {\em chart based at $\bar\xi$} is given by $q_{G_1}$ and $R_{G_1}$.
\end{definition}

In the chart above, the dynamics is described by the maps $\cF^u_G:D_*\to\bR^2$ and $\cF^s_G:D_*\to\bR$ via
\[
q(t,\xi)=q_{G_1}+R_{G_1}\big(\cF^u_G(\xi),\cF^s_G(\xi)\big).
\]
Let $\pi:\bR^3\to\bR^2$ be such that $\pi q$ consists of the first two coordinates of $R_{G_1}^{-1}q$. Then $\cF^u_G(\xi)=\pi(q(t,\xi)-q_{G_1})$, i.e., $\cF^u_G(\xi)$ is the projection of $q(t,\xi)$ on the plane orthogonal to $p_{G_1}$. The next two lemmata are consequences of the expansion of wave fronts under the dynamics.

\begin{lemma}\label{lem:separation}
There exists $\nu_*\in(0,1)$, depending only on the table and on the cone, such that, for $\delta$ small enough and all $\xi,\xi'\in D_*$,
\begin{equation}\label{eq:zetLipcont}
\|q(\xi')-q(\xi)\|\le\nu_*\|q(t,\xi')-q(t,\xi)\| .
\end{equation}
\end{lemma}
\begin{proof}
The points of $D_*$ have the same itinerary in $(0,t]$, by Lemmata \ref{lem:one-obstacle} and \ref{lem:types}. By Lemma \ref{lem:distances} and the cone condition \eqref{eq:SC}, $\|q(t,\xi')-q(t,\xi)\|^2\ge(1+2t\para)\|q(\xi')-q(\xi)\|^2$. Since $t\ge\tau_{\min}/4$, we can take $\nu_*=(1+\frac12\tau_{\min}\para)^{-\frac12}$.
\end{proof}

\begin{lemma}\label{lem:expansion}
There exists $\nu\in(0,1)$, depending only on the table and on the cone, such that, for $\delta$ small enough and all $\xi,\xi'\in D_*$,
\[
\|\cF^u_G(\xi')-\cF^u_G(\xi)\|\ge\nu^{-1}\|\xi'-\xi\| .
\]
\end{lemma}
\begin{proof}
The momenta of the points of the image differ from each other, and from $p_{G_1}$, by at most $\Const\delta^{\frac12}$. If the points of $D_*$ do not collide, the momenta do not change and this is Lemma \ref{lem:C2bound}. Otherwise, the momenta after the collision differ by at most $\|p(\xi)-p(\xi')\|+4\kappa\|q_-(\xi)-q_-(\xi')\|$, and we use Lemma \ref{lem:two-point}. As for $p_{G_1}=p(t,\bar\xi)$, if $\bar\xi\notin D_*$ the step is of type N. Then, for each $\xi\in D$, $\|p(t,\xi)-p(\xi)\|$ is $2\cos\vf\le\Const\delta^{\frac12}$ if $\xi$ collides and zero otherwise (Lemma \ref{lem:types}), while $\|p(\xi)-p(\bar\xi)\|\le\Const\delta$ (Lemma \ref{lem:C2bound}). By Lemma \ref{lem:monotone-inv} the image of $D_*$ is monotone and, with $\Delta=q(t,\xi')-q(t,\xi)$, $\langle\Delta,p(t,\xi)\rangle\le0\le\langle\Delta,p(t,\xi')\rangle$. Hence $|\langle\Delta,p_{G_1}\rangle|\le\Const\delta^{\frac12}\|\Delta\|$. Since $\cF^u_G(\xi')-\cF^u_G(\xi)$ is the projection of $q(t,\xi')-q(t,\xi)$ on $p_{G_1}^\perp$,
\begin{equation}\label{eq:proj}
\|\cF^u_G(\xi')-\cF^u_G(\xi)\|\ge(1-\Const\delta)^{\frac12}\|q(t,\xi')-q(t,\xi)\| .
\end{equation}
The claim follows from Lemma \ref{lem:separation}, with $\nu=\nu_*^{\frac12}$ and $\delta$ small, since $\|q(\xi')-q(\xi)\|\ge\|\xi'-\xi\|$.
\end{proof}

Since $D_*$ contains no tangent collision,  by \eqref{eq:etaG} and \eqref{eq:tau-explicit},  $q(t,\cdot)$ and $p(t,\cdot)$ are $\cC^1$ on $D_*$, and so is $\cF^u_G$. By Lemma \ref{lem:expansion} and the inverse function theorem, $\cF^u_G$ is a $\cC^1$ diffeomorphism of $D_*$ onto an open set $D_1$. Hence, the inverse $\Upsilon$ is well-defined and it satisfies $\|\Upsilon(\zeta)-\Upsilon(\zeta')\|\le\nu\|\zeta-\zeta'\|$. We call $G_1:D_1\to\bR$ the graph of the evolved standard pair
\begin{equation}\label{eq:new-graph-def}
G_1=\cF^s_G\circ\Upsilon .
\end{equation}
By \eqref{eq:contact}, and since $\langle p(t,\cdot),p_{G_1}\rangle>0$ for $\delta$ small, $p(t,\Upsilon)$ is the unit normal of the graph of $G_1$. Thus $\Phi_t\circ\bG\circ\Upsilon=\bG_1$, and $G_1\in\cC^2$ because its normal $p(t,\Upsilon)$ is $\cC^1$. Moreover, if $\bar\xi\in D_*$, then $0\in D_1$, $G_1(0)=0$ and $\nabla G_1(0)=0$, since $\Upsilon(0)=\bar\xi$. It follows that, given the {generalized} standard pair $\ell=((D, G),\rho)$ and any test function $\vf \in {\cC^0(\Omega)}$ we have
\begin{equation}\label{eq:immage_sp}
\begin{split}
(\Phi_t)_*\mu_\ell(\vf)=&\mu_\ell(\vf\circ \Phi_t)=\int_D \vf\circ \Phi_t\circ \bG(\xi)\rho(\xi) d\xi\\
=&\int_D \vf\circ\bG_1\circ \cF_G^u(\xi) \rho(\xi) d\xi\\
=&\int_{\cF_G^u(D)}\vf\circ\bG_1(\zeta)\;\rho\circ \Upsilon(\zeta)|\det(D\Upsilon(\zeta))| d\zeta.
\end{split}
\end{equation}
If $t$ is of type N, the same holds with $D_*$ in place of $D$ and $\mu_\ell$ restricted to $\bG(D_*)$. Accordingly, the new density is given by
\begin{equation}\label{eq:density1}
\rho_1=\rho\circ \Upsilon|\det(D\Upsilon)|.
 \end{equation}
It turns out that the regularity of the density \(\rho_1\) in \eqref{eq:density1} might be awful if the front had a nearly tangent collision, while the regularity of \(G_1\) in \eqref{eq:new-graph-def} is under control (Lemma \ref{lem:graph_regularity}). The way around it is to consider the evolved standard pair on a portion of the domain small enough to balance the unbounded distortion. We set up this computation in the next section.
\subsection{The right scale}\label{sec:tang_boundary}\ \\
Let $\ell=((D,G),\rho)$ be a generalized standard pair, descendant of a ready initial-standard pair and $t$ an admissible step for $\ell$. We work in the \emph{reference chart}, i.e.\ the chart of Definition \ref{def:chart} based at \(0\), which in type N serves both $D_c$ and $D_f$. If $t$ is of type F or T, let $\cJ=\cF^u_G(D)$. If $t$ is of type N, let
\begin{equation}\label{eq:Dprime}
D'_c=\cF^u_G(D_c),\qquad D'_f=\cF^u_G(D_f),
\end{equation}
and $c(\zeta)=\cos\vf(\Upsilon(\zeta))$ on $D'_c$, where $\Upsilon$ is the inverse of $\cF^u_G$ on $D_c$, resp.\ on $D_f$.

Let $c_0=(2\delta)^{1-\gamma}$ and, for $k\ge0$, let $c_{k+1}\in(0,c_k)$ be defined by\footnote{Roughly, the $c_k$ decay like $k^{-\frac{1-\gamma}{\gamma}}$, while $w_k$ decays like $k^{-\frac1\gamma}$.}
\begin{equation}\label{eq:layers}
c_k-c_{k+1}=w_k:=c_{k+1}^{\frac1{1-\gamma}} .
\end{equation}
The {\em layers} are the regions of $D'_c$ between consecutive level curves of $c=\cos\vf\circ\Upsilon$, the cosine of the collision angle as a function on the image: for \(k \in \bN_0\),
\[
\bL_{-1}=\{\zeta\in D'_c:c(\zeta)>c_0\},\qquad \bL_k=\{\zeta\in D'_c:c_{k+1}<c(\zeta)<c_k\}.
\]
The layers are introduced to bound the distortion: on small parts of a layer the expansion of the step is almost constant. We will see in Lemma \ref{lem:logcos} that $\ln c$ is $\gamma$-H\"older, with a uniform constant, on the pieces into which we will cut the layers (Definition \ref{def:cutting-rule}). That is, the right scale is the analogue of the homogeneity strips of planar billiards. For $\gamma=\frac13$ the layers have the scale of the homogeneity strips \cite{BSC91,MR2229799}: $c_k\sim k^{-2}$ and $w_k\sim k^{-3}$.

In a layer there might still be points of the image that are far from each other, contrary to our definition of standard pair. Therefore, we cut all the regions with a straight grid. Let $l_0=\delta/(2\sqrt2)$ and $a\in[0,l_0)^2$. Here, \(l_0\) gives the size of the grid and \(a\) an initial offset. The lines $\{\zeta_1\in a_1+l_0\bZ\}$ and $\{\zeta_2\in a_2+l_0\bZ\}$ divide the reference chart into open squares $Q$ of side $l_0$, the \emph{squares of the grid}. Since $Q$ has diameter $\delta/2$, by \eqref{eq:proj} the positions of two points of $Q\cap\cF^u_G(D_*)$ are at distance at most $(2/3)\delta$, for $\delta$ small, as required in \eqref{eq:sp_manif}.

\begin{definition}[Cutting rule]\label{def:cutting-rule}
The \emph{pieces} of $\ell$ by the step $t$ are the nonempty sets
\begin{itemize}
\item[(F,T)] $Q\cap{\cJ}$, if $t$ is of type F or T;
\item[(N)] $Q\cap\bL_k$, $k\ge-1$, and $Q\cap {D'_f}$, if $t$ is of type N,
\end{itemize}
with $Q$ a square of the grid.
Each piece above is then split into its connected components $U$ and each $U$ is written in the chart based at $\Upsilon(\zeta_U)$, for some $\zeta_U\in U$, so that its graph $G_U$ has $G_U(0)=0$ and $\nabla G_U(0)=0$. We denote by $U$ its domain $\cF^u_G(\Upsilon(U))$ in the new chart. The density $\rho_U$ in this chart is given by \eqref{eq:density1}, $p_U=\int_{\Upsilon(U)}\rho$ and $\ell_U=((U,G_U),p_U^{-1}\rho_U)$.
\end{definition}
The sets $D'_c$ and $D'_f$ may overlap, so each piece comes with its own $\Upsilon$; however, the sets $\Upsilon(U)$ are pairwise disjoint. The pairs $\ell_U$ are children of $\ell$. Moreover, we denote by $\Phi_t\ell$ the collection $\{(p_U,\ell_U)\}$. The pieces cover the image up to a null set, so that, by \eqref{eq:immage_sp},
\[
(\Phi_t)_*\mu_\ell=\sum_Up_U\,\mu_{\ell_U} = \mu_{\Phi_t \ell}.
\]
The same construction applies to every pair of a standard family, each pair with its own step. The offset $a$ will be chosen in Section \ref{sec:cuts}, for each pair, so that the boundary created by the grid is at most a constant times $\delta^{-1}$. In the following two sections we will show that the children generated by this definition are standard pairs.

\section{Graph invariance}\label{sec:graph-inv}
In this section we prove that the graphs of the evolved standard pairs satisfy the conditions of $\Gamma$ (see \eqref{eq:sp_manif}): they are $\cC^2$ up to the boundary and their curvature is $\gamma$-H\"older with the same constant $Z$. Throughout this section, $\ell=((D,G),\rho)$ is a generalized standard pair, descendant of a ready initial-standard pair, $t$ is an admissible step for $\ell$ and $D_*$ is as in Definition \ref{def:children}. Moreover, $\cF^u_G$, $\Upsilon$, $G_1$ are written in the chart based at a point of $D$ according to Definition \ref{def:chart}. We assume that $\delta >0$ is small enough as required by the results in Section \ref{sec:graph}.

Compared to Lemma \ref{lem:two-point}, the next lemma bounds the same quantities `on the obstacle' in terms of the final positions and the bounds become Lipschitz.

\begin{lemma}\label{sublem:tauYreg}
For all $\xi,\xi'\in D_c$,
\[
\begin{split}
|\tau(\xi)-\tau(\xi')|+|\cos\vf(\xi)-\cos\vf(\xi')|&+\|q_-(\xi)-q_-(\xi')\|+\|p(t,\xi)-p(t,\xi')\|\\
&\le\Const\|q(t,\xi)-q(t,\xi')\| .
\end{split}
\]
\end{lemma}
\begin{proof}
Let $x=\bG(\xi)$ and $x'=\bG(\xi')$. We denote with a prime the quantities computed at $\xi'$. By Lemma \ref{lem:C2bound} and \eqref{eq:zetLipcont},
\[
\|p'-p\|\le\Const\|q'-q\|\le\Const\|q'(t)-q(t)\| .
\]
By definition of \(D_c\), the two trajectories associated to \(\xi\) and \(\xi'\) have exactly one collision in $(0,t]$ with the same obstacle, so that \eqref{eq:m-identity} holds. All the terms on its right hand side are non-negative and, since $t$ is a step, $t-\bar\tau\ge\tau_{\min}/4$. Therefore,
\[
\tfrac{\tau_{\min}}4\|p'(t)-p(t)\|^2\le\fm(\Phi_tx,\Phi_tx')\le\|q'(t)-q(t)\|\,\|p'(t)-p(t)\|,
\]
that is, $\|p'(t)-p(t)\|\le4\tau_{\min}^{-1}\|q'(t)-q(t)\|$. By the collision law \eqref{eq:coll}, $p(t)-p=2\cos\vf\,n$, where $n$ is the unit normal, and similarly for $x'$. Therefore, we obtain
\[
2|\cos\vf'-\cos\vf|\le\|p'(t)-p(t)\|+\|p'-p\|\le\Const\|q'(t)-q(t)\| .
\]
Finally, by \eqref{eq:tau-explicit}, $\tau=-\langle q,p\rangle-\kappa^{-1}\cos\vf$ and $q_-=q+\tau p$. This, together with \eqref{eq:h-lip}, concludes the proof of the lemma.
\end{proof}
In the following lemma we show the invariance of the condition on \(B_G\). As usual, we show that the regularity behaves as a Lyapunov function, where the contraction comes from the expansion of divergent wave fronts.
\begin{lemma}[Curvature of the image]\label{lem:graph_regularity}
There exists \(Z_{\flat}>0\) depending only on the billiard, on $\gamma$ and on the cones such that for any \(Z \ge Z_{\flat}\) the following is true.  Let $D_1\subset\cF^u_G(D_*)$ be open, with $0\in D_1$ and $\sup_{\zeta\in D_1}\|\boG_1(\zeta)-q_{G_1}\|<\delta$. If \(\|B_{G}\|_{\cC^{\gamma}(D)} \le Z\) then \(\|B_{G_1}\|_{\cC^{\gamma}(D_1)} \le Z\).
\end{lemma}
\begin{proof}
Let $\zeta,\zeta'\in D_1$, $\xi=\Upsilon(\zeta)$, $\xi'=\Upsilon(\zeta')$, and let $d=\|q(t,\xi)-q(t,\xi')\|$ be the distance between the corresponding points of the image. The H\"older norms are computed with respect to the distance of the positions, so the assumption on $B_G$ and \eqref{eq:zetLipcont} give
\begin{equation}\label{eq:BG-contr}
\|B_G(\xi)-B_G(\xi')\|\le Z\|q(\xi)-q(\xi')\|^\gamma\le Z\nu_*^\gamma d^\gamma .
\end{equation}
Moreover, since the leaf of $G$ satisfies the local cone condition, by Lemmata \ref{lem:local-to-inf} and \ref{lem:cones-matrices} we have that $0\le B_G\le Z_0$.

By Lemma \ref{lem:p=Bq}, $B_{G_1}(\zeta)$ is the matrix $B(t)$ of Section \ref{subsec:Lagrangian-subspaces}, with $B=B_G(\xi)$. If the points of $D_*$ do not collide, this is $\bU_t(B_G(\xi))$ (see the proof of Lemma \ref{eq:B-evol}), and \eqref{eq:Gamma-facts} together with \eqref{eq:BG-contr} gives $\|B_{G_1}(\zeta)-B_{G_1}(\zeta')\|\le Z\nu_*^\gamma d^\gamma$.

Assume now that the points of $D_*$ collide. We apply Lemma \ref{lem:two-fronts} to the collisions of $\bG(\xi)$ and $\bG(\xi')$, with $B=B_G(\xi)$, $B'=B_G(\xi')$ and $s=t-\tau$, $s'=t-\tau'$. By definition of step, $s,s'\ge\tau_{\min}/4$. By Lemma \ref{sublem:tauYreg}, $\tau$, $\cos\vf$, $n=\kappa q_-$ and $p_+$ vary between $\xi$ and $\xi'$ at most by $\Const d$. Hence the same holds for $s$, $p=\cR p_+$ and $\eta_+$. In other words, recalling \(\Delta\) from \eqref{eq:Delta-def},  we have that \(\Delta\le\Const d\). Moreover, by \eqref{eq:sXO}, we have that $B_{G_1}(\zeta)=\bU_s(\Theta)$. Collecting the previous observations, equations \eqref{eq:two-fronts} and \eqref{eq:BG-contr} give
\[
\|B_{G_1}(\zeta)-B_{G_1}(\zeta')\|\le Z\nu_*^\gamma d^\gamma+\Const d\le(\nu_*^\gamma Z+\Const) d^\gamma .
\]
Here we also used that by assumption, $d<2\delta\le1$. Finally, $\|B_{G_1}\|\le4\tau_{\min}^{-1}$, by Lemma \ref{eq:bound}, since $t\ge\tau_{\min}/4$ if there is no collision and $s\ge\tau_{\min}/4$ otherwise. In conclusion $\|B_{G_1}\|_{\cC^\gamma}\le{4\tau_{\min}^{-1}}+\Const+\nu_*^\gamma Z$, which is at most $Z$ if 
\[
Z\ge Z_\flat:=(4\tau_{\min}^{-1}+\Const)(1-\nu_*^\gamma)^{-1},
\]
where $\Const$ is the constant in the bound on $\|B_{G_1}(\zeta)-B_{G_1}(\zeta')\|$ above. We take $\Const$ so large that $Z_\flat\ge Z_0$. This concludes the proof.
\end{proof}

The next lemma is a technical step needed to prove that \(G_1\) has a regular extension up to the boundary of its domain, see Lemma \ref{lem:E-images} below.
\begin{lemma}\label{lem:extension}
Let $\delta$ be small enough and $K\subset\overline{D_*}$ compact, with $h<0$ on $K$ if the points of $D_*$ collide. Then there is a $\cC^1$ diffeomorphism $\tilde F$ of a neighbourhood $A$ of $K$ onto an open set, with $\tilde F=\cF^u_G$ on $A\cap D_*$. In particular $\cF^u_G$ extends continuously to $D_*\cup K$. Moreover, the extension is Lipschitz on $K$ and satisfies the bound of Lemma \ref{lem:expansion} on $D_*\cup K$.
\end{lemma}
\begin{proof}
On $D_*$, the functions $q(t,\cdot)$ and $p(t,\cdot)$ are given by explicit formulas in terms of $\bG(\xi)$: either the free flight equation or free flights composed with a reflection, as in \eqref{eq:tau-explicit}. Applied to a $\cC^2$ extension of $G$ to a neighbourhood of $\overline D$, these formulas are $\cC^1$ near $K$. The case of free flight is immediate. Since on \(K\) we assume that $h<0$ and \(K\) is compact,  the case with a collision is no different. Therefore, the formula for $q(t,\cdot)$ extends to a $\cC^1$ function $\tilde q$ near $K$ and 
\[
\tilde F=\pi(\tilde q-q_{G_1})
\]
is a $\cC^1$ map near $K$ equal to $\cF^u_G$ on $D_*$. By Lemma \ref{lem:expansion} and continuity, $\tilde F$ satisfies the bound of that lemma on $D_*\cup K$, and its differential is invertible on $K$. Hence $\tilde F$ is injective on $K$ and it is a local diffeomorphism near each point of $K$. We show that $\tilde F$ is injective on a neighbourhood of $K$. If not, for each $n$ there would exist $\xi_n\ne\xi'_n$ at distance less than $1/n$ from $K$ with $\tilde F(\xi_n)=\tilde F(\xi'_n)$. Up to subsequences, $\xi_n\to x\in K$ and $\xi'_n\to x'\in K$. Then $\tilde F(x)=\tilde F(x')$ and thus $x=x'$. So for $n$ large both $\xi_n$ and $\xi'_n$ lie in a neighbourhood of $x$ where $\tilde F$ is injective, which is a contradiction. Thus $\tilde F$ is a $\cC^1$ diffeomorphism of a neighbourhood $A$ of $K$ onto an open set. In particular, $\tilde F$ is Lipschitz on the compact set $K$, which concludes the proof.
\end{proof}

\begin{lemma}[Extension to the boundary]\label{lem:E-images}
Let $\delta$ be small enough and $D_1\subset\cF^u_G(D_*)$ open. If the points of $D_*$ collide, assume that $\inf_{\zeta\in D_1}\cos\vf(\Upsilon(\zeta))>0$. Then $G_1\in\cC^2(\overline{D_1},\bR)$.
\end{lemma}
\begin{proof}
Let $K=\overline{\Upsilon(D_1)}$, which is compact, and let $\tilde F$ be as in Lemma \ref{lem:extension}. If the points of $D_*$ collide, $h<0$ on $K$ by the assumption on $\cos\vf$ and \eqref{eq:tau-explicit}. The formulas in the proof of that lemma extend also $\cF^s_G$ and $p(t,\cdot)$ to $\cC^1$ functions $\tilde F^s$ and $\tilde p$ near $K$. Let $\tilde G=\tilde F^s\circ\tilde F^{-1}$. It is defined in a neighbourhood of $\tilde F(K)=\overline{D_1}$ and coincides with $G_1$ on $D_1$. By \eqref{eq:contact} the graph of $\tilde G$ is orthogonal to $\tilde p\circ\tilde F^{-1}$. Since $\langle p(t,\cdot),p_{G_1}\rangle\ge\frac12$ on $D_*$, $\langle\tilde p,p_{G_1}\rangle>0$ near $K$. Hence $\nabla\tilde G$ is a $\cC^1$ function of $\tilde p\circ\tilde F^{-1}$ and $\tilde G\in\cC^2$, concluding the proof.
\end{proof}

Putting everything together we obtain the graph invariance.

\begin{corollary}[Graph invariance]\label{cor:children-graphs}
Let $Z\ge Z_\flat$, $\delta$ small enough, depending on $Z$ and $\gamma$, and let $\ell_U=((U,G_U),p_U^{-1}\rho_U)$ be one of the pairs of Definition \ref{def:cutting-rule}. Then $(U,G_U)$ satisfies all the conditions in \eqref{eq:sp_manif}.
\end{corollary}
\begin{proof}
The conditions on $G_U$ follow from Lemmata \ref{lem:history}, \ref{lem:E-images} and \ref{lem:graph_regularity}, and the size condition from the choice of the grid in Section \ref{sec:tang_boundary}. It remains to consider the domain. We need to verify that \(U\) is an admissible, simply connected domain without slits. We consider only the case in which \(t\) is of type N. In types F and T there are no cuts along the level sets of $h$, and a similar, easier argument applies. Let $V=\Upsilon(U)$.
  
By Lemmata \ref{lem:types} and \ref{lem:singularity}, for $\delta$ small we have that
\[
\langle\nabla h,\hat\varsigma_G(0)\rangle\ge\tfrac12\|\nabla h\|>0\quad\text{on } D.
\]
Hence $h$ is strictly increasing along the segments contained in $D$ and parallel to $\hat\varsigma_G(0)$. For $-\infty\le b<b'\le\infty$, set
\begin{equation}\label{eq:Dbb-def}
D_{b,b'}=\{\xi\in D\;:\;b<h(\xi)<b'\}.
\end{equation}
By Lemma \ref{lem:hole-free}, these sets are hole-free. By \eqref{eq:tau-explicit} and Definition \ref{def:cutting-rule}, $U$ is a connected component of $Q\cap\cF^u_G(D_{b,b'})$, where $Q$ is a convex open set bounded by  four lines and $b,b'$ are such that $D_{b,b'}\subset D_*$. Moreover, $b'<0$ if the points of $D_*$ collide. Since in every chart $\cF^u_G$ is a homeomorphism of $D_*$ onto its image, Lemma \ref{lem:hole-free} implies that $V$ and $U$ are simply connected.

We first prove that $V$ is admissible and has no slits, and then we transfer these properties to $U$. The points of $D\cap\partial V$ belong to $\cS_b$, to $\cS_{b'}$ or to the image under $\Upsilon$ of the part of $\partial Q$ in $\cF^u_G(D_*)$. The latter is a countable union of $\cC^1$ arcs of finite total length, since $\Upsilon$ is Lipschitz and $Q$ is bounded. The sets $\cS_b$ and $\cS_{b'}$ are $\cC^1$ curves and we claim that \(\cH^1(\cS_b)\le2\,\cH^1(\partial D)\) and that  the same holds for $\cS_{b'}$. Indeed, consider a line parallel to $\hat\varsigma_G(0)$. Each of its segments in $D$ contains at most one point of $\cS_b$ and has its final endpoint in $\partial D$. Since distinct segments have distinct endpoints, the line meets $\cS_b$ at most as many times as $\partial D$. The claim then follows from \eqref{eq:crossing} and $|\langle\hat\varsigma_G,\hat\varsigma_G(0)\rangle|\ge\frac12$. Hence $V$ is admissible.

We now prove that $V$ has no slits. Near each point of $D\cap\partial V$ the set $V$ lies on one side of a level set of $h$ or of $\langle\cF^u_G,e\rangle$, for some unit vector $e$. These functions are $\cC^1$ with nonzero gradient there. Hence $V$ has no slits by Lemma \ref{lem:domains}(d), applied with $(D,V)$ in place of $(V,U)$.

Finally, we transfer these properties to $U$. If the points collide, then $h\le b'<0$ on $\overline V$. Therefore, by Lemma \ref{lem:extension} with $K=\overline V$, in the chart of $U$ the map $\cF^u_G$ extends to $\overline V$ and satisfies the assumptions of Lemma \ref{lem:domains}(e). Hence $U$ is admissible and has no slits, concluding the proof.
\end{proof}

The same argument shows that each $D_{b,b'}$ from \eqref{eq:Dbb-def} is admissible and has no slits. In particular, this holds for $D_c=D_{-\infty,0}$ and $D_f=D_{0,\infty}$ (see Definition \ref{def:step}). We will need this observation in the proof of Lemma \ref{lem:child-weight}.

\section{Density invariance}\label{sec:density-inv}
In this section we prove that the children of standard pairs support a regular density. This concludes the first part of the invariance, showing that the children of a standard pair are standard pairs. The next step will be to study the evolution of the boundary. We keep the setting of Section \ref{sec:graph-inv}. Moreover, we let $\ell$ be a standard pair and, for $\xi,\xi'\in D_*$, we denote by 
\[
d=\|q(t,\xi)-q(t,\xi')\|
\]
the distance of their images. By \eqref{eq:density1} the new density is $\rho\circ\Upsilon\,|\det D\Upsilon|$. The first factor improves, since the step expands the distances. The second is $\cos\vf$ times a regular function and $\ln\cos\vf$ is not H\"older near a tangency. This is the reason for the layers.

\begin{lemma}\label{lem:jacobian}
Let $\delta$ be small enough, and let $J=\cos\vf\,|\det D\cF^u_G|$ if the points of $D_*$ collide, and $J=|\det D\cF^u_G|$ otherwise. Then, for all $\xi,\xi'\in D_*$ with $d\le1$,
\[
|\ln J(\xi)-\ln J(\xi')|\le\Const(1+Z)\,d^\gamma .
\]
\end{lemma}
\begin{proof}
Let $\bdelta\xi\in\bR^2$, $(\bdelta q,\bdelta p)=D\bG(\xi)\bdelta\xi$ and $(\bdelta q(t),\bdelta p(t))=d\Phi_t(\bdelta q,\bdelta p)$, so that $D\cF^u_G(\xi)\bdelta\xi=\pi\,\bdelta q(t)$. Assume first that the points of $D_*$ collide; we use the notation of Lemma \ref{lem:two-fronts}, with $B=B_G(\xi)$ and $s=t-\tau$. By Lemmata \ref{lem:p=Bq} and \ref{lem:aa}, $\bdelta q(t)=\cR(\Id+\tau B_G)\bdelta q+s\,\bdelta p(t)$, and $\bdelta p(t)=\bU_s(\Theta)\bdelta q(t)$ by \eqref{eq:sXO}. Since $\Id-s\bU_s(\Theta)=(\Id+s\Theta)^{-1}$,
\begin{equation}\label{eq:differential-exp-charts}
D\cF^u_G(\xi)\bdelta\xi=\pi\,(\Id+s\Theta)\,\cR\,(\Id+\tau B_G)\,\bdelta q .
\end{equation}
This is a composition of maps $\bR^2\to p^\perp\to p^\perp\to p_+^\perp\to p_+^\perp\to\bR^2$, with determinants, in absolute value, $(1+\|\nabla G\|^2)^{\frac12}$, by \eqref{eq:G-differ}, then $\det(\Id+\tau B_G)$, $1$, $\det(\Id+s\Theta)$ and $\langle p_+,p_{G_1}\rangle$. Hence $J=(1+\|\nabla G\|^2)^{\frac12}\,\langle p_+,p_{G_1}\rangle\,J_0$, with $J_0$ as in Lemma \ref{lem:two-fronts}. The first two factors lie between two positive constants, the second for $\delta$ small by the proof of Lemma \ref{lem:expansion}, and they vary at most by $\Const d$, by Lemmata \ref{lem:C2bound} and \ref{sublem:tauYreg}. As in the proof of Lemma \ref{lem:graph_regularity}, $\Delta\le\Const d$ and $\|B_G(\xi)-B_G(\xi')\|\le Zd^\gamma$. So the claim follows from Lemma \ref{lem:two-fronts}.

If the points of $D_*$ do not collide, then $\bdelta q(t)=(\Id+tB_G)\bdelta q$ and the same argument applies to $J=(1+\|\nabla G\|^2)^{\frac12}\langle p,p_{G_1}\rangle\det(\Id+tB_G)$.
\end{proof}

\begin{lemma}\label{lem:logcos}
Let $\delta$ be small enough, $\xi,\xi'$ be two points whose images belong to the same piece of Definition \ref{def:cutting-rule}, and assume that the points of the piece collide. Then
\[
|\ln\cos\vf(\xi)-\ln\cos\vf(\xi')|\le\Const d^\gamma .
\]
\end{lemma}
\begin{proof}
By Lemma \ref{sublem:tauYreg}, $|\cos\vf(\xi)-\cos\vf(\xi')|\le\Const d$, and $d<2\delta$ by the size condition. In type T, $\cos\vf\ge\kappa\delta^{\frac12}$ (Lemma \ref{lem:types}), so the left hand side is at most $\Const d\,\delta^{-\frac12}\le\Const d^\gamma$, since $\gamma<\frac12$. On $\bL_{-1}$, $\cos\vf>c_0=(2\delta)^{1-\gamma}$, so it is at most $\Const d\,(2\delta)^{\gamma-1}\le\Const d^\gamma$. On $\bL_k$, $\cos\vf>c_{k+1}$ and the two values of $\cos\vf$ differ by less than $w_k$, so it is at most
\[
\frac{\min\{w_k,\Const d\}}{c_{k+1}}\le\Const\frac{w_k^{1-\gamma}}{c_{k+1}}\,d^\gamma\le\Const d^\gamma,
\]
since $w_k^{1-\gamma}\le c_{k+1}$ by \eqref{eq:layers}.
\end{proof}
Recall the log-H\"older constant \(\parc(\ell)\) and its bound \(\parc\) from Definition \ref{def:standard-pairs}.
\begin{proposition}[Density invariance]\label{prop:children-densities}
Let $Z\ge Z_\flat$. There is $\parc_\flat=\Const(1+Z)$, with $\Const$ depending also on $\gamma$, such that, if $\parc\ge\parc_\flat$ and $\delta$ is small enough, depending on $Z$ and $\gamma$, the pairs $\ell_U$ of Definition \ref{def:cutting-rule} are standard pairs.
\end{proposition}
\begin{proof}
By Corollary \ref{cor:children-graphs}, $(U,G_U)\in\Gamma$. By \eqref{eq:density1}, in the chart of $U$, $\rho_U=\rho\circ\Upsilon\,|\det D\Upsilon|$. Let $\zeta,\zeta'\in U$, $\xi=\Upsilon(\zeta)$ and $\xi'=\Upsilon(\zeta')$. Since $\ell$ is a standard pair, \eqref{eq:zetLipcont} gives
\[
|\ln\rho(\xi)-\ln\rho(\xi')|\le\parc\,\|q(\xi)-q(\xi')\|^\gamma\le\parc\,\nu_*^\gamma d^\gamma ,
\]
while $\ln|\det D\Upsilon|$ varies at most by $\Const(1+Z)d^\gamma$, by Lemmata \ref{lem:jacobian} and \ref{lem:logcos} (the chart of $U$ is based at $\Upsilon(\zeta_U)\in D_*$, and $d<2\delta\le1$ by the size condition). Hence the log-H\"older constant of $\rho_U$ is at most $\nu_*^\gamma\parc+\Const(1+Z)$, which is at most $\parc$ if $\parc\ge\parc_\flat:=\Const(1+Z)(1-\nu_*^\gamma)^{-1}$. The normalisation by $p_U$ does not change it.
\end{proof}

\section{Boundary evolution}\label{sec:boundary-evol}

In this section we prove that a step contracts the boundary functional $W$ of Definition \ref{def:W}, up to an additive constant. The new boundary has three origins. The first is the image of the old boundary: its weight decreases, because \(\Phi_t\) acts as an expanding map on standard pairs. The second is the tangency $\cS_0$, where the image is torn: its weight is controlled by the old boundary, because the trace that $\cS_0$ leaves on a standard pair is almost a straight segment that crosses $D$. The third consists of the cuts that we introduce. Those between the layers are harmless, because there the collisions are almost tangent and the weight of these cuts is suppressed by the huge expansion. Those of the straight grid are responsible for an additive constant times $\delta^{-1}$. Recall \(Z_{\flat}\) and \(\parc_{\flat}\) from Lemma \ref{lem:graph_regularity} and Proposition \ref{prop:children-densities}, which give the invariant bounds on the graph and density regularity.

\begin{theorem}\label{prop:W-step}
There exist $\Lambda\ge1$ and $\theta\in(0,1)$, depending only on the table and on the cone, such that the following holds. Let $Z\ge Z_\flat$ and $\parc\ge\parc_\flat$. For $\delta$ small enough, for every standard pair $\ell$ that is a descendant of a ready initial-standard pair, and every admissible step $t$ for $\ell$, and for some offset $a$ of the grid,
\[
W(\Phi_t\ell)\le\theta\,W(\ell)+\Const\delta^{-1} .
\]
\end{theorem}
The theorem is proved in Section \ref{sec:W-proof}, where $\Lambda$ is chosen. Until then $\Lambda\ge1$ is any constant that depends only on the table and on the cone. Throughout this section $\ell$, $t$, $Z$ and $\parc$ are as in Theorem \ref{prop:W-step}. We denote by $o(1)$ the quantities that are bounded by a function of $\delta$ which depends only on the table, on the cone, on $\gamma$, $Z$, $\parc$ and $\Lambda$, and tends to zero as $\delta\to0$.

\subsection{The image of a curve}\label{sec:crushing}\ \\
The functional $W(\ell)$ is computed by integrating the density $\rho$ over curves in $\partial D$. Hence we first study how the weight of a curve changes in a step. Let $\sigma\subset D_*$ be a Lipschitz curve with unit tangent $\hat t$ and unit normal $\hat n$, which are defined almost everywhere. For notational convenience, throughout this section we denote $T=D\cF^u_G$. The image of $\sigma$ carries the density \eqref{eq:density1}, its tangent is $T\hat t$, and the length element is multiplied by $\|T\hat t\|$. Hence, by the change of variables, for each unit vector $u$,
\begin{equation}\label{eq:curve-weight}
\mathfrak P(\cF^u_G(\sigma))=\int_\sigma\rho\,\frac{\|T\hat t\|}{|\det T|}\,d\cH^1 \text{ }\text{ and }\text{ }
\mathfrak P_u(\cF^u_G(\sigma))=\int_\sigma\rho\,\frac{|\langle T\hat t,u^\perp\rangle|}{|\det T|}\,d\cH^1.
\end{equation}
Here, the left hand sides are computed with the density \eqref{eq:density1}. We now write the factors in \eqref{eq:curve-weight} in terms of $T^{-1}$. The area of the parallelogram of sides $T\hat t$ and $u$ is $|\langle T\hat t,u^\perp\rangle|$. On the other hand, this parallelogram is the image under $T$ of the parallelogram of sides $\hat t$ and $T^{-1}u$, which has area $|\langle\hat n,T^{-1}u\rangle|$. Since $T$ multiplies the areas by $|\det T|$, we obtain the first of the following identities. The second follows by taking the supremum over the unit vectors $u$.
\begin{equation}\label{eq:dual}
\frac{|\langle T\hat t,u^\perp\rangle|}{|\det T|}=|\langle\hat n,T^{-1}u\rangle| \qquad\text{and}\qquad\frac{\|T\hat t\|}{|\det T|}=\sup_{\|u\|=1}|\langle\hat n,T^{-1}u\rangle| .
\end{equation}

That is, all that we need is the inverse of the differential \(T^{-1}\). Recall that $\hat\varsigma_G = \nabla h/\|\nabla h\|$ is the unit normal to the level curves of $h$. For $\xi\in D_c$ let $\hat\eta_+(\xi)$ be the vector defined after \eqref{eq:eta-piu}, at the collision of $\bG(\xi)$, where $n=\kappa q_-(\xi)$ and $p_+=p(t,\xi)$, and let
\[
\hat u(\xi)=\frac{\pi\hat\eta_+(\xi)}{\|\pi\hat\eta_+(\xi)\|} .
\]
Recall that $\pi$ is the projection of the chart of the image front, see Definition \ref{def:chart}. As we will see, it is the direction along which a near tangent collision expands the most. The next lemma says that near a tangency the direction $\hat u$ is expanded by a factor of order $1/\cos\vf$, that the curves parallel to the tangency are crushed by a factor $\cos\vf$, and that the weight of the others is multiplied at most by $\nu<1$.

\begin{lemma}[Crushing law]\label{lem:crushing}
There exists $\nu\in(0,1)$, depending only on the table and on the cone, such that, for $\delta$ small enough, the following holds. For all $\xi\in D_*$ and all unit vectors $\hat t\in\bR^2$,
\begin{equation}\label{eq:crushing-all}
\|T^{-1}\|\le\nu\qquad\text{and}\qquad\frac{\|T\hat t\|}{|\det T|}\le\nu .
\end{equation}
Moreover, if the step is of type N and $\xi\in D_c$,
\begin{equation}\label{eq:crushing}
\|T^{-1}\hat u(\xi)\|\le\Const\cos\vf(\xi)\qquad\text{and}\qquad\frac{\|T\hat t\|}{|\det T|}\le\nu\,|\langle\hat t,\hat\varsigma_G(\xi)\rangle|+\Const\cos\vf(\xi) .
\end{equation}
\end{lemma}
\begin{proof}
The first bound in \eqref{eq:crushing-all} follows from Lemma \ref{lem:expansion} and the second follows from the first and equation \eqref{eq:dual}.

Let now the step be of type N and $\xi\in D_c$. In this case, by Lemma \ref{lem:types}, we have $\cos\vf\le\Const\delta^{\frac12}$ and $\sin\vf\ge\frac12$. We use the notation of Section \ref{sec:adapted-coordinates} and of \eqref{eq:Theta}, with $B=B_G(\xi)$ and $s=t-\tau$. We also denote by $O(\cos\vf)$ the vectors of norm at most $\Const\cos\vf$. Equation \eqref{eq:differential-exp-charts} is
\begin{equation}\label{eq:DF-factors}
T=\pi\,(\Id+s\Theta)\,\cR\,(\Id+\tau B_G)\,D\boG .
\end{equation}
Let $v$ be a unit vector of $\bR^2$ and let $V\in p_+^\perp$ be the vector with $\pi V=v$. By the proof of Lemma \ref{lem:expansion}, we have that $\|V\|\le1+\Const\delta$. Inverting \eqref{eq:DF-factors}, we obtain
\begin{equation}\label{eq:T-inverse}
D\boG\;T^{-1}v=(\Id+\tau B_G)^{-1}\,\cR\,(\Id+s\Theta)^{-1}V .
\end{equation}
Let $\hat b$ be a unit vector orthogonal to $n$ and $p$. It is also orthogonal to $\eta$, $p_+$ and $\eta_+$. Hence $\hat b$ and $\hat\eta_+$ form an orthonormal basis of $p_+^\perp$. Moreover, $\cR\hat b=\hat b$.

The idea is the following. By \eqref{eq:T-inverse}, to compute $T^{-1}v$ we have to follow $V$ backward through the flight after the collision, the collision itself and the flight before it. We will see that, up to errors of order $\cos\vf$, only the component of $V$ along $\hat b$ survives and it is sent to a vector which is contracted and almost parallel to the tangency.

We start with the flight after the collision. Let $M=(\Id+s\Theta)^{-1}$, which is a symmetric matrix with $\|M\|\le1$. Since $\hat\eta_+=-\eta_+/\sin\vf$, \eqref{eq:key-eta} gives $M\hat\eta_+=O(\cos\vf)$. Since $\Theta\hat b=\Theta_0\hat b$, we have that
\[
(\Id+s\Theta)\hat b=\beta^{-1}\hat b+s\langle\hat\eta_+,\Theta_0\hat b\rangle\hat\eta_+,\qquad \beta=(1+s\langle\hat b,\Theta_0\hat b\rangle)^{-1}\in(0,1].
\]
Applying $M$ to both sides we obtain $M\hat b=\beta\hat b+O(\cos\vf)$. Hence
\[
MV=\beta\,\langle\hat b,V\rangle\,\hat b+O(\cos\vf) .
\]
Next, we consider the collision and the flight before it. Let $e=(\Id+\tau B_G)^{-1}\hat b\in p^\perp$ and let $k\in\bR^2$ be such that $D\boG\,k=e$. Since $\|(\Id+\tau B_G)^{-1}\|\le1$ and $D\boG$ does not contract, \eqref{eq:T-inverse} gives
\begin{equation}\label{eq:normal-form}
T^{-1}v=\beta\,\langle\hat b,V\rangle\,k+O(\cos\vf).
\end{equation}
If $v=\hat u(\xi)$ then $V$ is parallel to $\hat\eta_+$ and so $\langle\hat b,V\rangle=0$. This is the first bound in \eqref{eq:crushing}.

To prove the second bound we need two facts about $k$. The first is that the contraction is uniform. Let $\nu_*=(1+\frac12\tau_{\min}\para)^{-\frac12}$, as in the proof of Lemma \ref{lem:separation}. Since $B_G\ge\para$ on $p^\perp$ by Lemma \ref{lem:local-to-inf}, we have that $\|k\|\le\|e\|\le(1+\tau\para)^{-1}$. Moreover, by Lemma \ref{eq:bound}, $\langle\hat b,\Theta_0\hat b\rangle\ge\langle\hat b,X\hat b\rangle\ge\para(1+\tau\para)^{-1}$. Since $t=\tau+s\ge\tau_{\min}/2$, it follows that
\begin{equation}\label{eq:weak-expansion}
\beta\,\|k\|\le\frac1{1+t\para}\le\nu_*^2 .
\end{equation}
The second fact is that $k$ is almost parallel to the tangency. By the proof of Lemma \ref{lem:singularity}, $\langle\varsigma_G,k\rangle=\langle w,D\boG\,k\rangle=\langle w,e\rangle$, with $w$ as in \eqref{eq:varsigma}. In the coordinates of Section \ref{sec:tang}, on $D_c$ we have $q_\perp=\kappa^{-1}\eta$ and $-\langle q,p\rangle=\tau+\kappa^{-1}\cos\vf$, by \eqref{eq:tau-explicit}. Hence $\kappa w=(\Id+\tau B_G)\eta+\kappa^{-1}\cos\vf\,B_G\eta$. Since $\langle(\Id+\tau B_G)\eta,e\rangle=\langle\eta,\hat b\rangle=0$, $\|B_G\|\le Z_0$ and $\|\varsigma_G\|\ge(4\kappa)^{-1}$, we obtain
\[
|\langle\hat\varsigma_G,k\rangle|\le\Const\cos\vf .
\]
We can now conclude. Let $\hat n$ be a unit vector orthogonal to $\hat t$. Decomposing $k$ along $\hat\varsigma_G$ and $\hat\varsigma_G^\perp$ and using $|\langle\hat n,\hat\varsigma_G^\perp\rangle|=|\langle\hat t,\hat\varsigma_G\rangle|$, we have that $|\langle\hat n,k\rangle|\le\|k\|\,|\langle\hat t,\hat\varsigma_G\rangle|+\Const\cos\vf$. By \eqref{eq:normal-form}, \eqref{eq:weak-expansion} and $|\langle\hat b,V\rangle|\le1+\Const\delta$, for each unit vector $v$,
\[
|\langle\hat n,T^{-1}v\rangle|\le(1+\Const\delta)\,\nu_*^2\,|\langle\hat t,\hat\varsigma_G\rangle|+\Const\cos\vf .
\]
By \eqref{eq:dual}, this proves \eqref{eq:crushing} with $\nu_*$ in place of $\nu$, for $\delta$ small. Finally, we call $\nu$ the larger of $\nu_*$ and the constant of Lemma \ref{lem:expansion}.
\end{proof}
From now on $\nu$ is the constant of Lemma \ref{lem:crushing}.

\subsection{The tangency cut}\label{sec:onecut}\ \\
In this subsection we consider steps of type N. Then the pair is near a tangency and Lemma \ref{lem:singularity} applies: $\cS_0$ is a $\cC^1$ curve with unit normal $\hat\varsigma_G$. Moreover $h$ is Lipschitz, by \eqref{eq:h-lip}, hence it extends to $\overline D$. Let
\[
A^c=\partial D\cap\{h<0\},\qquad A^n=\partial D\cap\{h\ge0\} .
\]
The unit vector $\hat \varsigma_G(0)$ is transversal to the tangency, while $A^c$ and $A^n$ are the parts of $\partial D$ on the colliding side and on the other one. By Lemma \ref{lem:singularity},
\begin{equation}\label{eq:theta-delta}
\theta_\delta:=\sup_{\xi\in D}\|\hat\varsigma_G(\xi) - \hat \varsigma_G(0)\|\le\Const(1+Z)\,\delta^\gamma .
\end{equation}
We take $\delta$ so small, depending also on $Z$, $\gamma$ and $\Lambda$, that $2\theta_\delta\le\Lambda^{-\frac12}$; in particular $\theta_\delta<1$.
The next lemma says that the tangency cannot be longer than the shadow of the boundary of $D$ on it.

\begin{lemma}[Projection]\label{lem:dir-projection}
For each unit vector $v$ with $|\langle v,\hat \varsigma_G(0)\rangle|>\theta_\delta$,
\[
\big(|\langle v,\hat \varsigma_G(0)\rangle|-\theta_\delta\big)\,\mathfrak P(\cS_0)\le\mathfrak P_v(\cS_0)\le e^{\parc(2\delta)^\gamma}\min\{\mathfrak P_v(A^c),\mathfrak P_v(A^n)\} .
\]
In particular, setting $\varrho_\delta=e^{\parc(2\delta)^\gamma}(1-\theta_\delta)^{-1}$,
\begin{equation}\label{eq:S0-proj}
\mathfrak P(\cS_0)\le\varrho_\delta\min\{\mathfrak P_{\hat\varsigma_G(0)}(A^c),\mathfrak P_{\hat\varsigma_G(0)}(A^n)\} .
\end{equation}
\end{lemma}
\begin{proof}
The first inequality holds because the normal to $\cS_0$ is $\hat\varsigma_G$ and, by \eqref{eq:theta-delta}, $|\langle\hat\varsigma_G,v\rangle|\ge|\langle \hat\varsigma_G(0),v\rangle|-\theta_\delta$. For the second we can assume $\langle v, \hat\varsigma_G(0)\rangle<-\theta_\delta$, since $\mathfrak P_v=\mathfrak P_{-v}$. Then, on $D$,
\[
\langle\nabla h,v\rangle=\|\nabla h\|\,\langle\hat\varsigma_G,v\rangle\le\|\nabla h\|\,\big(\langle \hat\varsigma_G(0),v\rangle+\theta_\delta\big)<0 .
\]
Consider the lines \(r_{\alpha} = \{x \in \bR^2: \langle x, v^{\perp}\rangle = \alpha\}\) parallel to \(v\). By the equation above, $h$ is strictly decreasing along each segment of $r_\alpha\cap D$. So each segment contains at most one point of $\cS_0$ and, if it does, its final endpoint belongs to $A^c$ and its initial one to $A^n$. Since $\rho(x)\le e^{\parc(2\delta)^\gamma}\rho(x')$ for all $x,x'\in\overline D$, denoting by \(y_x\) the final endpoint, on \(A^c\), of the segment that contains \(x\in\cS_0\), we have
\[
\rho(x) \le e^{\parc(2\delta)^\gamma} \rho(y_x) ,
\]
and the same with $A^n$ in place of $A^c$. Integrating in $\alpha$, by \eqref{eq:crossing}, this gives the second inequality (with $\rho=1$, it gives $\cH^1(\cS_0)<\infty$). Finally, \eqref{eq:S0-proj} is the case $v=\hat\varsigma_G(0)$.
\end{proof}

We can now estimate the effect of the cut. By Lemma \ref{lem:crushing}, the old boundary of the colliding side survives only through $\mathfrak P_{\hat\varsigma_G(0)^\perp}(A^c)$, since the other direction `hits' the unbounded expansion, while that of the other side, which becomes $\partial D_f$, can survive entirely. The next lemma is the key inequality of this section: \emph{before} the moderate contraction $\nu$, possibly close to one, is taken into account, the tangency does not increase the boundary, if the latter is measured by $W$.
\begin{lemma}[Cut inequality]\label{prop:one-cut}
Let $u_0$ be a unit vector that minimises $u\mapsto\mathfrak P_u(\ell)$. Then
\begin{equation}\label{eq:one-cut-W}
\begin{split}
\mathfrak P(A^n)+\mathfrak P(\cS_0)&+\mathfrak P_{\hat\varsigma_G(0)^\perp}(A^c)+\Lambda\,\mathfrak P_{u_0}(A^n\cup\cS_0)\\
&\le\varrho_\delta\,\big(1+2\Lambda^{-\frac12}+2\Lambda\theta_\delta\big)\,W(\ell) .
\end{split}
\end{equation}
\end{lemma}
\begin{proof}
Let $m=\mathfrak P_{u_0}(\ell)$, so that $W(\ell)=\mathfrak P(\ell)+\Lambda m$, and $a=|\langle u_0,\hat\varsigma_G(0)\rangle|$. Recall that $\mathfrak P(A^c)+\mathfrak P(A^n)=\mathfrak P(\ell)$, and the same for $\mathfrak P_{u_0}$. First,
\begin{equation}\label{eq:thin-direction}
\begin{split}
&\mathfrak P_{u_0}(A^n\cup\cS_0)\le\varrho_\delta\,\big(m+2\theta_\delta\,\mathfrak P(\ell)\big)\quad\text{and,}\\
&\text{if }a>\theta_\delta,\quad\mathfrak P_{u_0}(A^n\cup\cS_0)\le\varrho_\delta\,m .
\end{split}
\end{equation}
Indeed, if $a>\theta_\delta$, then $\mathfrak P_{u_0}(\cS_0)\le\varrho_\delta\,\mathfrak P_{u_0}(A^c)$, by Lemma \ref{lem:dir-projection}. Otherwise the normal $\hat\varsigma_G$ to $\cS_0$ satisfies $|\langle\hat\varsigma_G,u_0\rangle|\le2\theta_\delta$, by \eqref{eq:theta-delta}, so $\mathfrak P_{u_0}(\cS_0)\le2\theta_\delta\,\mathfrak P(\cS_0)\le2\theta_\delta\varrho_\delta\,\mathfrak P(\ell)$, by \eqref{eq:S0-proj}.

\smallskip
\noindent{\em The tangency crosses the direction $u_0$.} Let $a\ge\Lambda^{-\frac12}$. Then $a-\theta_\delta\ge\frac12\Lambda^{-\frac12}$, and Lemma \ref{lem:dir-projection} with $v=u_0$ gives $\mathfrak P(\cS_0)\le2\Lambda^{\frac12}\varrho_\delta\,\mathfrak P_{u_0}(A^c)\le2\Lambda^{\frac12}\varrho_\delta\,m$. Since $\mathfrak P(A^n)+\mathfrak P_{\hat\varsigma_G(0)^\perp}(A^c)\le\mathfrak P(\ell)$, by \eqref{eq:thin-direction} the left hand side of \eqref{eq:one-cut-W} is at most
\[
\varrho_\delta\,\big[\mathfrak P(\ell)+2\Lambda^{\frac12}m+\Lambda m\big]\le\varrho_\delta\,\big(1+2\Lambda^{-\frac12}\big)\,W(\ell) .
\]

\smallskip
\noindent{\em The tangency is almost parallel to $u_0$.} Let $a<\Lambda^{-\frac12}$. Then $\hat\varsigma_G(0)^\perp$ differs from $u_0$ or from $-u_0$ by at most $2\Lambda^{-\frac12}$, hence
\[
\mathfrak P_{\hat\varsigma_G(0)^\perp}(A^c)\le\mathfrak P_{u_0}(A^c)+2\Lambda^{-\frac12}\,\mathfrak P(A^c)\le m+2\Lambda^{-\frac12}\,\mathfrak P(\ell) .
\]
Since $\mathfrak P(\cS_0)\le\varrho_\delta\,\mathfrak P(A^c)$, by \eqref{eq:S0-proj}, and by \eqref{eq:thin-direction}, the left hand side of \eqref{eq:one-cut-W} is at most
\[
\varrho_\delta\,\big[\big(1+2\Lambda^{-\frac12}+2\Lambda\theta_\delta\big)\,\mathfrak P(\ell)+(1+\Lambda)\,m\big] ,
\]
and the claim follows, since $1+\Lambda\le(1+\Lambda^{-\frac12})\Lambda$.
\end{proof}
We now explain the logic of this estimate. Imagine that a round pair hits a tangency. The chord $\cS_0$ can increase the boundary $\mathfrak P$ by a fixed fraction, so we cannot control the new boundary with the old one if $\nu$ is close to one. But a round pair has a large boundary in all  directions: for $\Lambda$ large the term $\Lambda\mathfrak P_{u_0}(\ell)$ in $W(\ell)$ is much larger than $\mathfrak P(\cS_0)$. On the other hand, a pair with $\mathfrak P_{u_0}(\ell)$ much smaller than $\mathfrak P(\ell)$ is a needle, almost parallel to $u_0$, and for it a tangency cannot increase the boundary: if the tangency crosses the needle then it is short, and if it runs along the needle then the boundary of the colliding side is parallel to the tangency, hence it is crushed. The term $\Lambda\mathfrak P_{u_0}$ is not created on the colliding side, because there the stretching near the tangency produces needles.

\subsection{The cuts and the pieces}\label{sec:pieces}\ \\
Here we describe the boundary of the children. We write $F$ for $\cF^u_G$ in the reference chart.

\smallskip
\noindent{\em Extension to the boundary.} Let $K$ be one of the sets $\overline D\cap\{h\le b\}$, $b<0$, or $\overline{D_f}$, in type N, or $\overline D$ in types F and T, and let $D_*=D_c$, $D_f$, $D$ accordingly (Definitions \ref{def:step} and \ref{def:children}). By Lemma \ref{lem:extension}, $F|_{D_*}$ extends to a Lipschitz map on $K$, still called $F$, with $\|F(\xi)-F(\xi')\|\ge\nu^{-1}\|\xi-\xi'\|$. By the area formula \cite[3.2.20]{Fed69}, \eqref{eq:curve-weight} holds for each Borel set $\sigma\subset K$ contained in a countable union of Lipschitz curves, with $T$ the differential of the extension; by monotone convergence as $b\to0$, it holds for each such $\sigma\subset\overline D\cap\{h<0\}$, in particular for $A^c$. The bounds of Lemma \ref{lem:crushing} hold on $K$ by continuity.

\smallskip
\noindent{\em The children.} Let $D_*$ be $D_c$, $D_f$ or $D$, as in Definition \ref{def:children}, and $\cJ_*=F(D_*)$. Let $\cT_*\subset\cJ_*$ be the union of the cuts of Definition \ref{def:cutting-rule} in $\cJ_*$, so that the children $U$ that come from $D_*$, that is with $\Upsilon(U)\subset D_*$, are the connected components of $\cJ_*\setminus\cT_*$. Let $\partial_*$ be $\partial D\cap\{h<0\}$, $\partial D_f$ or $\partial D$ respectively.

For a child $U$ that comes from $D_*$ let $V_U=\Upsilon(U)$, let $F_U$ be the map $\cF^u_G$ in the chart of $\ell_U$, which is based at the point $\Upsilon(\zeta_U)\in D_*$, and let $T_U=DF_U$. If the points of $D_*$ collide, then $\cos\vf$ is bounded from below on $V_U$, by Definition \ref{def:cutting-rule}, so $h<0$ on $\overline{V_U}$. Hence in all the cases $F_U$ extends to $\overline{V_U}$, by Lemma \ref{lem:extension}, and what we said above holds for $F_U$ with $K=\overline{V_U}$. Moreover $\partial V_U$ is the union of $\partial V_U\cap\partial_*$, the old boundary, and $\partial V_U\cap D_*$, which comes from the cuts. Let $\hat n$ be the unit normal to $\partial V_U$ and $\hat t$ the unit tangent. We set
\begin{equation}\label{eq:old-new}
\begin{split}
P_U^{old}&=\int_{\partial V_U\cap\partial_*}\rho\,\frac{\|T_U\,\hat t\|}{|\det T_U|}\,d\cH^1,\qquad
P_U^{new}=\int_{\partial V_U\cap D_*}\rho\,\frac{\|T_U\,\hat t\|}{|\det T_U|}\,d\cH^1,\\
P_{U,u}^{old}&=\int_{\partial V_U\cap\partial_*}\rho\,|\langle\hat n,T_U^{-1}u\rangle|\,d\cH^1,\qquad u\in\bR^2,\ \|u\|=1 .
\end{split}
\end{equation}
Thus we compute the whole boundary of a child on $\partial V_U$, in the chart of the child, and we compare this chart with the reference one only on the cuts.

\begin{lemma}[The weight of the children]\label{lem:child-weight}
Let $\delta$ be small enough. For each child $U$ that comes from $D_*$ and each unit vector $u$,
\begin{equation}\label{eq:child-weight}
p_U\,W(\ell_U)\le P_U^{old}+\Lambda\,P_{U,u}^{old}+(1+\Lambda)\,P_U^{new} .
\end{equation}
Moreover, up to $\cH^1$-null sets, the sets $\partial V_U\cap\partial_*$ are disjoint pieces of $\partial_*$, and
\begin{equation}\label{eq:new-weight}
\sum_UP_U^{new}\le2(1+\Const\delta)\,\mathfrak P(\cT_*),
\end{equation}
where the sum is over the children that come from $D_*$, and $\mathfrak P(\cT_*)$ is computed in the reference chart, with the density \eqref{eq:density1}.
\end{lemma}
\begin{proof}
By the proof of Corollary \ref{cor:children-graphs}, the sets $V_U$ are admissible and have no slits, and the same holds for $D_*$, by the observation right after it. By Lemma \ref{lem:domains}(e), the boundary of the domain of $\ell_U$ is $F_U(\partial V_U)$.

We start with \eqref{eq:child-weight}. By \eqref{eq:density1} and continuity, the density of $\ell_U$ at the point $F_U(x)$, $x\in\overline{V_U}$, is $p_U^{-1}\rho(x)\,|\det T_U(x)|^{-1}$. Hence \eqref{eq:curve-weight} and \eqref{eq:dual}, for the map $F_U$ and $\sigma=\partial V_U$, express $p_U\,\mathfrak P(\ell_U)$ and $p_U\,\mathfrak P_u(\ell_U)$ as the integrals on $\partial V_U$ of the functions in \eqref{eq:old-new}. So $p_U\,\mathfrak P(\ell_U)=P_U^{old}+P_U^{new}$ and $p_U\,\mathfrak P_u(\ell_U)\le P_{U,u}^{old}+P_U^{new}$, and $W(\ell_U)\le\mathfrak P(\ell_U)+\Lambda\,\mathfrak P_u(\ell_U)$.

Next, the sets $V_U$ are pairwise disjoint, connected, open and admissible subsets of $D_*$. By Lemma \ref{lem:domains}(c), applied in $D_*$, $\cH^1$-almost every point of $\partial D_*$ belongs to $\partial V_U$ for at most one $U$, and $\cH^1$-almost every point of $D_*$ for at most two.

It remains to prove \eqref{eq:new-weight}. First we compare the charts. Let $x\in D_*$. Both $T_U(x)$ and $T(x)=DF(x)$ are the composition of $D_\xi q(t,x)$, whose range is $p(t,x)^\perp$, with the projection on the plane of the chart. Hence $T^{-1}v=T_U^{-1}v'$, where $v'$ and $v$ are the projections of the same vector of $p(t,x)^\perp$ and, by \eqref{eq:proj}, $\|v\|\le(1-\Const\delta)^{-\frac12}\|v'\|$. Since also $|\langle\hat n,T_U^{-1}v'\rangle|=|\langle\hat n,T^{-1}v\rangle|$, \eqref{eq:dual} gives, at the points of $D_*$,
\begin{equation}\label{eq:chart-compare}
\frac{\|T_U\,\hat t\|}{|\det T_U|}\le(1-\Const\delta)^{-\frac12}\,\frac{\|T\,\hat t\|}{|\det T|} .
\end{equation}
Next, let $x\in\partial V_U\cap D_*$. Then $x$ belongs to no $V_{U'}$, since these sets are open and disjoint. Hence $F(x)\in\cJ_*$ belongs to no child, that is, $F(x)\in\cT_*$. Since almost every such $x$ belongs to at most two of the sets $\partial V_U$, summing \eqref{eq:chart-compare} over $U$ and using \eqref{eq:curve-weight} for $F$ we obtain \eqref{eq:new-weight}.
\end{proof}

\subsection{The cuts}\label{sec:cuts}\ \\
In this subsection we estimate the weight of the cuts of Definition \ref{def:cutting-rule}, and we choose the offset $a$ of the straight grid (Section \ref{sec:tang_boundary}).
We start with the cuts between the layers. Let the step be of type N. Recall that $c=\cos\vf \circ \Upsilon$ is defined on \(D'_c\) (Section \ref{sec:tang_boundary}), so that the cuts between the layers are the curves $\{c=c_k\}$, $k\ge0$.

\begin{lemma}[Level curves]\label{lem:level-curves}
Let the step be of type N. For $\delta$ small enough, depending also on $Z$, $\gamma$ and $\parc$, and each $x>0$, the curve $\{\cos\vf=x\}$ has finite length and
\begin{equation}\label{eq:level-curves}
\mathfrak P(\{\cos\vf=x\})\le\varrho_\delta\,\mathfrak P(A^c)\qquad\text{and}\qquad\mathfrak P(\{c=x\})\le\Const\,x\;\mathfrak P(A^c) .
\end{equation}
\end{lemma}
\begin{proof}
By \eqref{eq:tau-explicit}, the curve $\{\cos\vf=x\}$ is a level curve of $h$, on which $h<0$. The proof of Lemma \ref{lem:dir-projection}, with $v=\hat\varsigma_G(0)$ and this curve in place of $\cS_0$, gives the first inequality: a segment that meets the curve has its final endpoint where $h<0$, that is on $A^c$. The same proof, with $1$ in place of $\rho$, shows that the curve has finite length. On the curve the tangent $\hat t$ is orthogonal to $\hat\varsigma_G$. Hence \eqref{eq:curve-weight} and \eqref{eq:crushing} give $\mathfrak P(\{c=x\})\le\Const\,x\,\mathfrak P(\{\cos\vf=x\})$, and $\varrho_\delta\le2$ for $\delta$ small.
\end{proof}
Thus the cut $\{c=c_k\}$ costs a factor $c_k$. The next lemma says that the sum of these factors is small.

\begin{lemma}[Layers]\label{lem:sum-layers}
The sequence $c_k$ of \eqref{eq:layers} is well defined and decreases to zero, $c_k\le2c_{k+1}$ and, since $\gamma<\frac12$,
\begin{equation}\label{eq:sumck}
\sum_{k\ge0}c_k\le\Const\delta^{1-2\gamma} ,
\end{equation}
where $\Const$ depends only on $\gamma$.
\end{lemma}
\begin{proof}
Let $b=\frac\gamma{1-\gamma}\in(0,1)$, so that \eqref{eq:layers} reads $c_k-c_{k+1}=c_{k+1}^{1+b}$. Since $x\mapsto x+x^{1+b}$ is an increasing bijection of $[0,\infty)$, $c_{k+1}$ is well defined and $c_k$ is decreasing. Moreover
\[
\frac{c_k}{c_{k+1}}=1+c_{k+1}^{b}\le1+c_0^{b}=1+(2\delta)^\gamma\le2 .
\]
Let $e=1-b\in(0,1)$. Since $x\mapsto x^e$ is concave and $c_k\le2c_{k+1}$,
\[
c_k^e-c_{k+1}^e\ge e\,c_k^{-b}(c_k-c_{k+1})=e\,c_k^{-b}c_{k+1}^{1+b}\ge\tfrac e2\,c_{k+1} .
\]
Summing over $k$ we get $\sum_{k\ge0}c_{k+1}\le\frac2e\,c_0^e$; in particular $c_k\to0$. Since $c_0=(2\delta)^{1-\gamma}$ and $(1-\gamma)e=1-2\gamma$, the right hand side is at most $\Const\delta^{1-2\gamma}$, and so is $c_0$.
\end{proof}

\begin{lemma}[The contribution of the cuts]\label{lem:cut-contribution}
The offset $a\in[0,l_0)^2$ can be chosen so that, for $\delta$ small enough, the sum of $P_U^{new}$ over all the children of $\ell$ is at most $o(1)\,\mathfrak P(\ell)+12\,\delta^{-1}$.
\end{lemma}
\begin{proof}
For $i=1,2$ the integral over $s\in[0,l_0)$ of the weight of the lines $\{\zeta_i\in s+l_0\bZ\}$ inside the sets that they cut, that is $D'_c$ and $D'_f$ in type N and $\cJ$ in types F and T, is the mass of these sets, by Fubini's theorem, which is at most one. Hence there is $a_i\in[0,l_0)$ for which this weight is at most $l_0^{-1}$, and the grid weighs at most $2\,l_0^{-1}=4\sqrt2\,\delta^{-1}$. In type N the curves $\{c=c_k\}$, $k\ge0$, weigh at most $\Const\delta^{1-2\gamma}\,\mathfrak P(A^c)$, by Lemmata \ref{lem:level-curves} and \ref{lem:sum-layers}. The claim follows from \eqref{eq:new-weight}, since $8\sqrt2\,(1+\Const\delta)\le12$ for $\delta$ small.
\end{proof}

\subsection{The old boundary}\label{sec:aligned}\ \\
By \eqref{eq:child-weight}, it remains to estimate $P_U^{old}+\Lambda P_{U,u}^{old}$ and, for each child, we can choose the direction $u$. On the colliding side of a step of type N the image is stretched along $\hat u$, which is then the good choice, since this direction is almost constant.

\begin{lemma}[The stretched direction]\label{lem:u-const}
Let the step be of type N. For $\delta$ small enough and all $\xi,\xi'\in D_c$,
\begin{equation}\label{eq:u-const}
\|\hat u(\xi)-\hat u(\xi')\|\le\Const\delta .
\end{equation}
\end{lemma}
\begin{proof}
We use the notation of Section \ref{sec:adapted-coordinates}. Recall that $\cos\vf\le\Const\delta^{\frac12}$ and $\sin\vf\ge\frac12$ on $D_c$. Since $\eta=n+\cos\vf\,p$ and $\eta_+=n-\cos\vf\,p_+$ (Lemma \ref{lem:phit_differential}), we have
\[
\hat\eta+\hat\eta_+=\frac{\cos\vf}{\sin\vf}\,(p+p_+) .
\]
By the proof of Lemma \ref{lem:expansion}, $\|p_+-p_{G_1}\|\le\Const\delta^{\frac12}$, while $\pi p_{G_1}=0$ and $\|p-p_+\|=2\cos\vf$. Hence $\|\pi(p+p_+)\|\le\Const\delta^{\frac12}$ and $\|\pi\hat\eta_++\pi\hat\eta\|\le\Const\delta$. On the other hand $\hat\eta=q_\perp/\|q_\perp\|$ (Section \ref{sec:tang}), which varies on $D$ at most by $\Const\delta$, by Lemma \ref{lem:C2bound} and \eqref{eq:qperp}. Hence $\pi\hat\eta_+$ varies on $D_c$ at most by $\Const\delta$. Moreover $\|\pi\hat\eta_+\|\ge\frac12$, since $\hat\eta_+$ is a unit vector orthogonal to $p_+$, which is close to $p_{G_1}$. This proves \eqref{eq:u-const}.
\end{proof}

In the other cases the image can be fat in all directions; we choose the image of the direction from which the parent is almost invisible. To do so, we need to know that $T^{-1}$ is almost constant.
\begin{lemma}[Directions]\label{lem:free-directions}
Let $D_*$ be $D_f$ in a step of type N, or $D$ in a step of type F or T. For all $\xi,\xi'\in\overline{D_*}$,
\begin{equation}\label{eq:inverse-const}
\|T(\xi)^{-1}-T(\xi')^{-1}\|\le\Const(1+Z)\,\delta^\gamma .
\end{equation}
Hence for each unit vector $u$ there exists a unit vector $v$ such that, for all $\xi\in\overline{D_*}$ and all unit vectors $\hat n$,
\[
|\langle\hat n,T(\xi)^{-1}v\rangle|\le\nu\,|\langle\hat n,u\rangle|+\Const(1+Z)\,\delta^\gamma .
\]
\end{lemma}
\begin{proof}
Let $\xi_0\in D_*$ and $v=T(\xi_0)u/\|T(\xi_0)u\|$, so that $T(\xi_0)^{-1}v=u/\|T(\xi_0)u\|$. By \eqref{eq:crushing-all}, $\|T(\xi_0)u\|\ge\nu^{-1}$. So the second claim follows from the first which, by continuity, we prove for $\xi,\xi'\in D_*$.

In a free flight $T=\pi\,(\Id+tB_G)\,D\boG$ (proof of Lemma \ref{lem:jacobian}). Since $B_G$ is $\gamma$-H\"older with constant $Z$ and $D\boG$ is Lipschitz (Lemma \ref{lem:C2bound}), $\|T(\xi)-T(\xi')\|\le\Const(1+Z)\,\delta^\gamma$. Since $\|T^{-1}\|\le1$ and $T(\xi)^{-1}-T(\xi')^{-1}=T(\xi)^{-1}(T(\xi')-T(\xi))T(\xi')^{-1}$, this gives \eqref{eq:inverse-const}. If the points collide, $T$ is the product \eqref{eq:DF-factors}, and $T^{-1}$ is the product of the inverses of the five factors. By \eqref{eq:GcK},
\[
(\Id+s\Theta)^{-1}=\Id-s\,\bU_s(\Theta),\qquad(\Id+\tau B_G)^{-1}=\Id-\tau\,\bU_\tau(B_G) ,
\]
with $\|\bU_s(\Theta)\|\le4\tau_{\min}^{-1}$ and $\|\bU_\tau(B_G)\|\le Z_0$. By Lemma \ref{lem:two-point}, $\tau$, $\cos\vf$, $n$ and $p_+$ vary on $D_*$ at most by $\Const\delta^{\frac12}$, hence so do $s$, $\cR$ and $\eta_+$, while $B_G$ varies at most by $2Z\delta^\gamma$. So, by Lemma \ref{lem:two-fronts} and its proof, with $\Delta\le\Const\delta^{\frac12}$, $\bU_\tau(B_G)$ and $\bU_s(\Theta)$ vary on $D_*$ at most by $\Const(1+Z)\delta^\gamma$. The inverse of $D\boG$ is the restriction to $p^\perp$ of a fixed linear map, by \eqref{eq:G-differ}, and that of $\pi$ on $p_+^\perp$ is a Lipschitz function of $p_+$, since $\langle p_+,p_{G_1}\rangle\ge\frac12$. Since $\gamma<\frac12$ and the inverses of all the factors are bounded, we obtain \eqref{eq:inverse-const} also in this case.
\end{proof}
Lemmata \ref{lem:u-const} and \ref{lem:free-directions} hold in the chart based at any point of $D_*$, with $\hat u$ and $v$ computed in that chart; in particular they hold in the charts of the children.

\begin{lemma}[The old boundary]\label{lem:old-boundary}
Let $u_0$ be a unit vector that minimises $u\mapsto\mathfrak P_u(\ell)$. For each child $U$ there is a unit vector $v_U$ such that, for $\delta$ small enough, the following two bounds hold. If the step is of type N, the sum of $P_U^{old}+\Lambda P_{U,v_U}^{old}$ over the children that come from $D_c$ is at most $\nu\,\mathfrak P_{\hat\varsigma_G(0)^\perp}(A^c)+o(1)\,\mathfrak P(\ell)$. If $D_*$ is $D_f$ in type N, or $D$ in types F and T, the sum of $P_U^{old}+\Lambda P_{U,v_U}^{old}$ over the children that come from $D_*$ is at most $\nu\,\big(\mathfrak P(\partial D_*)+\Lambda\,\mathfrak P_{u_0}(\partial D_*)\big)+o(1)\,\mathfrak P(\ell)$.
\end{lemma}
\begin{proof}
Let $\beta_U=\partial V_U\cap\partial_*$. By Lemma \ref{lem:child-weight} these sets are disjoint pieces of $\partial_*$, up to null sets, so it suffices to estimate $P_U^{old}$ and $P_{U,v_U}^{old}$ by integrals on $\beta_U$, and then sum.

We start with the children that come from $D_c$ in type N. We have $\cos\vf\le\Const\delta^{\frac12}$ on $D_c$ and $|\langle\hat t,\hat\varsigma_G\rangle|\le|\langle\hat n,\hat\varsigma_G(0)^\perp\rangle|+\theta_\delta$ on $\partial D$. Hence \eqref{eq:crushing}, in the chart of $U$, gives
\[
P_U^{old}\le\nu\,\mathfrak P_{\hat\varsigma_G(0)^\perp}(\beta_U)+\Const\big(\theta_\delta+\delta^{\frac12}\big)\,\mathfrak P(\beta_U) .
\]
Let $v_U$ be the vector $\hat u(\Upsilon(\zeta_U))$ computed in the chart of $U$. By \eqref{eq:crushing}, \eqref{eq:u-const} and $\|T_U^{-1}\|\le1$, $\|T_U^{-1}v_U\|\le\Const(\cos\vf+\delta)\le\Const\delta^{\frac12}$ on $\beta_U$, so $P_{U,v_U}^{old}\le\Const\delta^{\frac12}\,\mathfrak P(\beta_U)$.

In the other cases, let $v_U$ be the vector $v$ of Lemma \ref{lem:free-directions}, in the chart of $U$, for $u=u_0$. By \eqref{eq:crushing-all} and this lemma,
\[
P_U^{old}\le\nu\,\mathfrak P(\beta_U),\qquad P_{U,v_U}^{old}\le\nu\,\mathfrak P_{u_0}(\beta_U)+\Const(1+Z)\,\delta^\gamma\,\mathfrak P(\beta_U) .
\]
Finally $\partial_*=\partial D_*$, and $\mathfrak P(\partial D_*)\le3\,\mathfrak P(\ell)$: in type N, $\partial D_f\subset A^n\cup\cS_0$ and $\mathfrak P(\cS_0)\le\varrho_\delta\,\mathfrak P(\ell)\le2\,\mathfrak P(\ell)$, by \eqref{eq:S0-proj}.
\end{proof}

\subsection{Proof of Theorem \ref{prop:W-step}}\label{sec:W-proof}\ \\
Let the offset $a$ be as in Lemma \ref{lem:cut-contribution}. $W(\Phi_t\ell)$ is the sum of $p_UW(\ell_U)$ over the children. We use \eqref{eq:child-weight} with $u=v_U$, the vectors of Lemma \ref{lem:old-boundary}. By Lemma \ref{lem:cut-contribution},
\[
W(\Phi_t\ell)\le\sum_U\big(P_U^{old}+\Lambda P_{U,v_U}^{old}\big)+o(1)\,\mathfrak P(\ell)+12\,(1+\Lambda)\,\delta^{-1} .
\]
In types F and T, the sum is at most $\nu\,(\mathfrak P(\ell)+\Lambda\,\mathfrak P_{u_0}(\ell))+o(1)\,\mathfrak P(\ell)=\nu\,W(\ell)+o(1)\,\mathfrak P(\ell)$, by the second bound of Lemma \ref{lem:old-boundary} and the choice of $u_0$. In type N, adding the two bounds of the same lemma, and since $\partial D_f\subset A^n\cup\cS_0$, the sum is at most $\nu$ times the left hand side of \eqref{eq:one-cut-W}, plus $o(1)\,\mathfrak P(\ell)$. Hence, in all the types, by Lemma \ref{prop:one-cut} and since $\mathfrak P(\ell)\le W(\ell)$,
\[
W(\Phi_t\ell)\le\Big[\nu\,\varrho_\delta\,\big(1+2\Lambda^{-\frac12}+2\Lambda\theta_\delta\big)+o(1)\Big]\,W(\ell)+12\,(1+\Lambda)\,\delta^{-1} .
\]
We choose $\Lambda=64\,(1-\nu)^{-2}$, so that $2\nu\Lambda^{-\frac12}\le\frac{1-\nu}4$. Since $\varrho_\delta\to1$ and $\theta_\delta\to0$ as $\delta\to0$, for $\delta$ small enough the square bracket is at most $\theta=\frac{1+\nu}2$.
\qed

\section{Coupling}\label{sec:coupling-tools}
In this section we introduce the main tool of the paper, the coupling of two standard families. Roughly speaking, we match points of the two families that have the same position and close momenta, and we show that most of the points matched in this way stay close for all future times. After the definitions, we study the effect of a single collision on two matched points (Section \ref{sec:one-collision}). Then we show that, if two standard pairs contain two points whose orbits stayed close for a long time, then they can be matched on discs of a fixed size (Section \ref{sec:alignment}) and that, under an equidistribution condition, this allows us to couple a fixed fraction of the mass of any two standard families (Section \ref{sec:first-encounter}). Finally, we show that only a small part of the coupled mass is lost in the future (Section \ref{sec:decoupling}).

We start by declaring what it means to couple two standard families. To compare two families we look at their points at the same moment after a collision. Let \(s_{\flat} = \tau_{\min}/4\) and \(\Sigma_\flat=\Phi_{s_\flat}(\cM)\). This is the set of the points of $\Omega$ whose last collision, or tangent contact, took place exactly a time $s_\flat$ ago. Since two contacts with the obstacles are separated by a time of at least $\tau_{\min}=4s_\flat$, a point of $\Sigma_\flat$ has no other collision between the times $-s_\flat$ and $3s_\flat$. Let $\cF_\flat=\Phi_{s_\flat}\circ\cF\circ\Phi_{s_\flat}^{-1}:\Sigma_\flat\to\Sigma_\flat$. That is, the point $\cF_\flat z$ is reached a time $s_\flat$ after the next collision of $z$. If no tangent contact precedes this collision, it is the first return of $z$ to $\Sigma_\flat$. 

For $z\in\Omega$ let $\pi_\flat(z)\in\Sigma_\flat$ be the point of the orbit of $z$ at time $s_\flat$ after the last collision of $z$. It is convenient to couple only a particular class of standard pairs, whose points have a past that we control.
\begin{definition}[\Matdescs{}]\label{def:matdesc}
The \emph{\matdescs{}} are the standard pairs that are descendants of a ready initial-standard pair $\ell_0$ (Definitions \ref{def:ready} and \ref{def:children}) and whose points have all collided at least once since they left the leaf of $\ell_0$.
\end{definition}
By the remark after Definition \ref{def:ready}, \matdescs{} are ready. Moreover, the standard pairs that descend from \amatdesc{} are again \matdescs{}. From now on, the pairs of a standard family are \matdescs{}. Moreover, from now on $Z\ge Z_\flat$, $\parc\ge\parc_\flat$, and $\delta$ is small enough for the results of the previous sections to hold and for $\parc(2\delta)^\gamma\le\ln2$.

For \amatdesc{} $\ell=((D,G),\rho)$ and a family $\cG=\{(p_i,\ell_i)\}$ of \matdescs{} let
\[
\ell^\flat=\pi_\flat(\bG(D)),\qquad\mu^\flat_\ell=(\pi_\flat)_*\mu_\ell,\qquad\mu^\flat_\cG=\sum_ip_i\,\mu^\flat_{\ell_i} .
\]
In other words, $\ell^\flat$ is the leaf of $\ell$ carried to $\Sigma_\flat$ along the flow, and $\mu^\flat_\ell$ is the measure $\mu_\ell$ carried in the same way. The chart $\xi\mapsto\pi_\flat(\bG(\xi))$ is bi-Lipschitz from $D$ onto $\ell^\flat$. Indeed, it is Lipschitz by Lemmata \ref{lem:C2bound} and \ref{sublem:tauYreg}. For the inverse, let $(q,p)$, $(\tilde q,\tilde p)$ be two points of the leaf, lifted to $\bR^3$, let $v,\tilde v\in[0,\tau_{\max}]$ be the times of the flights that reach them from their images in $\ell^\flat$, and let $e$ be the distance of these images. The leaf is monotone, by Lemma \ref{lem:history}, so $|\langle\tilde q-q,p\rangle|\le\langle\tilde q-q,\tilde p-p\rangle\le\Const e$. On the other hand, $\tilde q-q$ differs from $\tilde v\tilde p-vp$ by at most $e$. Taking the product with $p$ we have $|\tilde v-v|\le\Const e$, hence $\|\tilde q-q\|\le\Const e$, and the claim follows from Lemma \ref{lem:C2bound}. Distances, discs and distances from the boundary \emph{in $\ell^\flat$} are those of $D$, in this chart. On the surfaces $\cF_\flat^n(\ell^\flat)$ we use the charts of the descendants of $\ell$. A disc in $\cF_\flat^n(\ell^\flat)$ is a disc in the domain of a descendant of $\ell$, not necessarily one of the children of Definition \ref{def:cutting-rule}.
Let $z$ be a point of the leaf of \amatdesc{} $\ell$ and let $x = \pi_{\flat}(z) \in \Sigma_{\flat}$. The image under the flow of the leaf near $z$ is a surface through $x$ which we call the \emph{wave front of $\ell$ at $x$}, and we call $B_\ell(x)$ its curvature at $x$; we use the same names at the points $\Phi_ux$ with $|u|\le s_\flat/2$. For $n\ge1$ we exclude from $\cF_\flat^n(\ell^\flat)$ the points whose orbit had a tangent contact since $\ell^\flat$. They form a set of measure zero, since in each step they lie on the curve $\cS_0$ (Lemma \ref{lem:singularity}). The other points belong to $\tilde\ell^\flat$ for some descendants $\tilde\ell$ of $\ell$, whose leaves are pieces of the image of the leaf of $\ell$. There, the wave front of $\ell$ is the wave front of $\tilde\ell$. For $x=(q,p)\in\cF_\flat^n(\ell^\flat)$, $n\ge0$, we have that
\begin{equation}\label{eq:B-section}
\para\,\Id\le B_\ell(x)\le s_\flat^{-1}\,\Id\qquad\text{on }p^\perp .
\end{equation}
Indeed, the upper bound is in Lemma \ref{eq:bound}, because $x$ is at time $s_\flat$ after a collision. For the lower bound, $x$ is reached from the point $z$ of the leaf of $\ell$ or of $\tilde\ell$ by a flight of duration $v\ge0$ backward in time, because the \matdescs{} are ready (remark after Definition \ref{def:ready}). The curvature of that leaf at $z$ is $\bU_v(B_\ell(x))\le B_\ell(x)$, and it is at least $\para\,\Id$ on $p^\perp$ by Lemmata \ref{lem:history}, \ref{lem:local-to-inf} and \ref{lem:cones-matrices}.

We now make precise what we mean by two points of two fronts that have the same position and close momenta.
\begin{definition}[Partners]\label{def:partners}
Let $\ell$ and $\bar\ell$ be \matdescs{} and let $x=(q,p)\in\ell^\flat$. A point $x'\in\bar\ell^\flat$ is the \emph{partner} of $x$ if there is $u$, with $|u|\le s_\flat/2$, such that the position of $\Phi_ux'$ is $q$. Let $p'$ be the momentum of $x'$, and let $B=B_\ell(x)$ and $B'=B_{\bar\ell}(\Phi_ux')$. The \emph{gaps} at $x$ are
\[
\fe(x)=\|p-p'\|,\qquad\fh(x)=\|B-B'\| .
\]
The same definition applies to $x\in\cF_\flat^n(\ell^\flat)$ and $x'\in\cF_\flat^n(\bar\ell^\flat)$, for $n\ge1$; in this case there may be more than one such $x'$, and we say that $x'$ is \emph{a partner} of $x$.
\end{definition}
In the time $u$ the point $x'$ flies without collisions, hence it passes through $q$ with the momentum $p'$. That is, up to this short flight, a point and its partner have the same position and, in general, different momenta. Moreover $0\le B'\le2s_\flat^{-1}\,\Id$, by Lemma \ref{eq:bound}, because $\Phi_ux'$ is at a time at least $s_\flat/2$ after its last collision.

We now show that a point has at most one partner in \amatdesc{} $\bar\ell$. First, for any \matdesc{} $\ell$ and any two points $(q,p),(\tilde q,\tilde p)$ of $\ell^\flat$,
\begin{equation}\label{eq:flat-cone}
\langle\tilde q-q,\tilde p-p\rangle\ge s_\flat\,\|\tilde p-p\|^2 .
\end{equation}
Indeed, the corresponding points $X,\tilde X$ of the leaf of $\ell$ have the same itinerary (proof of Lemma \ref{lem:history}). Let $\sigma,\tilde\sigma\ge s_\flat$ be the times since their last collisions. By \eqref{eq:m-identity}, applied to the last collision, where all the terms are non-negative, and since a free flight of duration $t$ adds $t\|\tilde p-p\|^2$ to $\fm$, we have $\fm(X,\tilde X)\ge\frac12(\sigma+\tilde\sigma)\|\tilde p-p\|^2$. The points of $\ell^\flat$ are reached by flying back for the times $\sigma-s_\flat$ and $\tilde\sigma-s_\flat$. Since $\langle\tilde p,\tilde p-p\rangle=-\langle p,\tilde p-p\rangle=\frac12\|\tilde p-p\|^2$, this subtracts $\frac12(\sigma+\tilde\sigma-2s_\flat)\|\tilde p-p\|^2$, and \eqref{eq:flat-cone} follows. We now lift the leaf of $\bar\ell$ to $\bR^3$. Let $(q_1,p_1)$, $(q_2,p_2)\in\bar\ell^\flat$ be two partners of a point, and let $u_1,u_2$ be the times at which they reach its position. These two positions differ by a vector of $\bZ^3$ of norm at most $2\kappa^{-1}+3s_\flat$, because each of them is within $\kappa^{-1}+\frac32s_\flat$ of the centre of the last obstacle. This vector is zero, because a ball and its translates are at distance at least $\tau_{\min}=4s_\flat$ from each other. Hence $q_2-q_1=u_1p_1-u_2p_2$, and \eqref{eq:flat-cone}, for $\bar\ell$, gives
\[
s_\flat\|p_2-p_1\|^2\le\langle u_1p_1-u_2p_2,p_2-p_1\rangle=-\tfrac12(u_1+u_2)\|p_2-p_1\|^2\le\tfrac{s_\flat}2\|p_2-p_1\|^2 .
\]
Hence $p_1=p_2$, and the two points are on the same line, at the same time after a collision with the same obstacle. That is, they coincide. The same proof applies to two partners in $\cF_\flat^n(\bar\ell^\flat)$ that have the same itinerary since $\bar\ell^\flat$.
We can now define a coupling. In the next definition $\fq_{ij}(x)$ is the fraction of the mass of $\ell_i$ at the point $x$ that is coupled with $\bar\ell_j$, and each point is coupled with its partner.
\begin{definition}[Coupling]\label{def:coupled}
Let $\eta>0$ and let $\cG=\{(p_i,\ell_i)\}$ and $\bar\cG=\{(\bar p_j,\bar\ell_j)\}$ be two standard families. An \emph{$\eta$-coupling} of $\cG$ with $\bar\cG$ consists of measurable functions $\fq_{ij}:\ell_i^\flat\to[0,1]$, one for each $i$ and $j$, such that:
\begin{enumerate}
\item[(a)] every point $x\in\ell_i^\flat$ with $\fq_{ij}(x)>0$ has a partner $\fv_{ij}(x)$ in $\bar\ell_j^\flat$, with gaps $\fe(x)\le\eta$ and $\fh(x)\le\eta$;
\item[(b)] no mass is used twice, in either family:
\[
\sum_j\fq_{ij}\le1\quad\text{for each $i$},\qquad
\sum_ip_i\,(\fv_{ij})_*\big(\fq_{ij}\,\mu^\flat_{\ell_i}\big)\le\bar p_j\,\mu^\flat_{\bar\ell_j}\quad\text{for each $j$}.
\]
\end{enumerate}
Let
\[
\nu=\sum_{ij}p_i\,\fq_{ij}\,\mu^\flat_{\ell_i}\qquad\text{and}\qquad\bar\nu=\sum_{ij}p_i\,(\fv_{ij})_*\big(\fq_{ij}\,\mu^\flat_{\ell_i}\big);
\]
by (b), $\nu\le\mu^\flat_\cG$ and $\bar\nu\le\mu^\flat_{\bar\cG}$. The measures $\nu$ and $\bar\nu$ are the \emph{coupled parts} of $\cG$ and $\bar\cG$. The \emph{coupled mass} is $\nu(\Sigma_\flat)=\bar\nu(\Sigma_\flat)$.
\end{definition}
Note that, according to this definition, the mass of one \matdesc{} may be coupled with several \matdescs{} of the other family. The definition is not symmetric. Indeed, if $x'$ is the partner of $x$, then $x$ is in general only close to the partner of $x'$.
\subsection{One collision of two partners}\label{sec:one-collision}\ \\
In this subsection we study how the gaps of Definition \ref{def:partners} change when a point and its partner collide with the same obstacle. If the collision is not too close to a tangency, the curvature gap contracts, up to errors controlled by the momentum gap, and the momentum gap contracts if both gaps are small. We start with two general lemmata. The first one computes the evolution of a tangent vector whose position component is zero. This is the infinitesimal version of two points with the same position and different momenta. The second one compares the curvatures, after a collision, of two fronts at two nearby points.

Throughout this subsection $\ell$ is \amatdesc{} and $x=(q,p)$ is a point of $\cF_\flat^k(\ell^\flat)$, for some $k\ge0$. We lift the points that we compare to $\bR^3$, close to each other. There the obstacles are balls, and \emph{the same obstacle} means the same ball. Let $\tau$ be the time of the next collision of $x$ and $t=\tau+s_\flat$, so that $\Phi_tx=\cF_\flat x$. Since $x\in\Sigma_\flat$, we have $\tau\ge3s_\flat$. For this collision we use the notation \eqref{eq:Theta}, with $B=B_\ell(x)$ and $s=s_\flat$, and we let $B_t=\bU_{s_\flat}(\Theta)$, so that $B_t=B_\ell(\cF_\flat x)$ by Lemma \ref{eq:B-evol}. By \eqref{eq:B-section}, $B\ge\para\,\Id$ on $p^\perp$ and $\|B\|\le s_\flat^{-1}$. 
Let
\begin{equation}\label{eq:lambda}
\lambda=\big(1+\tfrac12\tau_{\min}\para\big)^{-1}<1 .
\end{equation}
As we will see, this is the rate of contraction of the momentum gap. Let also $c>0$, which will bound $\cos\vf$ from below, and let $C_\flat\ge1$ be a large constant that depends only on the table, on the cone and on $Z$.

\begin{lemma}\label{lem:normal-map}
For $\bdelta p\perp p$ let $(\bdelta q_t,\bdelta p_t)=d\Phi_t(0,\bdelta p)$, at the point $x$. Then
\[
\bdelta p_t-B_t\,\bdelta q_t=\cN\bdelta p,\qquad\text{where}\quad\cN=(\Id+s_\flat\Theta)^{-1}\,\cR\,(\Id+\tau B)^{-1},
\]
and $\|\cN\bdelta p\|\le\lambda\,\|\bdelta p\|$. Moreover,
\[
\bdelta q_t=w+\frac{a}{\cos\vf}\,\eta_+,\qquad\text{with}\quad\|w\|+|a|\le\Const\|\bdelta p\| .
\]
\end{lemma}
\begin{proof}
By Lemma \ref{lem:aa} with $\bdelta q=0$ and by \eqref{eq:GcK}, $\bdelta q_t=\tau\cR\bdelta p+s_\flat\bdelta p_t$ and $\bdelta p_t=\cR\bdelta p+\tau\,\Theta_c\cR\bdelta p$, where $\Theta_c=\Theta-\cR X\cR$. Since $\Id-s_\flat\bU_{s_\flat}(\Theta)=(\Id+s_\flat\Theta)^{-1}$ and $\Id-\tau X=(\Id+\tau B)^{-1}$,
\[
\bdelta p_t-B_t\bdelta q_t=(\Id+s_\flat\Theta)^{-1}\big[\bdelta p_t-\tau\,\Theta\cR\bdelta p\big]=\cN\bdelta p .
\]
The bound follows from $\|(\Id+s_\flat\Theta)^{-1}\|\le1$ and $\|(\Id+\tau B)^{-1}\|\le(1+\tau\para)^{-1}\le\lambda$ on $p^\perp$. Finally, $\bdelta q_t=(\tau+s_\flat)\cR\bdelta p+s_\flat\tau\,\Theta_c\cR\bdelta p$, and the only unbounded term of $\Theta_c$ is $\frac{2\kappa}{\cos\vf}\eta_+\otimes\eta_+$.
\end{proof}

\begin{lemma}\label{lem:curv-points}
Let $\bar\ell$ be \amatdesc{}, $y\in\cF_\flat^{k'}(\bar\ell^\flat)$, for some $k'\ge0$, and $z=\Phi_uy$, with $|u|\le s_\flat/2$, and $d=\|x-z\|$. Assume that $x$ and $z$ have their next collision with the same obstacle, with $\cos\vf\ge c$ at both collisions. Then
\begin{equation}\label{eq:curv-points}
\begin{split}
\|B_t-B_{\bar\ell}(\cF_\flat y)\|&\le\lambda\,\|B-B_{\bar\ell}(z)\|+\Const\,\frac dc ,\\
\|(B_t-B_{\bar\ell}(\cF_\flat y))\,\eta_+\|&\le\Const\Big(\cos\vf\,\|B-B_{\bar\ell}(z)\|+\frac dc\Big).
\end{split}
\end{equation}
\end{lemma}
\begin{proof}
We write $p'$, $\tau'$, $n'$, $\cos\vf'$, $p'_+$, $\eta'_+$, $B'=B_{\bar\ell}(z)$, $X'=\bU_{\tau'}(B')$, $\Theta'_0$, $\Theta'$ for the quantities above at $z$. Since $\cF_\flat y$ is at time $s_\flat$ after the collision of $z$, $B_{\bar\ell}(\cF_\flat y)=\bU_{s_\flat}(\Theta')$ by Lemma \ref{eq:B-evol}. As in the remark after Definition \ref{def:partners}, $0\le B'\le2s_\flat^{-1}\Id$.

We argue as in Lemma \ref{lem:two-point}. By \eqref{eq:hdef}, $h$ is a polynomial in the state, hence $|h(x)-h(z)|\le\Const d$. By \eqref{eq:tau-explicit}, $\cos\vf=\kappa\sqrt{-h}$, hence
\[
|\cos\vf-\cos\vf'|=\frac{\kappa^2|h(x)-h(z)|}{\cos\vf+\cos\vf'}\le\Const\,\frac dc .
\]
The other quantities are polynomials in the state and $\cos\vf$: $\tau=-\langle q,p\rangle-\kappa^{-1}\cos\vf$, $n=\kappa(q+\tau p)$, $p_+=p+2\cos\vf\,n$ and $\eta_+=n-\cos\vf\,p_+$. Hence
\begin{equation}\label{eq:reg-gap}
|\tau-\tau'|+|\cos\vf-\cos\vf'|+\|n-n'\|+\|p_+-p_+'\|+\|\eta_+-\eta_+'\|\le\Const\,\frac dc .
\end{equation}

So the claim follows from \eqref{eq:two-fronts} with $s=s'=s_\flat$ and $\Delta\le\Const d/c$, since $\omega\le(1+\tau\para)^{-1}\le\lambda$.
\end{proof}

From now on $\bar\ell$ is \amatdesc{}, $x'\in\cF_\flat^k(\bar\ell^\flat)$ is a partner of $x$, $\fe$ and $\fh$ are the gaps at $x$, and $z=(q,p')=\Phi_ux'$ is as in Definition \ref{def:partners}. We use for $z$ the notation of the proof of Lemma \ref{lem:curv-points}, and we let $B'_t=\bU_{t-\tau'}(\Theta')$.
To apply the above lemmata to a point and its partner we need that both collide with the same obstacle, far from the tangencies. Moreover, to find a partner after the collision we need that the two points are not too close to the boundaries of their surfaces. This motivates the next definition.
\begin{definition}[Good partner]\label{def:good-partner}
Let $c>0$ and let $\fe_*>0$ be a number with $\fe\le\fe_*$. We say that $x$ \emph{has a good partner}, with the constants $c$ and $\fe_*$, if:
\begin{enumerate}
\item[(a)] $x$ and $z$ have their next collision with the same obstacle $O$, with $\cos\vf\ge c$ and $\cos\vf'\ge c$, and $C_\flat\,\fe_*\le c^3$;
\item[(b)] the discs of centres $x$ and $x'$ and radius $C_\flat^2\fe_*/c$ are contained in $\cF_\flat^k(\ell^\flat)$ and $\cF_\flat^k(\bar\ell^\flat)$, respectively, and the points of the second one have their next collision with $O$, with no tangent contact before it.
\end{enumerate}
\end{definition}
Condition (b) says that near $x'$ the surface $\cF_\flat^{k+1}(\bar\ell^\flat)$ is the image of a whole disc, without boundary. Indeed, the only boundaries that a collision creates come from the tangencies. Nor does $x$ have a tangent contact before its next collision. Otherwise the line of $x$ would touch an obstacle before $O$. But the lines of the points of the second disc fill a neighbourhood of the line of $z$ of size $\const C_\flat^2\fe_*/c$, while the lines of $x$ and $z$ are within $\Const\fe$ of each other up to $O$, so for $C_\flat$ large one of them would meet the interior of that obstacle. This argument uses only (a) and a disc of centre $x'$ and radius at least $C_\flat\fe/c$, as in Lemma \ref{lem:one-collision}.

If (a) holds, then Lemma \ref{lem:curv-points} applies with $y=x'$ and $d=\fe$; in particular \eqref{eq:reg-gap} holds with $d=\fe$. Hence, for $C_\flat$ large, $|\tau-\tau'|\le s_\flat/2$ and $\cos\vf\le2\cos\vf'\le4\cos\vf$. The last collision of $z$ took place at a time at most $-s_\flat/2$, and the one after $\tau'$ takes place not before $\tau'+4s_\flat>t$. Hence $z$ has exactly one collision between the times $0$ and $t$, $t-\tau'\ge s_\flat/2$ and, by Lemma \ref{eq:B-evol}, $B'_t$ is the curvature at $\Phi_tz$ of the front of $\bar\ell$.

\begin{lemma}\label{lem:curv-gap}
Assume that (a) of Definition \ref{def:good-partner} holds. Then
\begin{equation}\label{eq:curv-gap}
\|B_t-B'_t\|\le\lambda\,\fh+\Const\,\frac\fe c ,\qquad\|(B_t-B'_t)\,\eta_+\|\le\Const\Big(\cos\vf\,\fh+\frac\fe c\Big).
\end{equation}
\end{lemma}
\begin{proof}
By Lemma \ref{lem:curv-points}, the bounds \eqref{eq:curv-gap} hold with $B_{\bar\ell}(\cF_\flat x')$ in place of $B'_t$. Moreover $\Phi_tz=\Phi_{t-\tau'-s_\flat}\cF_\flat x'$, where $|t-\tau'-s_\flat|=|\tau-\tau'|\le\Const\fe/c$, by \eqref{eq:reg-gap}, and $t-\tau'\ge s_\flat/2$. Hence $\|B'_t-B_{\bar\ell}(\cF_\flat x')\|\le4s_\flat^{-2}|\tau-\tau'|\le\Const\fe/c$, by \eqref{eq:Gamma-facts} and Lemma \ref{eq:bound}.
\end{proof}

We can now state the main result of this subsection. 
\begin{lemma}[One collision of two partners]\label{lem:one-collision}
If $C_\flat$ is large enough, the following holds. Assume that (a) of Definition \ref{def:good-partner} holds and that, for some $R>C_\flat\,\fe/c$, the disc of centre $x'$ and radius $R$ is contained in $\cF_\flat^k(\bar\ell^\flat)$ and its points have their next collision with $O$, with no tangent contact before it; this is true if $x$ has a good partner. Then $\cF_\flat x$ has a partner in $\cF_\flat^{k+1}(\bar\ell^\flat)$, at distance at most $C_\flat\,\fe/c$ from $\cF_\flat x'$. The flight from this partner to the position of $\cF_\flat x$, that is, the time $u$ of Definition \ref{def:partners}, lasts at most $C_\flat\,\fe/c$. The gaps $\fe_1$, $\fh_1$ at $\cF_\flat x$ satisfy
\[
\begin{split}
\fe_1&\le\lambda\,\fe+C_\flat\Big[\fh\,\fe+Z\Big(\frac\fe c\Big)^{1+\gamma}+\frac{\fe^2}{c^3}\Big],\\
\fh_1&\le\lambda\,\fh+C_\flat\Big[\frac\fe c+Z\Big(\frac\fe c\Big)^{\gamma}\Big].
\end{split}
\]
\end{lemma}
\begin{proof}
Let $\bdelta p=p'-p$ and $(\bdelta q_t,\bdelta p_t)=d\Phi_t(0,\bdelta p)$. Since $p$ and $p'$ are unit vectors, the component of $\bdelta p$ along $p$ is at most $\fe^2$. Its contribution below is absorbed in the term $\fe^2/c^3$, so we may assume that $\bdelta p\perp p$.

We first follow the old partner $x'$. Let $\Psi$ be the map given by the formulas of a free flight up to the next obstacle of $x$ and $z$, one reflection and a free flight up to the time $t$. By the proof of Lemma \ref{lem:curv-points} it is a polynomial in $(q,p,\cos\vf)$, defined where $h<0$, and $\Psi(x)=\cF_\flat x$, $\Psi(z)=\Phi_tz$ by assumption. The points $(q,p'')$, with $p''$ on the shortest arc from $p$ to $p'$, lie in the plane through $q$ spanned by $p$ and $p'$, and their lines cross the chord between the collision points of $x$ and $z$. Hence they meet the obstacle, by convexity, and $\cos\vf\ge c/2$ there, since $h$ is Lipschitz and $C_\flat\fe\le c^3$. The second derivative of $\kappa\sqrt{-h}$ is then at most $\Const c^{-3}$, and Taylor's formula and Lemma \ref{lem:normal-map} give
\[
\Phi_tz-\cF_\flat x=(\bdelta q_t,\bdelta p_t)+O\Big(\frac{\fe^2}{c^3}\Big),\qquad\|\bdelta q_t\|\le\Const\,\frac\fe c .
\]
Moreover, as seen before Lemma \ref{lem:curv-gap}, $\cF_\flat x'=\pi_\flat(\Phi_tz)$ is reached from $\Phi_tz$ by a flight of duration $|\tau-\tau'|\le\Const\fe/c$.

We now look for the partner of $\cF_\flat x$. Let $F$ be the front of $\bar\ell$ at $\Phi_tz$. The map $\pi_\flat$ moves each point of $F$ along its orbit by a time $r$ with $|r|\le s_\flat$, and $r$ is a Lipschitz function on $F$ by Lemma \ref{sublem:tauYreg}. Since the momenta are Lipschitz on $F$, near $\Phi_tz$ the map $\pi_\flat$ is bi-Lipschitz from $F$ onto a neighbourhood of $\cF_\flat x'$ in $\cF_\flat^{k+1}(\bar\ell^\flat)$, with constants that depend only on the table. The points of the disc of centre $x'$ and radius $R$ all collide with $O$, so $h<0$ there, and they have no tangent contact before. Hence $\cF_\flat$ maps this disc diffeomorphically into $\cF_\flat^{k+1}(\bar\ell^\flat)$. Going back one collision the lengths are multiplied by at most a constant (Lemma \ref{lem:normal-map}), so the image of the disc contains the points at distance less than $R/\Const$ from $\cF_\flat x'$. Hence, since $R>C_\flat\fe/c$ and for $C_\flat$ large, $F$ contains the points at distance less than $\Const\fe/c$ from $\Phi_tz$. They are the image of a piece of the leaf of $\bar\ell$, whose curvature is $\gamma$-H\"older with constant $Z$ by \eqref{eq:sp_manif}, under a free flight, one collision and a free flight of duration $t-\tau'\ge s_\flat/2$. Hence, by the proof of Lemma \ref{lem:graph_regularity}, the curvature of $F$ is $\gamma$-H\"older there, with constant $\Const Z$. Moving along $F$ by $-\bdelta q_t$, up to $O(\fe^2/c^3)$, and then along the flow by a time at most $\Const\fe/c\le s_\flat/2$, we reach a point $y$ with the position of $\cF_\flat x$. Thus $\pi_\flat(y)\in\cF_\flat^{k+1}(\bar\ell^\flat)$ is a partner of $\cF_\flat x$. The flight between $\pi_\flat(y)$ and $y$ lasts at most $\Const\fe/c$, because so does the one between $\cF_\flat x'$ and $\Phi_tz$, and $r$ is Lipschitz on $F$. Along a front the momentum changes by the curvature times the displacement. Hence, by Lemma \ref{lem:normal-map}, the momentum of $y$ minus that of $\cF_\flat x$ is
\[
\bdelta p_t-B'_t\,\bdelta q_t+O\Big(Z\Big(\frac\fe c\Big)^{1+\gamma}+\frac{\fe^2}{c^3}\Big)=\cN\bdelta p+(B_t-B'_t)\,\bdelta q_t+O\Big(Z\Big(\frac\fe c\Big)^{1+\gamma}+\frac{\fe^2}{c^3}\Big).
\]

It remains to estimate the gaps. By Lemma \ref{lem:normal-map}, $\|\cN\bdelta p\|\le\lambda\,\fe$ and $\bdelta q_t=w+\frac a{\cos\vf}\eta_+$ with $\|w\|+|a|\le\Const\fe$. By \eqref{eq:curv-gap},
\[
\|(B_t-B'_t)\,w\|\le\Const\Big(\fh+\frac\fe c\Big)\fe,\qquad\frac{|a|}{\cos\vf}\,\|(B_t-B'_t)\,\eta_+\|\le\Const\Big(\fh\,\fe+\frac{\fe^2}{c^2}\Big).
\]
This gives the bound on $\fe_1$. Finally, $\fh_1$ is the distance between $B_t=B_\ell(\cF_\flat x)$ and the curvature of $F$ at $y$, which differs from $B'_t$ by at most $\Const(Z(\fe/c)^\gamma+\fe/c)$. Hence the bound on $\fh_1$ follows from the first bound in \eqref{eq:curv-gap}.
\end{proof}

Finally, we compare the factors by which the collision multiplies the areas of the two fronts. We will need this to compare the densities of two coupled measures after the collision.
\begin{lemma}\label{lem:jac-gap}
Assume that (a) of Definition \ref{def:good-partner} holds. Let $J$ be the factor by which one collision multiplies the areas of the front of $\ell$ at $x$, that is $J=|\det E|$, with $E=(\Id+s_\flat\Theta)\cR(\Id+\tau B)$, and let $J'$ be the same quantity at $z$, for the front of $\bar\ell$. Then
\[
|\ln J-\ln J'|\le\Const\Big(\fh+\frac\fe{c^2}\Big).
\]
\end{lemma}
\begin{proof}
Since $\cR$ is an isometry, $J=J_0/\cos\vf$, with $J_0$ as in Lemma \ref{lem:two-fronts}, and the same holds at $z$. Here the determinants are those of $3\times3$ matrices, which coincide with those on $p^\perp$ and $p_+^\perp$, since $Bp=0$ and $\Theta p_+=0$. By \eqref{eq:reg-gap} with $d=\fe$, $\Delta\le\Const\fe/c$, and $\|B-B_{\bar\ell}(z)\|\le\fh$. So $|\ln J_0-\ln J_0'|\le\Const(\fh+\fe/c)$. Finally $|\ln\cos\vf-\ln\cos\vf'|\le|\cos\vf-\cos\vf'|/c\le\Const\fe/c^2$, by \eqref{eq:reg-gap}.
\end{proof}

\subsection{Alignment}\label{sec:alignment}\ \\
In this subsection we consider two \matdescs{} that contain two points whose orbits stayed close to each other, and far from the tangencies, during the last $N$ collisions. We show that all the points of the first \matdesc{} in a disc of fixed size, independent of $N$, have a partner in the second one, with gaps that tend to zero as $N$ grows.

On $\Sigma_\flat$ we use the distance of $\bR^6$ and the measure $\mu^\flat=(\Phi_{s_\flat})_*\mu$, which is invariant under $\cF_\flat$. We denote by \(\cF_{\flat}^{-1}\) the inverse of \(\cF_{\flat}\) where it is defined.

\begin{lemma}\label{lem:partner-exists}
There are $C_\fe\ge1$ and $d_0>0$, depending only on the table and on the cone, such that the following holds. Let $\ell,\bar\ell$ be \matdescs{}, $x=(q,p)\in\ell^\flat$ and $y\in\bar\ell^\flat$, with $\|x-y\|\le d\le d_0$ and $y$ at distance at least $C_\fe d$ from the boundary of $\bar\ell^\flat$. Then $x$ has a partner $x'\in\bar\ell^\flat$, at distance at most $C_\fe d$ from $y$ in $\bar\ell^\flat$, and $\fe(x)\le C_\fe d$.
\end{lemma}
\begin{proof}
Let $F$ be the front of $\bar\ell$ at $y$. As in the proof of Lemma \ref{lem:one-collision}, $\pi_\flat$ is bi-Lipschitz from $F$ onto a neighbourhood of $y$ in $\bar\ell^\flat$, and, by Lemmata \ref{lem:C2bound} and \ref{eq:bound}, near $y$ the points of $F$ are Lipschitz functions of their positions. Hence, by assumption, there is a piece $F_d\ni y$ of $F$ with $\pi_\flat(F_d)\subset\bar\ell^\flat$, whose boundary has positions at distance at least $C_\fe d/\Const$ from the position $q_y$ of $y$. Let $w\in F_d$ be a point whose position $q_w$ is closest to $q$. Since $\|q-q_y\|\le d$, for $C_\fe$ large $w$ is an interior point, hence $q-q_w$ is normal to $F$, that is, $q=q_w+v\,p_w$ with $|v|\le d$. Then $\|q_w-q_y\|\le2d$ and $\|w-y\|\le\Const d$. By Lemma \ref{sublem:tauYreg}, $x'=\pi_\flat(w)=\Phi_{r_w}w$ with $|r_w|\le\Const d$, and $\Phi_{v-r_w}x'$ has position $q$, with $|v-r_w|\le s_\flat/2$ for $d_0$ small. Finally $\fe(x)\le\|p-p_y\|+\|p_y-p_w\|\le\Const d$.
\end{proof}

If \amatdesc{} $\ell$ is a descendant of \amatdesc{} $\hat\ell$ and the points of its leaf have had exactly $N$ collisions since the leaf of $\hat\ell$, so that $\cF_\flat^{-N}(\ell^\flat)\subset\hat\ell^\flat$, we call $\hat\ell$ an \emph{ancestor of $\ell$, $N$ collisions before}. For $x\in\ell^\flat$ and $j\le N$, $\cF_\flat^{-j}x$ is the point of its orbit $j$ collisions before. Let $C_G\ge1$ be a large constant and $\rho_0>0$ a small one, both depending only on the table, on the cone and on $Z$ (in the proof of Proposition \ref{prop:first} $\rho_0$ is decreased further, depending also on $\delta$, $B$ and $c_E$, but not on $\eta$), let $\beta=\gamma/(2+2\gamma)$ and, for $N\ge1$ and $0\le j\le N$, let
\[
r_N=C_G\rho_0\lambda^N,\qquad A_j=C_G\big(\rho_0\lambda^j+r_N^{1-\beta}\big),
\]
with $\lambda$ as in \eqref{eq:lambda}.

\begin{definition}[Points that stay close]\label{def:close}
Let $N\ge1$, and let $\ell_1,\ell_2$ be \matdescs{} with ancestors $\hat\ell_1,\hat\ell_2$, $N$ collisions before. Two points $x_1\in\ell_1^\flat$ and $x_2\in\ell_2^\flat$ \emph{stay close for $N$ collisions} if:
\begin{enumerate}
\item[(a)] $\|\cF_\flat^{-j}x_1-\cF_\flat^{-j}x_2\|\le r_N$ for $0\le j\le N$;
\item[(b)] for $1\le j\le N$, the points of $\Sigma_\flat$ at distance at most $A_j$ from $\cF_\flat^{-j}x_1$ have their next collision with the same obstacle, with no tangent contact before it and with $\cos\vf\ge r_N^\beta$;
\item[(c)] $x_2$ and $\cF_\flat^{-N}x_2$ are at distance at least $C_G\rho_0$ and $C_Gr_N^{1-\beta}$ from the boundaries of $\ell_2^\flat$ and $\hat\ell_2^\flat$, respectively, in these \matdescs{}.
\end{enumerate}
\end{definition}
In words, going back $N$ collisions the two orbits stay close, they meet no near tangency on neighbourhoods that shrink as the \matdescs{} do, and $x_2$ is not too close to the boundary of its \matdesc{}.

We can now prove the result announced at the beginning of this subsection. Note that the size $\rho_0$ of the disc does not depend on $\eta$, nor on $N$.
\begin{lemma}\label{lem:grow}
If $C_G$ is large and $\rho_0$ small enough, the following holds. For each $\eta>0$ there is $N_\eta$ such that, if $N\ge N_\eta$ and two points $x_1\in\ell_1^\flat$ and $x_2\in\ell_2^\flat$ stay close for $N$ collisions, and $x_1$ is at distance at least $\rho_0$ from the boundary of $\ell_1^\flat$, then each $x\in\ell_1^\flat$ at distance at most $\rho_0$ from $x_1$ in $\ell_1^\flat$ has a partner $x'\in\ell_2^\flat$, with $\fe(x)\le\eta$ and $\fh(x)\le\eta$. Moreover, $\fe(x)\le\Const r_N$ and $\|x'-x\|\le\Const r_N^{1-\beta}$, where $\Const$ depends only on the table, on the cone and on $Z$.
\end{lemma}
\begin{proof}
The idea is the following. First, we go back $N$ collisions, where the disc is so small that Lemma \ref{lem:partner-exists} gives a partner of each of its points. Then, we return to the present by applying Lemma \ref{lem:one-collision} $N$ times. Finally, we check that the partner obtained in this way belongs to $\ell_2^\flat$.

We start by fixing the parameters. Let $\lambda_\circ=\frac12(1+\lambda)$, with $\lambda$ as in \eqref{eq:lambda}, $K=\prod_{i\ge0}(1+3C_\flat s_\flat^{-1}\lambda^i/\lambda_\circ)$, and $\eta'=\min\{\eta,\eta_0\}$, with $C_\flat\eta_0\le\frac14(1-\lambda)$. Let $r=r_N$, $c=r^\beta$ and $\fe_*=2KC_\fe r$, with $C_\fe$ as in Lemma \ref{lem:partner-exists}. Since $1-3\beta>0$ and $\gamma(1-\beta)-\beta=\frac\gamma2$, for $N$ large we have $2r\le d_0$, $r\le\rho_0$, $\fe_*\le\eta'$, $6s_\flat^{-1}\lambda^N\le\eta'$, $C_\flat\fe_*\le c^3$ and
\[
\frac{C_\flat}{1-\lambda}\Big[\frac{\fe_*}c+Z\Big(\frac{\fe_*}c\Big)^\gamma\Big]\le\frac{\eta'}8,\qquad C_\flat\Big[\frac Zc\Big(\frac{\fe_*}c\Big)^\gamma+\frac{\fe_*}{c^3}\Big]\le\frac{1-\lambda}4 .
\]
Let $z_j=\cF_\flat^{-j}x_1$, $a_j=\cF_\flat^{-j}x$ and $w_j=\cF_\flat^{-j}x_2$; note that $A_j=C_G(\rho_0\lambda^j+r/c)$.

We first go back in time. Lengths of curves in $\cF_\flat^k(\tilde\ell^\flat)$, for \amatdesc{} $\tilde\ell$, are comparable with those of their projections on the front, orthogonally to the flow, by \eqref{eq:B-section} and Lemma \ref{sublem:tauYreg}. By the proof of Lemma \ref{lem:jacobian}, one collision maps the tangent vectors of the front by $E=(\Id+s_\flat\Theta)\cR(\Id+\tau B)$, and $\|E^{-1}\|=\|\cN\|\le\lambda$ by Lemma \ref{lem:normal-map}. Hence, going back $j$ collisions, the length of a curve in such a surface is multiplied by at most $\Const\lambda^j$. In particular, since the disc of centre $x_1$ and radius $\rho_0$ is contained in $\ell_1^\flat$, $\|a_j-z_j\|\le\Const\rho_0\lambda^j$, and $\|a_N-w_N\|\le2r$ for $C_G$ large.

We now return to the present, one collision at a time. By Lemma \ref{lem:partner-exists}, $a_N$ has a partner $y_0\in\hat\ell_2^\flat$, at distance at most $2C_\fe r$ from $w_N$ in $\hat\ell_2^\flat$, with $\fe_0\le2C_\fe r$ and, by \eqref{eq:B-section} and the remark after Definition \ref{def:partners}, $\fh_0\le3s_\flat^{-1}$. We show by induction on $k\le N$ that $a_{N-k}$ has a partner $y_k\in\cF_\flat^k(\hat\ell_2^\flat)$ with
\[
\fe_k\le K\lambda_\circ^k\fe_0\le\fe_*,\qquad\fh_k\le3s_\flat^{-1}\lambda^k+\tfrac18\eta',
\]
and that $\cF_\flat^{-k}y_k$ is at distance at most $\Const r/c$ from $w_N$ in $\hat\ell_2^\flat$. Let $j=N-k\ge1$. The points $a_j$ and $y_k$ are within $A_j$ of $z_j$, since $\|y_k-a_j\|\le\fe_k+|u|\le\Const r/c$; here $|u|\le\|y_0-a_N\|\le\Const r$ for $k=0$, since $|u|$ is the distance between the positions of $y_0$ and $a_N$, and $|u|\le\Const\fe_{k-1}/c$ for $k\ge1$, by Lemma \ref{lem:one-collision}. Hence (a) of Definition \ref{def:good-partner} holds, by Definition \ref{def:close}(b). By the same condition, the points of $\cF_\flat^k(\hat\ell_2^\flat)$ within $2C_\flat\fe_*/c$ of $y_k$ have their next collision with the same obstacle, with no tangent contact before it. They form a whole disc. Indeed, the previous collisions of these points have no tangent contacts either, by the same condition, and, since lengths contract going back, these points come from points of $\hat\ell_2^\flat$ within $\Const r/c$ of $w_N$, which are far from the boundary by Definition \ref{def:close}(c). So the assumption of Lemma \ref{lem:one-collision} holds, with $R=2C_\flat\fe_*/c$, and the lemma gives a partner $y_{k+1}$ of $a_{j-1}$ in $\cF_\flat^{k+1}(\hat\ell_2^\flat)$, at distance at most $C_\flat\fe_k/c$ from $\cF_\flat y_k$, and, by the choice of the parameters,
\[
\fe_{k+1}\le\Big(\lambda_\circ+\frac{3C_\flat\lambda^k}{s_\flat}\Big)\fe_k,\qquad\fh_{k+1}\le\lambda\fh_k+C_\flat\Big[\frac{\fe_k}c+Z\Big(\frac{\fe_k}c\Big)^\gamma\Big].
\]
The first bound gives $\fe_{k+1}\le K\lambda_\circ^{k+1}\fe_0$, and summing the second gives the bound on $\fh_{k+1}$. Going back $k+1$ collisions, the curve from $\cF_\flat y_k$ to $y_{k+1}$ shrinks by $\Const\lambda^{k+1}$, and $\sum_k\lambda^{k+1}\fe_k\le\Const r$. This gives the bound on the distance between $\cF_\flat^{-k-1}y_{k+1}$ and $w_N$.

The partner $y=y_N$ of $a_0=x$ has $\fe(x)\le\fe_*\le\eta$ and $\fh(x)\le3s_\flat^{-1}\lambda^N+\frac18\eta'\le\eta$. Moreover, $\fe_*\le\Const r$ and, by Lemma \ref{lem:one-collision}, $\|y-x\|\le\Const\fe_*/c\le\Const r^{1-\beta}$. It remains to show that $y\in\ell_2^\flat$. Since $\|x-x_2\|\le\Const\rho_0+r\le\Const\rho_0\le d_0$, Lemma \ref{lem:partner-exists} gives a partner $x''\in\ell_2^\flat$ of $x$, at distance at most $\Const\rho_0$ from $x_2$ in $\ell_2^\flat$. Going back $j$ collisions, $y$ stays within $\Const r/c$ of $a_j$, by the induction, and $x''$ within $\Const\rho_0\lambda^j$ of $w_j$, hence within $\Const\rho_0\lambda^j+r$ of $z_j$. So both stay within $A_j$ of $z_j$. Hence, by Definition \ref{def:close}(b), the two orbits have the same itinerary over the last $N$ collisions, and their collision times differ by much less than $s_\flat$, so that the collisions are interlaced. Indeed, the next collision of a point $w\in\Sigma_\flat$ takes place at the point $q'-s_\flat p'$, where $(q',p')=\cF_\flat w$, and $\tau(w)$ is the distance of this point from the position of $w$. So $\tau$ is a Lipschitz function of the pair $(w,\cF_\flat w)$, with no factor $1/\cos\vf$, and the collision times of the two orbits differ by at most $\Const\sum_{j\le N}(\rho_0\lambda^j+r/c)\le\Const(\rho_0+Nr/c)$, which is small for $\rho_0$ small and $N$ large. Thus $y$ and $x''$ are partners of $x$ with the same itinerary since $\hat\ell_2^\flat$, and they coincide, as we saw after Definition \ref{def:partners}. Hence $y=x''\in\ell_2^\flat$.
\end{proof}

\subsection{First encounter}\label{sec:first-encounter}\ \\
In this subsection we show that, under an equidistribution condition, any two standard families can be coupled, for a fixed fraction of their mass, after a number of collisions that does not depend on the families. We first describe how a standard family evolves from one collision to the next. Let $\cG$ be a standard family. Its \matdescs{} are evolved by their steps and the cutting rule, and so are their children, each with its own step. The points of a child either all collide during the step of its parent or none of them does. Indeed, the child lies in the image of $D_c$ or of $D_f$ (type N, Definitions \ref{def:step} and \ref{def:types}), of $D=D_c$ (type T, Lemma \ref{lem:types}), or no point collides (type F). We denote by $\cF^n_{\flat,*}\cG$ the family of the descendants of the \matdescs{} of $\cG$ produced by the step of their $n$-th collision, with their weights, and we set $\cF^0_{\flat,*}\cG=\cG$.
The next lemma says that these families describe the evolution of the measure under $\cF_\flat$, and that the functional $W$ contracts along the collisions, up to an additive constant.
\begin{lemma}\label{lem:counts}
There are $k_0\ge1$ and $C_0>0$, depending only on the table and on the cone, such that, for every family $\cG\in\fF_+$ of \matdescs{} and every $n,k\ge0$, the following holds. The family $\cF^n_{\flat,*}\cG$ belongs to $\fF_+$ and $\mu^\flat_{\cF^n_{\flat,*}\cG}=(\cF_\flat^n)_*\mu^\flat_\cG$. Each \matdesc{} of $\cF^{n+k}_{\flat,*}\cG$ has an ancestor in $\cF^n_{\flat,*}\cG$, $k$ collisions before, and the descendants of \amatdesc{} carry the image of its measure, in the following sense. If $(p_j,\ell_j)$ are the \matdescs{} of $\cF^{n+k}_{\flat,*}\cG$ that descend from the \matdesc{} $(p,\ell)$ of $\cF^n_{\flat,*}\cG$, then $\sum_jp_j\,\mu^\flat_{\ell_j}=p\,(\cF_\flat^k)_*\mu^\flat_\ell$. Moreover,
\begin{equation}\label{eq:W-counts}
W(\cF^{n+k}_{\flat,*}\cG)\le2^{-\lfloor k/k_0\rfloor}W(\cF^n_{\flat,*}\cG)+C_0\delta^{-1} .
\end{equation}
\end{lemma}
\begin{proof}
A step contains at most one collision of each point and lasts at least $\tau_{\min}/4$, while $\tau\le\tau_{\max}$. Hence each \matdesc{} of $\cF^{n+k}_{\flat,*}\cG$ descends from a unique \matdesc{} of $\cF^n_{\flat,*}\cG$, after a number of generations between $k$ and $m_*k$, with $m_*=\lfloor4\tau_{\max}/\tau_{\min}\rfloor+1$.
First, the children are standard pairs and represent their parent, by Corollary \ref{cor:children-graphs}, Proposition \ref{prop:children-densities} and $(\Phi_t)_*\mu_\ell=\mu_{\Phi_t\ell}$. \Amatdesc{} produced by the step of the $n$-th collision lies at least $s_\flat$ after that collision and before the next one, so $\pi_\flat$ maps the image of a point $x$ of the leaf of \amatdesc{} of $\cG$ to $\cF_\flat^n(\pi_\flat x)$. The same holds from the $n$-th to the $(n+k)$-th collision, for the descendants of one \matdesc{}. This proves the claims on the families and on their measures.

We now prove \eqref{eq:W-counts}. Let $C$ be the constant of Theorem \ref{prop:W-step}. For a descendant $\ell'$ of \amatdesc{} of $\cG$ and $k\ge0$, let $\cA_k(\ell')$ be the family of the descendants of $\ell'$ produced by the step of their $k$-th collision after $\ell'$, with the weights relative to $\ell'$ (the products of the weights $p_U$ of Definition \ref{def:cutting-rule} along the chain from $\ell'$); $\cA_0(\ell')=\{(1,\ell')\}$. As above, their generations relative to $\ell'$ are at most $m_*k$. We claim that, if these generations are at most $g$, then
\[
W(\cA_k(\ell'))\le\theta^kW(\ell')+Cg\,\delta^{-1} .
\]
This is trivial for $k=0$. Let $k\ge1$, so that $g\ge1$, and let $(p_j,\ell_j)$ be the children of $\ell'$. Then $\cA_k(\ell')$ is the union of the families $\cA_{k_j}(\ell_j)$, with the weights multiplied by $p_j$, where $k_j=k-1$ if the points of $\ell_j$ collide during the step of $\ell'$ and $k_j=k$ otherwise; the generations of the \matdescs{} of $\cA_{k_j}(\ell_j)$ relative to $\ell_j$ are at most $g-1$. Since $\theta^{k_j}\le\theta^{k-1}$, induction on $g$ and Theorem \ref{prop:W-step} give
\[
W(\cA_k(\ell'))=\sum_jp_jW(\cA_{k_j}(\ell_j))\le\theta^{k-1}\big(\theta W(\ell')+C\delta^{-1}\big)+C(g-1)\delta^{-1},
\]
which proves the claim. Finally, $\cF^{n+k}_{\flat,*}\cG$ is the union of the families $\cA_k(\ell')$, over the \matdescs{} $(p_{\ell'},\ell')$ of $\cF^n_{\flat,*}\cG$, with the weights multiplied by $p_{\ell'}$. Hence the claim with $g=m_*k$ gives $W(\cF^{n+k}_{\flat,*}\cG)\le\theta^kW(\cF^n_{\flat,*}\cG)+Cm_*k\,\delta^{-1}$. We choose $k_0$ such that $\theta^{k_0}\le\frac12$. Iterating in blocks of $k_0$ collisions, we obtain \eqref{eq:W-counts} with $C_0=3Cm_*k_0$.
\end{proof}

We now introduce the condition that allows us to couple two standard families. Roughly speaking, we ask that, after a fixed number of collisions, every standard family gives to each small cell of $\Sigma_\flat$ at least a fixed fraction of the invariant measure of the cell.
\begin{definition}[Equidistribution]\label{def:E}
Let $c_E\in(0,1]$ and $\ve>0$. We say that \emph{$(c_E,\ve)$-equidistribution holds} if there are a finite partition $\cQ$ of $\Sigma_\flat$ into Borel sets $Q$ of diameter at most $\ve$, and an integer $n_E\ge1$ such that $\mu^\flat_{\cF^{n_E}_{\flat,*}\cG}(Q)\ge c_E\,\mu^\flat(Q)$ for every standard family $\cG$ and every $Q\in\cQ$.
\end{definition}
We will assume that this property holds at one sufficiently small scale. For each $c_E\in(0,1]$ let $\ve'(c_E)>0$ be the constant defined in \eqref{eq:eps-prime}. It depends only on $c_E$, the table, the cone, $\gamma$, $Z$, $\parc$, $\delta$ and $B$, and its value is not used in this section.
\begin{assumption}[Equidistribution]\label{ass:EN}
There are $c_E\in(0,1]$ and $\ve\in(0,\ve'(c_E)]$ such that $(c_E,\ve)$-equidistribution holds.
\end{assumption}
Equidistribution is a condition at one scale and one time. If $B\ge2C_0$ it gives the same bound for $\cF^{n}_{\flat,*}\cG$, $n\ge n_E+k_0$. Indeed, by Lemma \ref{lem:counts}, applied to $\cG$ and to $\cF^{n-n_E}_{\flat,*}\cG$, the latter is then a standard family and $\mu^\flat_{\cF^{n}_{\flat,*}\cG}=(\cF_\flat^{n_E})_*\mu^\flat_{\cF^{n-n_E}_{\flat,*}\cG}$. Mixing enters only through this property (Theorem \ref{thm:E}). To use this condition we also need to know where the orbits depend continuously on the initial point. To this end we introduce the singular sets, backward and forward in time.

\begin{definition}[Singular sets]\label{def:sing}
For $n\ge0$, let $\fR_n$ be the set of the points $z\in\Sigma_\flat$ whose orbit, followed backward in time up to its $(n+1)$-th collision, has no tangent contact, the one at time $-s_\flat$ included; for $n<0$, let $\fR_n$ be the set of the points $z\in\Sigma_\flat$ whose orbit, followed forward in time up to its $|n|$-th collision, has no tangent contact. Tangent contacts are not counted as collisions. The set $\fS_n=\Sigma_\flat\setminus\fR_n$ is the \emph{singular set of order $n$}.
\end{definition}

\begin{lemma}\label{lem:sing}
Let $n\in\bZ$. The set $\fR_n$ is open in $\Sigma_\flat$. On $\fR_n$ the obstacles of the collisions of Definition \ref{def:sing} are locally constant, and the maps $\cF_\flat^{-j}$, $0\le j\le n$, if $n\ge0$, and $\cF_\flat^{j}$, $1\le j\le|n|$, if $n<0$, are well defined and continuous. Moreover, the set $\fS_n$ is compact and $\mu^\flat(\fS_n)=0$; hence $\mu^\flat(\{z\in\Sigma_\flat:\operatorname{dist}(z,\fS_n)\le r\})\to0$ as $r\to0$. Finally, there is $C_{-1}$, depending only on the table, such that $\mu^\flat(\{z\in\Sigma_\flat:\operatorname{dist}(z,\fS_{-1})\le r\})\le C_{-1}r$ for all $r>0$.
\end{lemma}
\begin{proof}
We work in $\bR^3$, where the obstacles are balls $O$ of radius $\kappa^{-1}$ ($\kappa$ depends on $O$) and centres $c_O$, at distance at least $\tau_{\min}$ from each other, and we let $h_O(q,p)=\|q-c_O\|^2-\langle q-c_O,p\rangle^2-\kappa^{-2}$, as in \eqref{eq:hdef}. Recall that the line of $(q,p)$ is tangent to $O$ if and only if $h_O(q,p)=0$, at the time $-\langle q-c_O,p\rangle$, and $h_O$ is constant along a free flight.

We use the time reversal. For $z=\Phi_{s_\flat}(x,p)$, with $(x,p)\in\cM$, let $z^*=\Phi_{s_\flat}(x,2\langle p,n(x)\rangle n(x)-p)$. The map $z\mapsto z^*$ is a continuous involution of $\Sigma_\flat$, and it preserves $\mu^\flat$, since $p\mapsto2\langle p,n\rangle n-p$ is an isometry of $\bS^2$ that preserves $\langle p,n\rangle$. The orbit of $z^*$ after the time $-s_\flat$ is the orbit of $z$ before the time $-s_\flat$, run backward. Hence, with $\Sigma^0_\flat=\Phi_{s_\flat}(\{\langle p,n(x)\rangle=0\})$, we have $\fS_0=\Sigma^0_\flat$ and, for $n\ge1$,
\[
\fS_n=\Sigma^0_\flat\cup\{z:z^*\in\fS_{-n}\},\qquad\cF_\flat^{-j}z=\big(\cF_\flat^{j}z^*\big)^*\quad\text{for }z\in\fR_n,\ j\le n .
\]
Here $\cF_\flat^{-j}z$ is the only preimage of $z$. Indeed, two points of $\Sigma_\flat$ with the same image differ by a tangent contact before their next collision. Since $\Sigma^0_\flat$ is compact and $\mu^\flat(\Sigma^0_\flat)=0$, it suffices to prove the lemma for $n<0$.

We now prove the continuity. Let $n=-m<0$ and $z=(q,p)\in\fR_n$, and let $O$ be the obstacle of the next collision of $z$, at the time $\tau$. Then $h_O(z)<0$, and the segment $\{q+tp:0\le t\le\tau\}$ meets the obstacles only at its endpoint, so it is at a positive distance from the obstacles other than $O$, which are locally finite. By \eqref{eq:tau-explicit}, the collision time with $O$ is a continuous function on $\{h_O<0\}$. Hence the points of $\Sigma_\flat$ near $z$ have their next collision with $O$, with no tangent contact before it, at a time close to $\tau$; so $\cF_\flat$ is continuous near $z$, by \eqref{eq:coll}. If $m\ge2$, then $\cF_\flat z\in\fR_{-(m-1)}$, and we conclude by induction on $m$.

It remains to estimate the measure of the singular sets. Let $r\le1$ and let $z=(q,p)\in\Sigma_\flat$ and $w=(q_w,p_w)\in\fS_{-1}$ with $\|z-w\|\le r$. Before its next collision the orbit of $w$ is tangent to a ball $O$, within the time $\tau_{\max}$. Thus $h_O(w)=0$ and $\|q_w-c_O\|\le\tau_{\max}+\kappa^{-1}$. Since $h_O$ is Lipschitz on bounded sets, $|h_O(z)|\le\Const r$. For each ball $O'$ of the last contact of $z$, there are boundedly many balls $O$ that can occur. We use as coordinates $p$ and the line of $z$, in which $\mu$ is $d\omega$ times the Lebesgue measure on $p^\perp$, up to the constant $c$. For $p$ and $O$ fixed, the lines with $|h_O|\le\Const r$ are those whose distance from $c_O$ has square within $\Const r$ of $\kappa^{-2}$. They form an annulus in $p^\perp$, of area at most $\Const r$. Integrating over $p$ and summing over $O'$, up to translations, and $O$, we obtain $\mu^\flat(\{\operatorname{dist}(\cdot,\fS_{-1})\le r\})\le\Const r$. This is the last claim, since for $r>1$ it is trivial.

We have proved that $\fR_n$ is open in the compact set $\Sigma_\flat$, so $\fS_n$ is compact and the sets $\{\operatorname{dist}(\cdot,\fS_n)\le r\}$ decrease to $\fS_n$ as $r\to0$. Finally, $\mu^\flat(\fS_{-1})=0$ by the bound above and, for $m\ge2$,
\[
\fS_{-m}=\fS_{-1}\cup\bigcup_{1\le j<m}\{z\in\fR_{-j}:\cF_\flat^jz\in\fS_{-1}\},
\]
which has measure zero because $\mu^\flat$ is invariant under $\cF_\flat$.
\end{proof}
We now record a simple consequence of Lemma \ref{lem:sing}. It says, quantitatively, that the points far from $\fS_{-1}$ have their next collision far from the tangencies, and that nearby points collide with the same obstacle.
\begin{lemma}\label{lem:near-tangency}
There is $C_h$, depending only on the table, such that, for $a,c>0$, if $z\in\Sigma_\flat$ is at distance at least $C_h(a+c^2)$ from $\fS_{-1}$, then the points of $\Sigma_\flat$ within $a$ of $z$ have their next collision with the same obstacle as $z$ and with $\cos\vf\ge c$.
\end{lemma}
\begin{proof}
The set $\fS_{-1}$ is not empty, since it contains the point at time $s_\flat$ after the previous contact, on the orbit of any state tangent to an obstacle. Since $\Sigma_\flat$ is bounded, for $C_h$ large the hypothesis is empty unless $a$ and $c$ are as small as needed below.

We first show that the next collisions are with the same obstacle. The set $\Sigma_\flat$ is the union, over the obstacles, of the sets $\{(y+s_\flat p,p):y\in\partial B_j,\langle p,n(y)\rangle\ge0\}$. These are at a positive distance from each other, and two close points of one of them are joined in it by a curve of length at most $\Const$ times their distance. To see this, $n(y)$ can be moved along a great arc, rotating $p$ with it, and then $p$ can be moved in its half sphere. Let $z'\in\Sigma_\flat$ with $\|z'-z\|\le a$. Then $z'$ is joined to $z$ by a curve in $\Sigma_\flat$ that stays within $\Const a$ of $z$, hence off $\fS_{-1}$. By Lemma \ref{lem:sing} the obstacle of the next collision is constant along it. So $z$ and $z'$ have their next collision with the same obstacle $O$.

It remains to show that $\cos\vf\ge c$. Assume that $z'=(q,p)$ collides with $O$ with $\cos\vf<c$. Let $c_O$ be the centre of $O$, $b$ the centre of the last obstacle of $z'$, $q_\perp$ the component of $q-c_O$ orthogonal to $p$ and $e=q_\perp/\|q_\perp\|$; here $\|q_\perp\|=\kappa^{-1}\sin\vf\ge\kappa^{-1}(1-c^2)$. For $\theta\ge0$ let $R_\theta$ be the rotation by the angle $\theta$ in the plane of $p$ and $e$, from $p$ towards $e$, and let $z_\theta=(b+R_\theta(q-b),R_\theta p)$. Since we rotate around $b$, the last contact of $z_\theta$ has the same angle as that of $z'$, so $z_\theta\in\Sigma_\flat$. The line of $z_\theta$ is at distance from $c_O$ at least
\[
g(\theta)=\langle b-c_O+R_\theta(q-b),R_\theta e\rangle=\langle b-c_O,R_\theta e\rangle+\langle q-b,e\rangle .
\]
We have $g(0)=\|q_\perp\|$, $|g''|\le\|b-c_O\|\le\Const$ and
\[
g'(0)=\langle c_O-b,p\rangle=\langle c_O-q,p\rangle+\langle q-b,p\rangle\ge3s_\flat+s_\flat ,
\]
since the next collision of $z'$ takes place after a time at least $3s_\flat$ and the last contact took place at time $-s_\flat$. Hence, for $c$ small and $\theta_c=c^2/(\kappa s_\flat)$, $g(\theta_c)\ge\kappa^{-1}(1-c^2)+2s_\flat\theta_c>\kappa^{-1}$, and the next collision of $z_{\theta_c}$ is not with $O$. But the curve $\theta\mapsto z_\theta$, $\theta\le\theta_c$, stays within $\Const c^2$ of $z'$, hence off $\fS_{-1}$ for $C_h$ large, which contradicts Lemma \ref{lem:sing}.
\end{proof}

Let $\ell,\bar\ell$ be \matdescs{}. On the points of $\ell^\flat$ that have a partner in $\bar\ell^\flat$ (Definition \ref{def:partners}) let $\fv$ be the \emph{partner map}, which maps each point to its partner, as in Definition \ref{def:coupled}.

The next lemma says that two different points cannot have the same partner, and that the partner map does not concentrate the mass.
\begin{lemma}\label{lem:partner-map}
There are $\eta_v>0$ and $C_v\ge1$, depending only on the table and on the cone, such that the following holds. Let $\ell,\bar\ell$ be \matdescs{}, with densities $\rho,\bar\rho$, and let $U\subset\ell^\flat$ be a set of diameter at most $\eta_v$ whose points have partners in $\bar\ell^\flat$ with $\fe\le\eta_v$. Then $\fv$ is injective on $U$ and $\fv_*(\mu^\flat_\ell|_U)\le C_v(\sup\rho/\inf\bar\rho)\,\mu^\flat_{\bar\ell}$. Moreover, two points of $\ell^\flat$ that have the same partner in $\bar\ell^\flat$, with $\fe\le\eta_v$, coincide, whatever their distance.
\end{lemma}
\begin{proof}

Let $x,\tilde x\in U$, with positions $q,\tilde q$ and partners $y=\fv(x)$, $\tilde y=\fv(\tilde x)$, so that $q=q_y+up_y$ and $\tilde q=q_{\tilde y}+\tilde up_{\tilde y}$, with $|u|,|\tilde u|\le s_\flat/2$. We show that $\|x-\tilde x\|\le\Const\|y-\tilde y\|$. Let $p,\tilde p$ be the momenta of $x,\tilde x$ and write $\tilde q-q=ap+w$, with $w\perp p$. For $\eta_v\le s_\flat$ we have $|a|\le s_\flat$, and \eqref{eq:flat-cone} gives
\[
s_\flat\|\tilde p-p\|^2\le-\tfrac a2\|\tilde p-p\|^2+\langle w,\tilde p-p\rangle,\qquad\text{hence}\qquad\tfrac{s_\flat}2\|\tilde p-p\|\le\|w\| .
\]
So, by Lemmata \ref{lem:C2bound} and \ref{sublem:tauYreg}, $\|x-\tilde x\|+|a|\le\Const\|w\|$. On the other hand $\tilde q-q=(\tilde u-u)p_{\tilde y}+u(p_{\tilde y}-p_y)+q_{\tilde y}-q_y$, and $\|p_{\tilde y}-p\|\le\Const\eta_v$, since the gap at $\tilde x$ and the diameter of $U$ are at most $\eta_v$. Projecting on $p$ and on $p^\perp$ gives $|\tilde u-u|\le\Const(|a|+\|y-\tilde y\|)$ and $\|w\|\le\Const\eta_v|\tilde u-u|+\Const\|y-\tilde y\|$, hence the claim for $\eta_v$ small.

So $\fv$ is injective on $U$ and its inverse is Lipschitz. Since the charts of $\ell$ and $\bar\ell$ are bi-Lipschitz onto $\ell^\flat$ and $\bar\ell^\flat$, as we saw after Definition \ref{def:matdesc}, the preimage under $\fv$ of a set has area at most a constant times the area of the set, and the bound on $\fv_*$ follows.

Finally, let $x,\tilde x$ be any two points of $\ell^\flat$ with the same partner $y=\tilde y$, with $\fe\le\eta_v$. Then, in the lift of $\ell$ to $\bR^3$, as after Definition \ref{def:partners}, $\tilde q-q=(\tilde u-u)p_y$, so $|a|\le|\tilde u-u|\le s_\flat$, and $\|p_{\tilde y}-p\|=\|p_y-p\|\le\eta_v$. These are the only two facts for which we used the diameter of $U$, hence the same argument gives $\|x-\tilde x\|\le\Const\|y-\tilde y\|=0$.
\end{proof}
The couplings that we follow in time start from couples of \matdescs{} of the following type.
\begin{definition}[Initial coupling]\label{def:initial}
Let $K_0\ge1$ and $\eta,\fe_*>0$. Let $\ell,\bar\ell$ be \matdescs{} and let $\fq_0:\ell^\flat\to[0,1]$, $\fq_0\not\equiv0$, be a function such that every $x$ with $\fq_0(x)>0$ has a partner $\fv(x)\in\bar\ell^\flat$, with $\fh(x)\le\eta$. We say that $(\ell,\bar\ell,\fq_0)$ is an \emph{initial coupling}, with constants $K_0,\eta,\fe_*$, if:
\begin{enumerate}
\item[(i)] $\fP(\ell),\fP(\bar\ell)\le K_0\delta^{-1}$;
\item[(ii)] $\sup\fq_0\le K_0\int\fq_0\,d\mu^\flat_{\ell}$ and $\operatorname{Hol}(\fq_0)\le\fe_*^{-2\beta\gamma}\sup\fq_0$, where $\operatorname{Hol}$ is the $\gamma$-H\"older constant for the distance of $\Sigma_\flat$;
\item[(iii)] every $x$ with $\fq_0(x)>0$ has $\fe(x)\le\fe_*$ and $\|\fv(x)-x\|\le\fe_*^{2\beta}$, and $\fv_*\big(\mu^\flat_{\ell}|_{\{\fq_0>0\}}\big)\le K_0\,\mu^\flat_{\bar\ell}$.
\end{enumerate}
\end{definition}
Condition (i) says that the boundaries of the two \matdescs{} are not too large, (ii) that the coupled part has a regular density, whose maximum is comparable with the coupled mass, and (iii) that the partners are close and that the partner map does not concentrate the mass.

The following is the main result of this subsection. It says that, if equidistribution holds at a sufficiently small scale, then any two standard families can be coupled, with a coupled mass that does not depend on the families. Moreover, the coupling is made of initial couplings.
\begin{proposition}[First encounter]\label{prop:first}
Let $c_E\in(0,1]$ and $B\ge2C_0$. For each $\eta>0$ and each  $\fe_*>0$ small enough, depending on $c_E$, $B$ and $\delta$, there is $\ve'>0$, depending only on $c_E$, $\eta$, $\fe_*$ and on the constants fixed before this section, such that, if $(c_E,\ve)$-equidistribution (Definition \ref{def:E}) holds for some $\ve\le\ve'$, then there are $n_\eta$ and $m_\eta>0$ such that, for any two standard families $\cG,\bar\cG$ and $n\ge n_\eta$, $\cF^n_{\flat,*}\cG$ has an $\eta$-coupling with $\cF^n_{\flat,*}\bar\cG$ of mass at least $m_\eta$. Moreover, there is $K_0\ge1$, which depends on $c_E$, $B$ and $\delta$, but not on $\eta$, $\fe_*$, $\ve$, nor on the partition and the time of Definition \ref{def:E}, such that each $(\ell_i,\bar\ell_j,\fq_{ij})$ with $\fq_{ij}\not\equiv0$ is an initial coupling with constants $K_0,\eta,\fe_*$.
\end{proposition}
\begin{proof}
The idea is the following. By $(c_E,\ve)$-equidistribution, after many collisions the two families put a definite mass in the same small cell $Q$ of $\Sigma_\flat$. If $Q$ is small enough, two points of $Q$ stay close for $N$ collisions, so, by Lemma \ref{lem:grow}, the \matdescs{} through $Q$ can be coupled on discs of radius $\rho_0$. The fractions are taken so small that the mass sent to $\bar\cG$ stays below half of its measure.

We may assume $\eta\le\eta_v$, and we take $\rho_0\le\eta_v/\Const$, so small that the bound below on the points that are not regular holds. Write $\cG_k=\cF^k_{\flat,*}\cG$ and $\bar\cG_k=\cF^k_{\flat,*}\bar\cG$. By Lemma \ref{lem:counts}, $W(\cG_k),W(\bar\cG_k)\le(B+C_0)\delta^{-1}$ for all $k$, and $\cG_k$, $\bar\cG_k$ are standard families for $k\ge k_0$. Fix $N\ge N_\eta$, as in Lemma \ref{lem:grow}, so large that the partners given by that lemma have $\fe\le\fe_*$ and are within $\fe_*^{2\beta}$ of their points, and let
\[
r=r_N,\qquad\sigma_j=C_h(2A_j+r^{2\beta}),
\]
with $A_j$ as before Definition \ref{def:close} and $C_h$ as in Lemma \ref{lem:near-tangency}. Since $\sum_j\lambda^j<\infty$, for $\rho_0$ small and $N$ large we have $r^{1-\beta}\le\rho_0$ and $C_{-1}\sum_{j=1}^N\sigma_j\le\frac14$, with $C_{-1}$ as in Lemma \ref{lem:sing}.

We first select the good points, whose last $N$ collisions are far from tangencies. By Lemma \ref{lem:sing}, $K=\{z\in\Sigma_\flat:\operatorname{dist}(z,\fS_N)\ge s\}$ has $\mu^\flat(\Sigma_\flat\setminus K)\le\frac14$ for some $s>0$. The maps $\cF_\flat^{-j}$, $j\le N$, are continuous on $\fR_N$, by Lemma \ref{lem:sing}, hence uniformly continuous on the compact set $\{\operatorname{dist}(\cdot,\fS_N)\ge s/2\}$. So there is $\ve'\in(0,s/2]$ such that $\|\cF_\flat^{-j}x-\cF_\flat^{-j}z\|\le r/2$ for $j\le N$, whenever $z\in K$ and $\|x-z\|\le\ve'$. Here $\rho_0$ depends only on $c_E$, and $N$, $s$, $\ve'$ only on $c_E$, $\eta$, $\fe_*$, besides the constants fixed before; none depends on $\cQ$, $n_E$, $\cG$, $\bar\cG$. This is the $\ve'$ of the statement. Let $\fG$ be the set of the $z\in K$ with $\operatorname{dist}(\cF_\flat^{-j}z,\fS_{-1})\ge\sigma_j$ for $1\le j\le N$. Since $\mu^\flat$ is invariant, Lemma \ref{lem:sing} with $n=-1$ gives $\mu^\flat(\Sigma_\flat\setminus\fG)\le\frac14+C_{-1}\sum_j\sigma_j\le\frac12$.

Next we select the \emph{regular} points, which are far from the boundary of their \matdesc{}, now and $N$ collisions before. Let $n\ge N$. Each \matdesc{} $\ell$ of $\cG_n$ has an ancestor $\hat\ell$ in $\cG_{n-N}$, $N$ collisions before. Let $R_\ell$ be the set of the $x\in\ell^\flat$ at distance at least $C_G\rho_0$ from the boundary of $\ell^\flat$ such that $\cF_\flat^{-N}x$ is at distance at least $C_Gr^{1-\beta}$ from the boundary of $\hat\ell^\flat$; we define $R_{\bar\ell}$ in the same way for the \matdescs{} $\bar\ell$ of $\bar\cG_n$. Here we consider only the points of $\fR_N$, where $\cF_\flat^{-N}$ is well defined (Lemma \ref{lem:sing}); this is enough, because $\ve\le s/2$ and so the cells that meet $\fG$ are contained in $\fR_N$. By Lemma \ref{lem:iso-layer}, the points of $\ell^\flat$ within $d$ of its boundary have $\mu^\flat_\ell$-measure at most $C_1d\,\fP(\ell)$. Hence, by Lemma \ref{lem:counts}, since the descendants of \amatdesc{} $\hat\ell$ of $\cG_{n-N}$ carry the image of its measure, and since $r^{1-\beta}\le\rho_0$, for $\rho_0$ small
\[
\sum_{(p_\ell,\ell)\in\cG_n}p_\ell\,\mu^\flat_\ell(\ell^\flat\setminus R_\ell)\le C_1C_G\big(\rho_0W(\cG_n)+r^{1-\beta}W(\cG_{n-N})\big)\le\frac{c_E}{32},
\]
and the same holds for $\bar\cG_n$. Finally we set $R_\ell=\emptyset$ for the \matdescs{} with $\fP(\ell)>32(B+C_0)\delta^{-1}/c_E$, in both families. Since $\sum p_\ell\,\fP(\ell)\le W(\cG_n)\le(B+C_0)\delta^{-1}$, these \matdescs{} have total weight at most $\frac{c_E}{32}$, so the points that are not regular have mass at most $\frac{c_E}{16}$ for each family.

We now choose a cell with many regular points. Let $\cQ$ and $n_E$ be as in Definition \ref{def:E}, with $\ve\le\ve'$, let $m_\cQ$ be the least positive $\mu^\flat(Q)$, $Q\in\cQ$, and let $n_\eta=n_E+N+k_0$. The cells of positive measure that meet $\fG$ have total measure at least $\frac12$, while the points that are not regular, for the two families together, have mass at most $\frac{c_E}8$. Hence in one of these cells, $Q$, the points that are not regular have mass at most $\frac{c_E}4\mu^\flat(Q)$. By Definition \ref{def:E} and the remark after it, for $n\ge n_\eta$,
\[
\sum_{(p_\ell,\ell)\in\cG_n}p_\ell\,\mu^\flat_\ell(Q\cap R_\ell)\ge\Big(c_E-\frac{c_E}4\Big)\mu^\flat(Q)\ge\frac{c_E}2\,m_\cQ,
\]
and the same holds for $\bar\cG_n$. We fix $z_Q\in Q\cap\fG$.

We show that the regular points of $Q$ stay close, in the sense of Definition \ref{def:close}. Let $\ell\in\cG_n$, $\bar\ell\in\bar\cG_n$, $x\in Q\cap R_\ell$ and $\bar x\in Q\cap R_{\bar\ell}$. Both points are within $\ve$ of $z_Q$, so $\cF_\flat^{-j}x$ and $\cF_\flat^{-j}\bar x$ are within $r/2$ of $\cF_\flat^{-j}z_Q$, for $j\le N$, which is (a) of Definition \ref{def:close}. The points within $A_j$ of $\cF_\flat^{-j}x$ are within $2A_j$ of $\cF_\flat^{-j}z_Q$, which is at distance at least $\sigma_j$ from $\fS_{-1}$; so, by Lemma \ref{lem:near-tangency}, they have their next collision with the same obstacle, with $\cos\vf\ge r^\beta$, and with no tangent contact before it, since they are not in $\fS_{-1}$, which is (b). Finally (c) holds since $\bar x\in R_{\bar\ell}$, and $x$ is at distance at least $\rho_0$ from the boundary of $\ell^\flat$, since $x\in R_\ell$. Hence, by Lemma \ref{lem:grow}, each point of $\ell^\flat$ within $\rho_0$ of $x$ in $\ell^\flat$ has a partner in $\bar\ell^\flat$, with $\fe,\fh\le\eta$.

We can now define the coupling. Let $L$ be the set of the \matdescs{} $\ell$ of $\cG_n$ with $Q\cap R_\ell\ne\emptyset$; for each of them we fix $x_\ell\in Q\cap R_\ell$. Let $M=\sum_{\ell\in L}p_\ell$, which is at least $\frac12c_Em_\cQ$. We define $\bar L$, $x_{\bar\ell}$ and $\bar M$ in the same way. For $\ell\in L$, let $\varphi_\ell$ be the tent $\varphi_\ell(x)=\max\{0,1-d_\ell(x,x_\ell)/\rho_0\}$ on $\ell^\flat$, where $d_\ell$ is the distance in $\ell^\flat$. For $\ell\in L$ and $\bar\ell\in\bar L$ let
\[
\fq_{\ell\bar\ell}=a\,p_{\bar\ell}\,\varphi_\ell,\qquad a=\frac{\rho_0^2}{2C_2\delta^2\max\{M,\bar M\}},
\]
and let $\fq_{\ell\bar\ell}=0$ for the other couples. Then $\sum_{\bar\ell}\fq_{\ell\bar\ell}=a\bar M\varphi_\ell\le\frac12$, which is the first bound in (b) of Definition \ref{def:coupled}, and (a) holds by what we have just proved.

It remains to prove the second bound in (b) and to bound the coupled mass. \Amatdesc{} has diameter less than $2\delta$ and $\parc(2\delta)^\gamma\le\ln2$, so its density satisfies $\frac12|D|^{-1}\le\rho\le2|D|^{-1}$, where $|D|\le\Const\delta^2$; moreover $|D|\ge\rho_0^2$ if $\ell\in L$, since $x_\ell$ is far from the boundary. The set $U=\{\varphi_\ell>0\}$ is contained in the disc of radius $\rho_0$ around $x_\ell$, so its diameter is at most $\eta_v$, since $\rho_0\le\eta_v/\Const$. So Lemma \ref{lem:partner-map} gives $\fv_*(\varphi_\ell\,\mu^\flat_\ell)\le C_2(\delta/\rho_0)^2\mu^\flat_{\bar\ell}$ on $\bar\ell^\flat$. Hence, for each $\bar\ell\in\bar L$,
\[
\sum_{\ell\in L}p_\ell\,\fv_*(\fq_{\ell\bar\ell}\,\mu^\flat_\ell)=a\,p_{\bar\ell}\sum_{\ell\in L}p_\ell\,\fv_*(\varphi_\ell\,\mu^\flat_\ell)\le aMC_2\Big(\frac\delta{\rho_0}\Big)^2p_{\bar\ell}\,\mu^\flat_{\bar\ell}\le\frac12\,p_{\bar\ell}\,\mu^\flat_{\bar\ell}.
\]
Finally, $\varphi_\ell\ge\frac12$ at the points within $\rho_0/2$ of $x_\ell$ in $\ell^\flat$, so $\mu^\flat_\ell(\varphi_\ell)\ge c_3(\rho_0/\delta)^2$, and the coupled mass is
\[
\nu(\Sigma_\flat)=a\bar M\sum_{\ell\in L}p_\ell\,\mu^\flat_\ell(\varphi_\ell)\ge c_3aM\bar M\Big(\frac{\rho_0}\delta\Big)^2\ge\frac{c_3c_E}{4C_2}\Big(\frac{\rho_0}\delta\Big)^4m_\cQ=:m_\eta .
\]
The constants $C_1,C_2,c_3$ depend only on the table and on the cone.

It remains to check the conditions of Definition \ref{def:initial}, with
\[
K_0=\max\big\{32(B+C_0)/c_E,\ C_2(\delta/\rho_0)^2,\ c_3^{-1}(\delta/\rho_0)^2\big\}.
\]
The \matdescs{} of $L$ and $\bar L$ have $\fP\le K_0\delta^{-1}$, by the definition of the regular points, which is (i). Since $\sup\fq_{\ell\bar\ell}=a\,p_{\bar\ell}$ and $\mu^\flat_\ell(\varphi_\ell)\ge c_3(\rho_0/\delta)^2$, while $\varphi_\ell$ is Lipschitz with constant $\Const/\rho_0$, (ii) holds for $\fe_*$ small. Finally (iii) holds by the choice of $N$ and by Lemma \ref{lem:partner-map}, applied to $U=\{\varphi_\ell>0\}$ as above.
\end{proof}

\subsection{Decoupling}\label{sec:decoupling}\ \\
In this subsection we investigate what a collision does to a coupling. Let $\ell$ and $\bar\ell$ be \matdescs{}, and let $\fv$ and $\fv_1$ be the partner maps from $\ell^\flat$ to $\bar\ell^\flat$ and from $\cF_\flat(\ell^\flat)$ to $\cF_\flat(\bar\ell^\flat)$. Suppose that a part $\fq\,\mu^\flat_\ell$ of $\mu^\flat_\ell$ is coupled with $\bar\ell$, so that $\fv_*(\fq\,\mu^\flat_\ell)\le\mu^\flat_{\bar\ell}$. After one collision, $\bar\ell$ carries the image $(\cF_\flat\circ\fv)_*(\fq\,\mu^\flat_\ell)$ of its coupled part, while, to keep the coupling, we would like to use $(\fv_1\circ\cF_\flat)_*(\fq\,\mu^\flat_\ell)$. If the two measures were equal, the coupling would survive the collision without loss. In general this is not the case. Indeed, the collision expands the fronts of $\ell$ and $\bar\ell$ by different factors, since their curvatures and their angles of collision differ, and the partner maps do not preserve the areas. The next lemma says that the two measures differ by a factor close to one if the gaps are small. Recall Definition \ref{def:good-partner}.

\begin{lemma}\label{lem:mismatch}
Let $x\in\ell^\flat$ have a good partner $x'=\fv(x)$, with the constants $c$ and $\fe_*$ (Definition \ref{def:good-partner}), and let $y=\fv_1(\cF_\flat x)$ be the partner of $\cF_\flat x$ given by Lemma \ref{lem:one-collision}. Then there is a point $\hat x\in\ell^\flat$, with $\|\hat x-x\|\le C_\flat\,\fe_*/c$, that has a partner in $\bar\ell^\flat$ and such that $y=\cF_\flat\fv(\hat x)$.
Moreover, if we restrict $\mu^\flat_\ell$ to small neighbourhoods of $x$ and of $\hat x$, respectively, the density of $(\fv_1\circ\cF_\flat)_*\mu^\flat_\ell$ with respect to $(\cF_\flat\circ\fv)_*\mu^\flat_\ell$ at $y$ is at most $e^{\fd}$, where
\[
\fd=C_\flat\Big(\fh+\frac{\fe_*}{c^2}+(1+\parc+Z)\Big(\frac{\fe_*}c\Big)^\gamma\Big).
\]
\end{lemma}

\begin{proof}
In this proof we write $\fe$ for $\fe_*$. Let $w=\cF_\flat^{-1}y$. We use the densities modulo the flow, and we call $\fJ(X,s)$ the factor by which $\Phi_s$ multiplies the areas of the front of $\bar\ell$ at $X$. Clearly $\fJ(X,s+s')=\fJ(X,s)\,\fJ(\Phi_sX,s')$. We write $a=e^{\pm b}$ for $e^{-b}\le a\le e^b$.

We first look for a point $\hat x$ whose partner is $w$. Since $y$ is within $C_\flat\fe/c$ of $\cF_\flat x'$, and going back one collision lengths are multiplied by at most a constant (proof of Lemma \ref{lem:grow}), $\|w-x'\|\le\Const\fe/c$. So the line of $w$ passes within $\Const\fe/c$ of the position of $x$. Since $x$ is far from the boundary of $\ell^\flat$ by Definition \ref{def:good-partner}, this line meets the position of a point $\hat x\in\ell^\flat$ with $\|\hat x-x\|\le\Const\fe/c$, that is, $w=\fv(\hat x)$. Here the flight time from $w$ to the position of $\hat x$ must be at most $s_\flat/2$. It differs by at most $\Const\fe/c$ from the time $u$ of $x$, and $|u|\le\Const\sqrt\fe$. Indeed, the last collisions of $x$ and $z$ are with the same obstacle, since their points are at distance less than $4s_\flat$, and they are the first points of this ball on the lines through $q$ with directions $-p$ and $-p'$. Let $\hat z=\Phi_{\hat u}w$ and $z_1=\Phi_{u_1}y$ be the points with the positions of $\hat x$ and of $\cF_\flat x$.

Next we compute how a partner map changes the areas. Let $w_0$ have a partner $w_0'$, with gap $\fe_0$, and let $z_0=\Phi_{u_0}w_0'$ be the point with the position of $w_0$. Read in the plane through this position orthogonal to the momentum of $w_0$, the partner map moves each point by its distance from the plane times $O(\fe_0)$. Hence it multiplies the areas of the fronts by $e^{\pm\Const\fe_0}\fJ(z_0,-u_0)$, the last factor being the flight from $z_0$ back to $w_0'$.

Let $\mu^\perp$ be the density modulo the flow of $\mu^\flat_\ell$, and $y=\Phi_{t_w}w$. Following $x$ along $\fv_1\circ\cF_\flat$ and $\hat x$ along $\cF_\flat\circ\fv$, the density in the statement is
\[
\frac{\mu^\perp(x)}{\mu^\perp(\hat x)}\cdot\frac{\fJ(\hat z,-\hat u)\,\fJ(w,t_w)}{J(x)\,\fJ(z_1,-u_1)}=\frac{\mu^\perp(x)}{\mu^\perp(\hat x)}\cdot\frac{\fJ(\hat z,T)}{J(x)},\qquad T=-\hat u+t_w+u_1 ,
\]
up to a factor $e^{\pm\Const\fe/c}$ from the partner maps, since the gaps at $\hat x$ and at $\cF_\flat x$ are at most $\Const\fe/c$. The equality follows from the group property. Indeed, the flights to and from the section cancel, and $\fJ(\hat z,T)$, $J(x)$ are the factors of the flow on the fronts of $\bar\ell$ and $\ell$ between two points with the same positions.

It remains to estimate the two fractions. The first one is $e^{\pm\Const(1+\parc+Z)(\fe/c)^\gamma}$, since $\mu^\perp$ is log-H\"older. Let $z=\Phi_ux'$ and $\cF_\flat x=\Phi_tx$. By Lemma \ref{lem:jac-gap} and \eqref{eq:reg-gap}, $J(x)=e^{\pm\Const(\fh+\fe/c^2)}\fJ(z,t)$. Finally, $\hat z$ and $z$ lie on the orbits of $w$ and $x'$, which are within $\Const\fe/c$, at times that differ by at most $\Const\fe/c$, and $|T-t|\le\Const\fe/c^2$ by \eqref{eq:reg-gap}. Hence, by Lemmata \ref{lem:two-fronts} and \ref{sublem:tauYreg}, $\fJ(\hat z,T)=e^{\pm\Const((1+Z)(\fe/c)^\gamma+\fe/c^2)}\fJ(z,t)$, where $\fe/c^2$ comes from $\ln\cos\vf'$. Indeed $\cos\vf'$ differs by at most $\Const\fe/c$ between $w$ and $x'$: the normal at the collision point and $\cos\vf'$ are Lipschitz functions of the state after the collision, and $y$ is within $C_\flat\fe/c$ of $\cF_\flat x'$. 
\end{proof}

Lemma \ref{lem:mismatch} tells us how to carry a coupling through a collision. We give up three things: the points without a good partner, which may lose their partner; a proportion of the rest, to compensate the mismatch of the densities; and a small constant, because the partner of $\cF_\flat x$ is the image of the partner of a nearby point $\hat x$ (Lemma \ref{lem:mismatch}), where the fraction may be smaller than at $x$. Recall that $\beta=\gamma/(2+2\gamma)$.

\begin{definition}[Update]\label{def:update}
Let $\fq:\ell^\flat\to[0,1]$ be a H\"older function such that every point $x$ with $\fq(x)>0$ has a partner $\fv(x)\in\bar\ell^\flat$, with $\fe(x)\le\fe_*$ and $\fh(x)\le\fh_*$, where $C_\flat\fe_*^{1-3\beta}\le1$. Let $\cX$ be the set of the points $x$ with $\fq(x)>0$ that do not have a good partner (Definition \ref{def:good-partner}), with the constants $c=\fe_*^{\beta}$ and $\fe_*$ (if $\cX=\emptyset$, we set $\operatorname{dist}(x,\cX)=\infty$), and let
\[
\fd_*=2C_\flat(1+\parc+Z)\big(\fh_*+\fe_*^{2\beta}\big),\qquad\ve_{*}=\operatorname{Hol}(\fq)\big(C_\flat\fe_*^{1-\beta}\big)^\gamma .
\]
The \emph{update} of $\fq$ is the function $\fq_1$ on $\cF_\flat(\ell^\flat)$ given by
\[
\fq_1(\cF_\flat x)=e^{-\fd_*}\,\min\big\{1,\fe_*^{-2\beta}\operatorname{dist}(x,\cX)\big\}\,\max\{\fq(x)-\ve_{*},0\} .
\]
\end{definition}
The three factors correspond, from the left, to the second, the first and the third of the above losses. The next lemma says that the update gives a coupling after the collision.

\begin{lemma}\label{lem:update}
Every point $\cF_\flat x$ with $\fq_1(\cF_\flat x)>0$ has a partner $\fv_1(\cF_\flat x)$ in $\cF_\flat(\bar\ell^\flat)$, with gaps as in Lemma \ref{lem:one-collision}, and $\fv_1$ is injective on the set of these points. Moreover, we have that $(\fv_1)_*\big(\fq_1\,(\cF_\flat)_*\mu^\flat_\ell\big)\le(\cF_\flat)_*\,\fv_*\big(\fq\,\mu^\flat_\ell\big)$.
\end{lemma}
\begin{proof}
Let $\fq_1(\cF_\flat x)>0$. Then $x\notin\cX$ and $\fq(x)>\ve_*$, so $x$ has a good partner, with the constants $c=\fe_*^{\beta}$ and $\fe_*$, and Lemma \ref{lem:one-collision} gives the partner $y=\fv_1(\cF_\flat x)$ and the gaps.

We now show that $\fv_1$ is injective on $\{\fq_1>0\}$; for $\fv$ this is in Lemma \ref{lem:partner-map}. Let $\cF_\flat\tilde x$ be another point of this set with partner $y$. By Lemma \ref{lem:mismatch}, $\cF_\flat^{-1}y$ is the partner of a point within $C_\flat\fe_*^{1-\beta}$ of $x$, and of a point within $C_\flat\fe_*^{1-\beta}$ of $\tilde x$. These two points coincide, by the last claim of Lemma \ref{lem:partner-map} (at both of them $\fq>0$, by the definition of $\ve_*$, so $\fe\le\fe_*\le\eta_v$), so $\|x-\tilde x\|\le2C_\flat\fe_*^{1-\beta}$. Moreover, by the proof of Lemma \ref{lem:mismatch}, $\cF_\flat^{-1}y$ belongs to the discs of centres $\fv(x)$ and $\fv(\tilde x)$ of Definition \ref{def:good-partner}(b). Hence, if we lift $\ell$ and $\bar\ell$ to $\bR^3$, the next collisions of $x$ and $\tilde x$ are with the same ball. So \eqref{eq:flat-cone} and the bounds of Lemma \ref{sublem:tauYreg} hold for $\cF_\flat x$ and $\cF_\flat\tilde x$, with the same proofs. Since the gaps at these points and the flights from $y$ to their positions are at most $\Const\fe_*^{1-\beta}$, which is small for $C_\flat$ large, we conclude as at the end of the proof of Lemma \ref{lem:partner-map}. This uses that $\ell$ is one \matdesc{}, and the identity $y=\cF_\flat\fv(\hat x)$ below uses the uniqueness of the partner in the \matdesc{} $\bar\ell$.

By Lemma \ref{lem:mismatch}, $y=\cF_\flat\fv(\hat x)$ for a point $\hat x\in\ell^\flat$ with $\|\hat x-x\|\le C_\flat\fe_*^{1-\beta}$, hence $\fq(\hat x)\ge\fq(x)-\ve_*$. We compare the two measures of the statement with $(\cF_\flat\circ\fv)_*\mu^\flat_\ell$. The density of the first one at $y$ is $\fq_1(\cF_\flat x)$ times the density of Lemma \ref{lem:mismatch}. The latter is at most $e^{\fd_*}$, since $\fe_*^{1-2\beta}$ and $\fe_*^{\gamma(1-\beta)}$ are at most $\fe_*^{2\beta}$, as $\beta<\frac16$ and $\gamma(1-\beta)\ge2\beta$. So the density of the first measure is at most $\fq(x)-\ve_*\le\fq(\hat x)$, which is the density of the second one at $y$. Since the first measure vanishes outside the set of these points $y$, the inequality follows.
\end{proof}

To estimate the mass that the update gives up, we need to know that \amatdesc{} has little mass near the tangencies.

For an obstacle $O$ of $\bR^3$, of centre $c_O$, let $h_O$ be the function \eqref{eq:hdef} in coordinates centred at $O$, as in the proof of Lemma \ref{lem:sing}, and let $u_O(q,p)=-\langle q-c_O,p\rangle$ be the time at which the line of $(q,p)$ is closest to $c_O$.
\begin{lemma}\label{lem:tangency-mass}
There is $C_T$, depending only on the table and on the cone, such that, for $\delta$ small enough, for every \matdesc{} $\ell$ and every $s>0$, 
\begin{equation}\label{eq:tangency-mass}
\mu^\flat_\ell\big(\{x\in\ell^\flat:\operatorname{dist}(x,\fS_{-1})<s\}\big)\le C_T\,s\,\fP(\ell) .
\end{equation}
\end{lemma}
\begin{proof}
If $s\ge\delta$ the claim holds since $\mu^\flat_\ell(\ell^\flat)=1\le16\pi\delta\,\fP(\ell)$, by Lemma \ref{lem:iso-layer} with $\ve=\delta$. Let $s<\delta$.

We lift $\ell$ to $\bR^3$. We first show that the set of the $x\in\ell^\flat$ such that $|h_O(x)|\le s$ for some obstacle $O$ with $-\frac12s_\flat\le u_O(x)\le\tau_{\max}+\kappa^{-1}+2s_\flat$ has $\mu^\flat_\ell$-measure at most $\Const s\,\fP(\ell)$. There are boundedly many obstacles $O$ to consider, so we fix one, and a point $x_0$ of this set. Let $O_-$ be the obstacle of the last collision of $x_0$. We have $u_{O_-}(x_0)\le-s_\flat$, so $O\ne O_-$ and $x_0$ is at distance at least $3s_\flat$ from $O$, since two obstacles are at distance at least $4s_\flat$. As $|h_O(x_0)|\le\delta$, the line of $x_0$ passes within $\kappa^{-1}+\Const\delta$ of $c_O$; so $u_O(x_0)\ge3s_\flat-\Const\delta$, and $u_O\ge2s_\flat$ on $\ell^\flat$, for $\delta$ small. For a point $(q,p)$ of the leaf, which lies at a time $v\ge0$ after $\ell^\flat$, in coordinates centred at $O$, this gives $\langle q,p\rangle\le v-2s_\flat$, while $\|B_G\|\le(s_\flat+v)^{-1}$ by Lemma \ref{eq:bound}. Hence
\[
\langle q_\perp,(\Id-\langle q,p\rangle B_G)\,q_\perp\rangle\ge\const\|q_\perp\|^2
\]
(this replaces $\langle q,p\rangle\le0$). Moreover $|h_O|\le\Const\delta$ on $D$, by \eqref{eq:h-lip}. So the proof of Lemma \ref{lem:singularity} applies to $h_O$, and it gives that $\|\nabla h_O\|\ge\const$ on $D$, and that its level sets $\cS_b$ are almost parallel straight lines. As in the proof of Lemma \ref{lem:dir-projection}, $\fP(\cS_b)\le2\,\fP(\ell)$. Since $h_O$ does not change along the free flights, the coarea formula gives $\mu^\flat_\ell(\{|h_O|\le s\})=\mu_\ell(\{|h_O|\le s\})\le\Const s\,\fP(\ell)$.

To prove \eqref{eq:tangency-mass}, let $x\in\ell^\flat$ be at distance less than $s$ from $w\in\fS_{-1}$. The orbit of $w$ is tangent to an obstacle $O$ at a time in $[0,\tau_{\max}]$, so $h_O(w)=0$ and $0\le u_O(w)\le\tau_{\max}$. Since $h_O$ and $u_O$ are polynomials in the state, $|h_O(x)|\le\Const s$ and $|u_O(x)-u_O(w)|\le\Const\delta$. So \eqref{eq:tangency-mass} follows from the claim above, with $\Const s$ in place of $s$, if $\Const s<\delta$. Otherwise it follows as in the case $s\ge\delta$.
\end{proof}

We can now describe the mass lost in an update. It stays on the same \matdesc{}, its density is small away from the points without a good partner, and its total mass is controlled by the gaps.

\begin{lemma}\label{lem:loss}
There is $C_L$, depending only on the table, on the cone, on $Z$ and on $\parc$, such that the following holds. In the setting of Definition \ref{def:update}, the mass that $\ell$ loses in the update is $\fq_-\,\mu^\flat_\ell$, with $\fq_-=\fq-\fq_1\circ\cF_\flat$. We have $0\le\fq_-\le\fq$.
Moreover, there are sets $A\subset\ell^\flat$ and $V\subset\bar\ell^\flat$, which depend only on $\fe_*$ and on $\ell$, respectively $\bar\ell$, with
\[
\mu^\flat_\ell(A)\le C_L\,\fe_*^{2\beta}\,\fP(\ell),\qquad\mu^\flat_{\bar\ell}(V)\le C_L\,\fe_*^{2\beta}\,\fP(\bar\ell),
\]
such that, if every point $x$ with $\fq(x)>0$ is within $\fe_*^{2\beta}$ of its partner, then $\fq_-\le\fd_*\,\fq+\ve_*$ at the points $x$ with $\fq(x)>0$, $x\notin A$ and $\fv(x)\notin V$.
\end{lemma}
\begin{proof}
By definition, $0\le\fq_1\circ\cF_\flat\le\fq$. At distance at least $\fe_*^{2\beta}$ from $\cX$ the cutoff is $1$, so $\fq_1\circ\cF_\flat\ge e^{-\fd_*}(\fq-\ve_*)$ and $\fq_-\le\fd_*\,\fq+\ve_*$.

We now construct the sets $A$ and $V$. By the bound just proved, it suffices to consider the points $x$ with $\fq(x)>0$ at distance less than $\fe_*^{2\beta}$ from $\cX$. Let $x_0\in\cX$ with $\|x-x_0\|<\fe_*^{2\beta}$. Since $x_0$ does not have a good partner, one of the following holds.
\begin{enumerate}
\item[(i)] $x_0$ and $\fv(x_0)$ do not have their next collision with the same obstacle and with $\cos\vf\ge\fe_*^{\beta}$. Since they are within $\fe_*^{2\beta}$ of each other, Lemma \ref{lem:near-tangency} gives $\operatorname{dist}(x_0,\fS_{-1})<2C_h\fe_*^{2\beta}$.
\item[(ii)] $x_0$ is within $C_\flat^2\fe_*^{1-\beta}\le C_\flat\fe_*^{2\beta}$ of the boundary of $\ell^\flat$.
\item[(iii)] The disc of centre $\fv(x_0)$ and radius $C_\flat^2\fe_*^{1-\beta}\le C_\flat\fe_*^{2\beta}$ is not contained in $\bar\ell^\flat$, that is, $\fv(x_0)$ is within $C_\flat\fe_*^{2\beta}$ of the boundary of $\bar\ell^\flat$.
\item[(iv)] Some point of this disc has its next collision with an obstacle different from that of $x_0$, or has a tangent contact before it. This point is within $\Const C_\flat\fe_*^{2\beta}$ of $x_0$, so Lemma \ref{lem:near-tangency} gives $\operatorname{dist}(x_0,\fS_{-1})\le\Const C_\flat\fe_*^{2\beta}$.
\end{enumerate}
Let $A$ be the set of the points of $\ell^\flat$ within $\Const C_\flat\fe_*^{2\beta}$ of $\fS_{-1}$ or of the boundary of $\ell^\flat$, and $V$ the set of the points of $\bar\ell^\flat$ within $\Const C_\flat\fe_*^{2\beta}$ of the boundary of $\bar\ell^\flat$. In all the cases but (iii) $x\in A$. In case (iii) $\fv(x)\in V$, since $\fv(x)$ is within $3\fe_*^{2\beta}$ of $\fv(x_0)$. The bounds on the measures follow from Lemmata \ref{lem:iso-layer} (as in the proof of Proposition \ref{prop:first}) and \ref{lem:tangency-mass}.
\end{proof}

We now update  an initial coupling (Definition \ref{def:initial}) at every collision. Let $\ell,\bar\ell$ be \matdescs{}. For $k\ge0$ let $\mu_k=(\cF_\flat^k)_*\mu^\flat_\ell$ and $\bar\mu_k=(\cF_\flat^k)_*\mu^\flat_{\bar\ell}$. By Lemma \ref{lem:counts}, $\mu_k=\sum p_{\tilde\ell}\,\mu^\flat_{\tilde\ell}$, over the \matdescs{} $\tilde\ell$ of $\cF^k_{\flat,*}\{(1,\ell)\}$; we call the sets $\tilde\ell^\flat$ the \emph{pieces} of $\cF_\flat^k(\ell^\flat)$, and similarly for $\bar\ell$.

The next proposition is the main result of this section. It says that an initial coupling can be followed for all future times, that the distance between the partners decreases exponentially and that the mass lost at each collision is small and decreases exponentially as well.
\begin{proposition}[Persistence]\label{prop:persistence}
There is $\vartheta\in(0,1)$, depending only on $\gamma$, the table and the cone, and, for each $K_0\ge1$, there is $C_P\ge1$, which depends also on $\delta$, but not on $\eta$ and $\fe_*$, such that the following holds for $\eta$ and $\fe_*$ small enough, depending on $K_0$. Let $(\ell,\bar\ell,\fq_0)$ be an initial coupling with constants $K_0,\eta,\fe_*$, with partner map $\fv$, and let $m_0=\int\fq_0\,d\mu^\flat_\ell$. For every $k\ge0$ there are functions $\fq_k$ on $\cF_\flat^k(\ell^\flat)$ and $\bar\fq_k$ on $\cF_\flat^k(\bar\ell^\flat)$, and a map $\fv_k$ with $(\fv_k)_*(\fq_k\,\mu_k)=\bar\fq_k\,\bar\mu_k$, where $\fv_0=\fv$, with the following properties. First, the partners are close:
\begin{equation}\label{eq:pers-close}
\|\fv_k(x)-x\|\le\vartheta^k\qquad\text{for every $x$ with }\fq_k(x)>0 .
\end{equation}
Second, the coupled mass does not increase:
\begin{equation}\label{eq:pers-monotone}
\fq_{k+1}\le\fq_k\circ\cF_\flat^{-1},\qquad\bar\fq_{k+1}\,\bar\mu_{k+1}\le(\cF_\flat)_*(\bar\fq_k\,\bar\mu_k),
\end{equation}
and, if $k\ge1$, $\bar\fq_{k+1}\le\bar\fq_k\circ\cF_\flat^{-1}$. Third, the densities are regular:
\begin{equation}\label{eq:pers-reg}
\fq_k,\bar\fq_k\le C_P\,m_0,\qquad\operatorname{Hol}(\fq_k)\le C_P\,\fe_*^{-\beta}\vartheta^{-k}\,m_0\quad\text{on each piece},
\end{equation}
and, if $k\ge1$, the same bound holds for $\operatorname{Hol}(\bar\fq_k)$. Finally, with $m_k=\int\fq_k\,d\mu_k$,
\begin{equation}\label{eq:pers-mass}
m_k-m_{k+1}\le C_P\,\vartheta^k\,(\eta+\fe_*^{\beta})\,m_0 .
\end{equation}
\end{proposition}

In the rest of this section we prove Proposition \ref{prop:persistence}. The proof has three parts. First we construct the coupled parts by induction on $k$, and we show that they are regular on the side of $\ell$ (Lemma \ref{lem:pers-couples}). Then we show that they are regular also on the side of $\bar\ell$ (Lemma \ref{lem:pers-second}). Finally we estimate the mass that we lose. From now on $(\ell,\bar\ell,\fq_0)$ is an initial coupling with constants $K_0,\eta,\fe_*$, as in the proposition, and $\eta$, $\fe_*$ are small, depending on $K_0$.

Let $\lambda_\circ=\frac12(1+\lambda)$, with $\lambda$ as in \eqref{eq:lambda}, $a=\gamma(1-3\beta)$, $\vartheta=\lambda_\circ^a$ and, for $k\ge0$,
\[
\fe_k=\lambda_\circ^k\,\fe_*,\qquad\fh_k=\vartheta^k\big(\eta+C_H\fe_*^a\big),\qquad C_H=\frac{C_\flat(1+Z)}{\vartheta-\lambda} .
\]
Since $\gamma<\frac12$, we have $\beta\le a\le2\beta$ and $2\beta\gamma\le\min\{a,\beta\}$. Hence
\begin{equation}\label{eq:pers-powers}
\fe_k^{\,2\beta}\le\vartheta^k\fe_*^{\beta},\qquad\fe_k^{\,a}\le\vartheta^k\fe_*^{\beta},\qquad\fe_k^{-2\beta\gamma}\le\fe_*^{-\beta}\vartheta^{-k} .
\end{equation}
Let $r_k=\fe_k^{2\beta}$. We use two facts about the pieces. First, if $w,\tilde w$ belong to one piece of $\cF_\flat^k(\ell^\flat)$ and $j\le k$, then $\cF_\flat^{-j}w$ and $\cF_\flat^{-j}\tilde w$ belong to one piece of $\cF_\flat^{k-j}(\ell^\flat)$, and
\begin{equation}\label{eq:pers-back}
\|\cF_\flat^{-j}w-\cF_\flat^{-j}\tilde w\|\le\Const\nu_*^{\,j}\,\|w-\tilde w\| .
\end{equation}
Indeed, the chart of \amatdesc{} is bi-Lipschitz onto its piece (see after Definition \ref{def:matdesc}), going back one step the distances of the positions are multiplied by at most $\nu_*$ (Lemma \ref{lem:separation}), and a collision takes at least one step. Second, the points at distance less than $d$ from the boundary of their piece have $\mu_k$-measure at most $C_1d\,\fP_k$, where $\fP_k=\sum p_{\tilde\ell}\,\fP(\tilde\ell)$ over the pieces of $\cF_\flat^k(\ell^\flat)$ (as in the proof of Proposition \ref{prop:first}), and $\fP_k\le((1+\Lambda)K_0+C_0)\delta^{-1}$ by \eqref{eq:W-counts} and Definition \ref{def:initial}(i). Both facts hold also for $\bar\ell$, with $\bar \fP_k$.

A point has at most one partner in \amatdesc{} (remark after Definition \ref{def:partners}), but $\cF_\flat^k(\bar\ell^\flat)$ is made of many \matdescs{}. So we keep track of the piece that contains the partner. Let $P_i$ be the pieces of $\cF_\flat^k(\ell^\flat)$, with \matdescs{} $\ell_i$ and weights $p_i$, and $\bar P_j$, $\bar\ell_j$, $\bar p_j$ those of $\cF_\flat^k(\bar\ell^\flat)$. We construct by induction on $k$ functions $\fq_{ij}\ge0$ on $P_i$ such that:
\begin{enumerate}
\item[(A)] if $\fq_{ij}(x)>0$, then $x$ has a partner $\fv_{ij}(x)\in \bar P_j$, within $r_k$ of $x$, with $\fe(x)\le\fe_k$ and $\fh(x)\le\fh_k$;
\item[(B)] for each $i$ the sets $\{\fq_{ij}>0\}$ are disjoint; if $\fv_{ij}(x)=\fv_{i'j}(\tilde x)$, with $\fq_{ij}(x)>0$ and $\fq_{i'j}(\tilde x)>0$, then $i=i'$ and $x=\tilde x$;
\item[(C)] $\fq_{ij}\le K_0m_0$ and $\operatorname{Hol}(\fq_{ij})\le C_2\,\fe_k^{-2\beta\gamma}\,m_0$ on $P_i$, where $C_2=\Const K_0$;
\item[(D)] for each $j$, $\sum_ip_i\,(\fv_{ij})_*\big(\fq_{ij}\,\mu^\flat_{\ell_i}\big)\le K_0^2m_0\;\bar p_j\,\mu^\flat_{\bar\ell_j}$.
\end{enumerate}
For $k=0$ there is one couple, with $\fq_0$ and $\fv$.

Given the functions of  level $k$, with the properties (A)--(D), we construct those of the next level as follows. Let $\hat\fq_{ij}$, on $\cF_\flat(P_i)$, be the update of $\fq_{ij}$ (Definition \ref{def:update}), for the \matdescs{} $\ell_i$ and $\bar\ell_j$, with $\fe_k$ and $\fh_k$, and with the bound in (C) in place of $\operatorname{Hol}(\fq)$, which can be replaced by any larger number in Lemmata \ref{lem:update} and \ref{lem:loss}. So $\fd_*=:\fd_k$ and $\ve_*$ are the same for all the couples. Let $\hat\fv_{ij}$ be the partner map of Lemma \ref{lem:update}, with values in $\cF_\flat(\bar P_j)$. For the pieces $P_U\subset\cF_\flat(P_i)$ and $\bar P_{\bar U}\subset\cF_\flat(\bar P_j)$ of the next level let
\[
\psi_U=\min\{1,r_{k+1}^{-1}\operatorname{dist}(\cdot,\partial P_U)\},\qquad\bar\psi_{\bar U}=\min\{1,r_{k+1}^{-1}\operatorname{dist}(\cdot,\partial \bar P_{\bar U})\},
\]
and, for $w\in P_U$,
\[
\fq_{U\bar U}(w)=\psi_U(w)\,\bar\psi_{\bar U}(\hat\fv_{ij}(w))\,\hat\fq_{ij}(w)\qquad\text{if }\hat\fq_{ij}(w)>0\text{ and }\hat\fv_{ij}(w)\in \bar P_{\bar U},
\]
while $\fq_{U\bar U}(w)=0$ otherwise; the partner map is $\fv_{U\bar U}=\hat\fv_{ij}$. The two cutoffs keep the coupled mass away from the boundaries of the pieces, on both sides.

\begin{lemma}\label{lem:pers-couples}
If $\eta$ and $\fe_*$ are small enough, depending on $K_0$, the functions $\fq_{ij}$ have the properties (A)--(D), for every $k\ge0$. Moreover, if $\fq_{U\bar U}(\cF_\flat x)>0$, with $x\in P_i$ and $\bar P_{\bar U}\subset\cF_\flat(\bar P_j)$, and if $y=\fv_{U\bar U}(\cF_\flat x)$, then there is a point $\hat x\in P_i$ such that
\begin{equation}\label{eq:pers-hat}
\cF_\flat^{-1}y=\fv_{ij}(\hat x),\qquad\fq_{ij}(\hat x)>0 .
\end{equation}
Finally, for every piece $\bar P_{\bar U}\subset\cF_\flat(\bar P_j)$,
\begin{equation}\label{eq:pers-side}
\sum_i\sum_{P_U\subset\cF_\flat(P_i)}p_U\,(\hat\fv_{ij})_*(\hat\fq_{ij}\,\mu^\flat_{\ell_U})\big|_{\bar P_{\bar U}}
\le(\cF_\flat)_*\sum_ip_i\,(\fv_{ij})_*(\fq_{ij}\,\mu^\flat_{\ell_i})\Big|_{\bar P_{\bar U}} .
\end{equation}
\end{lemma}
\begin{proof}
We argue by induction on $k$. For $k=0$, (A), (C) and (D) follow from Definition \ref{def:initial}(ii), (iii) and $\fh\le\eta$, and (B) holds by Lemma \ref{lem:partner-map}, for $\fe_*\le\eta_v$. Assume now that (A)--(D) hold at  level $k$.

We first prove (A) at  level $k+1$. By Lemma \ref{lem:one-collision} with $c=\fe_k^\beta$, since $\beta(1+\gamma)=\gamma/2$, the gaps of the partner $\fv_{U\bar U}(w)=\hat\fv_{ij}(w)$ at $w$ satisfy
\[
\fe(w)\le\fe_k\Big(\lambda+C_\flat\big[\fh_k+Z\fe_k^{\gamma/2}+\fe_k^{1-3\beta}\big]\Big)\le\fe_{k+1},\qquad\fh(w)\le\lambda\,\fh_k+C_\flat(1+Z)\,\fe_k^{\,a}\le\fh_{k+1},
\]
for $\eta$ and $\fe_*$ small. By the same lemma, the partner is within $\Const\fe_k^{1-\beta}\le r_{k+1}$ of the point.

We will also need the following uniqueness after the collision. Let $w\in\cF_\flat(P_i)$ have the partners $y,\tilde y\in\cF_\flat(\bar P_j)$, and let their last collisions, for the leaf of $\bar\ell_j$ lifted to $\bR^3$, be with the same ball $O$. Then $y=\tilde y$. Indeed, by \eqref{eq:tauO} the times of these collisions, for the two points of the leaf of $\bar\ell_j$, differ by at most $\Const\delta^{\frac12}$. So, for $\delta$ small, there is a time after both and before the next ones, and \eqref{eq:m-identity} gives \eqref{eq:flat-cone} for $y$ and $\tilde y$, with the same proof. So $y=\tilde y$, as we saw after Definition \ref{def:partners}.

We turn to \eqref{eq:pers-hat}. By Lemma \ref{lem:mismatch}, for the \matdescs{} $\ell_i$ and $\bar\ell_j$, the point $\cF_\flat^{-1}y$ of $\bar P_j$ is the partner of a point $\hat x\in P_i$ with $\|\hat x-x\|\le C_\flat\fe_k^{1-\beta}$. By (C) and Definition \ref{def:update}, $\fq_{ij}(\hat x)\ge\fq_{ij}(x)-\ve_*>0$. Since the partner in $\bar P_j$ is unique, \eqref{eq:pers-hat} follows.

We now prove (B). Let $\fq_{U\bar U_1}(w)>0$ and $\fq_{U\bar U_2}(w)>0$, with $\bar P_{\bar U_1}\subset\cF_\flat(\bar P_j)$ and $\bar P_{\bar U_2}\subset\cF_\flat(\bar P_{j'})$. Then $\fq_{ij}$ and $\fq_{ij'}$ are positive at $\cF_\flat^{-1}w$, so $j=j'$ by (B), and $\hat\fv_{ij}(w)$ belongs to both pieces, which are disjoint unless $\bar U_1=\bar U_2$.

Let now $\fv_{U_1\bar U}(\cF_\flat x)=\fv_{U_2\bar U}(\cF_\flat\tilde x)=y$, with $x\in P_{i_1}$, $\tilde x\in P_{i_2}$, $\bar P_{\bar U}\subset\cF_\flat(\bar P_j)$, $\fq_{U_1\bar U}(\cF_\flat x)>0$ and $\fq_{U_2\bar U}(\cF_\flat\tilde x)>0$. By \eqref{eq:pers-hat}, $\cF_\flat^{-1}y$ is the image under $\fv_{i_1j}$ of a point of $P_{i_1}$ where $\fq_{i_1j}>0$, and the image under $\fv_{i_2j}$ of a point of $P_{i_2}$ where $\fq_{i_2j}>0$. By (B), $i_1=i_2$. So $x$ and $\tilde x$ are in the same piece, and $\cF_\flat x=\cF_\flat\tilde x$ by the injectivity in Lemma \ref{lem:update}; since the pieces are disjoint, $U_1=U_2$.

Next we prove (C). The first bound is clear. For the second one we first show that $\bar\psi_{\bar U}\circ\hat\fv_{ij}$ acts as one more cutoff: for $w,\tilde w\in P_U$ with $\fq_{U\bar U}(w)\ge\fq_{U\bar U}(\tilde w)$, and $d=\|w-\tilde w\|$,
\begin{equation}\label{eq:pers-cutoff}
\fq_{U\bar U}(w)-\fq_{U\bar U}(\tilde w)\le\big|(\psi_U\hat\fq_{ij})(w)-(\psi_U\hat\fq_{ij})(\tilde w)\big|+\Const K_0m_0\,(r_{k+1}^{-1}d)^\gamma .
\end{equation}
We may assume that $\fq_{U\bar U}(w)>0$ and $C''d\le r_{k+1}$, with $C''$ a large constant, since $\fq_{U\bar U}\le K_0m_0$. Let $y=\hat\fv_{ij}(w)$, let $b$ be the distance of $y$ from $\partial \bar P_{\bar U}$, and let $C'$ be a large constant. If $b\le C'd$, then $\bar\psi_{\bar U}(y)\le C'r_{k+1}^{-1}d$, and \eqref{eq:pers-cutoff} holds. If $b>C'd$, the points of $\bar P_{\bar U}$ near $y$ fill the front up to distance $b/\Const$. Hence the position of $\tilde w$ is on the orbit of a point $\tilde y\in \bar P_{\bar U}$ with $\|\tilde y-y\|\le\Const d$, as for the point $\hat x$ in the proof of Lemma \ref{lem:mismatch}, and $\tilde y$ is a partner of $\tilde w$, since $|u|\le r_{k+1}$ at $w$. If $\hat\fq_{ij}(\tilde w)>0$, then $\hat\fv_{ij}(\tilde w)=\tilde y$ by the uniqueness after the collision, which applies. To see this, we lift the leaves of $\ell_i$ and $\bar\ell_j$ so that the partners are close; then the points of one piece have their last collision with the same ball, and so do a point and its partner, by Definition \ref{def:good-partner}(a) and \eqref{eq:reg-gap}. So the two values of $\bar\psi_{\bar U}$ differ by at most $\Const r_{k+1}^{-1}d$, and \eqref{eq:pers-cutoff} follows. If $\hat\fq_{ij}(\tilde w)=0$, the left hand side of \eqref{eq:pers-cutoff} is at most $(\psi_U\hat\fq_{ij})(w)$ and $(\psi_U\hat\fq_{ij})(\tilde w)=0$.

Let $x=\cF_\flat^{-1}w$ and $\tilde x=\cF_\flat^{-1}\tilde w$. By Definition \ref{def:update}, $\hat\fq_{ij}(w)$ is obtained from $\fq_{ij}(x)$ by subtracting a constant, taking the positive part, and multiplying by a constant at most one and by a cutoff with values in $[0,1]$ and Lipschitz constant $r_k^{-1}$; $\psi_U$ has Lipschitz constant $r_{k+1}^{-1}$. A function with values in $[0,1]$ and Lipschitz constant $L$ is $\gamma$-H\"older with constant $L^\gamma$. Hence, by \eqref{eq:pers-cutoff},
\[
\begin{split}
|\fq_{U\bar U}(w)-\fq_{U\bar U}(\tilde w)|\le\ &|\fq_{ij}(x)-\fq_{ij}(\tilde x)|\\
&+\Const K_0m_0\big(r_k^{-\gamma}\|x-\tilde x\|^\gamma+r_{k+1}^{-\gamma}\|w-\tilde w\|^\gamma\big).
\end{split}
\]
The piece $P_U$ determines $P_i$, and $\bar P_{\bar U}$ determines $\bar P_j$. So we can sum over the levels, up to  level $0$, where $\operatorname{Hol}(\fq_0)\le\fe_*^{-2\beta\gamma}K_0m_0$ by Definition \ref{def:initial}(ii). Since $r_j\ge r_k$ for $j\le k$, and by \eqref{eq:pers-back}, the sum is geometric and gives (C), where $C_2$ does not depend on $k$.

Finally we prove (D) and \eqref{eq:pers-side}. Let $\bar P_{\bar U}\subset\cF_\flat(\bar P_j)$. By Lemma \ref{lem:counts}, $\sum_Up_U\,\mu^\flat_{\ell_U}=p_i\,(\cF_\flat)_*\mu^\flat_{\ell_i}$ over the pieces $P_U$ of $\cF_\flat(P_i)$, and the same holds for $\bar\ell_j$. So Lemma \ref{lem:update}, for each $i$, gives \eqref{eq:pers-side}. By (D) at  level $k$, the right hand side of \eqref{eq:pers-side} is at most $K_0^2m_0\,\bar p_{\bar U}\,\mu^\flat_{\bar\ell_{\bar U}}$. Since $\fq_{U\bar U}\le\hat\fq_{ij}$, this proves (D) at  level $k+1$.
\end{proof}

The functions of Proposition \ref{prop:persistence} are $\fq_k=\sum_j\fq_{ij}$ on $P_i$, $\fv_k=\fv_{ij}$ on $\{\fq_{ij}>0\}$, and, on $\bar P_j$, the density $\bar\fq_k$ of the left hand side of (D) with respect to $\bar p_j\,\mu^\flat_{\bar\ell_j}$. By (B) at each point at most one term of the sum is not zero, so $\fv_k$ is well defined and (C) holds for $\fq_k$.
It remains to prove that $\bar\fq_k$ is regular. This is less immediate, because $\bar\fq_k$ is the density of an image measure, and we have to control how the partner map changes the areas.

\begin{lemma}\label{lem:pers-second}
If $\eta$ and $\fe_*$ are small enough, depending on $K_0$, then, for every $k\ge1$,
\[
\operatorname{Hol}(\bar\fq_k)\le C_P\,\fe_k^{-2\beta\gamma}\,m_0\qquad\text{on each piece of }\cF_\flat^k(\bar\ell^\flat),
\]
where $C_P$ depends on $K_0$ and $\delta$, but not on $\eta$, $\fe_*$ and $k$. The same holds for $k=0$ if $\fq_0$ vanishes at the points at distance less than $\fe_*^{2\beta}$ from the boundary of $\ell^\flat$.
\end{lemma}
\begin{proof}
The idea is to write $\bar\fq_k$ as $\fq_k$ times a regular function $g_k$. For a point $w$ of a piece of $\cF_\flat^k(\ell^\flat)$ let $\mu^\perp(w)$ be the density of $\mu_k$ modulo the flow, as in the proof of Lemma \ref{lem:mismatch}, that is, the density with respect to the area of the wave front at $w$. On each piece $\ln\mu^\perp$ is $\gamma$-H\"older, with constant $\Const(1+\parc+Z)$, because so are the logarithm of the density of a standard pair and its curvature. Let $\bar\mu^\perp$ be the same for $\bar\mu_k$.

Let $P=P_i$ and $\bar P=\bar P_j$, let $\fq_{ij}(x)>0$ and $y=\fv_{ij}(x)$; let $p,p'$ be their momenta, so that $z=\Phi_uy$ has the position $q$ of $x$ and the momentum $p'$. Let $S$ be the surface of the positions of the points of $P$, and $\nu$ its unit normal at $q$. A small part of $S$ around $q$, of area $\sigma$, is crossed by the orbits of the points of $P$ whose position is there, and by the orbits of their partners. Up to $o(\sigma)$, the measures of these two sets of points are $\mu^\perp(x)\langle p,\nu\rangle\sigma$ and $\bar\mu^\perp(z)\langle p',\nu\rangle\sigma$. Let
\begin{equation}\label{eq:pers-g}
g_k(y)=\frac{\mu^\perp(x)\,\langle p,\nu\rangle}{\bar\mu^\perp(z)\,\langle p',\nu\rangle} .
\end{equation}
By (B), $x$ is the only point with $\fq_k(x)>0$ and $\fv_k(x)=y$, and $\fv_k=\fv_{ij}$ near $x$. Hence
\begin{equation}\label{eq:pers-qg}
\bar\fq_k(y)=\fq_k(x)\,g_k(y)\qquad\text{if }\fq_k(x)>0\text{ and }y=\fv_k(x),
\end{equation}
and $\bar\fq_k=0$ at the other points. From now on $\bar\fq_k$ is the function given by these formulas at every point.

We compute $\nu$. Let $n$ be the normal at the last collision of $x$, $\cos\vf=\langle p,n\rangle$ and $\eta_+=n-\cos\vf\,p$. If the point moves on $P$, its position moves by $\bdelta w+\zeta p$, with $\bdelta w\perp p$, its momentum by $B\bdelta w$, with $B=B_\ell(x)$, and the point of the collision, a time $s_\flat$ before, by $(\Id-s_\flat B)\bdelta w+\zeta p$. This vector is orthogonal to $n$, so $\zeta=-\langle\ft,\bdelta w\rangle$ with
\[
\cos\vf\;\ft=(\Id-s_\flat B)\,\eta_+ .
\]
Thus the tangent vectors of $S$ at $q$ are the vectors $\bdelta w-\langle\ft,\bdelta w\rangle\,p$; that is, $\nu$ is parallel to $p+\ft$, and $\ft\perp p$. Moreover $\bar\mu^\perp(z)=\bar\mu^\perp(y)/\bar\fJ(y,u)$, where $\bar\fJ(y,u)=\det(\Id+uB_{\bar\ell}(y))$ is the factor by which the flight from $y$ to $z$ multiplies the areas of the front. Hence \eqref{eq:pers-g} reads
\begin{equation}\label{eq:pers-g2}
g_k(y)=\frac{\mu^\perp(x)}{\bar\mu^\perp(y)}\cdot\frac{\bar\fJ(y,u)}{\langle p,p'\rangle+\langle p'-p,\ft\rangle} .
\end{equation}

We need two properties of $g_k$. First, $g_k\le2K_0$ on $\fv_k(\{\fq_k>0\})$. Indeed $g_0\le K_0$ by Definition \ref{def:initial}(iii). If $\fq_{U\bar U}(\cF_\flat x)>0$ and $y=\fv_{U\bar U}(\cF_\flat x)$, then $y=\cF_\flat\fv_{ij}(\hat x)$ with $\fq_{ij}(\hat x)>0$, by \eqref{eq:pers-hat}, and Lemma \ref{lem:mismatch}, for the \matdescs{} $\ell_i$ and $\bar\ell_j$, gives $g_{k+1}(y)\le e^{\fd_k}g_k(\fv_{ij}(\hat x))$; and $\sum_k\fd_k\le\ln2$ for $\eta$ and $\fe_*$ small. Second, if $\fq_{ij}(x),\fq_{ij}(\tilde x)>0$, $y=\fv_{ij}(x)$, $\tilde y=\fv_{ij}(\tilde x)$ and $\|x-\tilde x\|\le\Const\|y-\tilde y\|\le1$, then
\begin{equation}\label{eq:pers-logg}
|\ln g_k(y)-\ln g_k(\tilde y)|\le C_g\,\|y-\tilde y\|^\gamma,\qquad C_g=\Const(1+\parc+Z).
\end{equation}
Indeed, let $d=\|y-\tilde y\|$ and let $\tilde p,\tilde p',\tilde\ft,\tilde\vf$ be the quantities above at $\tilde x$. On a piece $\ln\mu^\perp$, $\ln\bar\mu^\perp$, $B_\ell$ and $B_{\bar\ell}$ are $\gamma$-H\"older, with constant $\Const(1+\parc+Z)$, while the momenta, $n$, $\cos\vf$, $\eta_+$ are Lipschitz, and $|u-\tilde u|\le\Const d$, since the positions of $x$, $\tilde x$ are reached by the orbits of $y$, $\tilde y$ at these times. So only the term with $\ft$ in \eqref{eq:pers-g2} needs care, since $\cos\vf$ can be small. Let $\Theta_0$ and $\Theta$ be as in \eqref{eq:Theta}, with $s=s_\flat$, for the last collision of $x$. Then $B=\bU_{s_\flat}(\Theta)$, so $\Id-s_\flat B=(\Id+s_\flat\Theta)^{-1}$ and, as in the proof of \eqref{eq:key-eta},
\[
\ft=\frac{v}{\cos\vf+2\kappa s_\flat\langle\eta_+,v\rangle},\qquad v=(\Id+s_\flat\Theta_0)^{-1}\eta_+,
\]
where the denominator is larger than a constant. Hence $\|\ft\|\le\Const$. Moreover $\Theta_0$ is $\gamma$-H\"older, with constant $\Const(1+Z)$, as in the proof of Lemma \ref{lem:graph_regularity}, so $\|\ft-\tilde\ft\|\le\Const(1+Z)\,d^\gamma$. Since the momenta are Lipschitz, the same bound holds for $|\langle p'-p,\ft\rangle-\langle\tilde p'-\tilde p,\tilde\ft\rangle|$.
Finally, in \eqref{eq:pers-g2} the denominator is at least $\frac12$, since $|\langle p'-p,\ft\rangle|\le\Const\fe_k$, and $\Id+uB_{\bar\ell}\ge\frac12\Id$, since $|u|\le s_\flat/2$ and $\|B_{\bar\ell}\|\le s_\flat^{-1}$.

We can now bound $\operatorname{Hol}(\bar\fq_k)$. Let $y,\tilde y$ be two points of a piece $\bar P=\bar P_j$ of $\cF_\flat^k(\bar\ell^\flat)$, with $\bar\fq_k(y)\ge\bar\fq_k(\tilde y)$ and $\bar\fq_k(y)>0$, and let $d=\|y-\tilde y\|$. Then $y=\fv_{ij}(x)$ with $\fq_{ij}(x)>0$, for one $i$. Let $P=P_i$ and let $b$ be the distance of $x$ from the boundary of $P$. Since $\fq_{ij}$ contains the cutoff of $P$ if $k\ge1$, and by assumption if $k=0$,
\begin{equation}\label{eq:pers-edge}
\fq_{ij}(x)\le K_0m_0\,\big(\fe_k^{-2\beta}\,b\big)^\gamma .
\end{equation}
Let $C_3$ be a large constant. We may assume $C_4d\le\fe_k^{2\beta}$, with $C_4$ large, since otherwise $|\bar\fq_k(y)-\bar\fq_k(\tilde y)|\le K_0^2m_0\le K_0^2m_0\,(C_4\fe_k^{-2\beta}d)^\gamma$. There are two cases.

If $b\le C_3d$, then \eqref{eq:pers-edge}, \eqref{eq:pers-qg} and $g_k\le2K_0$ give
\[
|\bar\fq_k(y)-\bar\fq_k(\tilde y)|\le\bar\fq_k(y)\le2K_0^2m_0\,\big(C_3\,\fe_k^{-2\beta}d\big)^\gamma .
\]

If $b>C_3d$, the orbit of $\tilde y$ passes within $2d$ of the position of $x$, while the positions of the points of $P$ fill $S$ up to distance $b/\Const$ from that position. Hence, for $C_3$ large, the orbit of $\tilde y$ crosses $S$ at the position of a point $\tilde x\in P$ with $\|\tilde x-x\|\le\Const d$, as for the point $\hat x$ in the proof of Lemma \ref{lem:mismatch} ($S$ is a Lipschitz graph over $p^\perp$, by Lemma \ref{sublem:tauYreg}), at a time $\tilde u$ with $|\tilde u|\le|u|+\Const d\le s_\flat/2$, since $|u|\le\|x-y\|\le\fe_k^{2\beta}$. So $\tilde y$ is the partner of $\tilde x$ in $\bar P_j$. If $\fq_{ij}(\tilde x)=0$, then, by \eqref{eq:pers-qg}, (C) and $g_k\le2K_0$,
\[
|\bar\fq_k(y)-\bar\fq_k(\tilde y)|\le\bar\fq_k(y)=g_k(y)\,|\fq_{ij}(x)-\fq_{ij}(\tilde x)|\le2K_0C_2\,\fe_k^{-2\beta\gamma}\,m_0\,(\Const d)^\gamma .
\]
If $\fq_{ij}(\tilde x)>0$, then $\fv_{ij}(\tilde x)=\tilde y$, so $\bar\fq_k(\tilde y)=\fq_{ij}(\tilde x)\,g_k(\tilde y)$ by \eqref{eq:pers-qg}, and, by (C), \eqref{eq:pers-logg} and the bounds on $\fq_{ij}$ and $g_k$,
\[
\begin{split}
|\bar\fq_k(y)-\bar\fq_k(\tilde y)|&\le g_k(y)\,|\fq_{ij}(x)-\fq_{ij}(\tilde x)|+\fq_{ij}(\tilde x)\,|g_k(y)-g_k(\tilde y)|\\
&\le\Const K_0\big(C_2\,\fe_k^{-2\beta\gamma}+K_0\,C_ge^{C_g}\big)\,m_0\,d^\gamma .
\end{split}
\]
In all cases $|\bar\fq_k(y)-\bar\fq_k(\tilde y)|\le C_P\,\fe_k^{-2\beta\gamma}\,m_0\,d^\gamma$, for a constant $C_P$ that does not depend on $\eta$, $\fe_*$ and $k$.
\end{proof}

\begin{proof}[Proof of Proposition \ref{prop:persistence}]
By (A) and \eqref{eq:pers-powers} we have \eqref{eq:pers-close}. The bounds \eqref{eq:pers-reg} follow from (C) and (D), and the one on $\operatorname{Hol}(\bar\fq_k)$, $k\ge1$, from Lemma \ref{lem:pers-second}, always by \eqref{eq:pers-powers}.

We now prove \eqref{eq:pers-monotone}. By the definition of $\bar\fq_k$, the right hand side of \eqref{eq:pers-side} is $(\bar\fq_k\circ\cF_\flat^{-1})\,\bar p_{\bar U}\,\mu^\flat_{\bar\ell_{\bar U}}$. Since $\fq_{U\bar U}\le\hat\fq_{ij}$, summing over $j$ and $\bar U$ we obtain the inequality between the measures in \eqref{eq:pers-monotone}, that is, $\bar\fq_{k+1}\le\bar\fq_k\circ\cF_\flat^{-1}$ almost everywhere; for $k\ge1$ the two functions are continuous on the pieces, by Lemma \ref{lem:pers-second}, and the inequality holds everywhere. Finally, $\fq_{U\bar U}(w)\le\fq_{ij}(\cF_\flat^{-1}w)$ gives $\fq_{k+1}\le\fq_k\circ\cF_\flat^{-1}$.

We turn to \eqref{eq:pers-mass}. The mass $m_k-m_{k+1}$ is lost in the updates or removed by the cutoffs. For the updates we use Lemma \ref{lem:loss} for each couple, with sets $A_i\subset P_i$, which do not depend on $j$, and $V_j\subset \bar P_j$, which do not depend on $i$. By (B), (C) and (D) their loss is at most
\[
\begin{split}
\sum_{ij}p_i\int\big(\fd_k\,\fq_{ij}&+\ve_*\Id_{\{\fq_{ij}>0\}}\big)\,d\mu^\flat_{\ell_i}+\sum_{ij}p_i\int_{A_i}\fq_{ij}\,d\mu^\flat_{\ell_i}+\sum_{ij}p_i\,(\fv_{ij})_*(\fq_{ij}\,\mu^\flat_{\ell_i})(V_j)\\
&\le\fd_k\,m_0+\ve_*+K_0m_0\sum_ip_i\,\mu^\flat_{\ell_i}(A_i)+K_0^2m_0\sum_j\bar p_j\,\mu^\flat_{\bar\ell_j}(V_j)\\
&\le\fd_k\,m_0+\ve_*+C_L\,r_k\,K_0^2m_0\,(\fP_k+\bar \fP_k).
\end{split}
\]
The cutoff $\psi_U$ removes at most $K_0m_0$ times the measure of the points within $r_{k+1}$ of the boundary of their piece. By \eqref{eq:pers-side} and the bound in (D), $\bar\psi_{\bar U}$ removes at most $K_0^2m_0$ times the same measure on the side of $\bar\ell$; moreover the points whose partner is in no piece have measure zero, since the pieces cover $\cF_\flat(\bar P_j)$ up to a set of measure zero. Hence
\[
m_k-m_{k+1}\le\fd_k\,m_0+\ve_*+\Const K_0^2m_0\big[r_k(\fP_k+\bar \fP_k)+r_{k+1}(\fP_{k+1}+\bar \fP_{k+1})\big].
\]
Here $\fd_k\le\Const\big(\fh_k+\fe_k^{2\beta}\big)$, with $\Const$ depending also on $Z$ and $\parc$, and $\ve_*\le\Const C_2\,\fe_k^{\,a}\,m_0$, since $\gamma(1-\beta)-2\beta\gamma=a$. By the bounds on $\fP_k$, $\bar \fP_k$ and by \eqref{eq:pers-powers}, this gives \eqref{eq:pers-mass}. This concludes the proof of the proposition.
\end{proof}

\section{Exponential mixing}\label{sec:decay}
In this section we prove Theorem \ref{thm:decay}. The idea is the following. Given two standard families, we wait until a fixed fraction of their mass can be coupled, by Proposition \ref{prop:first}. By Proposition \ref{prop:persistence}, most of this mass remains coupled for all future times, while the mass that leaves the coupling, after some time, can be coupled again. We repeat this procedure, and we show that the mass that is not coupled decreases exponentially. To keep track of the time that a measure needs before it can be coupled, we introduce the following classes.

We assume $B\ge2C_0$, $Z\ge2s_\flat^{-1}$ and $\parc\ge2\parc_\flat$, with $C_0$ as in Lemma \ref{lem:counts} and $\parc_\flat$ as in Proposition \ref{prop:children-densities}. We measure time in units of $N_c$ collisions, where $N_c\ge k_0$ is fixed below. \Matdescs{}, families of \matdescs{} and their pieces are as in Section \ref{sec:coupling-tools}.

\begin{definition}[Classes]\label{def:classes}
For $r\ge0$, $\cU_r$ is the set of the probability measures $\nu$ such that $(\cF_\flat^{rN_c})_*\nu=\mu^\flat_\cG$ for some standard family $\cG$.
\end{definition}
Thus $\cU_0$ is the set of the measures of the standard families, and a measure of $\cU_r$ becomes one of them after $r$ units of time. The next lemma says that the classes improve with time, and that a measure with a H\"older density, bounded from below, with respect to a family of \matdescs{} belongs to one of them. The constants of the density affect only the index of the class.

\begin{lemma}\label{lem:regular}
We have $\cU_r\subset\cU_{r+1}$, $(\cF_\flat^{N_c})_*\cU_{r+1}\subset\cU_r$, and $\cU_r$ is convex. Moreover, there is $C_R$, depending only on the table, on the cone, on $\gamma$, $Z$, $\parc$ and $B$, such that the following holds. Let $\cG=\{(p_i,\ell_i)\}$ be a family of \matdescs{} with $W(\cG)\le A\delta^{-1}$, and let $d_i:\ell_i^\flat\to[\epsilon,1]$ be functions with $\operatorname{Hol}(d_i)\le H$, where $A,H\ge1$ and $\epsilon\in(0,1]$. Let $m=\sum_ip_i\int d_i\,d\mu^\flat_{\ell_i}$. Then
\[
\frac1m\sum_ip_i\,d_i\,\mu^\flat_{\ell_i}\in\cU_r\qquad\text{for every $r$ with}\quad rN_c\ge C_R\Big(1+\ln\frac{AH}{\epsilon\,m}\Big).
\]
\end{lemma}
\begin{proof}
We start with the inclusions. Let $\nu\in\cU_r$ and $\cG$ be a standard family with $(\cF_\flat^{rN_c})_*\nu=\mu^\flat_\cG$. By Lemma \ref{lem:counts}, $\cF^{N_c}_{\flat,*}\cG$ is a family of \matdescs{} with measure $(\cF_\flat^{(r+1)N_c})_*\nu$ and $W\le\frac12B\delta^{-1}+C_0\delta^{-1}\le B\delta^{-1}$, since $N_c\ge k_0$ and $B\ge2C_0$. Hence $\nu\in\cU_{r+1}$. The second inclusion is the definition, and $\cU_r$ is convex because $W$ is additive.

We now prove the second statement. Let $\cG_n=\cF^n_{\flat,*}\cG$ and, for \amatdesc{} $\tilde\ell$ of $\cG_n$ that descends from $\ell_i$, let $d=d_i\circ\cF_\flat^{-n}$ on $\tilde\ell^\flat$. By Lemma \ref{lem:counts}, $(\cF_\flat^n)_*\sum_ip_id_i\mu^\flat_{\ell_i}=\sum_{\tilde\ell}p_{\tilde\ell}\,d\,\mu^\flat_{\tilde\ell}$.

We first look at the densities. The distance of two points of $\tilde\ell^\flat$ is comparable with the distance of the corresponding positions on the leaf of $\tilde\ell$ (see after Definition \ref{def:matdesc}), and, going back one step, the latter is multiplied by at most $\nu_*<1$ (Lemma \ref{lem:separation}). Since a collision takes at least one step, $\operatorname{Hol}(d)\le\Const\nu_*^{\gamma n}H$ on $\tilde\ell^\flat$. Let $\tilde\ell=((U,G_U),\rho_U)$, $m_{\tilde\ell}=\int d\,d\mu^\flat_{\tilde\ell}$, and let $\tilde\ell_d$ be the pair with the same $(U,G_U)$ and the density $m_{\tilde\ell}^{-1}d\,\rho_U$, where $d$ is read on $U$ through $\pi_\flat\circ\bG_U$; thus $d\,\mu^\flat_{\tilde\ell}=m_{\tilde\ell}\,\mu^\flat_{\tilde\ell_d}$. Since $d\ge\epsilon$, the log-H\"older constant of this density is at most the one of $\rho_U$ plus $\Const\nu_*^{\gamma n}H/\epsilon$. For $n\ge1$ the former is at most $\nu_*^\gamma\parc+(1-\nu_*^\gamma)\parc_\flat\le\frac12(1+\nu_*^\gamma)\parc$, by the proof of Proposition \ref{prop:children-densities} and $\parc\ge2\parc_\flat$. Hence $\tilde\ell_d$ is a standard pair for $n\ge n_1$, where $n_1$ is the least positive integer with $\Const\nu_*^{\gamma n_1}H\le\frac12(1-\nu_*^\gamma)\parc\,\epsilon$.

It remains to estimate the boundary. Let $\cG^d=\{(p_{\tilde\ell}\,m_{\tilde\ell}/m,\tilde\ell_d)\}$, over the \matdescs{} $\tilde\ell$ of $\cG_{n_1}$. It is a family of \matdescs{} (Definition \ref{def:children} does not involve the densities) with measure $m^{-1}(\cF_\flat^{n_1})_*\sum_ip_id_i\mu^\flat_{\ell_i}$. Since $d\le1$, we have $\fP(\tilde\ell_d)\le m_{\tilde\ell}^{-1}\fP(\tilde\ell)$. Hence, by $W\le(1+\Lambda)\fP$ and \eqref{eq:W-counts},
\[
W(\cG^d)\le\frac{1+\Lambda}m\sum_{\tilde\ell}p_{\tilde\ell}\,\fP(\tilde\ell)\le\frac{1+\Lambda}m\,W(\cG_{n_1})\le\frac{(1+\Lambda)(A+C_0)}{m\,\delta} .
\]
By \eqref{eq:W-counts} again, $\cF^n_{\flat,*}\cG^d$ is a standard family as soon as $2^{-\lfloor n/k_0\rfloor}(1+\Lambda)(A+C_0)\le\frac12Bm$. Both $n_1$ and the least such $n$ are at most a constant times $1+\ln(AH/\epsilon m)$, which gives the claim.
\end{proof}
Let $K_0$ be as in Proposition \ref{prop:first}, and $\vartheta$, $C_P$ as in Proposition \ref{prop:persistence}. The constants are chosen in this order. First we fix $\delta$, $B$ and the constants that depend only on the table, the cone, $Z$, $\parc$, $\delta$ and $B$; they do not depend on $c_E$. Then, for each $c_E\in(0,1]$: $\rho_0$ (proof of Proposition \ref{prop:first}), $K_0$, $\vartheta$, $C_P$; then $\eta$ and $\fe_*$ so small that the two propositions apply and
\[
\varepsilon_P:=\frac{C_P}{1-\vartheta}\,\big(\eta+\fe_*^{\beta}\big)\le\frac1{256} .
\]
Finally, for these $\eta$ and $\fe_*$, let
\begin{equation}\label{eq:eps-prime}
\ve'(c_E)=\ve'(c_E,\eta,\fe_*),
\end{equation}
where $\ve'(c_E,\eta,\fe_*)$ is the constant $\ve'$ of Proposition \ref{prop:first}.
From now on we suppose that Assumption \ref{ass:EN} holds, with the constants chosen for this $c_E$.
Then we fix $N_c\ge\max\{n_\eta+1,k_0\}$ with $\vartheta^{N_c}\le\frac12$, and we let
\[
p_c=\frac{m_\eta}{8\,C_P},\qquad\fr=\frac1{256},\qquad\varepsilon_\star=\frac1{64},\qquad\vartheta_c=\max\{\vartheta,\tfrac12\}^{N_c}\le\frac12 .
\]
Note that $p_c\le\frac12$, since $m_\eta\le1$ and $C_P\ge1$.

\begin{definition}[Coupled measures]\label{def:coupled-mass}
Let $\cG,\bar\cG$ be standard families, let $\{(p_i,\ell_i)\}$ and $\{(\bar p_j,\bar\ell_j)\}$ be the families $\cF^{N_c-1}_{\flat,*}\cG$ and $\cF^{N_c-1}_{\flat,*}\bar\cG$, and let $\fq_{ij}$ be a coupling of the first with the second as in Proposition \ref{prop:first}. For $k\ge0$ let $\mu_{i,k}=(\cF_\flat^k)_*\mu^\flat_{\ell_i}$ and $\bar\mu_{j,k}=(\cF_\flat^k)_*\mu^\flat_{\bar\ell_j}$. If $\fq_{ij}\not\equiv0$, let $\fq_{ij,k}$, $\bar\fq_{ij,k}$ and $m_{ij}$ be the $\fq_k$, $\bar\fq_k$ and $m_0$ of Proposition \ref{prop:persistence} for the initial coupling $(\ell_i,\bar\ell_j,\fq_{ij})$. From now on the sums over $i,j$ are over the couples with $\fq_{ij}\not\equiv0$. 
For $r\ge0$, $\cP_r$ is the set of the pairs $(\pi,\bar\pi)$ of probability measures that, for some $\cG$, $\bar\cG$, for some coupling $\fq_{ij}$ as above and for $k=rN_c+1$, are proportional to
\[
\sum_{ij}p_i\,\big(\fq_{ij,k}+2^{-rN_c}\fr\,m_{ij}\big)\,\mu_{i,k}\qquad\text{and}\qquad\sum_{ij}p_i\,\big(\bar\fq_{ij,k}+2^{-rN_c}\fr\,m_{ij}\big)\,\bar\mu_{j,k} .
\]
\end{definition}
By Proposition \ref{prop:persistence}, the measures $\fq_{ij,k}\,\mu_{i,k}$ and $\bar\fq_{ij,k}\,\bar\mu_{j,k}$ have the same mass, and the second one is the image of the first one under a map that moves the points by at most $\vartheta^k$. The coupling starts one collision before the time $N_c$, so that $k\ge1$ in $\cP_r$ and the bounds of Proposition \ref{prop:persistence} on the densities hold on both sides. In $\cP_r$ we add to them a small uncoupled mass on the same pieces, the same on the two sides. This gives a lower bound to the density of the mass that leaves the coupling, so that Lemma \ref{lem:regular} applies to it. We can now describe how the mass of two probability measures is distributed among the classes.

\begin{definition}[Decomposition]\label{def:decomposition}
Let $\nu,\bar\nu$ be probability measures, and let $c=(c_r)_{r\ge0}$ and $u=(u_r)_{r\ge0}$ be sequences of non-negative numbers with $\sum_r(c_r+u_r)=1$. We write $(\nu,\bar\nu)\sim(c,u)$ if
\[
\nu=\sum_rc_r\,\pi_r+\sum_ru_r\,\omega_r,\qquad\bar\nu=\sum_rc_r\,\bar\pi_r+\sum_ru_r\,\bar\omega_r,
\]
for some $(\pi_r,\bar\pi_r)\in\cP_r$ and $\omega_r,\bar\omega_r\in\cU_r$.
\end{definition}
Thus $c_r$ is the mass that has been coupled for $r$ units of time, and $u_r$ is the uncoupled mass that needs $r$ units of time to become a standard family.

The next lemma describes the evolution of such a decomposition in a unit of time. The uncoupled mass improves its class by one, a fraction $p_c$ of the uncoupled mass of class zero gets coupled, and a small part of the coupled mass leaves the coupling. This part is exponentially small in the time $r$ spent in the coupling, but it needs a time proportional to $r$ before it can be coupled again.
\begin{lemma}[The scheme]\label{lem:scheme}
There are integers $r_0,\beta_1,\beta_2\ge1$ such that the following holds. If $(\nu,\bar\nu)\sim(c,u)$, then $\big((\cF_\flat^{N_c})_*\nu,(\cF_\flat^{N_c})_*\bar\nu\big)\sim(\tilde c,\tilde u)$, where, for some $\varepsilon_r\in[0,\varepsilon_\star\vartheta_c^{\,r}]$,
\[
\begin{split}
\tilde c_0&=p_c\,u_0,\qquad\tilde c_{r+1}=(1-\varepsilon_r)\,c_r,\\
\tilde u_r&=u_{r+1}+\Id_{\{r=r_0\}}(1-p_c)\,u_0+\sum_{s\,:\,\beta_1s+\beta_2=r}\varepsilon_s\,c_s .
\end{split}
\]
\end{lemma}
\begin{proof}
Let $\pi_r,\bar\pi_r,\omega_r,\bar\omega_r$ be as in Definition \ref{def:decomposition}. We treat separately the three kinds of terms.

We start with the uncoupled mass of class $r+1$. By Lemma \ref{lem:regular}, $(\cF_\flat^{N_c})_*\omega_{r+1}$ and $(\cF_\flat^{N_c})_*\bar\omega_{r+1}$ belong to $\cU_r$.

Next we consider the uncoupled mass of class $0$. We show that there are $(\pi^*_0,\bar\pi^*_0)\in\cP_0$ and $\omega,\bar\omega\in\cU_{r_0}$ with
\[
(\cF_\flat^{N_c})_*\omega_0=p_c\,\pi^*_0+(1-p_c)\,\omega,\qquad(\cF_\flat^{N_c})_*\bar\omega_0=p_c\,\bar\pi^*_0+(1-p_c)\,\bar\omega .
\]
Let $\omega_0=\mu^\flat_\cG$ and $\bar\omega_0=\mu^\flat_{\bar\cG}$, with $\cG,\bar\cG$ standard families, take a coupling as in Definition \ref{def:coupled-mass}, and let $S=\sum_{ij}p_i\,m_{ij}\ge m_\eta$. The two measures of the definition with $r=0$ have mass $m_\star=\sum_{ij}p_i(m_{ij,1}+\fr\,m_{ij})$, where $m_{ij,1}=\int\fq_{ij,1}\,d\mu_{i,1}\ge\frac12m_{ij}$ by \eqref{eq:pers-mass}, since $\varepsilon_P\le\frac12$. So $m_\star\ge\frac12S$. Let $(\pi^*_0,\bar\pi^*_0)\in\cP_0$ be the corresponding pair and $t=p_c/m_\star\le2p_c/m_\eta=(4C_P)^{-1}$.

We consider $\bar\omega_0$. Let $\bar a_j=\bar p_j^{\,-1}\sum_ip_i\,m_{ij}$; by the second bound in (b) of Definition \ref{def:coupled}, $\bar a_j\le1$. By Lemma \ref{lem:counts},
\[
(\cF_\flat^{N_c-1})_*\bar\omega_0=\sum_j\bar p_j(1-\bar a_j)\,\mu^\flat_{\bar\ell_j}+\sum_{ij}p_i\,m_{ij}\,\mu^\flat_{\bar\ell_j} .
\]
We apply $(\cF_\flat)_*$ and subtract $p_c\,\bar\pi^*_0$ from the second sum:
\[
\begin{split}
(\cF_\flat^{N_c})_*\bar\omega_0-p_c\,\bar\pi^*_0&=\sum_j\bar p_j(1-\bar a_j)\,\bar\mu_{j,1}+\sum_{ij}p_i\,m_{ij}\,\bar d_{ij}\,\bar\mu_{j,1},\\
\bar d_{ij}&=1-t\,\Big(\frac{\bar\fq_{ij,1}}{m_{ij}}+\fr\Big).
\end{split}
\]
By Proposition \ref{prop:persistence} with $k=1$, $\frac12\le\bar d_{ij}\le1$ and $\operatorname{Hol}(\bar d_{ij})\le\fe_*^{-\beta}\vartheta^{-1}$. So the difference is a measure as in Lemma \ref{lem:regular}, with density $1$ on the \matdescs{} of the first sum. Here the family is $\cF^{N_c}_{\flat,*}\bar\cG$, where each \matdesc{} is counted several times, with weights that add up to its weight. This does not change $W$, which is at most $B\delta^{-1}$ by the proof of Lemma \ref{lem:regular}. The mass of the difference is $1-p_c\ge\frac12$. So, by Lemma \ref{lem:regular}, the difference is $(1-p_c)\,\bar\omega$ with $\bar\omega\in\cU_{r_0}$, where $r_0$ is the least integer with $r_0N_c\ge C_R(1+\ln(4B\,\fe_*^{-\beta}\vartheta^{-1}))$. The same holds for $\omega_0$, with $\fq_{ij,1}$ in place of $\bar\fq_{ij,1}$ and $a_i=\sum_jm_{ij}$ in place of $\bar a_j$, since $a_i\le1$ by the first bound in (b).

Finally, we consider the coupled mass. We show that, for each $r\ge0$, there are $\varepsilon_r\in(0,\varepsilon_\star\vartheta_c^{\,r}]$, $(\pi^*_{r+1},\bar\pi^*_{r+1})\in\cP_{r+1}$ and $\omega,\bar\omega\in\cU_{\beta_1r+\beta_2}$ with
\[
(\cF_\flat^{N_c})_*\pi_r=(1-\varepsilon_r)\,\pi^*_{r+1}+\varepsilon_r\,\omega,\qquad(\cF_\flat^{N_c})_*\bar\pi_r=(1-\varepsilon_r)\,\bar\pi^*_{r+1}+\varepsilon_r\,\bar\omega .
\]
Let $(\pi_r,\bar\pi_r)$ be given by a coupling as in Definition \ref{def:coupled-mass}, let $k=rN_c+1$ and $k_1=k+N_c$, and let $(\pi^*_{r+1},\bar\pi^*_{r+1})\in\cP_{r+1}$ be given by the same coupling. For each $i,j$ with $\fq_{ij}\not\equiv0$,
\[
(\cF_\flat^{N_c})_*\big[(\fq_{ij,k}+2^{-rN_c}\fr\,m_{ij})\,\mu_{i,k}\big]-(\fq_{ij,k_1}+2^{-(r+1)N_c}\fr\,m_{ij})\,\mu_{i,k_1}=m_{ij}\,D_{ij}\,\mu_{i,k_1},
\]
where
\[
D_{ij}=\frac{\fq_{ij,k}\circ\cF_\flat^{-N_c}-\fq_{ij,k_1}}{m_{ij}}+\big(2^{-rN_c}-2^{-(r+1)N_c}\big)\fr ,
\]
and the same holds on the side of $\bar\ell_j$, with $\bar D_{ij}$ defined by $\bar\fq_{ij,k}$ and $\bar\fq_{ij,k_1}$. By \eqref{eq:pers-monotone} and \eqref{eq:pers-reg}, $2^{-rN_c-1}\fr\le D_{ij},\bar D_{ij}\le2C_P$. Going back $N_c$ collisions, the distances on a piece are multiplied by at most a constant (proof of Lemma \ref{lem:regular}). So, by Proposition \ref{prop:persistence}, on each piece
\[
\operatorname{Hol}(D_{ij}),\ \operatorname{Hol}(\bar D_{ij})\le\Const C_P\,\fe_*^{-\beta}\vartheta^{-k_1} .
\]
Let $m_{ij,k}=\int\fq_{ij,k}\,d\mu_{i,k}$. By \eqref{eq:pers-mass}, $m_{ij,k}-m_{ij,k_1}\le\varepsilon_P\vartheta^k\,m_{ij}$ and $m_{ij,k}\ge\frac12m_{ij}$. So $\sum_{ij}p_i\,m_{ij}\,D_{ij}\,\mu_{i,k_1}$ and $\sum_{ij}p_i\,m_{ij}\,\bar D_{ij}\,\bar\mu_{j,k_1}$ have the same mass, which is at most $(\varepsilon_P\vartheta^k+\fr\,2^{-rN_c})\sum_{ij}p_im_{ij}$, while the two measures of Definition \ref{def:coupled-mass} have mass at least $\frac12\sum_{ij}p_im_{ij}$. Hence, summing over $i,j$, we get the two identities, with $\omega$ and $\bar\omega$ proportional to these two sums and
\[
\varepsilon_r\le2\,(\varepsilon_P+\fr)\,\max\{\vartheta,\tfrac12\}^{rN_c}\le\varepsilon_\star\vartheta_c^{\,r} .
\]
The measure $\omega$ is as in Lemma \ref{lem:regular}. Indeed, the family is made of the pieces of the surfaces $\cF_\flat^{k_1}(\ell_i^\flat)$, that is, of the \matdescs{} of the families $\cF^{k_1}_{\flat,*}\{(1,\ell_i)\}$, each one repeated for every $j$, with weights proportional to $p_im_{ij}$, and the functions are $D_{ij}/(2C_P)$. For this family $W\le((1+\Lambda)K_0+C_0)\delta^{-1}$, by \eqref{eq:W-counts} and Definition \ref{def:initial}(i). Moreover $\epsilon=2^{-rN_c-2}\fr/C_P$, $H=\Const\fe_*^{-\beta}\vartheta^{-k_1}$ and $m\ge\epsilon$. So the logarithm in Lemma \ref{lem:regular} is at most a constant plus a constant times $r$, and there are integers $\beta_1,\beta_2$, which do not depend on $r$, such that $\omega\in\cU_{\beta_1r+\beta_2}$. The same holds for $\bar\omega$.

To conclude, we push forward the decompositions of $\nu$ and $\bar\nu$ term by term, and we collect the terms of each class. Each class $\cP_r$ receives only one term, and the classes $\cU_r$ are convex, by Lemma \ref{lem:regular}. This gives $(\tilde c,\tilde u)$.
\end{proof}
To exploit this lemma we need a quantity that contracts under the above evolution. It is natural to give a large weight to the uncoupled mass that needs a long time before it can be coupled, and a small weight to the mass that has been coupled for a long time. Let $\psi_-=\frac34$ and, for $\psi_+>1$,
\[
\|(c,u)\|_\star=\frac14\sum_{r\ge0}\psi_-^{\,r}\,c_r+\sum_{r\ge0}\psi_+^{\,r}\,u_r \in[0,\infty].
\]
\begin{lemma}\label{lem:contraction}
There are $\psi_+>1$ and $\upsilon\in(0,1)$ such that, for $(c,u)$ and $(\tilde c,\tilde u)$ as in Lemma \ref{lem:scheme},
\[
\|(\tilde c,\tilde u)\|_\star\le\upsilon\,\|(c,u)\|_\star .
\]
\end{lemma}
\begin{proof}
Let $\psi_+>1$ be so close to one that $\psi_+^{r_0}\le1+\frac14p_c$, $\psi_+^{\beta_1}\le\frac32$ and $\psi_+^{\beta_2}\le2$. By Lemma \ref{lem:scheme},
\[
\|(\tilde c,\tilde u)\|_\star=\Big[\frac{p_c}4+\psi_+^{r_0}(1-p_c)\Big]u_0+\sum_{r\ge1}\psi_+^{r-1}u_r+\sum_{r\ge0}\Big[\frac14\psi_-^{\,r+1}(1-\varepsilon_r)+\psi_+^{\beta_1r+\beta_2}\varepsilon_r\Big]c_r .
\]
The first bracket is at most $1-\frac12p_c$. In the last one, $\varepsilon_r\le\varepsilon_\star\vartheta_c^{\,r}$ and $\vartheta_c\psi_+^{\beta_1}\le\frac34=\psi_-$, so the bracket is at most $\frac14\psi_-^{\,r}\,(\psi_-+8\varepsilon_\star)\le\frac78\cdot\frac14\psi_-^{\,r}$, because $\varepsilon_\star\le\frac1{64}$. Hence the claim holds with $\upsilon=\max\{1-\frac12p_c,\psi_+^{-1},\frac78\}$.
\end{proof}
\subsection{Proof of Theorem \ref{thm:decay}}\label{sec:proof-main}\ \\
For $\alpha\in(0,1]$ let $C^\alpha(\Sigma_\flat)$ and $\|\cdot\|_\alpha$ be defined as on $\cM$.
We start by showing that the two measures of a couple in $\cP_r$ are close, when they are tested on H\"older functions.

\begin{lemma}\label{lem:close}
For all $r\ge0$, $(\pi,\bar\pi)\in\cP_r$, $\alpha\in(0,1]$ and $f\in C^\alpha(\Sigma_\flat)$,
\[
|\pi(f)-\bar\pi(f)|\le2\,\|f\|_\alpha\,\vartheta_c^{\,\alpha r} .
\]
\end{lemma}
\begin{proof}
Let $(\pi,\bar\pi)$ be given by a coupling as in Definition \ref{def:coupled-mass}, let $k=rN_c+1$ and let $m$ be the common mass of the two measures to which $\pi$ and $\bar\pi$ are proportional. By Proposition \ref{prop:persistence}, $\bar\fq_{ij,k}\,\bar\mu_{j,k}$ is the image of $\fq_{ij,k}\,\mu_{i,k}$ under a map that moves the points by at most $\vartheta^k$, so
\[
\Big|\int f\,\fq_{ij,k}\,d\mu_{i,k}-\int f\,\bar\fq_{ij,k}\,d\bar\mu_{j,k}\Big|\le\|f\|_\alpha\,\vartheta^{\alpha k}\int\fq_{ij,k}\,d\mu_{i,k} .
\]
The other terms of the two measures contribute at most $2\|f\|_\infty2^{-rN_c}\fr\sum_{ij}p_im_{ij}$, and $m\ge\frac12\sum_{ij}p_im_{ij}$, as in the proof of Lemma \ref{lem:scheme}. Hence $|\pi(f)-\bar\pi(f)|\le\|f\|_\alpha(\vartheta^{\alpha k}+4\fr\,2^{-rN_c})\le2\|f\|_\alpha\max\{\vartheta,\frac12\}^{\alpha rN_c}$.
\end{proof}

\begin{proposition}\label{prop:two-families}
For every $\alpha\in(0,1]$ there are $C_\alpha>0$ and $\vartheta_\alpha\in(0,1)$ such that, for all $r,n\ge0$, $\nu,\bar\nu\in\cU_r$ and $f\in C^\alpha(\Sigma_\flat)$,
\[
\Big|\int f\circ\cF_\flat^n\,d\nu-\int f\circ\cF_\flat^n\,d\bar\nu\Big|\le C_\alpha\,\|f\|_\alpha\,\vartheta_\alpha^{\,n-rN_c} .
\]
\end{proposition}
\begin{proof}
Let $n\ge(r+1)N_c$; otherwise the bound holds if $C_\alpha\ge2\vartheta_\alpha^{-N_c}$. Write $n=rN_c+j+mN_c$ with $N_c\le j<2N_c$ and $m\ge0$. Let $\cG,\bar\cG$ be standard families with $(\cF_\flat^{rN_c})_*\nu=\mu^\flat_\cG$ and $(\cF_\flat^{rN_c})_*\bar\nu=\mu^\flat_{\bar\cG}$. Since $j\ge k_0$, the families $\cF^j_{\flat,*}\cG$ and $\cF^j_{\flat,*}\bar\cG$ are standard, by the proof of Lemma \ref{lem:regular}. Their measures are decomposed by $c=0$, $u_0=1$ and $u_s=0$ for $s\ge1$, whose norm is one. So, applying Lemmata \ref{lem:scheme} and \ref{lem:contraction} $m$ times, $\big((\cF_\flat^n)_*\nu,(\cF_\flat^n)_*\bar\nu\big)\sim(c,u)$ with $\|(c,u)\|_\star\le\upsilon^m$. In particular $\sum_su_s\le\upsilon^m$ and $\sum_{s\le R}c_s\le4\,(4/3)^R\upsilon^m$ for every $R\ge0$. By Definition \ref{def:decomposition} and Lemma \ref{lem:close},
\[
\begin{split}
\Big|\int f\circ\cF_\flat^n\,d\nu-\int f\circ\cF_\flat^n\,d\bar\nu\Big|&\le2\|f\|_\infty\Big(\sum_{s\le R}c_s+\sum_su_s\Big)+2\|f\|_\alpha\vartheta_c^{\,\alpha R}\\
&\le2\|f\|_\alpha\Big(5\,(4/3)^R\upsilon^m+\vartheta_c^{\,\alpha R}\Big).
\end{split}
\]
We take for $R$ the largest integer with $(4/3)^R\le\upsilon^{-m/2}$. Then both terms are exponentially small in $m$, and $m\ge(n-rN_c)/N_c-2$.
\end{proof}

It remains to write $\mu^\flat$, with a density, as an integral of measures to which Proposition \ref{prop:two-families} applies. We use the lines that leave an obstacle and pass through a given point. Their front is a piece of a sphere centred at that point.
\begin{lemma}\label{lem:sources}
There is a finite measure space $(\cZ,\fs)$ such that the following holds. Let $g$ be a Lipschitz function on $\Sigma_\flat$, with $L^{-1}\le g\le L$ and Lipschitz constant at most $L$. Then there exist $m_z>0$, an integer $r_L\ge0$ that depends only on $L$, and measures $\nu_z\in\cU_{r_L}$, depending measurably on $z\in\cZ$, such that
\[
g\,\mu^\flat=\int_\cZ m_z\,\nu_z\,d\fs(z).
\]
\end{lemma}
\begin{proof}
The obstacles are balls of radius $\kappa^{-1}$, where $\kappa$, and so $t_*$ and $c_*$ below, depend on the obstacle. Let $d_*>0$ be so small that $t_*:=(2\kappa^{-1}d_*+d_*^2)^{\frac12}\le s_\flat$ for all the obstacles, and let $\cZ$ be the union of the spheres of radius $\kappa^{-1}+d_*$ concentric with the obstacles, with unit normal $\hat n$ and with the measure $\fs=c\,dA$, where $c$ is the normalizing constant of $\mu$. For $z\in\cZ$ let $\fO(z)=\{p\in\bS^2:\langle p,\hat n(z)\rangle>c_*\}$, with $c_*=t_*/(\kappa^{-1}+d_*)$, and let $\widehat\cZ=\{(z,p)\,:\,z\in\cZ,\ p\in\fO(z)\}$.

Let $(z,p)\in\widehat\cZ$, let $O$ be the obstacle of $z$ and $w$ the vector from the centre of $O$ to $z$; so $\|w\|=\kappa^{-1}+d_*$, $\|w\|^2-\kappa^{-2}=t_*^2$ and $\langle w,p\rangle>t_*$. Since $\|w-sp\|^2=\|w\|^2-2s\langle w,p\rangle+s^2$, the point $z-sp$ is outside $O$ for $0\le s<t(z,p)$ and on $\partial O$ for $s=t(z,p)$, where
\begin{equation}\label{eq:t-source}
t(z,p)=\langle w,p\rangle-\big(\langle w,p\rangle^2-t_*^2\big)^{\frac12}\in[d_*,t_*) ,
\end{equation}
and there $\langle p,n\rangle=\kappa\langle w-t(z,p)p,p\rangle>0$. For $0\le s\le t(z,p)$ this point is at distance at most $d_*<\tau_{\min}$ from $O$, hence outside the other obstacles. So $(z,p)\in\Omega$, and its last collision took place a time $t(z,p)$ before, at $\iota(z,p)=(z-t(z,p)\,p,p)\in\cM$.

Let now $p$ and the obstacle $O$ be fixed. The orthogonal projection onto $p^\perp$ maps $\{q\in\partial O:\langle p,n(q)\rangle>0\}$ bijectively onto an open disc of radius $\kappa^{-1}$. It maps onto the same disc, again bijectively, the set of the points $z$ of the sphere concentric with $O$ such that $p\in\fO(z)$, because $\langle w,p\rangle>t_*$ if and only if $\langle w,p\rangle>0$ and $\|w\|^2-\langle w,p\rangle^2<\kappa^{-2}$. The Jacobians are $\langle p,n\rangle$ and $\langle p,\hat n\rangle$, respectively, and $z\mapsto z-t(z,p)\,p$ commutes with the projection. So this map is a bijection between the two sets, and it carries $\langle p,\hat n\rangle\,dA$ to $\langle p,n\rangle\,dA$. Hence, by Fubini's theorem, $\iota$ carries the measure $c\,\langle p,\hat n\rangle\,dA\,d\omega$ on $\widehat\cZ$ to $\mu$. Moreover $\mu^\flat=(\Phi_{s_\flat})_*\mu$, and on $\widehat\cZ$, since $t(z,p)<s_\flat$, we have $\pi_\flat=\Phi_{s_\flat}\circ\iota$, that is $\pi_\flat(z,p)=(z+(s_\flat-t(z,p))\,p,p)$, which is continuous. Hence, for every Borel set $E\subset\Sigma_\flat$,
\[
\int_Eg\,d\mu^\flat=\int_\cZ d\fs(z)\int_{\fO(z)}(\Id_E\,g)(\pi_\flat(z,p))\,\langle p,\hat n(z)\rangle\,d\omega(p) ,
\]
where the inner integral is a measurable function of $z$, by Fubini's theorem. Since $t(z,p)+s_\flat<\tau_{\min}$, the points $(z,p)$ and $(z+s_\flat p,p)$ have the same image under $\pi_\flat$. Hence
\[
g\,\mu^\flat=\int_\cZ\sigma_z\,d\fs(z),
\]
where $\sigma_z$ is the image under $\pi_\flat$ of the measure $g\circ\pi_\flat\,\langle p,\hat n(z)\rangle\,d\omega(p)$ on the piece of sphere $\{(z+s_\flat p,p):p\in\fO(z)\}$.

We cut this piece of sphere into the pieces with $p\in P_j$, where $P_1,\dots,P_J$ is a fixed partition of $\bS^2$, up to a set of measure zero, into intersections of finitely many open hemispheres, of diameter less than $\delta/s_\flat$, with $J\le\Const(s_\flat/\delta)^2$. Each piece is the leaf of a ready initial-standard pair $\ell_{z,j}$ with constant density. Indeed, in the chart based at one of its points, with momentum $p_G$, it is the graph of $G(\xi)=(s_\flat^2-\|\xi\|^2)^{\frac12}-s_\flat$ on a domain $D_{z,j}$ of diameter less than $2\delta$, which is convex because each condition $\langle e,p\rangle>k$, with $\langle e,p_G\rangle>k\ge0$, is concave in $\xi$. For two of its points $q'-q=s_\flat(p'-p)$, so $\fl=0$, $\fm=s_\flat\|p'-p\|^2$ and $B_G=s_\flat^{-1}(\Id-\boP\otimes\boP)$. These facts give the conditions of $\Gamma_+$, since $\para_+s_\flat\le\para_0s_\flat\le\frac14$ and $\parb\le\frac3{16}\tau_{\min}=\frac34s_\flat$, $Z\ge2s_\flat^{-1}$ and $\delta$ is small. Finally, its points have no collision between the times $-s_\flat$ and $2s_\flat$. Since $d\xi=s_\flat^2\langle p,p_G\rangle\,d\omega(p)$, on this piece the measure above is $2Ls_\flat^{-2}|D_{z,j}|\,d_{z,j}\,\mu_{\ell_{z,j}}$, with
\[
d_{z,j}(p)=\frac{g(\pi_\flat(z,p))\,\langle p,\hat n(z)\rangle}{2L\,\langle p,p_G\rangle}\in\Big[\frac{c_*}{2L^2},1\Big],\qquad|d_{z,j}(p)-d_{z,j}(p')|\le\Const\|p-p'\|^{\frac12} .
\]
The last bound holds because $t(z,p)$, given by \eqref{eq:t-source}, is $\frac12$-H\"older in $p$.

Let $\cG^0_z$ be the family of the pairs $\ell_{z,j}$, with weights proportional to $|D_{z,j}|$. The domains are convex, of diameter less than $2\delta$, and their total area is at least $\pi s_\flat^2(1-c_*)$; so $W(\cG^0_z)\le A_0\delta^{-1}$, for a constant $A_0$. By the proof of Lemma \ref{lem:counts}, the descendants of these pairs produced by the step of their first collision form a family $\cG^1_z$ of \matdescs{}, with $\mu^\flat_{\cG^1_z}=(\cF_\flat)_*(\pi_\flat)_*\mu_{\cG^0_z}$ and $W(\cG^1_z)\le(A_0+C_0)\delta^{-1}$. On the \matdescs{} of $\cG^1_z$ the functions $d_{z,j}$, carried by the flow, have H\"older constant at most a constant $H_0$, because going back the distances are multiplied by at most a constant (proof of Lemma \ref{lem:regular}) and $\gamma<\frac12$. So, by Lemma \ref{lem:regular}, the measure $(\cF_\flat)_*\sigma_z$, normalized, belongs to $\cU_r$ for an integer $r$ that depends only on $L$. Let $m_z=\sigma_z(\Sigma_\flat)$, $\nu_z=\sigma_z/m_z$ and $r_L=r+2$. Since $2N_c-1\ge k_0$, the proof of Lemma \ref{lem:regular} gives $\nu_z\in\cU_{r_L}$. Since $\sigma_z(E)$ is measurable in $z$ for every Borel set $E$, so are $m_z$ and $\nu_z(E)$.
\end{proof}

\begin{proof}[Proof of Theorem \ref{thm:decay}]
The map $(q,p)\mapsto(q+s_\flat p,p)$ is bi-Lipschitz from $\cM$ onto $\Sigma_\flat$, and it transforms $\cF$ and $\mu$ into $\cF_\flat$ and $\mu^\flat$. So it suffices to prove the theorem for $\cF_\flat$, $\mu^\flat$ and real functions $f,g\in C^\alpha(\Sigma_\flat)$. Let
\[
\operatorname{Cov}_n(f,g)=\int f\circ\cF_\flat^n\,g\,d\mu^\flat-\int f\,d\mu^\flat\int g\,d\mu^\flat .
\]

We start with a special case. Let $g$ be Lipschitz, with $1\le g\le3$ and Lipschitz constant at most $1$. We apply Lemma \ref{lem:sources}, with $L=3$, to $g$ and to the function $1$. This gives $m_z,\nu_z$ and $\bar m_z,\bar\nu_z$, with $\int m_z\,d\fs=\mu^\flat(g)$ and $\int \bar m_z\,d\fs=1$. Since $\mu^\flat$ is invariant, for $n\ge0$
\[
\operatorname{Cov}_n(f,g)=\int_\cZ\!\int_\cZ m_z\,\bar m_{z'}\Big[\int f\circ\cF_\flat^{n}\,d\nu_z-\int f\circ\cF_\flat^{n}\,d\bar\nu_{z'}\Big]\,d\fs(z)\,d\fs(z').
\]
By Proposition \ref{prop:two-families}, $|\operatorname{Cov}_n(f,g)|\le3\,C_\alpha\|f\|_\alpha\,\vartheta_\alpha^{\,n-r_3N_c}$.

Let now $g$ be any Lipschitz function. Then $\hat g=2+g/\|g\|_1$, where $\|\cdot\|_1$ is the norm $\|\cdot\|_\alpha$ with $\alpha=1$, is as in the special case and $\operatorname{Cov}_n(f,g)=\|g\|_1\operatorname{Cov}_n(f,\hat g)$. So $|\operatorname{Cov}_n(f,g)|\le C\|f\|_\alpha\|g\|_1\vartheta_\alpha^{\,n}$.

Finally, let $g\in C^\alpha(\Sigma_\flat)$, with $\alpha<1$. For $l\ge1$ let $g_l(x)=\inf_y\{g(y)+l\|g\|_\alpha\|x-y\|\}$. Then $g_l$ is Lipschitz with constant $l\|g\|_\alpha$, $|g_l|\le\|g\|_\alpha$, and $0\le g-g_l\le\|g\|_\alpha\sup_{s\ge0}(s^\alpha-ls)\le\|g\|_\alpha l^{-\alpha}$. Hence, by the bound for Lipschitz functions,
\[
|\operatorname{Cov}_n(f,g)|\le|\operatorname{Cov}_n(f,g_l)|+2\|f\|_\alpha\|g\|_\alpha l^{-\alpha}\le C\|f\|_\alpha\|g\|_\alpha\big(l\,\vartheta_\alpha^{\,n}+l^{-\alpha}\big),
\]
and $l=\vartheta_\alpha^{-n/2}$ gives the theorem, with the $\vartheta$ of its statement equal to $\vartheta_\alpha^{\alpha/2}$.
\end{proof}

\section{The Central Limit Theorem}\label{sec:CLT}

In this section we prove the Central Limit Theorem for the billiard map, that is Proposition \ref{thm:CLT}, and then Theorems \ref{thm:lorentz}, \ref{thm:CLT-var} and Corollary \ref{cor:lorentz-D}. Inspired by \cite[Section 3]{Liv96}, we condition on the past and use that the conditional measures equidistribute. In our case the conditional measures are those of the \matdescs{}, as in \cite{Dol04lim, MR2499824}, and the conditioning is provided by Lemma \ref{lem:regular}. Indeed, as we will see, a function of the past is a regular density on the \matdescs{}.

We work on $\Sigma_\flat$. The map $\Phi_{s_\flat}:\cM\to\Sigma_\flat$, $(q,p)\mapsto(q+s_\flat p,p)$, is bi-Lipschitz and it conjugates $\cF$, $\mu$ to $\cF_\flat$, $\mu^\flat$. We use it to carry to $\Sigma_\flat$ the functions and the definitions of Section \ref{sec:setting}, without changing the names. So, in this section, for $x=(q,p)\in\Sigma_\flat$, $\tau(x)$ is $s_\flat$ plus the time from $x$ to its next collision and $\varkappa(x)=\tau(x)p$. The adapted H\"older functions are the bounded Borel functions $f:\Sigma_\flat\to\bR^d$ for which there is $C$ with $\|f(x)-f(y)\|\le C\|x-y\|^\alpha$ for all $x,y$ whose last contact is not tangent and with the same next obstacle, in the cover (here the last obstacles can be different, since $f$ is bounded and the points of $\Sigma_\flat$ with different last obstacles are at a distance bounded from below). The matrix $\Sigma_f$ is \eqref{eq:CLT-cov} with $\cF_\flat$, $\mu^\flat$ in place of $\cF$, $\mu$. A point $a\in\Sigma_\flat$ with $\cF_\flat^qa=a$ is nonsingular if $a\in\fR_{-q}$ (Definition \ref{def:sing}).

The exponent $\gamma\in(0,\frac12)$ of Section \ref{sec:standard} was arbitrary. Hence, given $f$, we can fix it with $\gamma\le\alpha/2$. For this $\gamma$, Assumption \ref{ass:EN} holds by the mixing of the billiard map (Remark \ref{rem:mixing}) and Theorem \ref{thm:E}, as in the proof of Theorem \ref{thm:main}. So the constants, and the classes $\cU_r$, can depend on $f$, through $\alpha$.

\begin{proposition}[Central Limit Theorem]\label{thm:CLT}
Let $f:\Sigma_\flat\to\bR^d$ be adapted H\"older, with $\int f\,d\mu^\flat=0$, and $S_nf=\sum_{k<n}f\circ\cF_\flat^k$. Then the series of $\Sigma_f$ converges exponentially fast, and $n^{-\frac12}S_nf$ converges in law to $\cN(0,\Sigma_f)$ with respect to every probability measure absolutely continuous with respect to $\mu^\flat$, and to every $\nu\in\cU_r$, $r\ge0$.
\end{proposition}

\subsection{Functions of the past}\ \\
In this subsection we prove that the measures of the classes $\cU_r$ equidistribute also when they are tested on adapted H\"older functions, which can be discontinuous on the singular set. Then we show that the same is true if we condition on the past. For $x\in\Sigma_\flat$ let $c_-(x)$ be the cosine of the angle of the last contact of $x$, and $c_+(x)=c_-(\cF_\flat x)$; $c_-$ is a Lipschitz function. Let
\[
\fS_s=\fS_{-1}\cup\{x\in\Sigma_\flat:c_-(x)=0\},
\]
with $\fS_{-1}$ as in Definition \ref{def:sing}. This set is compact, because $\fS_{-1}$ is compact (Lemma \ref{lem:sing}) and $c_-$ is continuous. Moreover,
\begin{equation}\label{eq:per-sing}
\mu^\flat(\{x:\operatorname{dist}(x,\fS_s)\le u\})\le\Const u\qquad\text{for all }u>0 .
\end{equation}
Indeed, for $\fS_{-1}$ this is Lemma \ref{lem:sing}. Since $c_-$ is Lipschitz, at distance at most $u$ from $\{c_-=0\}$ we have $c_-\le\Const u$, which defines a set of measure at most $\Const u^2$.
\begin{lemma}\label{lem:CLT-equi}
Let $r\ge0$. If $g$ is adapted H\"older, there are $C_g$ and $\vartheta_g\in(0,1)$, independent of $r$, such that, for all $n\ge0$ and $\nu\in\cU_r$,
\begin{equation}\label{eq:CLT-equi}
\Big|\int g\circ\cF_\flat^n\,d\nu-\int g\,d\mu^\flat\Big|\le C_g\,\vartheta_g^{\,n-rN_c}.
\end{equation}
Moreover, let $g$ be a bounded Borel function, continuous at the points of $\Sigma_\flat\setminus S$, where $S\subset\Sigma_\flat$ is compact and $\mu^\flat(S)=0$. Then $\int g\circ\cF_\flat^n\,d\nu\to\int g\,d\mu^\flat$ as $n\to\infty$, uniformly in $\nu\in\cU_r$.
\end{lemma}
\begin{proof}
If $g$ is H\"older, \eqref{eq:CLT-equi} follows from Proposition \ref{prop:two-families}. Indeed, by Lemma \ref{lem:sources}, applied to the constant function $1$, $\mu^\flat$ is an integral of measures of $\cU_{r_1}$, it is invariant, and $\cU_r,\cU_{r_1}\subset\cU_{r+r_1}$.

For $S$ as in the second statement and $\rho\in(0,1]$ let $\chi_\rho(x)=\min\{1,(\rho^{-1}\operatorname{dist}(x,S)-1)^+\}$. This is a function with Lipschitz constant $\rho^{-1}$, which vanishes within $\rho$ of $S$ and is $1$ at distance at least $2\rho$ from it. For $\nu\in\cU_r$,
\begin{equation}\label{eq:CLT-cut}
\Big|\int(g-g\chi_\rho)\circ\cF_\flat^n\,d\nu\Big|\le\|g\|_\infty\int(1-\chi_\rho)\circ\cF_\flat^n\,d\nu .
\end{equation}

We now prove \eqref{eq:CLT-equi} for an adapted H\"older $g$. Let $S=\fS_s$. The set $\Sigma_\flat$ is the union of finitely many sets at positive distance, each the bi-Lipschitz image of $\{(n,p)\in\bS^2\times\bS^2:\langle p,n\rangle\ge0\}$. So there is $c>0$ such that a point $y$ within $c\rho$ of a point $x$ with $\operatorname{dist}(x,S)>\rho$ is joined to it by a path in $\Sigma_\flat\setminus S$; so $c_-(x),c_-(y)>0$ and $x,y$ have the same next obstacle, by Lemma \ref{lem:sing}. Hence $g\chi_\rho$ is H\"older, with norm at most $\Const\rho^{-1}$. By the H\"older case, applied to $g\chi_\rho$ and to $1-\chi_\rho$, by \eqref{eq:CLT-cut} and by $\mu^\flat(1-\chi_\rho)\le\Const\rho$ (see \eqref{eq:per-sing}), the left hand side of \eqref{eq:CLT-equi} is at most $\Const(\rho^{-1}\vartheta^{\,n-rN_c}+\rho)$, for some $\vartheta\in(0,1)$. Take $\rho=\vartheta^{(n-rN_c)/2}$; for $n\le rN_c$ there is nothing to prove.

Finally, let $g$ and $S$ be as in the second statement. The function $g\chi_\rho$ is continuous on the compact set $\Sigma_\flat$, so it is a uniform limit of Lipschitz functions, and the claim holds for it and for $1-\chi_\rho$. By \eqref{eq:CLT-cut}, the limsup, as $n\to\infty$, of the supremum over $\nu\in\cU_r$ of the difference of the two sides is at most $2\|g\|_\infty\,\mu^\flat(1-\chi_\rho)$, which tends to zero with $\rho$.
\end{proof}

We now consider the conditioning on the past. The next lemma says that a function $a$ that depends only on the first $k$ points of the orbit, in the sense of \eqref{eq:CLT-past}, is almost independent of what happens after $n$ more collisions.
\begin{lemma}\label{lem:CLT-cond}
Let $f:\Sigma_\flat\to\bR$ be adapted H\"older{} with exponent at least $\gamma$. There is an integer $r_f$ such that the following holds. Let $\cG$ be a standard family, $k\ge0$ and $a:\Sigma_\flat\to[-1,1]$ a Borel function such that, for all $x,y\in\Sigma_\flat$,
\begin{equation}\label{eq:CLT-past}
|a(x)-a(y)|\le\sum_{i=0}^{k-1}|f(\cF_\flat^ix)-f(\cF_\flat^iy)| .
\end{equation}
Then the probability measures proportional to $(\cF_\flat^k)_*\big((2+a)\mu^\flat_\cG\big)$ and to $(\cF_\flat^k)_*\mu^\flat_\cG$ belong to $\cU_{r_f}$. Hence, for $n\ge0$, if $g$ is adapted H\"older and $\mu^\flat(g)=0$, then
\begin{equation}\label{eq:CLT-cond-a}
\Big|\int a\;g\circ\cF_\flat^{k+n}\,d\mu^\flat_\cG\Big|\le C\vartheta_g^{\,n},
\end{equation}
while, if $g$ is as in the second statement of Lemma \ref{lem:CLT-equi}, then
\begin{equation}\label{eq:CLT-cond-b}
\Big|\int a\;g\circ\cF_\flat^{k+n}\,d\mu^\flat_\cG-\int a\,d\mu^\flat_\cG\int g\,d\mu^\flat\Big|\le\omega(n),
\end{equation}
where $C$ and the sequence $\omega(n)\to0$ depend on $f$ and $g$, but not on $\cG$, $k$, $a$.
\end{lemma}
\begin{proof}
Let $\ell$ be \amatdesc{} of $\cF^k_{\flat,*}\cG$, $x,y\in\ell^\flat$ and $1\le j\le k$. The points $\cF_\flat^{-j}x$, $\cF_\flat^{-j}y$ belong to $\ell_j^\flat$, for one \matdesc{} $\ell_j$ of $\cF^{k-j}_{\flat,*}\cG$, the ancestor of $\ell$. As in \eqref{eq:pers-back}, $\|\cF_\flat^{-j}x-\cF_\flat^{-j}y\|\le\Const\nu_*^{\,j}\|x-y\|$. Moreover the last contact of $\cF_\flat^{-j}x$ and $\cF_\flat^{-j}y$ is a collision, not tangent, and they have the same next obstacle, in the cover. Indeed, the points of $\ell$ come from points of $\ell_j$ that, at each step, were on the same side of the tangency, and in a step all the collisions are with one obstacle (Definitions \ref{def:step} and \ref{def:children}, Lemma \ref{lem:one-obstacle}). Since the distances are bounded and $\gamma\le\alpha$,
\[
\begin{split}
|a(\cF_\flat^{-k}x)-a(\cF_\flat^{-k}y)|&\le\sum_{j=1}^k|f(\cF_\flat^{-j}x)-f(\cF_\flat^{-j}y)|\\
&\le\Const\sum_{j\ge1}\nu_*^{\,\alpha j}\|x-y\|^\alpha\le H\|x-y\|^\gamma ,
\end{split}
\]
with $H$ independent of $k$. By Lemma \ref{lem:counts}, $(\cF_\flat^k)_*\big(\frac13(2+a)\mu^\flat_\cG\big)=\sum_\ell p_\ell\,d\,\mu^\flat_\ell$, over the \matdescs{} $(p_\ell,\ell)$ of $\cF^k_{\flat,*}\cG$, with $d=\frac13(2+a\circ\cF_\flat^{-k})\in[\frac13,1]$, and $W(\cF^k_{\flat,*}\cG)\le(B+C_0)\delta^{-1}$. So Lemma \ref{lem:regular} applies, with $\epsilon=\frac13$, $m\ge\frac13$, $A=\max\{1,B+C_0\}$, and it gives the first claim; for the second measure take $a=0$.

Let $\nu_a,\nu_0\in\cU_{r_f}$ be the two measures and $\bar a=\int a\,d\mu^\flat_\cG$. Then
\[
\int a\;g\circ\cF_\flat^{k+n}\,d\mu^\flat_\cG=(2+\bar a)\int g\circ\cF_\flat^n\,d\nu_a-2\int g\circ\cF_\flat^n\,d\nu_0 ,
\]
and the two bounds follow from Lemma \ref{lem:CLT-equi}.
\end{proof}

\subsection{Proof of Proposition \ref{thm:CLT}}\ \\
We show that the characteristic functions converge, first for the measures of the standard families, and then for the other initial measures. Let $\xi\in\bR^d$, $g=\langle\xi,f\rangle$, $g_j=g\circ\cF_\flat^j$, $S_k=\sum_{j<k}g_j$ and $c_l=\mu^\flat(g\,g_l)$. Let $\cG$ be a standard family and $\bE$ the integral with respect to $\mu^\flat_\cG$. In this proof $\vartheta\in(0,1)$, $\Const$ and the $o(1)$ depend on $g$, but not on $\cG$.

We first estimate the correlations. Let $s\in[0,1]$ and $a_k=e^{isS_k}$. We claim that there are sequences $\omega_l(n)\to0$, as $n\to\infty$, independent of $s$ and $\cG$, such that, for $0\le k\le i\le j$ and $l\ge0$,
\begin{equation}\label{eq:CLT-corr}
\begin{split}
&|\bE(a_kg_j)|\le\Const\vartheta^{\,j-k},\qquad|\bE(a_kg_ig_j)|\le\Const\vartheta^{\,j-i},\\
&|\bE(a_kg_ig_{i+l})-\bE(a_k)\,c_l|\le\omega_l(i-k).
\end{split}
\end{equation}
The real and imaginary parts of $a_k$ satisfy \eqref{eq:CLT-past}, for the function $g$ in place of $f$. Hence \eqref{eq:CLT-cond-a} gives the first bound. Those of $(1+\|g\|_\infty)^{-1}a_kg_i$ are also bounded by one and satisfy \eqref{eq:CLT-past}, with $i+1$ in place of $k$. This gives the second bound for $j>i$, and for $j=i$ it is trivial. Finally, $g\,g_l$ is bounded and continuous at the points of $\fR_{-(l+1)}$, at which $c_->0$, because $\cF_\flat^l$ is continuous there and the next obstacles of $x$ and $\cF_\flat^lx$ are locally constant (Lemma \ref{lem:sing}), while $\fS_{-(l+1)}\cup\{c_-=0\}$ is compact and has measure zero; so \eqref{eq:CLT-cond-b} gives the third.

For $k=0$ the proof of the second bound applies also to $\bE(g_i\,g'_{i+l})$, where $g,g'$ are two adapted H\"older functions with zero average and exponent at least $\gamma$. As $i\to\infty$ this integral converges to $\mu^\flat(g\;g'\circ\cF_\flat^l)$, as in the third bound. Hence
\begin{equation}\label{eq:CLT-dec}
|\mu^\flat(g\;g'\circ\cF_\flat^l)|\le\Const\vartheta^l,\qquad l\ge0 ,
\end{equation}
where $\Const$ and $\vartheta$ depend on $g$ and $g'$. In particular $|c_l|\le\Const\vartheta^l$, the series $\Sigma_f$ converges exponentially fast and, summing over the pairs of times and using that $\mu^\flat$ is invariant,
\begin{equation}\label{eq:CLT-var}
\mu^\flat\big(\|S_nf\|^2\big)\le\Const n .
\end{equation}
Let $\sigma^2=\langle\xi,\Sigma_f\,\xi\rangle=c_0+2\sum_{l\ge1}c_l$.

We now estimate the characteristic function, as a telescoping sum. Let $s=n^{-\frac12}$ and $\phi_j=\bE(a_j)$. We have to show that $\phi_n\to e^{-\frac12\sigma^2}$. Let $m=\lceil C_m\ln n\rceil$, with $\vartheta^m\le n^{-1}$, let $m\le j<n$ and $a=a_{j-m}$. Since $g$ is bounded,
\[
a_{j+1}-a_j=a_j\big(is\,g_j-\tfrac12s^2g_j^2\big)+O(s^3),\qquad a_j=a\Big(1+is\sum_{l=1}^mg_{j-l}\Big)+O(s^2m^2).
\]
Hence
\[
\phi_{j+1}-\phi_j=is\,\bE(a\,g_j)-s^2\Big[\tfrac12\bE(a\,g_j^2)+\sum_{l=1}^m\bE(a\,g_{j-l}g_j)\Big]+O(s^3m^2).
\]
By \eqref{eq:CLT-corr}, the first term is $O(sn^{-1})$. For $0\le l\le m$ we have $j-l-(j-m)=m-l$ and $|c_l|\le\Const\vartheta^l$; so \eqref{eq:CLT-corr} gives
\[
\sum_{l=0}^m\big|\bE(a\,g_{j-l}g_j)-\bE(a)c_l\big|\le\sum_{l=0}^m\min\{\omega_l(m-l),\Const\vartheta^l\},
\]
which does not depend on $j$ and tends to zero as $n\to\infty$, by dominated convergence. Finally $\bE(a)=\phi_j+O(sm)$ and $\sum_{l>m}|c_l|\le\Const\vartheta^m$. Therefore there is a sequence $\eta_n\to0$, independent of $j$ and $\cG$, such that
\[
\phi_{j+1}=\big(1-\tfrac12s^2\sigma^2\big)\phi_j+s^2e_j,\qquad|e_j|\le\eta_n\qquad(m\le j<n).
\]
The powers of $1-\frac12s^2\sigma^2$ with exponent at most $n$ are bounded by $e^{|\sigma^2|}$. So, iterating from $m$ to $n$, and since $ns^2=1$ and $|\phi_m-1|\le\Const sm$,
\[
\Big|\phi_n-\Big(1-\frac{\sigma^2}{2n}\Big)^{n-m}\Big|\le\Const(sm+\eta_n) .
\]
Hence $\phi_n\to e^{-\frac12\sigma^2}$, uniformly in $\cG$. In particular $\sigma^2\ge0$, because $|\phi_n|\le1$; so $\Sigma_f$ is positive semidefinite. Since $\xi$ is arbitrary, this is the convergence of the characteristic functions.

It remains to consider the other initial measures. For $\nu\in\cU_r$ we apply the above to $(\cF_\flat^{rN_c})_*\nu$: $S_nf\circ\cF_\flat^{rN_c}-S_nf$ is bounded by $2rN_c\|f\|_\infty$. By Lemma \ref{lem:sources}, a measure $h\mu^\flat$, with $h$ Lipschitz and bounded from below by a positive constant, is an integral of measures of some $\cU_r$, so the claim holds for it, by dominated convergence. These densities are dense in the set of  probability densities in $L^1(\mu^\flat)$, and the characteristic functions with respect to $h\mu^\flat$ and $h'\mu^\flat$ differ by at most $\|h-h'\|_{L^1(\mu^\flat)}$.\qed

\subsection{Proof of Theorem \ref{thm:lorentz}}\ \\
The idea is the following. By the law of large numbers, the number of collisions up to time $t$ is close to $t$ divided by the average of $\tau$. Hence, the position of the particle at time $t$ can be compared with the sum of the displacements over a fixed number of collisions, to which Proposition \ref{thm:CLT} applies.

Let $x$ be the initial state and $x_1\in\Sigma_\flat$ the point of its orbit at time $s_\flat$ after its next collision. The Liouville measure on a fundamental domain is the image of $\bar\tau^{-1}\mu^\flat\times dt$ on $\{(z,u):0\le u<\tau(z)\}$, up to a constant factor, under $(z,u)\mapsto\Phi_u\Phi_{-s_\flat}z$, where $\bar\tau=\mu^\flat(\tau)$, and the point $x_1$ of this state is $\cF_\flat z$. Since $\mu^\flat$ is invariant, the law of $x_1$ is absolutely continuous with respect to $\mu^\flat$. The positions at time $t$ of the particles that start from $x$ and from $x_1$ differ by at most $\Const$. So we can assume that the initial state is on $\Sigma_\flat$, with a law $\nu$ absolutely continuous with respect to $\mu^\flat$.

Let $n(t)$ be the number of  collisions up to time $t$ and $N=\lfloor t/\bar\tau\rfloor$. Then
\begin{equation}\label{eq:CLT-time}
\|q(t)-q(0)-S_{n(t)}\varkappa\|\le2\tau_{\max},\qquad|t-S_{n(t)}\tau|\le2\tau_{\max}.
\end{equation}
Moreover $\mu^\flat(\varkappa)=0$, since the time reversal $z\mapsto z^*$ of the proof of Lemma \ref{lem:sing} preserves $\mu^\flat$ and $\varkappa(z^*)=-\varkappa(\cF_\flat^{-1}z)$ almost everywhere. By Proposition \ref{thm:CLT}, $t^{-\frac12}S_N\varkappa$ converges in law to $\cN(0,D)$. So, for $\eta>0$, we must show that $\nu(A_t)\to0$ as $t\to\infty$, where $A_t$ is the set of  points for which there is $n$ with $|t-S_n\tau|\le2\tau_{\max}$ and $\|S_n\varkappa-S_N\varkappa\|\ge\eta\sqrt t$. Since $\nu$ is absolutely continuous, it suffices to show that $\mu^\flat(A_t)\to0$. Here $\Const$ can depend on $\eta$, and $t$ is large.

Let $m_\pm=N\pm\lceil t^{\frac58}\rceil$. If $|t-S_n\tau|\le2\tau_{\max}$ for some $n\ge m_+$, then $S_{m_+}(\tau-\bar\tau)\le-\bar\tau t^{\frac58}+\Const$, since $S_n\tau$ increases with $n$, and similarly for $n\le m_-$. By \eqref{eq:CLT-var} for $\tau-\bar\tau$ and Chebyshev's inequality, this has probability at most $\Const t\,(t^{\frac58})^{-2}=\Const t^{-\frac14}$. On the other hand, let $k=\lceil t^{\frac38}\rceil$. By the invariance of $\mu^\flat$ and \eqref{eq:CLT-var} for $\varkappa$, the probability that $\|S_m\varkappa-S_N\varkappa\|\ge\frac12\eta\sqrt t$ for some multiple $m$ of $k$ with $|m-N|\le2t^{\frac58}$ is at most
\[
\Const\,\frac{t^{\frac58}}{t^{\frac38}}\cdot\frac{t^{\frac58}}{\eta^2t}\le\Const t^{-\frac18},
\]
and between two consecutive multiples of $k$ the sum changes by at most $k\|\varkappa\|_\infty<\frac12\eta\sqrt t$. Hence $\mu^\flat(A_t)\le\Const t^{-\frac18}$.
\qed

\subsection{Proof of Theorem \ref{thm:CLT-var}}\label{sec:CLT-var}\ \\
The idea of the proof is the following. If the variance vanishes, then a two-sided sum of correlations vanishes for every test function. We choose a test function supported on the points that follow the periodic orbit for a long time. There the sum is large, and what is left is bounded, because after the last constraint the measure is regular along the unstable surfaces. All the functions below are defined almost everywhere. As before, $\cF_\flat^{-1}$ denotes the inverse of $\cF_\flat$ where it is defined.

We start with a consequence of zero variance. Let $\Sigma_f\,\xi=0$, $f_\xi=\langle\xi,f\rangle$, and let $h$ be a Lipschitz function on $\Sigma_\flat$. The function $(f_\xi,h-\mu^\flat(h))$ is adapted H\"older, with zero average and the exponent of $f$. Its matrix $\Sigma$ is positive semidefinite by Proposition \ref{thm:CLT}, and $\Sigma_{11}=\langle\xi,\Sigma_f\,\xi\rangle=0$. Hence $\Sigma_{12}=0$, that is, since $\mu^\flat$ is invariant and $\mu^\flat(f_\xi)=0$,
\begin{equation}\label{eq:CLT-zero}
\sum_{j\in\bZ}\mu^\flat\big(h\;f_\xi\circ\cF_\flat^{\,j}\big)=0,
\end{equation}
where the series converges absolutely, by \eqref{eq:CLT-dec} for $h-\mu^\flat(h)$ and $f_\xi$, in the two orders.

Next we look for balls on which $\cF_\flat$ is regular. Let $\fS_s$, $c_-$, $c_+$ be as before Lemma \ref{lem:CLT-equi}.
\begin{lemma}\label{lem:reg-balls}
There is $c_{\rm r}\in(0,1]$, depending only on the table, such that the following holds. Let $x\in\Sigma_\flat$, with $d=\operatorname{dist}(x,\fS_s)>0$, and $y\in\Sigma_\flat\cap B(x,c_{\rm r}d)$. Then:
\begin{enumerate}
\item[(i)] $y$ has the last obstacle of $x$, in the cover, and $c_-(y)\ge c_{\rm r}d$;
\item[(ii)] $y$ has the next obstacle of $x$, in the cover, $c_+(y)^2\ge c_{\rm r}d$, and $\cF_\flat$ is $\cC^1$ and Lipschitz on $\Sigma_\flat\cap B(x,c_{\rm r}d)$.
\end{enumerate}
\end{lemma}
\begin{proof}
$\Sigma_\flat$ is the union, over the obstacles, of the sets $\{(\bar q+s_\flat p,p):\bar q\in\partial B_j,\ \langle p,n(\bar q)\rangle\ge0\}$, which are at positive distance from each other, also in the cover; each is the bi-Lipschitz image of $\{(n,p)\in\bS^2\times\bS^2:\langle p,n\rangle\ge0\}$. On each of them $c_-=\langle p,n\rangle$ is Lipschitz and, turning $p$ towards the tangent plane with $\bar q$ fixed, $c_-$ vanishes after an angle at most $2c_-$; so $c_-\ge\operatorname{dist}(\cdot,\{c_-=0\})/\Const$. Hence, for $c_{\rm r}$ small, $y$ has the last obstacle of $x$ and $c_-(y)\ge(1-c_{\rm r})d/\Const\ge c_{\rm r}d$. This is (i). Let $y'$ be another point of the ball. By Lemma \ref{lem:near-tangency}, with $a=c_{\rm r}d$ and $c=(c_{\rm r}d)^{\frac12}$, and $2C_hc_{\rm r}\le1$, the points $y,y'$ have the next obstacle of $x$, with $\cos\vf\ge c$. Near $y$, $\cF_\flat$ is given by the formulas of a free flight, a reflection and a free flight of duration $s_\flat$, which are polynomials in the state and in $\cos\vf=\kappa\sqrt{-h}$, with $h<0$ (proof of Lemma \ref{lem:curv-points}); so it is $\cC^1$, and it is Lipschitz by \eqref{eq:reg-gap}, whose proof uses only that the two points have the same next obstacle, with $\cos\vf\ge c$.
\end{proof}

We now define the \emph{tubes} around a periodic orbit. Let $a\in\Sigma_\flat$ be a nonsingular periodic point, of period $q$, and $a_i=\cF_\flat^ia$, $i\in\bZ$. Let $B_i(\rho)=\Sigma_\flat\cap B(a_i,\rho)$. The points $a_i$ are finitely many and at a positive distance from the compact set $\fS_s$. So, by Lemma \ref{lem:reg-balls}, there are $\ve_a>0$ and $c_a>0$ such that the points of $B_i(4\ve_a)$ have the last and the next obstacle of $a_i$, in the cover, with $c_-\ge c_a$ and $c_+\ge c_a$, and $\cF_\flat$ is Lipschitz and $\cC^1$ on $B_i(4\ve_a)$; decreasing $\ve_a$, the same holds for $\cF_\flat^{-1}$, by the time reversal of the proof of Lemma \ref{lem:sing}. For $L\ge0$ and $\rho\le4\ve_a$ let
\[
\begin{split}
&\cT_L(\rho)=\{y:\cF_\flat^iy\in B_i(\rho),\ 0\le i\le L\},\\
&\cO_L(\rho)=\{x:\cF_\flat^{-i}x\in B_{-i}(\rho),\ 0\le i\le L\}.
\end{split}
\]
The first lemma says that the tube does not become much smaller if we divide its radius by a constant. It is enough to know it for infinitely many $L$, and then it follows from the expansion of the quantity $\langle q'-q,p'-p\rangle$.

\begin{lemma}\label{lem:CLT-thin}
Let $a$ be a nonsingular periodic point of period $q$, $R\ge1$ and $0<\rho\le4\ve_a/R$. There is $C$ such that $\mu^\flat(\cT_L(R\rho))\le C\mu^\flat(\cT_L(\rho))$ for infinitely many multiples $L$ of $q$.
\end{lemma}
\begin{proof}
Let $\fm$ be as in \eqref{eq:secant-ml}, in the cover; so $|\fm(y,y')|\le\|y-y'\|^2$. Let $y,y'\in\Sigma_\flat$ have the same next obstacle, let $q_-,q'_-$ be the points of their next collisions, $\vf,\vf'$ the angles and $p_+,p'_+$ the velocities after them. Both flights after the collision last $s_\flat$. Hence, as for \eqref{eq:m-identity},
\[
\fm(\cF_\flat y,\cF_\flat y')-\fm(y,y')\ge\kappa(\cos\vf+\cos\vf')\|q'_--q_-\|^2+s_\flat\|p'_+-p_+\|^2 .
\]
Since $\cF_\flat y=(q_-+s_\flat p_+,p_+)$, there is $c\in(0,1]$, depending on $a$, such that the right hand side is at least $c\,\|\cF_\flat y-\cF_\flat y'\|^2$ if $y'=a_i$ and $y\in B_i(4\ve_a)$.

Let $m$ be a positive multiple of the period and $y\in\cT_{L+2m}(R\rho)$; let $d_i=\|\cF_\flat^{i+m}y-a_i\|$ for $-m\le i\le L+m$, so that $d_i\le R\rho$, and, for $0\le j\le m$, $D_j=\sum_{i=-m+j}^{L+m-j}d_i^2$. Summing the above bound from $-m+j$ to $L+m-j$,
\[
c\,D_{j+1}\le c\sum_{i=-m+j+1}^{L+m-j}d_i^2\le d_{-m+j}^2+d_{L+m-j}^2=D_j-D_{j+1}\qquad(0\le j<m),
\]
so $D_{j+1}\le(1+c)^{-1}D_j$, and $D_1\le2c^{-1}(R\rho)^2$. Hence $D_m\le2c^{-1}(1+c)^{1-m}R^2\rho^2<\rho^2$ if $m$ is large, depending on $c$ and $R$ but not on $L$. We fix such an $m$. Then $\cF_\flat^my\in\cT_L(\rho)$, that is, $\cT_{L+2m}(R\rho)\subset\cF_\flat^{-m}(\cT_L(\rho))$ (preimage) and, since $\mu^\flat$ is invariant, $\mu^\flat(\cT_{L+2m}(R\rho))\le\mu^\flat(\cT_L(\rho))$.

Let $\Lambda_a\ge1$ be a Lipschitz constant of $\cF_\flat$ on the sets $B_i(4\ve_a)$. Then $B_0(R\rho\Lambda_a^{-L})\subset\cT_L(R\rho)$ and, since $\mu^\flat$ has near $a$ a density bounded from below with respect to the four-dimensional volume of $\Sigma_\flat$, $\mu^\flat(\cT_L(R\rho))\ge c'\Lambda_a^{-4L}$, with $c'>0$ that depends on $a$, $R$, $\rho$. Let $C>\Lambda_a^{8m}$. If the claim fails for this $C$, there is $L_0$ such that, for every multiple $L\ge L_0$ of the period,
\[
\mu^\flat(\cT_{L+2m}(R\rho))\le\mu^\flat(\cT_L(\rho))<C^{-1}\mu^\flat(\cT_L(R\rho)).
\]
Hence $c'\Lambda_a^{-4(L_0+2mj)}\le\mu^\flat(\cT_{L_0+2mj}(R\rho))\le C^{-j}$ for all $j$, if $L_0$ is a multiple of the period: a contradiction, for $j$ large.
\end{proof}

The second lemma controls the correlations after the last constraint. They are bounded, uniformly in the length $L$ of the tube, by the measure of a tube with a larger radius.
\begin{lemma}\label{lem:CLT-tube}
Let $a$ be a nonsingular periodic point, $g$ an adapted H\"older real function, with exponent at least $\gamma$ and $\mu^\flat(g)=0$, and $C_\chi\ge1$. There are $\ve_1>0$ and $C_3\ge1$, which depend only on $a$ and on the constants fixed before, with $C_3\ve_1\le4\ve_a$, and, for each $\ve\in(0,\ve_1]$, a constant $C$ such that the following holds. Let $L\ge0$ and, for $0\le i\le L$, let $\chi_i:\Sigma_\flat\to[0,1]$ have Lipschitz constant at most $C_\chi/\ve$ and vanish outside $B_{-i}(\ve)$. Then $\hat H=\prod_{i=0}^{L}\chi_i\circ\cF_\flat^{-i}$ satisfies
\[
\Big|\sum_{k\ge0}\mu^\flat\big(\hat H\;g\circ\cF_\flat^k\big)\Big|\le C\,\mu^\flat(\cO_L(C_3\ve)).
\]
\end{lemma}
\begin{proof}
Note that $\hat H=0$ outside $\cO_L(\ve)$. In this proof $\Const$ depends only on the table, the cone and $a$, unless said otherwise. By the proof of Lemma \ref{lem:sources}, for the constant function $1$, and the invariance of $\mu^\flat$,
\begin{equation}\label{eq:CLT-src}
\mu^\flat=\int_\cZ(\cF_\flat^{L+1})_*\sigma_z\,d\fs(z),
\end{equation}
where $\sigma_z$ is the image under $\pi_\flat$ of the measure $\langle p,\hat n(z)\rangle\,d\omega(p)$ on $\{(z+s_\flat p,p):p\in\fO(z)\}$. We show that, for each $z$, the points that matter are in one \matdesc{}.

Fix $z$, and let $E_z$ be the set of the $p\in\fO(z)$ with $\cF_\flat^{L+1}\pi_\flat(z,p)\in\cO_L(\ve)$. If $E_z=\emptyset$, then $\hat H\circ\cF_\flat^{L+1}=0$ $\sigma_z$-almost everywhere. Otherwise we fix $p_0\in E_z$ and we let $y_0=(z+s_\flat p_0,p_0)$ and, for $0\le m\le L$, $y_{m+1}=\Phi_{t_m}y_m$, where $t_m$ is $s_\flat+d_*$ plus the time from $y_m$ to its next collision, with $d_*\le s_\flat$ as in the proof of Lemma \ref{lem:sources}; so $t_m\le\tau_{\max}$. Let $x_m=\pi_\flat(y_m)=\cF_\flat^m\pi_\flat(z,p_0)$, so $x_m\in B_{m-L-1}(\ve)$ for $1\le m\le L+1$, and $\|x_0-a_{-L-1}\|\le\Const\ve$, since $\cF_\flat^{-1}$ is Lipschitz on $B_{-L}(\ve)$. Let $\varrho=C_2\ve$, with $C_2$ a large constant that depends only on $a$ and on the constants fixed before, fixed below, and $\ve\le\ve_1$ small, depending on $C_2$. We define by induction pairs $\ell_0,\dots,\ell_{L+1}$, with constant density, the disc $D(\varrho)=\{\|\xi\|<\varrho\}$ as domain and $y_m=\bG_m(0)$, such that the leaf of $\ell_{m+1}$ is contained in the image under $\Phi_{t_m}$ of that of $\ell_m$.

The leaf of $\ell_0$ is the part of the sphere $\{(z+s_\flat p,p)\}$ over $D(\varrho)$, in the chart based at $y_0$. Since $c_-(x_0)\ge c_a$, the distance of $p_0$ from the boundary of $\fO(z)$ is at least $\Const^{-1}$; so, for $\ve$ small, this is the leaf of a ready initial-standard pair, as in the proof of Lemma \ref{lem:sources}, and it is contained in $\{(z+s_\flat p,p):p\in\fO(z)\}$.

Given $\ell_m$, the points of $\ell_m^\flat$ are within $\Const\varrho+\Const\ve\le4\ve_a$ of $a_{m-L-1}$, so their next collision is with the same obstacle, with $\cos\vf\ge c_a$, and, for $\ve$ small, $t_m$ is an admissible step in which all of them collide. In the chart based at $y_{m+1}$, the image of the leaf under $\Phi_{t_m}$ is a graph over an open set $V$, which contains $0$, and the inverse $\Upsilon:V\to D(\varrho)$ of the map between the charts contracts the distances by $\nu<1$ (Lemma \ref{lem:expansion} and the lines after it). Moreover $D(\varrho)\subset V$. Indeed, if not, there is $\zeta$ with $\|\zeta\|<\varrho$, $\zeta\notin V$ and $s\zeta\in V$ for $0\le s<1$. Then $\|\Upsilon(s\zeta)\|\le\nu\varrho$, so $\Upsilon(s\zeta)$ has a limit point $\xi\in D(\varrho)$ as $s\to1$, and $\zeta$ is the image of $\xi$ by continuity, a contradiction. So we can take for $\ell_{m+1}$ the part of the image over $D(\varrho)$. It is \amatdesc{}. Indeed, a disc is admissible, simply connected and without slits, and the conditions of \eqref{eq:sp_manif} on the graph follow from Lemmata \ref{lem:history}, \ref{lem:E-images} and \ref{lem:graph_regularity}, because $\cos\vf\ge c_a$.

We have $\cF_\flat^{-i}\ell_{L+1}^\flat\subset\ell_{L+1-i}^\flat$, whose points are within $C_3\ve$ of $a_{-i}$, $0\le i\le L$; hence $\ell_{L+1}^\flat\subset\cO_L(C_3\ve)$. On the other hand, if $C_2$ is large, $\cF_\flat^{L+1}\pi_\flat(z,p_1)\in\ell_{L+1}^\flat$ for every $p_1\in E_z$. Indeed, let $x'_m$ be the points of its orbit; then $\|x'_m-x_m\|\le2\ve$ for $1\le m\le L+1$, and $\|x'_0-x_0\|\le\Const\ve$. So $\|p_1-p_0\|\le\Const\ve$ and $x'_0\in\ell_0^\flat$. If $x'_m\in\ell_m^\flat$, then $x'_{m+1}$ and $x_{m+1}$ are the projections under $\pi_\flat$ of two points of the image of the leaf of $\ell_m$; there the distances are comparable with those on $\Sigma_\flat$, so these points are at distance at most $\Const\ve<\varrho$, and $x'_{m+1}\in\ell_{m+1}^\flat$. We write $\ell_z=\ell_{L+1}$. Thus $\hat H=0$ at $(\cF_\flat^{L+1})_*\sigma_z$-almost every point outside $\ell_z^\flat$, and $W(\ell_z)\le\Const/\ve$.

Next we look at the densities. On $\ell_z^\flat$ the measure $(\cF_\flat^{L+1})_*\sigma_z$ is $m'_z\,v\,\mu^\flat_{\ell_z}$, where $\sup v=1$ and $m'_z>0$. Here $v$ is proportional to the product of the initial density, which is Lipschitz and bounded from below (proof of Lemma \ref{lem:sources}, for the constant function $1$), carried by the flow, and of the Jacobians of the steps. By Lemma \ref{lem:jacobian}, by $|\ln\cos\vf-\ln\cos\vf'|\le\Const c_a^{-1}d$ (Lemma \ref{sublem:tauYreg}), and since going back the distances are multiplied by at most $\nu_*$ at each step, $v\ge\epsilon$ and $\operatorname{Hol}(v)\le H$, with $\epsilon>0$ and $H$ that depend on $a$ but not on $L$, $z$. For the same reason, on $\ell_z^\flat$,
\[
\operatorname{Hol}(\hat H)\le\sum_{i=0}^{L}\frac{C_\chi}{\ve}\,\Const\nu_*^{\,\gamma i}\le\frac{\Const C_\chi}{\ve}.
\]
We write $\hat H\,v=(1+\hat H)\,v-v$. By Lemma \ref{lem:regular}, applied to the family $\{(1,\ell_z)\}$ and to the functions $\frac12(1+\hat H)v$ and $v$, both measures, normalized, belong to $\cU_r$, with $r$ that depends on $a$, $\ve$, $C_\chi$ but not on $L$, $z$. So, by \eqref{eq:CLT-equi}, for every $K$,
\[
\Big|\sum_{k=0}^K\int\hat H\,v\;g\circ\cF_\flat^k\,d\mu^\flat_{\ell_z}\Big|\le\Const\int(2+\hat H)\,v\,d\mu^\flat_{\ell_z}\le\Const\int v\,d\mu^\flat_{\ell_z},
\]
where the constants depend on $a$, $\ve$, $C_\chi$, $g$. We multiply by $m'_z$: the right hand side becomes $\Const\,(\cF_\flat^{L+1})_*\sigma_z(\ell_z^\flat)\le\Const\,(\cF_\flat^{L+1})_*\sigma_z(\cO_L(C_3\ve))$. Integrating over $z$, by \eqref{eq:CLT-src},
\[
\Big|\sum_{k=0}^K\mu^\flat\big(\hat H\;g\circ\cF_\flat^k\big)\Big|\le\Const\,\mu^\flat(\cO_L(C_3\ve)),
\]
and we let $K\to\infty$; the series converges, since by \eqref{eq:CLT-equi} its terms are exponentially small.
\end{proof}

We will also use the time reversal. Let $z\mapsto z^*$ be the involution of the proof of Lemma \ref{lem:sing}. It preserves $\mu^\flat$, it is bi-Lipschitz, with a constant $C_*$, and $\cF_\flat^{-j}z=(\cF_\flat^jz^*)^*$ almost everywhere. Hence, for bounded functions $h$, $g$ and $k\ge1$, with $h^*(z)=h(z^*)$ and $g^*(z)=g(z^*)$,
\begin{equation}\label{eq:CLT-rev}
\mu^\flat\big(h\;g\circ\cF_\flat^{-k}\big)=\mu^\flat\big(h^*\;g^*\circ\cF_\flat^{k}\big)=\mu^\flat\big(h^*\;\tilde g\circ\cF_\flat^{k-1}\big),\qquad\tilde g=g^*\circ\cF_\flat .
\end{equation}
If $g$ is adapted H\"older, so is $\tilde g$, with half the exponent; for $g=\langle\xi,f\rangle$ this is at least $\gamma$, since $\gamma\le\alpha/2$. Indeed, if $z$ has position $q$, velocity $v$ and its next collision after a time $t(z)$, then $(\cF_\flat z)^*$ has position $q+(t(z)-s_\flat)v$ and velocity $-v$. Hence it is on the line of $z$, run backward, and its next collision is the last collision of $z$. The last contact of $(\cF_\flat z)^*$ is the next collision of $z$, not tangent. For two points $z,z'$ with the same next obstacle and the last contact not tangent, $|t(z)-t(z')|\le\Const\|z-z'\|^{\frac12}$ by \eqref{eq:tau-explicit}; and, if $\|z-z'\|$ is small, their last collisions are with the same obstacle, so that $(\cF_\flat z)^*$ and $(\cF_\flat z')^*$ have the same next obstacle. Finally, $a^*$ is a nonsingular periodic point, with $\cF_\flat^{-i}a^*=(a_i)^*$.

We can now prove Theorem \ref{thm:CLT-var}. Let $a$ be a nonsingular periodic point of period $q$ and assume, by contradiction, that $\Sigma_f\,\xi=0$ and $b=\langle\xi,S_qf(a)\rangle\ne0$; changing the sign of $\xi$, $b>0$. Let $\psi(t)=\min\{1,2(1-t)^+\}$ and $\psi_i(x)=\psi(\|x-a_i\|/\ve_0)$, where $\ve_0$ is so small that Lemma \ref{lem:CLT-tube} applies to $a$ with $\ve=\ve_0$, $C_\chi=2$, and to $a^*$ with $\ve=C_*\ve_0$, $C_\chi=2C_*^2$, that $C_3C_*^2\ve_0\le4\ve_a$, where $C_3$ is the larger of the two constants of the lemma, for $a$ and $a^*$, and that $|f_\xi(x)-f_\xi(a_i)|\le b/(4q)$ for $x\in B_i(\ve_0)$; the latter is possible because $x$ and $a_i$ have the same next obstacle, in the cover. For $K\ge1$ let $L=Kq$ and
\[
h=\prod_{i=0}^{L}\psi_i\circ\cF_\flat^{\,i} .
\]
It is a Lipschitz function. Indeed, by induction on $m$, the function $\prod_{i\le m}\psi_i\circ\cF_\flat^i$ vanishes outside a compact subset of the open set on which $\cF_\flat^{m+1}$ is $\cC^1$. If $h(x)>0$ then $\cF_\flat^jx\in B_j(\ve_0)$ for $0\le j\le L$, so $S_Lf_\xi(x)\ge Kb-\frac14Kb\ge\frac12Kb$, and
\[
\sum_{j=0}^{L-1}\mu^\flat\big(h\;f_\xi\circ\cF_\flat^{\,j}\big)\ge\frac{Kb}2\,\mu^\flat(h).
\]
Since $\mu^\flat$ is invariant, $\sum_{j\ge L}\mu^\flat(h\,f_\xi\circ\cF_\flat^j)=\sum_{k\ge0}\mu^\flat(\hat H\,f_\xi\circ\cF_\flat^k)$, with $\hat H=h\circ\cF_\flat^{-L}=\prod_{i=0}^{L}\psi_{L-i}\circ\cF_\flat^{-i}$; here $\psi_{L-i}$ is centred at $a_{L-i}=a_{-i}$. By Lemma \ref{lem:CLT-tube} for $a$ and $f_\xi$, this sum is at most $C\mu^\flat(\cO_L(C_3\ve_0))=C\mu^\flat(\cT_L(C_3\ve_0))$ in absolute value; the equality holds because $\cO_L(\rho)=\cF_\flat^L(\cT_L(\rho))$ up to a set of measure zero. By \eqref{eq:CLT-rev}, $\sum_{k\ge1}\mu^\flat(h\,f_\xi\circ\cF_\flat^{-k})=\sum_{k\ge0}\mu^\flat(h^*\,\tilde f_\xi\circ\cF_\flat^k)$, with $h^*=\prod_{i=0}^{L}\psi_i^*\circ\cF_\flat^{-i}$, where $\psi_i^*(z)=\psi_i(z^*)$ vanishes outside the ball of radius $C_*\ve_0$ centred at $(a_i)^*=\cF_\flat^{-i}a^*$, and has Lipschitz constant at most $2C_*/\ve_0$. So Lemma \ref{lem:CLT-tube}, for $a^*$ and $\tilde f_\xi$, gives the bound $C\mu^\flat(\{z:\|\cF_\flat^{-i}z-(a_i)^*\|<C_3C_*\ve_0,\ 0\le i\le L\})$, and the image of this set under $z\mapsto z^*$ is contained in $\cT_L(C_3C_*^2\ve_0)$. Since $h=1$ on $\cT_L(\frac12\ve_0)$, altogether there is $C$, independent of $K$, with
\[
\sum_{j\in\bZ}\mu^\flat\big(h\;f_\xi\circ\cF_\flat^{\,j}\big)\ge\frac{Kb}2\,\mu^\flat\big(\cT_L(\tfrac12\ve_0)\big)-2C\mu^\flat\big(\cT_L(C_3C_*^2\ve_0)\big).
\]
By Lemma \ref{lem:CLT-thin}, with $\rho=\frac12\ve_0$ and $R=2C_3C_*^2$, for infinitely many $K$ the right hand side is at least $(\frac12Kb-2CC')\,\mu^\flat(\cT_L(\frac12\ve_0))$, with $C'$ independent of $K$. This is positive for $K$ large, which contradicts \eqref{eq:CLT-zero}.\qed

\subsection{Proof of Corollary \ref{cor:lorentz-D}}\ \\
We have $D=\Sigma_\varkappa/\mu^\flat(\tau)$, and $\varkappa$ is adapted H\"older with $\mu^\flat(\varkappa)=0$. So the first claim is Theorem \ref{thm:CLT-var} for $f=\varkappa$. By Lemma \ref{lem:periodic} there are three nonsingular periodic points with linearly independent displacements. They are orthogonal to the kernel of $D$, which is then trivial. Since $D$ is positive semidefinite, by Proposition \ref{thm:CLT}, it is positive definite.\qed

\appendix

\section{Equidistribution}\label{app:E}
In this appendix we deduce the equidistribution property of Definition \ref{def:E} from the mixing of the billiard map (Remark \ref{rem:mixing}).
\begin{theorem}\label{thm:E}
If $\cF$ is mixing, then $(c_E,\ve)$-equidistribution (Definition \ref{def:E}) holds for every $c_E\in(0,1)$ and every $\ve>0$.
\end{theorem}
Mixing concerns sets of positive measure, while the measure of \amatdesc{} lives on a surface. The idea is then to take a small piece of \amatdesc{} and to move it by a small random rigid motion. The argument has two parts.
\begin{enumerate}
\item[(1)] {\em The moved piece is equidistributed on average.} For each point of the piece, the law of the moved point is absolutely continuous. So mixing applies to it, and the time needed does not depend on the point, nor on the piece (Lemma \ref{lem:average}).
\item[(2)] {\em The piece follows the moved pieces.} If the motion is small, the points of the moved piece have partners in the original piece, with small gaps. By Proposition \ref{prop:persistence}, most of them stay close to their partners forever (Lemma \ref{lem:back}).
\end{enumerate}
Hence the original piece is equidistributed as well. The partners play here the role that in the classical argument is played by the stable holonomy.

\Matdescs{} and standard families are those of Section \ref{sec:coupling-tools}. All the measures are on $\Sigma_\flat$, where $\cF_\flat$ is mixing with respect to $\mu^\flat$, since $\Phi_{s_\flat}$ conjugates it to the billiard map. We work in $\bR^3$, with the lifts of the \matdescs{} and of the obstacles. For a state $z$ let $\Psi(z)\in\Sigma_\flat$ be the point of its orbit at time $s_\flat$ after its next collision. Thus, if $z$ is in the leaf of \amatdesc{}, $\Psi(z)=\cF_\flat(\pi_\flat(z))$.

The following quantities are chosen in this order, each depending only on the previous ones, on $c_E$, on the partition $\cQ$ and the number $d$ of Section \ref{sec:proof-E}, and on the constants fixed before this appendix, $\delta$ included: the distance $\sigma$ from the tangencies, the radius $r$ of the pieces, the radius $\varrho$ of the functions that we use to cut them, the error $\omega$, the size $\theta$ of the motions and their density $\bW$, the mixing time $n_{\rm m}$. None of them depends on the family, on the \matdesc{}, or on the piece. We denote by $C_\sigma$ constants, possibly different at each occurrence, that depend only on $\sigma$ and on the constants fixed before this appendix.

\subsection{Ready pieces}\ \\
In this subsection we select the points of \amatdesc{} around which a small disc can be followed for $M+1$ collisions without being cut, and we show that these discs become initial-standard pairs. Let $\sigma\in(0,1)$. We say that $x\in\Sigma_\flat$ is \emph{$\sigma$-regular} if its distance from the singular set $\fS_{-1}$ (Definition \ref{def:sing}) is at least $\sigma$. Let $c_\sigma=(\sigma/2C_h)^{\frac12}$, where $C_h\ge1$ is the constant of Lemma \ref{lem:near-tangency}. By that lemma, with $a=c^2=c_\sigma^2$, and since the points within $c_\sigma^2<\sigma$ of $x$ are not in $\fS_{-1}$,
\begin{equation}\label{eq:near-regular}
\parbox{0.84\textwidth}{if $x$ is $\sigma$-regular, the points of $\Sigma_\flat$ within $c_\sigma^2$ of $x$ have their next collision with the same obstacle, with $\cos\vf\ge c_\sigma$ and with no tangent contact before it.}
\end{equation}
By \eqref{eq:tau-explicit}, on these points $\cF_\flat$ is Lipschitz, with constant $C_\sigma$.

Let $\ell=((D,G),\rho)$ be \amatdesc{} and let $x_\xi=\pi_\flat(\bG(\xi))$, for $\xi\in D$. Given $\sigma$ and $r$, we call $c\in D$ a \emph{good centre} if the disc $B(c,r)=\{\|\xi-c\|<r\}$ is contained in $D$ and the points $\cF_\flat^jx_c$, $0\le j\le M+1$, are $\sigma$-regular. 

\begin{lemma}\label{lem:regular-points}
For each $\sigma$ there is $r_\sigma>0$ such that, if $r\le r_\sigma$ and $c$ is a good centre of \amatdesc{} $\ell$, the following holds. For $\xi,\xi'\in B(c,r)$ and $0\le j\le M+2$ we have $\|\cF_\flat^jx_\xi-\cF_\flat^jx_{\xi'}\|\le C_\sigma\|\xi-\xi'\|$. For each $j\le M+1$ the points $\cF_\flat^jx_\xi$, $\xi\in B(c,r)$, have their next collision with the same obstacle, with $\cos\vf\ge c_\sigma$ and with no tangent contact before it. Moreover, there is a time $T$ such that the points $X(\xi)=\Phi_T(\bG(\xi))$, $\xi\in B(c,r)$, have had exactly $M+1$ collisions since $\bG(\xi)$, the last one at a time in $[-\frac52s_\flat,-2s_\flat]$. The set $X(B(c,r))$, with the image under $X$ of the measure $\mu_\ell$ restricted to $B(c,r)$ and normalised, is a ready initial-standard pair.
\end{lemma}
We call this pair the \emph{ready piece} of centre $c$. Note that $\pi_\flat(X(\xi))=\cF_\flat^{M+1}x_\xi$.
\begin{proof}
The map $\xi\mapsto x_\xi$ is Lipschitz (Lemmata \ref{lem:C2bound} and \ref{sublem:tauYreg}). If the first claim holds for some $j\le M+1$, then, for $r$ small, the points $\cF_\flat^jx_\xi$ are within $c_\sigma^2$ of $\cF_\flat^jx_c$, so \eqref{eq:near-regular} gives the second claim for $j$ and the first one for $j+1$.

We now construct the time $T$. We restrict $\ell$ to $B(c,r)$ and we evolve it by the following steps. By the first part, all the points have their next collision with the same obstacle, at times that differ by at most $C_\sigma r$. Let $T_*$ be the supremum of these times. Then, for $r$ small, $T_*+s_\flat$ is a step, by the proof of Lemma \ref{lem:step-exists}. At the end of this step the points are at a time between $s_\flat$ and $s_\flat+C_\sigma r$ after their last collision; so we can repeat the argument, $M+1$ times. Then we let the points fly for a time $s_\flat$, which is a step of type F. So the last collision was at a time in $[-2s_\flat-C_\sigma r,-2s_\flat]$. Since the next one is at least $4s_\flat$ after it, no point collides in $(-s_\flat,s_\flat]$, so the final pair is ready.

It remains to check that, at each step, the image is the leaf of a standard pair. It has diameter at most $C_\sigma r<\delta$, and the conditions on $G$ in \eqref{eq:sp_manif} hold by Lemmata \ref{lem:history}, \ref{lem:E-images} and \ref{lem:graph_regularity}, as in the proof of Corollary \ref{cor:children-graphs}. Since $\cos\vf\ge c_\sigma$, the map from the disc to the domain of the image extends to a diffeomorphism of a neighbourhood of the closed disc (Lemma \ref{lem:extension}); so this domain is admissible, simply connected and without slits (Lemma \ref{lem:domains}(e)). For the density, the first restriction, in the chart based at $c$, increases $\parc(\ell)$ by at most one, for $r$ small. Then we argue as in the proof of Proposition \ref{prop:children-densities}. Instead of Lemma \ref{lem:logcos} we use that $|\ln\cos\vf-\ln\cos\vf'|\le C_\sigma d\le d^\gamma$, for points at distance $d\le C_\sigma r$ and $r$ small; since $\parc\ge2\parc_\flat$ (Section \ref{sec:decay}) and, as we may assume, $(1-\nu_*^\gamma)\parc_\flat\ge2$, the constant is again at most $\parc$ after the first step. Finally, the points have had $M+1$ collisions and then a free flight of duration at least $2s_\flat$. So, by the last claim of Proposition \ref{cor:secant-block}, the leaf satisfies \eqref{eq:SC} with $\para_+=\chi^M\para_0$ in place of $\para$, that is, it belongs to $\Gamma_+$.
\end{proof}

\subsection{Moved pieces}\ \\
We now introduce the rigid motions, and we check that a ready piece, if it is moved only slightly, has the same next collision as before, up to small errors. Consider a ready piece of centre $c$, and let $(q_0,p_0)=X(c)$. A \emph{motion} is a couple $g=(v,R)$, with $v\in\bR^3$ and $R\in SO(3)$. It acts on the states by
\[
g(q,p)=\big(q_0+v+R(q-q_0),\,Rp\big),
\]
and we set $|g|=\|v\|+\|R-\Id\|$. The identity is $g=1$. We move the piece, and not the obstacles. For $\xi\in B(c,r)$ let
\[
\Psi_g(\xi)=\Psi(g\,X(\xi)),\qquad\text{so that}\qquad\Psi_1(\xi)=\cF_\flat^{M+2}x_\xi .
\]
\begin{lemma}\label{lem:rotated}
For each $\sigma$ there is $\theta_\sigma>0$ such that the following holds for $r\le r_\sigma$, if $r_\sigma$ is small enough. For every ready piece, every motion $g$ with $|g|\le\theta_\sigma$ and all $\xi,\xi'\in B(c,r)$, the state $g\,X(\xi)$ has no contact with the obstacles at the times in $[-s_\flat,s_\flat]$; its next collision has $\cos\vf\ge1/C_\sigma$ and no tangent contact before it, and the obstacle depends neither on $\xi$ nor on $g$. Moreover
\[
C_\sigma^{-1}\|\xi-\xi'\|\le\|\Psi_g(\xi)-\Psi_g(\xi')\|\le C_\sigma\|\xi-\xi'\|,\qquad\|\Psi_g(\xi)-\Psi_1(\xi)\|\le C_\sigma|g| .
\]
Furthermore, there is \amatdesc{} $\ell_g$ such that $\ell_g^\flat=\Psi_g(B(c,r))$ and $\mu^\flat_{\ell_g}$ is the image under $\Psi_g$ of $\mu_\ell$ restricted to $B(c,r)$ and normalised. Moreover $\fP(\ell_g)\le C_\sigma r^{-1}$.
\end{lemma}
\begin{proof}
Let $K_\sigma$ be the set of the states $\Phi_ux$ with $x\in\Sigma_\flat$ $\sigma$-regular and $s_\flat\le u\le\frac32s_\flat$. By Lemma \ref{lem:regular-points}, $X(c)\in K_\sigma$. At the times in $[-s_\flat,s_\flat]$ the orbit of a state of $K_\sigma$ is at a time between $s_\flat$ and $\frac72s_\flat$ after its last collision; so it is at a distance from the obstacles bounded away from zero. Moreover, as in the proof of Lemma \ref{lem:sing}, the states close to a given state of $K_\sigma$ have their next collision with the same obstacle, with $\cos\vf$ bounded away from zero and no tangent contact before it. The set $K_\sigma$ is compact, up to the translations of $\bZ^3$. Hence there is $\ve_\sigma>0$ such that these properties hold, uniformly, for the states within $\ve_\sigma$ of a state of $K_\sigma$, and there $\Psi$ is Lipschitz with constant $C_\sigma$. This gives the first statement, since $\|g\,X(\xi)-X(c)\|\le C_\sigma r+\Const|g|$, except for the lower bound. The latter holds because the distances of the positions do not contract along the steps. This is Lemma \ref{lem:separation}, which applies also to the moved piece, since \eqref{eq:SC} is invariant under rigid motions. So, at the time $s_\flat$ after the last of the next collisions, the positions of the points of the moved piece are at distance at least $\|\xi-\xi'\|$. By the argument after Definition \ref{def:matdesc}, this distance is at most $\Const\|\Psi_g(\xi)-\Psi_g(\xi')\|$.

We now construct the \matdesc{} $\ell_g$. The conditions that define $\Gamma_+$ and the class of the densities are invariant under rigid motions. So the moved piece is again an initial-standard pair, and, by the first statement, it is ready and all its points have their next collision with the same obstacle. If we evolve it up to the time $s_\flat$ after the last of these collisions, we obtain a standard pair $\ell_g$, by the proof of Lemma \ref{lem:regular-points}. It is \amatdesc{}, in the sense of Section \ref{sec:coupling-tools}, since it descends from a ready initial-standard pair and its points collided. The domain of $\ell_g$ is the image of $B(c,r)$ under a map which, with its inverse, is Lipschitz with constant $C_\sigma$. So the length of its boundary is at most $C_\sigma r$ and the density is at most $C_\sigma r^{-2}$, which gives the bound on $\fP(\ell_g)$.
\end{proof}

\subsection{The average over the motions}\ \\
Let $dR$ be the Haar probability on $SO(3)$ and let $\bW$ be a continuous probability density on the motions, with respect to $dv\,dR$, that vanishes for $|g|>\theta$, with $\theta\le\theta_\sigma$.
The next lemma is the only place in this appendix where we use the mixing. 

\begin{lemma}\label{lem:average}
Let $A_1,\dots,A_k$ be Borel subsets of $\Sigma_\flat$ and let $\epsilon>0$. There is $n_0$ such that, for every $n\ge n_0$, every $i$, every ready piece, with $r\le r_\sigma$, and every $\xi\in B(c,r)$,
\[
\int\Id_{A_i}\big(\cF_\flat^n\Psi_g(\xi)\big)\,\bW(g)\,dv\,dR\ge\mu^\flat(A_i)-\epsilon .
\]
\end{lemma}
\begin{proof}
For a ready piece and $\xi\in B(c,r)$, let $z=(q,p)=X(\xi)$. Let $m$ be the law of $g\,z$ when $g$ has law $\bW\,dv\,dR$. We have to bound from below $(\cF_\flat^n)_*\nu(A_i)$, where $\nu=\Psi_*m$ is the law of $\Psi_g(\xi)$.

We begin by showing that $\nu$ is absolutely continuous with respect to $\mu^\flat$. First, we write the density of $m$. For $p,\tilde p\in\bS^2$ let $dR_{p,\tilde p}$ be the uniform probability on the circle $\{R\in SO(3):Rp=\tilde p\}$. If $\tilde p$ is uniform on $\bS^2$ and $R$ has law $dR_{p,\tilde p}$, then $R$ has law $dR$. Hence $m$ has a density with respect to $d\tilde q\,d\omega(\tilde p)$, which is proportional to
\[
\int\bW\big(\tilde q-q_0-R(q-q_0),R\big)\,dR_{p,\tilde p} .
\]
Second, let $N\subset\Sigma_\flat$ with $\mu^\flat(N)=0$. The set $\Psi^{-1}(N)$ consists of the free flights that end with the collisions of the points of $N$. These flights last at most $\tau_{\max}$, so the $dq\,d\omega(p)$-measure of $\Psi^{-1}(N)$ is at most $\Const\mu^\flat(N)=0$: in the coordinates given by $p$ and by the line of the particle, $\langle p,n\rangle\,dA\,d\omega$ is $d\omega$ times the Lebesgue measure on $p^\perp$, and the reflection preserves $d\omega$ and $|\langle p,n\rangle|$.

Next we show that $\nu$ depends continuously on $(q_0,z)$, in total variation. The above density of $m$ is a continuous function of $(\tilde q,\tilde p)$ and of $(q_0,z)$, and it vanishes for $\tilde q$ outside a bounded set, if $(q_0,z)$ is bounded. So $m$ depends continuously on $(q_0,z)$ in total variation. The same holds for $\nu$, since $\Psi_*$ does not increase the total variation.

We can now use the mixing. Let $\nu=a\,\mu^\flat$ be one of these laws, $a\in L^1(\mu^\flat)$. Since $\cF_\flat$ is mixing, $(\cF_\flat^n)_*\nu(A_i)=\int a\,\Id_{A_i}\circ\cF_\flat^n\,d\mu^\flat$ converges to $\mu^\flat(A_i)$. Finally, up to the translations of $\bZ^3$, the couples $(q_0,z)$ that we consider range in a bounded set. So, by the continuity, there are finitely many laws $\nu_1,\dots,\nu_h$ such that each $\nu$ is within $\frac\epsilon2$ of one of them in total variation. It suffices to take $n_0$ such that $(\cF_\flat^n)_*\nu_j(A_i)\ge\mu^\flat(A_i)-\frac\epsilon2$ for all $n\ge n_0$, $i$ and $j$.
\end{proof}

\subsection{Back to the piece}\ \\
We now couple each moved piece with the original one. We cut the pieces with the functions
\[
\phi_c(\xi)=\max\big\{0,1-\varrho^{-1}\|\xi-c\|\big\},\qquad0<\varrho\le\tfrac r4 .
\]
\begin{lemma}\label{lem:back}
Let $r\le r_\sigma$, with $r_\sigma$ small enough. For each $\omega>0$ there is $\theta\in(0,\theta_\sigma]$, depending only on $\sigma,r,\varrho,\omega$, such that the following holds. Let $d>0$, let $Q^-\subset Q$ be Borel subsets of $\Sigma_\flat$, with the points of $Q^-$ at distance more than $d$ from $\Sigma_\flat\setminus Q$, and let $n\ge0$ be such that $\vartheta^n\le d$, where $\vartheta$ is the constant of Proposition \ref{prop:persistence}. Then, for every ready piece and every motion $g$ with $|g|\le\theta$,
\begin{equation}\label{eq:rot-back}
\int\phi_c\,\Id_{Q^-}\circ\cF_\flat^n\circ\Psi_g\,d\mu_\ell\le\int\phi_c\,\Id_Q\circ\cF_\flat^n\circ\Psi_1\,d\mu_\ell+\omega ,
\end{equation}
where we read $\mu_\ell$ in the chart, that is, $d\mu_\ell=\rho\,d\xi$.
\end{lemma}
\begin{proof}
Let $\mu_c$ be the measure $\rho\,d\xi$ restricted to $B(c,r)$ and normalised; it suffices to prove \eqref{eq:rot-back} with $\mu_c$ in place of $\mu_\ell$. By Lemma \ref{lem:rotated}, $\mu^\flat_{\ell_g}=(\Psi_g)_*\mu_c$. We couple $\ell_g$ with $\ell_1$. Let $\fq_0$ be the function on $\ell_g^\flat$ with
\[
\fq_0(\Psi_g(\xi))=\phi_c(\xi) .
\]
In this proof $C$ denotes constants that depend on $\sigma$, $r$ and $\varrho$, but not on $g$.

We first look for the partners. Let $\|\xi-c\|\le\frac r2$. The points $\Psi_g(\xi)$ and $\Psi_1(\xi)$ are at distance at most $C|g|$, and the second one is at distance at least $1/C$ from the boundary of $\ell_1^\flat$. So, for $|g|$ small, Lemma \ref{lem:partner-exists} gives a partner of $x=\Psi_g(\xi)$ in $\ell_1^\flat$:
\begin{equation}\label{eq:rot-partner}
\begin{split}
&\fv(x)=\Psi_1(\zeta_g(\xi)),\qquad\|\zeta_g(\xi)-\xi\|\le C|g|,\\
&\fe(x)\le C|g|,\qquad\|\fv(x)-x\|\le C|g| .
\end{split}
\end{equation}

We now compare the curvatures. Let $\|\xi-c\|\le\varrho$ and $x=\Psi_g(\xi)$. The states $g\,X(\xi)$ and $X(\xi)$ are within $C|g|$ of each other, and so are the curvatures of the two pieces there, since they are conjugated by $R$. By Lemma \ref{lem:rotated}, the next collisions are with the same obstacle, with $\cos\vf\ge1/C$. Hence, by Lemma \ref{lem:two-fronts}, the curvatures of the fronts of $\ell_g$ at $\Psi_g(\xi)$ and of $\ell_1$ at $\Psi_1(\xi)$ differ by at most $C|g|$. On $\ell_1^\flat$ the curvature is $\gamma$-H\"older with constant $C$, and a flight of duration $u$ changes it by at most $C|u|$, by \eqref{eq:Gamma-facts}. By \eqref{eq:rot-partner}, $\fv(x)$ is within $C|g|$ of $\Psi_1(\xi)$ and it reaches the position of $x$ in a time at most $C|g|$. Hence $\fh(x)\le C|g|^\gamma$.

Next we show that the coupling persists. Let $\eta,\fe_*>0$ be small. We check that, for $|g|$ small, depending on $\eta$ and $\fe_*$, $(\ell_g,\ell_1,\fq_0)$ is an initial coupling (Definition \ref{def:initial}), with a constant $K_0$ that depends on $\sigma$, $r$ and $\varrho$, but not on $\eta$, $\fe_*$ and $g$. Item (i) is in Lemma \ref{lem:rotated}. In (ii), $\sup\fq_0=\phi_c(c)=1$ and $\int\fq_0\,d\mu^\flat_{\ell_g}=\int\phi_c\,d\mu_c\ge1/C$, while $\operatorname{Hol}(\fq_0)\le C\le\fe_*^{-2\beta\gamma}$. The first two bounds in (iii) are in \eqref{eq:rot-partner}, and the last one is Lemma \ref{lem:partner-map}, which applies for $r_\sigma$ small. Finally $\fh\le\eta$ by the previous step.

Let $\fq_k,\bar\fq_k,\mu_k,\bar\mu_k,\fv_k$ be given by Proposition \ref{prop:persistence}. Let $\nu_g=\fv_*(\fq_0\,\mu^\flat_{\ell_g})$ and $\vartheta^n\le d$. By \eqref{eq:pers-monotone} and \eqref{eq:pers-mass}, $\fq_n\,\mu_n\le(\cF_\flat^n)_*(\fq_0\,\mu^\flat_{\ell_g})$ and the difference has mass at most $\frac{C_P}{1-\vartheta}(\eta+\fe_*^\beta)$. By \eqref{eq:pers-close}, $\fv_n$ maps the points of $Q^-$ with $\fq_n>0$ into $Q$. By \eqref{eq:pers-monotone}, $\bar\fq_n\,\bar\mu_n\le(\cF_\flat^n)_*\nu_g$. Hence
\begin{equation}\label{eq:rot-follow}
\begin{split}
(\cF_\flat^n)_*(\fq_0\,\mu^\flat_{\ell_g})(Q^-)&\le(\fq_n\,\mu_n)(Q^-)+\tfrac{C_P}{1-\vartheta}(\eta+\fe_*^\beta)\\
&\le(\bar\fq_n\,\bar\mu_n)(Q)+\tfrac{C_P}{1-\vartheta}(\eta+\fe_*^\beta)\\
&\le(\cF_\flat^n)_*\nu_g(Q)+\tfrac{C_P}{1-\vartheta}(\eta+\fe_*^\beta) .
\end{split}
\end{equation}
Since $C_P$ does not depend on $\eta$ and $\fe_*$, we can fix them so that the last term is at most $\frac\omega2$.

We now compare the densities. The left hand side of \eqref{eq:rot-follow} is $\int\phi_c\,\Id_{Q^-}\circ\cF_\flat^n\circ\Psi_g\,d\mu_c$. So it remains to show that, for $|g|$ small,
\begin{equation}\label{eq:rot-push}
\nu_g\le(\Psi_1)_*\big((\phi_c+\tfrac\omega2)\,\mu_c\big) .
\end{equation}
By \eqref{eq:rot-partner}, $\nu_g=(\Psi_1)_*(f_g\,\mu_c)$, where $f_g\,\mu_c=(\zeta_g)_*(\phi_c\,\mu_c)$. We use two facts: $\zeta_g$ is close to the identity, and the densities $f_g$ are $\gamma$-H\"older with a constant $H$ that does not depend on $g$ (it depends on $\fe_*$, which is fixed). The second fact follows from Lemma \ref{lem:pers-second} with $k=0$, since $f_g=\bar\fq_0\circ\Psi_1$ and $\Psi_1$ is Lipschitz. The condition of that lemma holds for $\fe_*$ small: by Lemma \ref{lem:rotated}, if $\phi_c(\xi)>0$ the point $\Psi_g(\xi)$ is at distance at least $1/C$ from the boundary of $\ell_g^\flat$, since $\varrho\le\frac r4$.

Let $f_g(\xi)>0$, so that $\|\xi-c\|\le\frac r2$, let $s\le\frac r4$ and $\ve_g=C|g|\le s$, with $C$ as in \eqref{eq:rot-partner}. The points that $\zeta_g$ maps into $B(\xi,s)$ are in $B(\xi,s+\ve_g)$. Hence
\[
\begin{split}
\big(f_g(\xi)-Hs^\gamma\big)\,\mu_c(B(\xi,s))&\le\int_{B(\xi,s)}f_g\,d\mu_c\le\int_{B(\xi,s+\ve_g)}\phi_c\,d\mu_c\\
&\le\Big(\phi_c(\xi)+\frac{2s}\varrho\Big)\,\mu_c(B(\xi,s+\ve_g)) .
\end{split}
\]
Since $\rho$ is bounded from above and below, $\mu_c(B(\xi,s+\ve_g))\le(1+C\ve_g/s)\,\mu_c(B(\xi,s))$. So
\[
f_g(\xi)\le\Big(\phi_c(\xi)+\frac{2s}\varrho\Big)\Big(1+\frac{C\ve_g}s\Big)+Hs^\gamma .
\]
We choose first $s$ and then $|g|$ small, and we obtain $f_g\le\phi_c+\frac\omega2$, that is \eqref{eq:rot-push}.
\end{proof}

\subsection{Proof of Theorem \ref{thm:E}}\label{sec:proof-E}\ \\
Let $c_E\in(0,1)$, $\ve>0$ and $\varkappa=\frac13(1-c_E)$, so that $(1-\varkappa)^2-\varkappa\ge c_E$.

We first choose the good centres. Let $\cG=\{(p_\ell,\ell)\}$ be a standard family. For \amatdesc{} $\ell=((D,G),\rho)$ of $\cG$ let $A_\ell\subset D$ be the set of the good centres (a Borel set, by \eqref{eq:near-regular}). We claim that we can choose $\sigma$, $r\le r_\sigma$ and $\varrho\le\frac r4$, in this order, such that, for every $\cG$,
\begin{equation}\label{eq:good-mass}
\sum_\ell p_\ell\,\mu_\ell\big(\{\xi\in D:B(\xi,\varrho)\subset A_\ell\}\big)\ge1-\varkappa .
\end{equation}
Indeed, let $\xi\in D$ and let $c\in B(\xi,\varrho)\setminus A_\ell$. If $B(c,r)\not\subset D$, then $\xi$ is within $2r$ of the boundary of $D$; by Lemma \ref{lem:iso-layer}, these points have total mass at most $\Const r\,W(\cG)\le\Const rB\delta^{-1}$. Otherwise, there is a first $j\le M+1$ such that $\cF_\flat^jx_c$ is not $\sigma$-regular. By the proof of Lemma \ref{lem:regular-points}, applied to the first $j$ collisions, $\cF_\flat^jx_\xi$ is within $C_\sigma\varrho$ of $\cF_\flat^jx_c$, hence within $2\sigma$ of $\fS_{-1}$, for $\varrho$ small. By Lemma \ref{lem:counts}, the law of $\cF_\flat^jx_\xi$ is the measure of the family $\cF^j_{\flat,*}\cG$. So, by \eqref{eq:tangency-mass} and \eqref{eq:W-counts}, these points have total mass at most
\[
\sum_{j\le M+1}2C_T\,\sigma\,W(\cF^j_{\flat,*}\cG)\le2(M+2)\,C_T\,\sigma\,(B+C_0)\,\delta^{-1} .
\]
This proves the claim.

Next we choose the partition. Let $\cQ$ be a finite partition of $\Sigma_\flat$ into Borel sets of diameter at most $\ve$ with $\mu^\flat(\partial Q)=0$, where $\partial Q$ is the boundary relative to $\Sigma_\flat$ (it exists: for each point, all but countably many spheres around it are $\mu^\flat$-null). For $d>0$ let $Q^-$ be the set of the points of $Q$ at distance more than $d$ from $\Sigma_\flat\setminus Q$; we fix $d$ so small that $\mu^\flat(Q^-)\ge(1-\varkappa)\,\mu^\flat(Q)$ for all $Q\in\cQ$.

We now consider one piece. Let $\omega>0$, let $\theta$ be given by Lemma \ref{lem:back} and choose a density $\bW$ that vanishes for $|g|>\theta$. Let $n_{\rm m}$ be the time $n_0$ of Lemma \ref{lem:average} for the sets $Q^-$, $Q\in\cQ$, and for $\epsilon=\omega$, increased so that $\vartheta^{n_{\rm m}}\le d$. Let $\ell$ be \amatdesc{} of $\cG$ and $c\in A_\ell$. We integrate \eqref{eq:rot-back} with respect to $\bW(g)\,dv\,dR$ and we use Lemma \ref{lem:average} for each $\xi$: for $n\ge n_{\rm m}$ and $Q\in\cQ$,
\begin{equation}\label{eq:piece-equi}
\begin{split}
\int\phi_c\,\Id_Q\circ\cF_\flat^n\circ\Psi_1\,d\mu_\ell
&\ge\iint\phi_c\,\Id_{Q^-}\circ\cF_\flat^n\circ\Psi_g\,d\mu_\ell\,\bW\,dv\,dR-\omega\\
&\ge\mu^\flat(Q^-)\int\phi_c\,d\mu_\ell-2\omega .
\end{split}
\end{equation}

It remains to integrate over the centres. Let $Z_\varrho=\int_{\bR^2}\phi_c(\xi)\,dc=\frac\pi3\varrho^2$. For $\xi\in D$ we have $\int_{A_\ell}\phi_c(\xi)\,dc\le Z_\varrho$, with equality if $B(\xi,\varrho)\subset A_\ell$. We integrate \eqref{eq:piece-equi} over $c\in A_\ell$, we multiply by $p_\ell$ and we sum over the \matdescs{} of $\cG$. Since $\Psi_1(\xi)=\cF_\flat^{M+2}x_\xi$, by Lemma \ref{lem:counts}, \eqref{eq:good-mass} and $|A_\ell|\le|D|\le\pi\delta^2$,
\[
Z_\varrho\,\mu^\flat_{\cF^{n+M+2}_{\flat,*}\cG}(Q)\ge(1-\varkappa)\,Z_\varrho\,\mu^\flat(Q^-)-2\pi\delta^2\omega .
\]
We choose $\omega$ so small that $2\pi\delta^2\omega\le\varkappa Z_\varrho\,\mu^\flat(Q)$ for all $Q\in\cQ$ with $\mu^\flat(Q)>0$. Then
\[
\mu^\flat_{\cF^{n+M+2}_{\flat,*}\cG}(Q)\ge\big((1-\varkappa)^2-\varkappa\big)\,\mu^\flat(Q)\ge c_E\,\mu^\flat(Q)
\]
for all $Q\in\cQ$, which is the theorem, with $n_E=n_{\rm m}+M+2$.\qed

\section{Proofs of Lemmata \ref{lem:hole-free} and \ref{lem:domains}}\label{app:density}
In this appendix we prove the two geometric lemmata stated in Section \ref{sec:standard}. 
\begin{proof}[Proof of Lemma \ref{lem:hole-free}]
We start with a preliminary observation. Let $\operatorname{Ind}_\sigma(z)$ be the winding number of a closed path $\sigma$ around a point $z$ outside its range $\sigma^*$. It is constant on each component of $\bR^2\setminus\sigma^*$ and zero on the unbounded one, and a connected open set $U$ is simply connected if and only if $\operatorname{Ind}_\sigma(z)=0$ for every closed path $\sigma$ in $U$ and every $z\notin U$ \cite[Thms.~10.10, 13.11]{Rud87}. Hence
\begin{equation}\label{eq:hole-free-ind}
V\text{ is hole-free}\iff\operatorname{Ind}_\sigma(z)=0\text{ for each closed path }\sigma\text{ in }V\text{ and }z\notin V.
\end{equation}
Indeed, let $\sigma$ be a closed path in a component $U$ of $V$, and $z\notin U$ with $\operatorname{Ind}_\sigma(z)\ne0$. If $V$ is hole-free there is no such $z$. If the right hand side of \eqref{eq:hole-free-ind} holds, then $z$ belongs to another component $U'$ of $V$; since $\overline{U'}$ is connected and does not meet $\sigma^*\subset U$, we have $\operatorname{Ind}_\sigma\ne0$ on $\partial U'$, which is not empty and does not meet $V$: a contradiction.

If $z\notin V\cap V'$, then $z\notin V$ or $z\notin V'$, so the first claim follows from \eqref{eq:hole-free-ind}. A homeomorphism maps components onto components, and simple connectedness is a topological property.

We now consider the sets $\{g<b\}$ and $\{g>b\}$. Let $\sigma$ be a closed path in $V_b=\{g<b\}$, and assume that $\operatorname{Ind}_\sigma(z)\ne0$ for some $z\notin V_b$. By \eqref{eq:hole-free-ind}, the points where $\operatorname{Ind}_\sigma\ne0$ belong to $V$; in particular $z\in V$ and $g(z)\ge b$. The half line $\{z+sv\}_{s\ge0}$ meets $\sigma^*$, otherwise $z$ would be in the unbounded component of $\bR^2\setminus\sigma^*$; let $s_1>0$ be the least $s$ with $z+sv\in\sigma^*$. For $s<s_1$ the point $z+sv$ is in the component of $z$, hence in $V$, and $z+s_1v\in\sigma^*\subset V$. So $g(z+s_1v)>g(z)\ge b$, while $\sigma^*\subset V_b$: a contradiction. The second set is the first one for $-g$ and $-v$.
\end{proof}
\begin{proof}[Proof of Lemma \ref{lem:domains}]
We first prove (a). The sets $\overline V$ and $\bR^2\setminus V$ are closed and connected, the second by \cite[Thm.~13.11]{Rud87} since $V$ is bounded, and their union is $\bR^2$. Since the plane is unicoherent \cite[\S57, I, Thm.~9(i) and II, Thm.~2]{Kur68}, their intersection $\partial V$ is connected.

We now prove (b). By the properties of admissible sets recalled before Definition \ref{def:no-slits}, it suffices to show the following: if $U\subset\bR^2$ is admissible, connected and not empty, then the points of $\partial U$ that are points of density zero of $U$ form an $\cH^1$-null set. For $\cH^1$-almost every $x\in\partial U$ there is a line $T$ through $0$ such that $\int_{(\partial U-x)/s}\phi\,d\cH^1\to\int_T\phi\,d\cH^1$ as $s\to0$, for each continuous $\phi$ with compact support \cite[Thm.~2.83(i)]{AFP00}. Hence, for each compact set $K$,
\begin{equation}\label{eq:tangent-usc}
\limsup_{s\to0}s^{-1}\cH^1\big(\partial U\cap(x+sK)\big)\le\cH^1(T\cap K) .
\end{equation}
Fix such an $x$ and assume that it is a point of density zero of $U$. Let $e$ be a unit vector spanning $T$. We write $y=x+y_1e+y_2e^\perp$ and we set
\[
\Lambda=\{|y_2|\le\tfrac18|y_1|\},\qquad Q_r=\{|y_1|<r,\ |y_2|<r\} .
\]
The error terms $o(\cdot)$ are for $s\to0$. By \eqref{eq:tangent-usc},
\begin{equation}\label{eq:cone-halves}
\cH^1(\partial U\cap Q_{2s}\setminus\Lambda)=o(s),\qquad\cH^1\big(\partial U\cap\Lambda\cap\{\tfrac s2\le\pm y_1\le s\}\big)\le\tfrac s2+o(s) .
\end{equation}
Moreover $|U\cap Q_{2s}|=o(s^2)$. So, by Fubini's theorem, the lines $L$ parallel to $e$ or to $e^\perp$ such that $\cH^1(U\cap L\cap Q_{2s})\ge s$ form, in each of the two families, a set of parameters of measure $o(s)$. We call the other ones {\em thin}. We show that, for $s$ small, there are $a_\pm,b_\pm$ with $\pm a_\pm,\pm b_\pm\in(\frac s2,s)$ such that the lines $\{y_1=a_\pm\}$ and $\{y_2=b_\pm\}$ do not meet $U$ in $Q_{2s}$.

Consider the lines $\{y_2=b\}$, with $|b|\in(\frac s2,s)$. In $Q_{2s}$ they do not meet $\Lambda$, where $|y_2|<\frac s4$. Hence, by \eqref{eq:cone-halves} and projecting on the $y_2$ axis, they do not meet $\partial U\cap Q_{2s}$, except for a set of $b$ of measure $o(s)$. If such a line is thin, its segment in $Q_{2s}$, of length $4s$, is not contained in $U$, hence it does not meet $U$.

Consider the lines $\{y_1=a\}$, with $a\in(\frac s2,s)$; the case $-a\in(\frac s2,s)$ is the same. Except for a set of $a$ of measure $o(s)$, they meet $\partial U\cap Q_{2s}$ only in $\Lambda$, where $|y_2|\le\frac s8$. Let $m$ be the measure of the set of the $a$ for which they meet it in at least two points. By \eqref{eq:crossing}, with $u=e^\perp$, and \eqref{eq:cone-halves}, $2m\le\frac s2+o(s)$. So for a set of $a$ of measure at least $\frac s4-o(s)$ there is at most one such point. If such a line is thin, then the point, or the point $y_2=0$ if there is none, divides its segment in $Q_{2s}$ in two parts of length at least $\frac{15}8s$ that do not meet $\partial U$ and, since the line is thin, are not contained in $U$. Hence they do not meet $U$. Since $U$ is open, the point is not in $U$ either.

The boundary of the rectangle $R=(a_-,a_+)\times(b_-,b_+)$, in the coordinates $(y_1,y_2)$, does not meet $U$, and $x\in R\cap\partial U$, so $U$ meets $R$. Since $U$ is connected, $U\subset R\subset Q_s$. This is impossible for $s$ small.

Next we prove (c). By (b), up to an $\cH^1$-null set we can consider only the points $x$ that are points of density at least $\frac12$ of each $U_i$ with $x\in\partial U_i$. If there are $k$ such $i$, then, the $U_i$ being disjoint subsets of $V$, we have $\frac k2\,\pi r^2(1+o(1))\le|V\cap B(x,r)|\le\pi r^2$ as $r\to0$. Hence $k\le2$, and $k\le1$ if $x$ is a point of density $0$ or $\frac12$ of $V$, as is $\cH^1$-almost every point of $\partial V$.

We now prove (d). Let $x\in\partial U$. If $x\in V$, then $x$ is a point of density $\frac12$ of $\{g<g(x)\}$, so it is not a point of density one of $U$. If $x\in\partial V$ is a point of density one of $U$, it is also one of $V$, and these points form an $\cH^1$-null set.

Finally, we prove (e). The map $F$ is a homeomorphism of the compact set $\overline V$ onto $F(\overline V)=\overline{F(V)}$. Since $F$ is injective and $F(V)$ is open, $\partial F(V)=F(\partial V)$. We cover $\partial V$ by finitely many balls $B'$, each with closure in some $B_x$, so that $\tilde F_x$ and its inverse are Lipschitz on $\overline{B'}$ and on its image. Then $\cH^1(F(\partial V))<\infty$, $F$ maps the $\cH^1$-null subsets of $\partial V$ to $\cH^1$-null sets and, for each Lipschitz curve $\sigma$, $F\circ\sigma$ is Lipschitz on the compact set $\sigma^{-1}(\partial V\cap\overline{B'})$, so it extends to a Lipschitz curve. Thus $F(V)$ is admissible. Let now $x'\in\partial V\cap B'$ and $y=F(x')$, and let $\tilde F_x$ be the map chosen for $B'$. Since $F^{-1}$ is continuous, $F(V)\cap B(y,s)=\tilde F_x(V\cap B')\cap B(y,s)$ for $s$ small. If $y$ is a point of density one of $F(V)$, then $\tilde F_x(B'\setminus V)$ has density zero at $y$, hence $B'\setminus V$ has density zero at $x'$, that is, $x'$ is a point of density one of $V$. Therefore $F(V)$ has no slits.
\end{proof}

\section{Periodic orbits with prescribed displacement}\label{app:periodic}
In this appendix we prove Lemma \ref{lem:periodic}. We work in the cover $\bR^3$, where the obstacles are balls. First we compare an orbit that almost closes, up to a translation, with the shortest closed polygon with a vertex in each of the obstacles met by the orbit, and we show that the distance between the two is exponentially small far from the two ends. Then we show that, if the orbit stays far enough from the singularities, the polygon is itself an orbit. The constants $\vf_0$ and $M$ are those of Lemma \ref{def:mild-tangency}, and $c_0=\cos\vf_0$.

\subsection{Closed polygons}\ \\
Let $x_0,\dots,x_k$, $k\ge2$, be consecutive collision points of an orbit without tangent contacts, in the cover. Let $O_i$ be the closed ball hit at $x_i$, $\kappa_i^{-1}$ its radius, $n_i$ its outer normal at $x_i$, $p_i$ the velocity after the collision at $x_i$ and, for $i\ge1$, $\cos\vf_i=\langle p_i,n_i\rangle>0$. Thus
\begin{equation}\label{eq:per-orbit}
\begin{split}
&x_{i+1}=x_i+t_ip_i,\quad t_i\ge\tau_{\min}\qquad(0\le i<k),\\
&p_i-p_{i-1}=2\cos\vf_i\,n_i\qquad(1\le i\le k).
\end{split}
\end{equation}
We assume that there are $v\in\bZ^3$ and $\eta>0$ such that $O_k=O_0+v$ and
\begin{equation}\label{eq:per-close}
x_k=x_0+v+e,\qquad p_k=p_0+e',\qquad\|e\|,\|e'\|\le\eta .
\end{equation}
Let $(z_0,\dots,z_{k-1})$ be a minimum point, on the compact set $O_0\times\dots\times O_{k-1}$, of
\[
\sum_{i=0}^{k-1}\|z_{i+1}-z_i\|,\qquad z_k:=z_0+v .
\]
Consecutive obstacles are different, hence $s_i=\|z_{i+1}-z_i\|\ge\tau_{\min}$. Let $u_i=s_i^{-1}(z_{i+1}-z_i)$ for $0\le i<k$, and $u_k=u_0$. For the moment, we do not claim that the sides of the polygon avoid the other obstacles, nor that the $z_i$ are on the boundary of the obstacles.

\begin{lemma}\label{lem:per-var}
For $1\le i\le k$ and all $x\in O_i$ we have $\langle u_i-u_{i-1},x-z_i\rangle\le0$.
\end{lemma}
\begin{proof}
As $k\ge2$, $z_i$ is an endpoint of exactly two sides. If we replace $z_i$ with $z_i+\epsilon(x-z_i)\in O_i$, $\epsilon\in(0,1]$, the length changes by $-\epsilon\langle u_i-u_{i-1},x-z_i\rangle+O(\epsilon^2)$, which cannot be negative. For $i=k$ we move $z_0$ and translate by $v$.
\end{proof}
This is a weak form of the reflection law, and it is all we need to compare the polygon with the orbit. Let
\[
\Delta_i=z_i-x_i,\qquad \varpi_i=u_i-p_i,\qquad \sigma_i=\langle\Delta_i,\varpi_i\rangle,\qquad 0\le i\le k .
\]

\begin{lemma}\label{lem:per-step}
For $0\le i<k$ we have
\[
\sigma_{i+1}-\sigma_i\ \ge\ \tau_{\min}\|\varpi_i\|^2+\kappa_{\min}\cos\vf_{i+1}\,\|\Delta_{i+1}\|^2 .
\]
\end{lemma}
\begin{proof}
We start with the flight. We have $\Delta_{i+1}-\Delta_i=s_iu_i-t_ip_i$ and, since $u_i,p_i$ are unit vectors,
\[
\langle s_iu_i-t_ip_i,u_i-p_i\rangle=(s_i+t_i)(1-\langle u_i,p_i\rangle)=\tfrac{s_i+t_i}2\|\varpi_i\|^2\ge\tau_{\min}\|\varpi_i\|^2 .
\]

We now consider the collision. Let $j=i+1$ and let $c$ be the centre of $O_j$, so that $x_j=c+\kappa_j^{-1}n_j$. By Lemma \ref{lem:per-var} with $x=x_j$, $\langle\Delta_j,u_j-u_{j-1}\rangle\ge0$. Since $\|\Delta_j+\kappa_j^{-1}n_j\|=\|z_j-c\|\le\kappa_j^{-1}$, we have $-\langle\Delta_j,n_j\rangle\ge\frac{\kappa_j}2\|\Delta_j\|^2$. Hence, by \eqref{eq:per-orbit},
\[
\langle\Delta_j,\varpi_j-\varpi_{j-1}\rangle=\langle\Delta_j,u_j-u_{j-1}\rangle-2\cos\vf_j\langle\Delta_j,n_j\rangle\ge\kappa_j\cos\vf_j\,\|\Delta_j\|^2 .
\]
The sum of the two inequalities is the claim.
\end{proof}
So $\sigma_i$ is non-decreasing. This is a version of Lemma \ref{lem:secant} in which one of the two objects is only a minimal polygon. Since the orbit almost closes, $\sigma_0$ and $\sigma_k$ are almost equal, and this gives a bound on all the differences between the orbit and the polygon.
\begin{lemma}\label{lem:per-closing}
Let $\cos\vf_k\ge c_*>0$ and $m_*=\min\{1,\tau_{\min},\kappa_{\min}c_*\}$. Then
\[
\sum_{i=0}^{k-1}\|\varpi_i\|^2+\|\Delta_k\|^2\le\frac{2\eta^2}{m_*^2},\qquad |\sigma_0|,|\sigma_k|\le\frac{4\eta^2}{m_*^2}.
\]
\end{lemma}
\begin{proof}
By \eqref{eq:per-close}, $\Delta_0=\Delta_k+e$ and $\varpi_k=\varpi_0-e'$. So
\[
\sigma_k-\sigma_0=\langle\Delta_k,\varpi_0-e'\rangle-\langle\Delta_k+e,\varpi_0\rangle\le\eta(\|\Delta_k\|+\|\varpi_0\|).
\]
Let $X$ be the left hand side of the first claim. By Lemma \ref{lem:per-step}, $m_*X\le\sigma_k-\sigma_0\le\eta\sqrt{2X}$, which is the first claim. So $\|\Delta_k\|$ and $\|\varpi_0\|$ are at most $A=\sqrt2\,\eta/m_*\ge\eta$, and $|\sigma_k|,|\sigma_0|\le(A+\eta)A\le2A^2$.
\end{proof}
We now improve this bound far from the two ends. To this end we use that, by Lemma \ref{def:mild-tangency}, among $M+1$ consecutive collisions there is always one which is not nearly tangent.
\begin{lemma}\label{lem:per-shadow}
Let $m_0=\min\{\tau_{\min},\kappa_{\min}c_0\}$, $\theta=(1+2m_0)^{-1}$, $N=M+2$, and let $c_*,m_*$ be as in Lemma \ref{lem:per-closing}. Then, for $0\le i<k$,
\[
\tau_{\min}\|\varpi_i\|^2+\kappa_{\min}\cos\vf_{i+1}\|\Delta_{i+1}\|^2\le\frac{8\eta^2}{m_*^2}\,\theta^{\lfloor\min\{i,k-1-i\}/N\rfloor}.
\]
\end{lemma}
\begin{proof}
Let $1\le i<k$ with $\cos\vf_i\ge c_0$. By Lemma \ref{lem:per-step}, $\sigma_{i+1}-\sigma_{i-1}\ge m_0(\|\Delta_i\|^2+\|\varpi_i\|^2)\ge2m_0|\sigma_i|$. If $a\ge0$ and $a+N\le k$, by Lemma \ref{def:mild-tangency} there is such an $i$ with $a<i<a+N$. Since $\sigma$ is non-decreasing,
\[
\begin{split}
\sigma_a\ge0\ &\Longrightarrow\ \sigma_{a+N}\ge\sigma_{i+1}\ge\sigma_{i-1}+2m_0\sigma_i\ge(1+2m_0)\sigma_a,\\
\sigma_{a+N}\le0\ &\Longrightarrow\ |\sigma_a|\ge|\sigma_{i-1}|\ge|\sigma_{i+1}|+2m_0|\sigma_i|\ge(1+2m_0)|\sigma_{a+N}|.
\end{split}
\]
By iteration, the positive part of $\sigma_{i+1}$ is at most $\theta^{\lfloor(k-1-i)/N\rfloor}|\sigma_k|$ and the negative part of $\sigma_i$ is at most $\theta^{\lfloor i/N\rfloor}|\sigma_0|$. By Lemma \ref{lem:per-step}, the left hand side of the claim is at most $\sigma_{i+1}-\sigma_i$, hence at most the sum of these two quantities, and we conclude by Lemma \ref{lem:per-closing}.
\end{proof}
Finally, we show that the polygon satisfies the reflection law at each vertex where its direction changes.
\begin{lemma}\label{lem:per-refl}
Let $1\le i\le k$. If $u_i\ne u_{i-1}$ then $z_i\in\partial O_i$ and, with $n$ the outer normal of $O_i$ at $z_i$, $u_i=u_{i-1}-2\langle u_{i-1},n\rangle n$ and $\langle u_i,n\rangle>0$.
\end{lemma}
\begin{proof}
Let $b=u_i-u_{i-1}\ne0$. By Lemma \ref{lem:per-var}, $z_i$ maximises $\langle b,\cdot\rangle$ on $O_i$. So $z_i\in\partial O_i$ and $b=\lambda n$, with $\lambda>0$. Since $u_i,u_{i-1}$ are unit vectors, $\lambda=2\langle u_i,n\rangle=-2\langle u_{i-1},n\rangle$.
\end{proof}

\subsection{Proof of Lemma \ref{lem:periodic}}\ \\
We can now construct the periodic orbits. Let $\fS_s$ and $c_-$ be as before Lemma \ref{lem:CLT-equi}, and $d(y)=\operatorname{dist}(y,\fS_s)$ for $y\in\Sigma_\flat$. 

To prescribe the displacement modulo $2\bZ^3$, we look for an orbit that almost closes in the doubled table of Section \ref{sec:setting}, that is, on the torus $(\bR/2\bZ)^3$. It has eight copies of each obstacle and, after a rescaling by $\frac12$, it is a table with finite horizon. So its billiard map is mixing (Remark \ref{rem:mixing}). We still write $\cF_\flat$ for the map carried to the points at the time $s_\flat$ after a collision, and $\mu^\flat_2$ for its invariant probability measure: on each of the eight copies of $\Sigma_\flat$ it is $\frac18\mu^\flat$.

We first define the good points. For $\beta\in(0,1]$ let $G$ be the set of the $y\in\Sigma_\flat$ whose orbit, in the past and in the future, has no tangent contact, and such that
\[
d(\cF_\flat^jy)\ge\beta(1+|j|)^{-2}\qquad\text{for all }j\in\bZ .
\]
By \eqref{eq:per-sing}, Lemma \ref{lem:sing} and the invariance of $\mu^\flat$, the complement of $G$ has measure at most $\Const\beta\sum_j(1+|j|)^{-2}$. We fix $\beta$, depending only on the table, such that $\mu^\flat(G)>0$. Let $\eta\in(0,1)$, to be chosen below, {\em depending only on the table}.

Next we look for an orbit that almost closes. We regard $G$ as a $\bZ^3$-periodic set in the cover. There is a Borel set $A_0\subset G$, of diameter at most $\eta/2$, with positive measure. The sets $A=A_0+2\bZ^3$ and $A'=A_0+\nu+2\bZ^3$ have the same positive measure in the doubled table so, by mixing,
\[
\mu_2^\flat(A\cap\cF_\flat^{-k}A')\longrightarrow\mu_2^\flat(A)^2>0\qquad\text{as }k\to\infty,
\]
and there are $k\ge2$, $y\in A_0$ and $v\in\nu+2\bZ^3$ with $\cF_\flat^ky\in A_0+v$. Both $y$ and $\cF_\flat^ky$ are in $G$, hence
\begin{equation}\label{eq:per-margins}
d(\cF_\flat^iy)\ge d_i:=\beta(1+\min\{i,k-i\})^{-2},\qquad 0\le i\le k .
\end{equation}
Let $x_i,p_i,O_i,\vf_i$ be as in the previous subsection, for the orbit of $y$: the point $\cF_\flat^iy$ is $(x_i+s_\flat p_i,p_i)$. Let $c_{\rm r}$ be the constant of Lemma \ref{lem:reg-balls}. If $\eta<c_{\rm r}\beta$, by that lemma $y$ and $\cF_\flat^ky-v$ have the same last obstacle, in the cover, so $O_k=O_0+v$. Since $s_\flat<1$, \eqref{eq:per-close} holds. Moreover, by the same lemma,
\begin{equation}\label{eq:per-cos}
\begin{split}
&\cos\vf_i=c_-(\cF_\flat^iy)\ge c_{\rm r}d_i\qquad(1\le i\le k),\\
&\text{in particular}\quad\cos\vf_k\ge c_*:=c_{\rm r}\beta .
\end{split}
\end{equation}

We now show that the polygon follows the orbit. Let $z_i,u_i$ be the polygon of the previous subsection. By Lemma \ref{lem:per-shadow}, \eqref{eq:per-cos} and, for $\varpi_k=\varpi_0-e'$, Lemma \ref{lem:per-closing},
\[
\|\Delta_i\|+\|\varpi_i\|+\|\varpi_{i-1}\|\le\Const\eta\,(1+\ell_i)\,\theta^{\ell_i/(2N)},\qquad \ell_i=\min\{i,k-i\},\quad 1\le i\le k .
\]
Since $d_i=\beta(1+\ell_i)^{-2}$, and $\Delta_0=\Delta_k+e$, we can fix $\eta$, depending only on the table, such that, for all $k$,
\begin{equation}\label{eq:per-win}
\begin{split}
&\|\Delta_i\|+2\|\varpi_i\|+\|\varpi_{i-1}\|<c_{\rm r}d_i\qquad(1\le i\le k),\\
&\|\Delta_0\|+2\|\varpi_0\|<c_{\rm r}d_0 .
\end{split}
\end{equation}

It remains to show that the polygon is an orbit. Let $1\le i\le k$. By \eqref{eq:per-orbit}, \eqref{eq:per-cos} and \eqref{eq:per-win},
\[
\|(u_i-u_{i-1})-2\cos\vf_i\,n_i\|\le\|\varpi_i\|+\|\varpi_{i-1}\|<2\cos\vf_i ,
\]
so $u_i\ne u_{i-1}$. By Lemma \ref{lem:per-refl} the polygon is reflected at $z_i\in\partial O_i$, and not tangentially; by translation, the same holds at $z_0=z_k-v$.

It remains to see that the sides do not meet other obstacles. For $0\le i<k$ the point $\zeta_i=(z_i+s_\flat u_i,u_i)$ belongs to $\Sigma_\flat$, and its distance from $\cF_\flat^iy$ is at most $\|\Delta_i\|+(1+s_\flat)\|\varpi_i\|<c_{\rm r}d_i$, by \eqref{eq:per-win}. By Lemma \ref{lem:reg-balls}, the next obstacle of $\zeta_i$ is that of $\cF_\flat^iy$, that is, $O_{i+1}$. The half line from $z_i$ with direction $u_i$ enters $O_{i+1}$ at $z_{i+1}$, since $\langle u_i,n\rangle<0$ there, by Lemma \ref{lem:per-refl}. So $z_{i+1}$ is the next collision point and $\cF(z_i,u_i)=(z_{i+1},u_{i+1})$. Finally, $d(\zeta_i)>0$, because $c_{\rm r}\le1$, so there is no tangent contact.

In conclusion, $\cF^k(z_0,u_0)=(z_0+v,u_0)$ in the cover. Hence $a=(z_0,u_0)$ is a nonsingular periodic point with $w(a)=v\in\nu+2\bZ^3$, which is the first claim.

For the second claim, we apply the first one to the three vectors of the canonical basis of $\bZ^3$. The matrix of the three displacements is the identity modulo $2$, so its determinant is odd, hence not zero.\qed

\section*{List of symbols}
\ \\
We list the main symbols used in the paper grouped by the section where they are first defined. Appendix \ref{app:periodic} has its own notation for $c_0$, $G$, $\beta$, $p_i$, $u_i$, $\ell_i$, $\varpi_i$, $\Delta_i$, $N$ and $\eta$, and in Appendix \ref{app:density} $\Lambda$ is a cone.

\newcommand{\symgroup}[1]{\medskip\noindent{\em #1}}
\newlist{symbols}{description}{1}
\setlist[symbols]{style=multiline,leftmargin=2.9cm,labelwidth=2.7cm,labelsep=0.2cm,font=\normalfont,itemsep=1pt,topsep=3pt}

\symgroup{The billiard} (Section \ref{sec:setting}).
\begin{symbols}
\item[$B_j$, $\kappa_j$, $\kappa$, $\kappa_{\min}$] the obstacles and their curvatures (the radii are $\kappa_j^{-1}$); $\kappa$ is the curvature of the obstacle under consideration, and $\kappa_{\min}=\min_j\kappa_j$.
\item[$\cD$] the configuration space, that is, the torus $\bT^3$ without the interiors of the obstacles.
\item[$\Omega_0$, $\Omega$] the phase space $\cD\times\bS^2$, and its quotient that identifies the velocities before and after a collision.
\item[$\Phi_t$] the billiard flow.
\item[$\tau$, $\tau_{\min}$, $\tau_{\max}$] the time of the next collision, and its bounds from below (for a point that leaves an obstacle) and from above. In Section \ref{sec:CLT}, on $\Sigma_\flat$, $\tau$ also includes the time $s_\flat$ since the last collision.
\item[$\cM$, $\cF$, $\mu$] the states just after a collision, the billiard map and its invariant probability measure.   
\item[$n$, $\vf$] the unit normal to an obstacle, pointing into $\cD$, and the angle between the outgoing velocity and $n$; $\cos\vf=0$ is a tangency. The letter $n$ is also the unit normal to $\partial D$ in the definition of $\fP_u$ (in Section \ref{sec:boundary-evol} this normal is $\hat n$), and a number of collisions.
\item[$\vf_0$, $M$] no orbit has more than $M$ consecutive collisions with $|\vf|>\vf_0$ (Lemma \ref{def:mild-tangency}). In the proof of Proposition \ref{prop:first}, $M$ is a mass.
\item[$\varkappa$, $\Sigma_f$] the displacement between two collisions, in the cover $\bR^3$, and the covariance matrix of $f$ in the Central Limit Theorem \eqref{eq:CLT-cov}. In Section \ref{sec:proof-E}, $\varkappa$ is a number.
\item[$w(a)$] the displacement, in the cover, during one period of the periodic point $a$.
\end{symbols}

\symgroup{Collisions, wave fronts and cones} (Section \ref{sec:basic}).
\begin{symbols}
\item[$q_\pm$, $p_\pm$] position and momentum just before ($-$) and just after ($+$) a collision.
\item[$\bdelta q$, $\bdelta p$] the components of a tangent vector to the phase space.
\item[$\cR$] the reflection with respect to the plane orthogonal to $n$.
\item[$\eta$, $\eta_+$, $\hat\eta_+$] the components of $n$ orthogonal to $p$ and to $p_+$ \eqref{eq:eta-piu}, and the unit vector $-\eta_+/\sin\vf$. From Section \ref{sec:coupling-tools} on, $\eta$ is also a small number, see below.
\item[$\bU_t(B)$] the curvature, after a free flight of duration $t$, of a front of curvature $B$ \eqref{eq:GcK}.
\item[$\Theta$] the curvature of a front just after a collision \eqref{eq:Theta}.
\item[$\fm$, $\fl$] the two quadratic quantities, computed on two points of a front, that define monotonicity and the local cone condition \eqref{eq:secant-ml}.
\item[$\para$, $\parb$] the parameters of the local cone condition (Definition \ref{def:local-cone}).
\item[$\chi$, $\para_0$, $\para_+$] the constants that give the cone parameter after many collisions (\eqref{eq:chi-a0}, Proposition \ref{cor:secant-block}); $\para_+=\chi^M\para_0$ is defined before \eqref{eq:sp_manif}.
\end{symbols}

\symgroup{Standard pairs and families} (Section \ref{sec:standard}).
\begin{symbols}
\item[$\ell=((D,G),\rho)$] a standard pair: domain, graph and density (Definition \ref{def:standard-pairs}). In Theorem \ref{thm:lorentz}, Corollary \ref{cor:lorentz-D} and their proofs, $D$ is the diffusion matrix.
\item[$\boG$, $\boP$, $\bG$] the position and the momentum of the points of the pair, as functions on $D$, and $\bG=(\boG,\boP)$; $\bG(D)$ is the leaf \eqref{eq:etaG}.
\item[$B_G$] the curvature of the graph of $G$ \eqref{eq:BG-def}.
\item[$\Gamma$, $\Gamma_+$] the admissible graphs \eqref{eq:sp_manif}, and those with the better cone parameter $\para_+$.
\item[$\delta$] the size of the standard pairs.
\item[$\gamma$, $Z$, $\parc$] the H\"older exponent, and the bounds on the H\"older norm of $B_G$ and on the $\gamma$-H\"older constant of $\ln\rho$.
\item[$Z_\flat$, $\parc_\flat$] the thresholds for $Z$ and $\parc$: above them the bounds on the graphs and on the densities are invariant (Lemma \ref{lem:graph_regularity}, Proposition \ref{prop:children-densities}). The number $Z_0$ is the upper bound in \eqref{eq:Bbound}.
\item[$\cG=\{(p_i,\ell_i)\}$] a family of pairs $\ell_i$, with weights $p_i$.
\item[$\mu_\ell$, $\mu_\cG$] the probability measures associated with a pair and with a family.
\item[$\fP$, $\fP_u$] the integral of $\rho$ over $\partial D$, and that of $\rho\,|\langle n,u\rangle|$, with $n$ the unit normal to $\partial D$: the parts of $\partial D$ parallel to $u$ do not count in $\fP_u$ (Section \ref{sec:dir-families}).
\item[$W$, $\Lambda$] the functional $\fP+\Lambda\min_u\fP_u$, and the constant in it (Definition \ref{def:W}). In Section \ref{sec:basic} and at the beginning of Section \ref{sec:standard}, $W$ is a subset of $\Omega_0$.
\item[$B$] the constant in the bound $W\le B\delta^{-1}$ that defines the standard families (Definition \ref{def:standard-family}). Elsewhere $B$ is the curvature of a front.
\item[$\cH^1$] the one-dimensional Hausdorff measure.
\end{symbols}

\symgroup{One step} (Sections \ref{sec:evolution}--\ref{sec:boundary-evol}).
\begin{symbols}
\item[F, T, N] the types of steps: free flight, transversal, near tangent (Definition \ref{def:types}).
\item[$h$, $h_O$] the function whose sign says whether a line meets the obstacle: $h<0$ collision, $h=0$ tangency \eqref{eq:hdef}. In Section \ref{sec:CLT}, $h$ is a function on $\Sigma_\flat$.
\item[$D_c$, $D_f$, $\cS_b$] the colliding and the free part of $D$, and the level curves $\{h=b\}$; $\cS_0$ is the tangency.
\item[$D_*$] one of the sets $D_c$, $D_f$, $D$, according to the type of the step (Definition \ref{def:children}).
\item[$U$, $\ell_U$, $p_U$, $\Phi_t\ell$] a piece of the image of a pair, the corresponding child and its weight, and the family of the children (Definition \ref{def:cutting-rule}).
\item[$\cF^u_G$, $\Upsilon$] the map of a step, read in the charts, and its inverse (Section \ref{sec:graph}).
\item[$p_{G_1}$, $\pi$] the momentum at the base point of the chart of the image, and the projection on the plane orthogonal to it (Definition \ref{def:chart}). In Section \ref{sec:decay}, $\pi$ is a measure.
\item[$\theta$] the factor, less than one, by which a step contracts $W$ (Theorem \ref{prop:W-step}). In Appendices \ref{app:E} and \ref{app:periodic}, $\theta$ has other meanings; in $u_\theta$ (Section \ref{sec:dir-families}) and in the proof of Lemma \ref{lem:near-tangency} it is an angle.
\item[$c_k$, $\bL_k$] the values of $\cos\vf$ at which we cut near a tangency, and the layers between them \eqref{eq:layers}.
\item[$\nu_*$, $\nu$] the contraction factors, less than one, of the inverse of a step, for the positions and in the charts (Lemmata \ref{lem:separation}, \ref{lem:expansion} and \ref{lem:crushing}). From Section \ref{sec:coupling-tools} on, $\nu$ is usually a measure, and sometimes a unit normal; in the proof of Lemma \ref{lem:CLT-tube} it is again the constant of Lemma \ref{lem:expansion}. In Lemma \ref{lem:periodic} and in Appendix \ref{app:periodic}, $\nu\in\bZ^3$.
\item[$\hat\varsigma_G$] the unit normal to the level curves of $h$ (Lemma \ref{lem:singularity}).
\end{symbols}

\symgroup{Coupling} (Section \ref{sec:coupling-tools}).
\begin{symbols}
\item[$s_\flat$, $\Sigma_\flat$] the time $\tau_{\min}/4$, and the set of the points at time $s_\flat$ after a collision.
\item[$\cF_\flat$, $\mu^\flat$] the billiard map and its invariant measure, carried to $\Sigma_\flat$ by $\Phi_{s_\flat}$.
\item[$\pi_\flat$] the map that sends a point to the point of $\Sigma_\flat$ on its orbit, after its last collision.
\item[$\ell^\flat$, $\mu^\flat_\ell$, $\mu^\flat_\cG$] the images under $\pi_\flat$ of the leaf of $\ell$, of $\mu_\ell$ and of $\mu_\cG$.
\item[$\cF^n_{\flat,*}\cG$] the family of the descendants of the \matdescs{} of $\cG$ after $n$ collisions (Section \ref{sec:first-encounter}).
\item[$k_0$, $C_0$] the constants of the contraction of $W$ along the collisions (Lemma \ref{lem:counts}).
\item[$B_\ell(x)$] the curvature at $x$ of the wave front of $\ell$.
\item[$\bar\ell$, $\bar\cG$, $x'$] a bar denotes the second family, a prime the partner of a point (Definitions \ref{def:partners} and \ref{def:coupled}).
\item[$\fv$, $\fe$, $\fh$] the map from a point to its partner, and the gaps between their momenta and between the curvatures of their fronts (Definitions \ref{def:partners} and \ref{def:coupled}).
\item[$\fq$] the density, with values in $[0,1]$, of the coupled part of \amatdesc{} (Definition \ref{def:coupled}).
\item[$\eta$, $\fe_*$] upper bounds for the gaps: $\eta$ for both gaps in an $\eta$-coupling (Definition \ref{def:coupled}), while in an initial coupling $\fh\le\eta$ and $\fe\le\fe_*$ (Definition \ref{def:initial}). In Definitions \ref{def:good-partner} and \ref{def:update}, $\fe_*$ is any upper bound for the momentum gap.
\item[$\fd$, $\fd_*$, $\fh_*$] a bound for the logarithm of the mismatch of the densities in one collision (Lemma \ref{lem:mismatch}), and the bounds for $\fd$ and for the curvature gap in an update (Definition \ref{def:update}).
\item[$\fq_k$, $\fv_k$, $\mu_k$] the coupled density, the partner map and the image of $\mu^\flat_\ell$ after $k$ collisions (Proposition \ref{prop:persistence}).
\item[$\fe_k$, $\fh_k$, $\fd_k$, $\fP_k$] the values of $\fe_*$, $\fh_*$, $\fd_*$ at the level $k$, and the weighted sum of $\fP$ over the pieces (proof of Proposition \ref{prop:persistence}).
\item[$K_0$] the constant in the definition of an initial coupling (Definition \ref{def:initial}).
\item[$C_\flat$] a large constant that depends only on the table, on the cone and on $Z$ (Section \ref{sec:one-collision}).
\item[$\operatorname{Hol}(\cdot)$] the $\gamma$-H\"older constant of a function, for the distance of $\Sigma_\flat$ (Definition \ref{def:initial}).
\item[$\lambda$, $\vartheta$] rates less than one: $\lambda$ for the contraction of the momentum gap in one collision \eqref{eq:lambda}, $\vartheta$ for the decay in Proposition \ref{prop:persistence}. In the theorems of Section \ref{sec:setting}, $\vartheta$ is the rate of mixing.
\item[$\beta$] the exponent $\gamma/(2+2\gamma)$ (Section \ref{sec:alignment}).
\item[$\fS_n$, $\fR_n$] the singular set of order $n$ and its complement in $\Sigma_\flat$; the past is $n\ge0$, the future $n<0$ (Definition \ref{def:sing}).
\item[$z^*$] the time reversal of $z\in\Sigma_\flat$ (proof of Lemma \ref{lem:sing}).
\item[$\rho_0$] the radius of the discs on which two \matdescs{} are coupled (Section \ref{sec:alignment}).
\item[$c_E$] the fraction of the mass in the equidistribution property (Definition \ref{def:E}).
\end{symbols}

\symgroup{Exponential mixing} (Section \ref{sec:decay}).
\begin{symbols}
\item[$N_c$] the number of collisions in a unit of time of the coupling scheme.
\item[$\cU_r$] the probability measures that become the measure of a standard family after $rN_c$ collisions (Definition \ref{def:classes}).
\item[$\cP_r$] the pairs of measures that have been coupled for $r$ units of time (Definition \ref{def:coupled-mass}).
\item[$c_r$, $u_r$] the coupled and the uncoupled masses (Definition \ref{def:decomposition}).
\item[$p_c$] the fraction of the mass of class zero that is coupled in a unit of time.
\item[$(\cZ,\fs)$] the measure space of the sources (Lemma \ref{lem:sources}).
\end{symbols}

\symgroup{The Central Limit Theorem} (Section \ref{sec:CLT}).
\begin{symbols}
\item[$c_-$, $c_+$, $\fS_s$] the cosines of the angles of the last and of the next collision of a point of $\Sigma_\flat$, and the set $\fS_{-1}\cup\{c_-=0\}$.
\item[$\cT_L(\rho)$, $\cO_L(\rho)$] the tubes around a periodic orbit, in the future and in the past (Section \ref{sec:CLT-var}).
\item[$c_{\rm r}$] the constant of Lemma \ref{lem:reg-balls}, not to be confused with the coupled mass $c_r$.
\end{symbols}

\symgroup{Constants.} We denote by $\Const$ (large) and $\const$ (small) positive constants, possibly different at each occurrence, that depend only on the table and possibly on $\para$, $\parb$ and, from Section \ref{sec:coupling-tools} on, on $\gamma$, $Z$ and $\parc$, unless we say otherwise.

\bibliographystyle{amsalpha}
\bibliography{refs}

@book {AFP00,
    AUTHOR = {Ambrosio, Luigi and Fusco, Nicola and Pallara, Diego},
     TITLE = {Functions of bounded variation and free discontinuity
              problems},
    SERIES = {Oxford Mathematical Monographs},
 PUBLISHER = {The Clarendon Press, Oxford University Press, New York},
      YEAR = {2000},
     PAGES = {xviii+434},
      ISBN = {0-19-850245-1},
   MRCLASS = {49-02 (49J45 49K10 49Qxx)},
  MRNUMBER = {1857292},
MRREVIEWER = {J.\ E.\ Brothers},
}

@article {MR2448022,
    AUTHOR = {Bachurin, P. and B\'alint, P. and T\'oth, I. P.},
     TITLE = {Local ergodicity for systems with growth properties including
              multi-dimensional dispersing billiards},
   JOURNAL = {Israel J. Math.},
  FJOURNAL = {Israel Journal of Mathematics},
    VOLUME = {167},
      YEAR = {2008},
     PAGES = {155--175},
      ISSN = {0021-2172,1565-8511},
   MRCLASS = {37A25 (28D15 37D20 37D50)},
  MRNUMBER = {2448022},
MRREVIEWER = {Roberto\ Markarian},
       DOI = {10.1007/s11856-008-1045-7},
       URL = {https://doi.org/10.1007/s11856-008-1045-7},
}

@article {MR3742756,
    AUTHOR = {Baladi, V. and Demers, M. F. and Liverani, C.},
     TITLE = {Exponential decay of correlations for finite horizon {S}inai
              billiard flows},
   JOURNAL = {Invent. Math.},
  FJOURNAL = {Inventiones Mathematicae},
    VOLUME = {211},
      YEAR = {2018},
    NUMBER = {1},
     PAGES = {39--177},
      ISSN = {0020-9910,1432-1297},
   MRCLASS = {37D50 (37A50)},
  MRNUMBER = {3742756},
MRREVIEWER = {Hongkun\ Zhang},
       DOI = {10.1007/s00222-017-0745-1},
       URL = {https://doi.org/10.1007/s00222-017-0745-1},
}

@article {MR1915299,
    AUTHOR = {B\'alint, P. and Chernov, N. and Sz\'asz, D. and T\'oth, I. P.},
     TITLE = {Multi-dimensional semi-dispersing billiards: singularities and
              the fundamental theorem},
   JOURNAL = {Ann. Henri Poincar\'e},
  FJOURNAL = {Annales Henri Poincar\'e. A Journal of Theoretical and
              Mathematical Physics},
    VOLUME = {3},
      YEAR = {2002},
    NUMBER = {3},
     PAGES = {451--482},
      ISSN = {1424-0637,1424-0661},
   MRCLASS = {37D50 (37A25 37A60 82C05)},
  MRNUMBER = {1915299},
MRREVIEWER = {Roberto\ Markarian},
       DOI = {10.1007/s00023-002-8624-7},
       URL = {https://doi.org/10.1007/s00023-002-8624-7},
}

@article {MR2052299,
    AUTHOR = {B\'alint, P. and Chernov, N. and Sz\'asz, D. and T\'oth, I. P.},
     TITLE = {Geometry of multi-dimensional dispersing billiards},
   JOURNAL = {Ast\'erisque},
  FJOURNAL = {Ast\'erisque},
    NUMBER = {286},
      YEAR = {2003},
     PAGES = {119--150},
      ISSN = {0303-1179,2492-5926},
   MRCLASS = {37D50 (37A60 37N20)},
  MRNUMBER = {2052299},
MRREVIEWER = {Roberto\ Markarian},
}

@article {MR2453251,
    AUTHOR = {B\'alint, P. and T\'oth, I. P.},
     TITLE = {Exponential decay of correlations in multi-dimensional
              dispersing billiards},
   JOURNAL = {Ann. Henri Poincar\'e},
  FJOURNAL = {Annales Henri Poincar\'e. A Journal of Theoretical and
              Mathematical Physics},
    VOLUME = {9},
      YEAR = {2008},
    NUMBER = {7},
     PAGES = {1309--1369},
      ISSN = {1424-0637,1424-0661},
   MRCLASS = {37D50 (37A25 37A60)},
  MRNUMBER = {2453251},
MRREVIEWER = {Nikolai\ Chernov},
       DOI = {10.1007/s00023-008-0389-1},
       URL = {https://doi.org/10.1007/s00023-008-0389-1},
}

@article {MR2914139,
    AUTHOR = {B\'alint, P. and T\'oth, I. P.},
     TITLE = {Example for exponential growth of complexity in a finite
              horizon multi-dimensional dispersing billiard},
   JOURNAL = {Nonlinearity},
  FJOURNAL = {Nonlinearity},
    VOLUME = {25},
      YEAR = {2012},
    NUMBER = {5},
     PAGES = {1275--1297},
      ISSN = {0951-7715,1361-6544},
   MRCLASS = {37D50},
  MRNUMBER = {2914139},
MRREVIEWER = {Roberto\ Markarian},
       DOI = {10.1088/0951-7715/25/5/1275},
       URL = {https://doi.org/10.1088/0951-7715/25/5/1275},
}

@article {MR3775149,
    AUTHOR = {B\'alint, P. and N\'andori, P. and Sz\'asz, D. and T\'oth, I. P.},
     TITLE = {Equidistribution for standard pairs in planar dispersing
              billiard flows},
   JOURNAL = {Ann. Henri Poincar\'e},
  FJOURNAL = {Annales Henri Poincar\'e. A Journal of Theoretical and
              Mathematical Physics},
    VOLUME = {19},
      YEAR = {2018},
    NUMBER = {4},
     PAGES = {979--1042},
      ISSN = {1424-0637,1424-0661},
   MRCLASS = {37D50 (60G30 81P40)},
  MRNUMBER = {3775149},
MRREVIEWER = {Massimo\ Campanino},
       DOI = {10.1007/s00023-018-0648-8},
       URL = {https://doi.org/10.1007/s00023-018-0648-8},
}

@article {MR2059040,
    AUTHOR = {B\"or\"oczky, Jr., K. and Tardos, G.},
     TITLE = {The longest segment in the complement of a packing},
   JOURNAL = {Mathematika},
  FJOURNAL = {Mathematika. A Journal of Pure and Applied Mathematics},
    VOLUME = {49},
      YEAR = {2002},
    NUMBER = {1-2},
     PAGES = {45--49},
      ISSN = {0025-5793},
   MRCLASS = {52C17},
  MRNUMBER = {2059040},
MRREVIEWER = {Chuanming\ Zong},
       DOI = {10.1112/S002557930001603X},
       URL = {https://doi.org/10.1112/S002557930001603X},
}

@article {MR606459,
    AUTHOR = {Bunimovich, L. A. and Sina{\u\i}, Ya. G.},
     TITLE = {Statistical properties of {L}orentz gas with periodic
              configuration of scatterers},
   JOURNAL = {Comm. Math. Phys.},
  FJOURNAL = {Communications in Mathematical Physics},
    VOLUME = {78},
      YEAR = {1981},
    NUMBER = {4},
     PAGES = {479--497},
      ISSN = {0010-3616,1432-0916},
   MRCLASS = {82A05 (58F11 58F13 60F17 60K35)},
  MRNUMBER = {606459},
MRREVIEWER = {Sheldon\ Goldstein},
       URL = {http://projecteuclid.org/euclid.cmp/1103908786},
}

@article {BSC91,
    AUTHOR = {Bunimovich, L. A. and Sina\u i, Ya.\ G. and Chernov, N. I.},
     TITLE = {Statistical properties of two-dimensional hyperbolic
              billiards},
   JOURNAL = {Uspekhi Mat. Nauk},
  FJOURNAL = {Akademiya Nauk SSSR i Moskovskoe Matematicheskoe Obshchestvo.
              Uspekhi Matematicheskikh Nauk},
    VOLUME = {46},
      YEAR = {1991},
    NUMBER = {4(280)},
     PAGES = {43--92, 192},
      ISSN = {0042-1316},
   MRCLASS = {58F11 (58F15 60J60)},
  MRNUMBER = {1138952},
MRREVIEWER = {Valery\ Covachev},
       DOI = {10.1070/RM1991v046n04ABEH002827},
       URL = {https://doi.org/10.1070/RM1991v046n04ABEH002827},
}

@article {MR5068786,
    AUTHOR = {Canestrari, G.},
     TITLE = {On linear response for discontinuous perturbations of smooth
              endomorphisms},
   JOURNAL = {Adv. Math.},
  FJOURNAL = {Advances in Mathematics},
    VOLUME = {497},
      YEAR = {2026},
     PAGES = {Paper No. 111008},
      ISSN = {0001-8708,1090-2082},
   MRCLASS = {37C40 (37A25 37C75 37C83 37D45)},
  MRNUMBER = {5068786},
       DOI = {10.1016/j.aim.2026.111008},
       URL = {https://doi.org/10.1016/j.aim.2026.111008},
}

@misc{Can26,
  author       = {Canestrari, G.},
  title        = {Linear response for {S}inai billiards with small holes},
  year         = {2026},
  howpublished = {Preprint, arXiv:2604.19671},
}

@article {MR1675363,
    AUTHOR = {Chernov, N.},
     TITLE = {Decay of correlations and dispersing billiards},
   JOURNAL = {J. Stat. Phys.},
  FJOURNAL = {Journal of Statistical Physics},
    VOLUME = {94},
      YEAR = {1999},
    NUMBER = {3-4},
     PAGES = {513--556},
      ISSN = {0022-4715,1572-9613},
   MRCLASS = {37D50 (28D05 37A99 37C40 82C40)},
  MRNUMBER = {1675363},
MRREVIEWER = {Guido\ Gentile},
       DOI = {10.1023/A:1004581304939},
       URL = {https://doi.org/10.1023/A:1004581304939},
}

@article {MR2219528,
    AUTHOR = {Chernov, N.},
     TITLE = {Advanced statistical properties of dispersing billiards},
   JOURNAL = {J. Stat. Phys.},
  FJOURNAL = {Journal of Statistical Physics},
    VOLUME = {122},
      YEAR = {2006},
    NUMBER = {6},
     PAGES = {1061--1094},
      ISSN = {0022-4715,1572-9613},
   MRCLASS = {37D50 (37A50 37A60 60F05 60F15 60F17 82C05)},
  MRNUMBER = {2219528},
MRREVIEWER = {Roberto\ Markarian},
       DOI = {10.1007/s10955-006-9036-8},
       URL = {https://doi.org/10.1007/s10955-006-9036-8},
}

@article {MR1665752,
    AUTHOR = {Chernov, N.},
     TITLE = {Statistical properties of piecewise smooth hyperbolic systems
              in high dimensions},
   JOURNAL = {Discrete Contin. Dyn. Syst.},
  FJOURNAL = {Discrete and Continuous Dynamical Systems},
    VOLUME = {5},
      YEAR = {1999},
    NUMBER = {2},
     PAGES = {425--448},
      ISSN = {1078-0947,1553-5231},
   MRCLASS = {58F15 (28D05 58F11)},
  MRNUMBER = {1665752},
MRREVIEWER = {Heber\ Enrich},
       DOI = {10.3934/dcds.1999.5.425},
       URL = {https://doi.org/10.3934/dcds.1999.5.425},
}

@article {Che94,
    AUTHOR = {Chernov, N. I.},
     TITLE = {Statistical properties of the periodic {L}orentz gas.
              {M}ultidimensional case},
   JOURNAL = {J. Statist. Phys.},
  FJOURNAL = {Journal of Statistical Physics},
    VOLUME = {74},
      YEAR = {1994},
    NUMBER = {1-2},
     PAGES = {11--53},
      ISSN = {0022-4715,1572-9613},
   MRCLASS = {58F11 (58F03 58F15 82C40)},
  MRNUMBER = {1257815},
MRREVIEWER = {Andr\'as\ Kr\'amli},
       DOI = {10.1007/BF02186805},
       URL = {https://doi.org/10.1007/BF02186805},
}

@article {MR2499824,
    AUTHOR = {Chernov, N. and Dolgopyat, D.},
     TITLE = {Brownian {B}rownian motion. {I}},
   JOURNAL = {Mem. Amer. Math. Soc.},
  FJOURNAL = {Memoirs of the American Mathematical Society},
    VOLUME = {198},
      YEAR = {2009},
    NUMBER = {927},
     PAGES = {viii+193},
      ISSN = {0065-9266,1947-6221},
      ISBN = {978-0-8218-4282-9},
   MRCLASS = {37D50 (34C29 60F17 60J65 82C31)},
  MRNUMBER = {2499824},
MRREVIEWER = {P\'eter\ B\'alint},
       DOI = {10.1090/memo/0927},
       URL = {https://doi.org/10.1090/memo/0927},
}

@book {MR2229799,
    AUTHOR = {Chernov, N. and Markarian, R.},
     TITLE = {Chaotic billiards},
    SERIES = {Mathematical Surveys and Monographs},
    VOLUME = {127},
 PUBLISHER = {American Mathematical Society, Providence, RI},
      YEAR = {2006},
     PAGES = {xii+316},
      ISBN = {0-8218-4096-7},
   MRCLASS = {37D50 (37D45 37N20)},
  MRNUMBER = {2229799},
MRREVIEWER = {Serge\ E.\ Troubetzkoy},
       DOI = {10.1090/surv/127},
       URL = {https://doi.org/10.1090/surv/127},
}

@article {MR3556527,
    AUTHOR = {De Simoi, J. and Liverani, C.},
     TITLE = {Statistical properties of mostly contracting fast-slow
              partially hyperbolic systems},
   JOURNAL = {Invent. Math.},
  FJOURNAL = {Inventiones Mathematicae},
    VOLUME = {206},
      YEAR = {2016},
    NUMBER = {1},
     PAGES = {147--227},
      ISSN = {0020-9910,1432-1297},
   MRCLASS = {37D30 (37A25 37A50 37C30 60F10)},
  MRNUMBER = {3556527},
MRREVIEWER = {Xueting\ Tian},
       DOI = {10.1007/s00222-016-0651-y},
       URL = {https://doi.org/10.1007/s00222-016-0651-y},
}

@article {MR3205751,
    AUTHOR = {De Simoi, J. and T\'oth, I. P.},
     TITLE = {An expansion estimate for dispersing planar billiards with
              corner points},
   JOURNAL = {Ann. Henri Poincar\'e},
  FJOURNAL = {Annales Henri Poincar\'e. A Journal of Theoretical and
              Mathematical Physics},
    VOLUME = {15},
      YEAR = {2014},
    NUMBER = {6},
     PAGES = {1223--1243},
      ISSN = {1424-0637,1424-0661},
   MRCLASS = {37D50},
  MRNUMBER = {3205751},
MRREVIEWER = {Andrew\ Parrish},
       DOI = {10.1007/s00023-013-0272-6},
       URL = {https://doi.org/10.1007/s00023-013-0272-6},
}

@article {MR2241812,
    AUTHOR = {Dolgopyat, D.},
     TITLE = {Averaging and invariant measures},
   JOURNAL = {Mosc. Math. J.},
  FJOURNAL = {Moscow Mathematical Journal},
    VOLUME = {5},
      YEAR = {2005},
    NUMBER = {3},
     PAGES = {537--576},
      ISSN = {1609-3321,1609-4514},
   MRCLASS = {37D30 (34C29 37A50 37C40)},
  MRNUMBER = {2241812},
MRREVIEWER = {Da-Quan\ Jiang},
       DOI = {10.17323/1609-4514-2005-5-3-537-576},
       URL = {https://doi.org/10.17323/1609-4514-2005-5-3-537-576},
}

@article {Dol04lim,
    AUTHOR = {Dolgopyat, Dmitry},
     TITLE = {Limit theorems for partially hyperbolic systems},
   JOURNAL = {Trans. Amer. Math. Soc.},
  FJOURNAL = {Transactions of the American Mathematical Society},
    VOLUME = {356},
      YEAR = {2004},
    NUMBER = {4},
     PAGES = {1637--1689},
      ISSN = {0002-9947,1088-6850},
   MRCLASS = {37D30 (37C40 60F15)},
  MRNUMBER = {2034323},
MRREVIEWER = {Lorenzo\ J.\ D\'iaz},
       DOI = {10.1090/S0002-9947-03-03335-X},
       URL = {https://doi.org/10.1090/S0002-9947-03-03335-X},
}

@misc{Esl26,
  author       = {Eslami, P.},
  title        = {An explicit three-dimensional dispersing billiard with finite horizon},
  year         = {2026},
  howpublished = {Preprint, arXiv:2611.25175},
}

@misc{Esl17,
  author       = {Eslami, P.},
  title        = {On piecewise expanding maps},
  year         = {2017},
  howpublished = {Preprint, arXiv:1711.09245},
}

@book {Fed69,
    AUTHOR = {Federer, Herbert},
     TITLE = {Geometric measure theory},
    SERIES = {Die Grundlehren der mathematischen Wissenschaften},
    VOLUME = {Band 153},
 PUBLISHER = {Springer-Verlag New York, Inc., New York},
      YEAR = {1969},
     PAGES = {xiv+676},
   MRCLASS = {28.80 (26.00)},
  MRNUMBER = {257325},
MRREVIEWER = {J.\ E.\ Brothers},
}

@article {MR1051504,
    AUTHOR = {Kr\'amli, A. and Sim\'anyi, N. and Sz\'asz, D.},
     TITLE = {A ``transversal'' fundamental theorem for semi-dispersing
              billiards},
   JOURNAL = {Comm. Math. Phys.},
  FJOURNAL = {Communications in Mathematical Physics},
    VOLUME = {129},
      YEAR = {1990},
    NUMBER = {3},
     PAGES = {535--560},
      ISSN = {0010-3616,1432-0916},
   MRCLASS = {58F11 (58F18)},
  MRNUMBER = {1051504},
MRREVIEWER = {Valery\ Covachev},
       URL = {http://projecteuclid.org/euclid.cmp/1104180851},
}

@book {Kur68,
    AUTHOR = {Kuratowski, K.},
     TITLE = {Topology. {V}ol. {II}},
   EDITION = {New},
      NOTE = {Translated from the French by A. Kirkor},
 PUBLISHER = {Academic Press, New York-London; Pa\'nstwowe Wydawnictwo
              Naukowe [Polish Scientific Publishers], Warsaw},
      YEAR = {1968},
     PAGES = {xiv+608},
   MRCLASS = {54.00},
  MRNUMBER = {259835},
}

@article {MR1924485,
    AUTHOR = {Henk, M. and Zong, C.},
     TITLE = {Segments in ball packings},
   JOURNAL = {Mathematika},
  FJOURNAL = {Mathematika. A Journal of Pure and Applied Mathematics},
    VOLUME = {47},
      YEAR = {2000},
    NUMBER = {1-2},
     PAGES = {31--38},
      ISSN = {0025-5793},
   MRCLASS = {52C17 (05B40 11H31)},
  MRNUMBER = {1924485},
MRREVIEWER = {Peter\ M.\ Gruber},
       DOI = {10.1112/S0025579300015692},
       URL = {https://doi.org/10.1112/S0025579300015692},
}

@incollection {Liv96,
    AUTHOR = {Liverani, Carlangelo},
     TITLE = {Central limit theorem for deterministic systems},
 BOOKTITLE = {International {C}onference on {D}ynamical {S}ystems
              ({M}ontevideo, 1995)},
    SERIES = {Pitman Res. Notes Math. Ser.},
    VOLUME = {362},
     PAGES = {56--75},
 PUBLISHER = {Longman, Harlow},
      YEAR = {1996},
      ISBN = {0-582-30296-X},
   MRCLASS = {28D05 (60F05)},
  MRNUMBER = {1460797},
MRREVIEWER = {Nikolai\ Chernov},
}

@book {Mat95,
    AUTHOR = {Mattila, Pertti},
     TITLE = {Geometry of sets and measures in {E}uclidean spaces},
    SERIES = {Cambridge Studies in Advanced Mathematics},
    VOLUME = {44},
      NOTE = {Fractals and rectifiability},
 PUBLISHER = {Cambridge University Press, Cambridge},
      YEAR = {1995},
     PAGES = {xii+343},
      ISBN = {0-521-46576-1; 0-521-65595-1},
   MRCLASS = {28A75 (49Q20)},
  MRNUMBER = {1333890},
MRREVIEWER = {Harold\ Parks},
       DOI = {10.1017/CBO9780511623813},
       URL = {https://doi.org/10.1017/CBO9780511623813},
}

@misc{NT26,
  author       = {N{\'a}ndori, P. and T{\'o}th, I. P.},
  title        = {Explicit examples of dispersing billiards on the torus with finite horizon and no corner points},
  year         = {2026},
  howpublished = {Preprint, arXiv:2612.15017},
}

@article {MR721733,
    AUTHOR = {Pesin, Ya. B. and Sina{\u\i}, Ya. G.},
     TITLE = {Gibbs measures for partially hyperbolic attractors},
   JOURNAL = {Ergodic Theory Dynam. Systems},
  FJOURNAL = {Ergodic Theory and Dynamical Systems},
    VOLUME = {2},
      YEAR = {1982},
    NUMBER = {3-4},
     PAGES = {417--438},
      ISSN = {0143-3857,1469-4417},
   MRCLASS = {58F11 (34C35)},
  MRNUMBER = {721733},
MRREVIEWER = {M.\ I.\ Brin},
       DOI = {10.1017/S014338570000170X},
       URL = {https://doi.org/10.1017/S014338570000170X},
}

@book {Rud87,
    AUTHOR = {Rudin, Walter},
     TITLE = {Real and complex analysis},
   EDITION = {Third},
 PUBLISHER = {McGraw-Hill Book Co., New York},
      YEAR = {1987},
     PAGES = {xiv+416},
      ISBN = {0-07-054234-1},
   MRCLASS = {00A05 (26-01 30-01 46-01)},
  MRNUMBER = {924157},
}

@article {MR274721,
    AUTHOR = {Sina{\u\i}, Ya. G.},
     TITLE = {Dynamical systems with elastic reflections. {E}rgodic
              properties of dispersing billiards},
   JOURNAL = {Russian Math. Surveys},
  FJOURNAL = {Russian Mathematical Surveys},
    VOLUME = {25},
      YEAR = {1970},
    NUMBER = {2},
     PAGES = {137--189},
      ISSN = {0042-1316},
   MRCLASS = {28.70},
  MRNUMBER = {274721},
MRREVIEWER = {V.\ Drobot},
}

@article {MR896880,
    AUTHOR = {Sina{\u\i}, Ya. G. and Chernov, N.},
     TITLE = {Ergodic properties of certain systems of two-dimensional discs and three-dimensional balls},
   JOURNAL = {Russian Math. Surveys},
  FJOURNAL = {Russian Mathematical Surveys},
    VOLUME = {42},
      YEAR = {1987},
    NUMBER = {3},
     PAGES = {181--207},
      ISSN = {0042-1316},
   MRCLASS = {58F15 (28D05 58F11 82A05)},
  MRNUMBER = {896880},
MRREVIEWER = {Luchezar\ Stojanov},
}

@incollection {MR3716095,
    AUTHOR = {Sz{\'a}sz, D.},
     TITLE = {Multidimensional hyperbolic billiards},
 BOOKTITLE = {Dynamical systems, ergodic theory, and probability: in memory
              of {K}olya {C}hernov},
    SERIES = {Contemp. Math.},
    VOLUME = {698},
     PAGES = {201--220},
 PUBLISHER = {American Mathematical Society, Providence, RI},
      YEAR = {2017},
      ISBN = {978-1-4704-2773-3; 978-1-4704-4224-8},
   MRCLASS = {37D50},
  MRNUMBER = {3716095},
       DOI = {10.1090/conm/698/14028},
       URL = {https://doi.org/10.1090/conm/698/14028},
}

@article {MR1637655,
    AUTHOR = {Young, L.-S.},
     TITLE = {Statistical properties of dynamical systems with some
              hyperbolicity},
   JOURNAL = {Ann. of Math. (2)},
  FJOURNAL = {Annals of Mathematics. Second Series},
    VOLUME = {147},
      YEAR = {1998},
    NUMBER = {3},
     PAGES = {585--650},
      ISSN = {0003-486X,1939-8980},
   MRCLASS = {58F15 (58F11)},
  MRNUMBER = {1637655},
MRREVIEWER = {Nikolai\ Chernov},
       DOI = {10.2307/120960},
       URL = {https://doi.org/10.2307/120960},
}

@article {MR1750438,
    AUTHOR = {Young, L.-S.},
     TITLE = {Recurrence times and rates of mixing},
   JOURNAL = {Israel J. Math.},
  FJOURNAL = {Israel Journal of Mathematics},
    VOLUME = {110},
      YEAR = {1999},
     PAGES = {153--188},
      ISSN = {0021-2172,1565-8511},
   MRCLASS = {37D25 (37A25 37D50)},
  MRNUMBER = {1750438},
MRREVIEWER = {Benoit\ Saussol},
       DOI = {10.1007/BF02808180},
       URL = {https://doi.org/10.1007/BF02808180},
}
\end{document}